\documentclass[11pt,reqno]{amsart}
\usepackage[margin=1in]{geometry}
\usepackage{amssymb}
\usepackage{graphicx}
\usepackage{float}
\usepackage{xcolor} 
\usepackage{tensor}
\usepackage{amsmath}
\usepackage{amsthm}
\usepackage{pxfonts, bm, mathtools}
\usepackage{dsfont}
\usepackage{mathrsfs}
\usepackage{appendix}
\usepackage{comment}

\makeatletter
\renewcommand{\subsubsection}{\@startsection{subsubsection}{3}%
  \z@{.5\linespacing\@plus.7\linespacing}{.25\linespacing}%
  {\normalfont\itshape}}
\renewcommand{\paragraph}{\@startsection{paragraph}{4}%
  \z@\z@{-\fontdimen2\font}%
  {\normalfont\bfseries}}
\makeatother

\usepackage{enumitem}
\setlist[enumerate]{leftmargin=1.5em}

\setlist[itemize]{leftmargin=1.5em}
\usepackage{seqsplit} 
\usepackage{caption}
\usepackage{subcaption}
\usepackage{flafter}
\makeatletter
\def\fps@figure{!htp}
\makeatother
\newlength{\numprofilepanelheight}
\newcommand{\numprofiletriptych}[4]{%
\begingroup
\renewcommand{\thesubfigure}{\Alph{subfigure}}%
\captionsetup[subfigure]{font=scriptsize,labelformat=parens,labelsep=space,
justification=centering,singlelinecheck=false,skip=3pt}%
\setlength{\numprofilepanelheight}{.275\textwidth}%
\begin{subfigure}[b]{.32\textwidth}\centering
\includegraphics[width=\linewidth,height=\numprofilepanelheight,keepaspectratio,trim={0 0 #3 21bp},clip]{#1}%
\caption{Vorticity and streamlines}
\end{subfigure}\hfill
\begin{subfigure}[b]{.29\textwidth}\centering
\includegraphics[width=\linewidth,height=\numprofilepanelheight,keepaspectratio,trim={#4 0 0 21bp},clip]{#1}%
\caption{Centerline profile}
\end{subfigure}\hfill
\begin{subfigure}[b]{.37\textwidth}\centering
\includegraphics[width=\linewidth]{#2}%
\caption{Vorticity surface}
\end{subfigure}%
\endgroup
}
\usepackage{placeins}
\usepackage{ulem}

\usepackage{thmtools}
\usepackage{thm-restate}
\usepackage{lipsum}

\usepackage{todonotes}

\mathtoolsset{showonlyrefs}

\definecolor{green}{rgb}{0,0.5,0} 

\newcommand{\dd}{\textrm{d}}

\newtheorem{thm}{Theorem}[section]

\newtheorem{lem}[thm]{Lemma}
\newtheorem{prop}[thm]{Proposition}

\newtheorem{defn}[thm]{Definition}

\newtheorem{rem}[thm]{Remark}

\theoremstyle{definition}

\newtheorem{numobs}[thm]{Numerical Results}

\numberwithin{equation}{section}

\usepackage[hypertexnames=false]{hyperref}

\newcommand{\nrm}[1]{\Vert#1\Vert}
\newcommand{\abs}[1]{\left\vert#1\right\vert}

\newcommand{\set}[1]{\{#1\}}
\newcommand{\Set}[1]{\left\{#1\right\}}
\newcommand{\tld}[1]{\widetilde{#1}}

\newcommand{\wht}[1]{\widehat{#1}}
\newcommand{\nnrm}[1]{{\vert\kern-0.25ex\vert\kern-0.25ex\vert #1 
		\vert\kern-0.25ex\vert\kern-0.25ex\vert}}

\newcommand{\dist}{\mathrm{dist}\,}
\newcommand{\sgn}{{\mathrm{sgn}}\,}
\newcommand{\supp}{{\mathrm{supp}}\,}

\newcommand{\aeq}{\simeq}

\newcommand{\lap}{\Delta}

\newcommand{\rd}{\partial}
\newcommand{\nb}{\nabla}

\newcommand{\imp}{\Rightarrow}

\newcommand{\impmi}{\Leftrightarrow}

\newcommand{\0}{\emptyset}

\newcommand{\ift}{\infty}

\newcommand{\alp}{\alpha}
\newcommand{\bt}{\beta}
\newcommand{\gmm}{\gamma}
\newcommand{\Gmm}{\Gamma}
\newcommand{\dlt}{\delta}

\newcommand{\eps}{\varepsilon}

\newcommand{\kpp}{\kappa}
\newcommand{\lmb}{\lambda}

\newcommand{\sgm}{\sigma}

\newcommand{\tht}{\theta}

\newcommand{\omg}{\omega}
\newcommand{\Omg}{\Omega}

\newcommand{\zt}{\zeta}

\newcommand{\bfa}{{\bf a}}

\newcommand{\bfe}{{\bf e}}

\newcommand{\bfr}{{\bf r}}

\newcommand{\bfx}{{\bf x}}
\newcommand{\bfy}{{\bf y}}
\newcommand{\bfz}{{\bf z}}

\newcommand{\bfA}{{\bf A}}

\newcommand{\bfF}{{\bf F}}

\newcommand{\bfX}{{\bf X}}
\newcommand{\bfY}{{\bf Y}}

\newcommand{\bbM}{\mathbb M}
\newcommand{\bbN}{\mathbb N}

\newcommand{\bbR}{\mathbb R}

\newcommand{\bbV}{\mathbb V}

\newcommand{\calA}{\mathcal A}
\newcommand{\calB}{\mathcal B}

\newcommand{\calD}{\mathcal D}
\newcommand{\calE}{\mathcal E}
\newcommand{\calF}{\mathcal F}

\newcommand{\calI}{\mathcal I}

\newcommand{\calK}{\mathcal K}
\newcommand{\calL}{\mathcal L}

\newcommand{\calO}{\mathcal O}

\newcommand{\calS}{\mathcal S}

\newcommand{\weakto}{\rightharpoonup}

\newcommand{\Abs}[1]{\left\vert#1\right\vert}		
\newcommand{\f}[2]{\frac{#1}{#2}}       
\newcommand{\ii}[2]{\int_{#1}^{#2}}     

\newcommand{\q}{\text{ }}       
\newcommand{\qd}{\quad }
\newcommand{\qqd}{\qquad }

\newcommand{\bfone}{\mathbf{1}}

\newcommand{\ol}[1]{\overline{#1}}

\newcommand{\domain}{{\bbR^2_+}}
\newcommand{\paren}[1]{\left(#1\right)}
\newcommand{\lp}[1]{{L^{#1}(\bbR^2_+)}}
\newcommand{\lnrm}[2]{ \|#1\|_{L^{#2}(\bbR^2_+)} }

\DeclareMathOperator*{\argmax}{arg\,max}

\title[Geometric Rigidity of Sadovskii Vortices]{Geometric Rigidity of Variational Sadovskii Vortices}

\author[G. Qin]{Guolin Qin}
\address[G. Qin]{State Key Laboratory of Mathematical Sciences,
Academy of Mathematics and Systems Science, Chinese Academy of Sciences, Beijing 100190, P.R. China}
\email{qinguolin18@mails.ucas.ac.cn}

\author[Y.-J. Sim]{Young-Jin Sim}
\address[Y.-J. Sim]{School of Mathematics, Korea Institute for Advanced Study, 85 Hoegi-ro, Seoul 02455, Republic of Korea}
\email{yjsim@kias.re.kr}

\author[K. Woo]{Kwan Woo}
\address[K. Woo]{Departement Mathematik und Informatik, Universit\"at Basel, CH-4051 Basel, Switzerland}
\email{kwan.woo@unibas.ch}
\begin{document}

\begin{abstract}
     We study how energy maximization restricts the geometry and vorticity distribution of variational Sadovskii vortices for the two-dimensional incompressible Euler equations.
     These traveling dipoles maximize the kinetic energy under impulse and $L^p$ Casimir constraints, with $1 < p \le \infty$.
     We prove that every maximizer has a simply connected core whose free boundary meets the symmetry axis orthogonally.
     For vortex patches, we further establish convexity and strictly positive curvature of the free boundary, resolving a conjecture of Choi--Jeong--Sim (Ann. PDE, 2025).
     We also show that, for $p \in (2, \infty)$, the vorticity superlevel sets shrink to a single point as the level approaches the maximum.
     We then study how these vortices vary with $p$, proving convergence to the Lamb--Chaplygin dipole as $p \to 2$, to Sadovskii patches as $p \to \infty$, and to a point-vortex dipole as $p \downarrow 1$.
\end{abstract}

\maketitle

\tableofcontents

\section{Introduction}\label{sec: introduction}
In this paper, we study the geometric properties of the Sadovskii vortices constructed by variational principles in \cite{CJS2025,ACJSW2026}, which we call \textit{variational Sadovskii vortices}.
Our aim is to understand how energy maximization selects both the shape of their supports and the distribution of vorticity.

We begin by introducing the traveling wave setting in planar flow.
The two-dimensional incompressible Euler equations in vorticity form read
\begin{equation}\label{eq: Euler}
\begin{cases}
\rd_t\omg+u\cdot\nb\omg=0,\\
u=\nb^\perp(-\lap_{\bbR^2})^{-1}\omg,\\
\omg|_{t=0}=\omg_0,
\end{cases}
\qquad
\nb^\perp=(\rd_{x_2},-\rd_{x_1}).
\end{equation}
We consider traveling vortex dipoles, namely solutions of the form $\omg(t,\bfx)=\zeta(\bfx-Wte_1)$, where $W>0$, $e_1=(1,0)$, and the profile $\zeta$ satisfies
$$
\zeta(x_1,x_2)=-\zeta(x_1,-x_2)\ge 0
\qquad(x_1\in\bbR,\ x_2>0).
$$
The Lamb--Chaplygin dipole is a classical example with an explicit formula \cite{Chaplygin2007,Lamb1993,MV1994}.
For a more general background on vortex motion, we refer to \cite{MP1983,MP1994,Aref2007,MB2002}.

We focus on touching configurations, in which the supports of the positive and negative vorticity meet on the symmetry axis.
Motivated by the Prandtl--Batchelor theory of steady flows at large Reynolds number \cite{Pra,Bat}, Gol'dshtik, Childress, and Sadovskii \cite{Gold,Childress1966,Sadovskii1971} studied touching configurations with uniform vorticity.
Related configurations involving external flows, boundaries, or vortex sheets have been studied in \cite{Chernyshenko1988, Chernyshenko1993, Smith1986, MST1988, Freilich2016,FL2017}.
Following \cite{CJS2025,ACJSW2026}, we use the term \textit{Sadovskii vortex patch}, or simply \textit{Sadovskii patch}, for the case without a vortex sheet.
More generally, the term \textit{Sadovskii vortex} includes touching dipoles with nonconstant vorticity; see Section~\ref{subsec:setting} for the precise definition.

Numerical studies traced families of traveling vortex patches from separated, nearly circular pairs to a touching configuration \cite{Pierrehumbert1980,ST1982,WOZ1984,YK1994,LW2012}.
The touching configuration also appears in numerical and asymptotic studies of head-on interactions of vortex rings \cite{Carley2002,SLF2008,CGV2016}.
We refer to \cite{LLW2016} for a review of vortex pair dynamics.
In \cite{HM2017, GH2023}, corotating and counter-rotating patches near point-vortex pairs were constructed.
For nonconstant vorticity, Albrecht--Elcrat--Miller \cite{AEM2011} numerically computed steady dipoles by prescribing the relation between vorticity and the relative stream function.

The existence of a Sadovskii vortex patch was proved in \cite{CJS2025} through a variational construction, and independently in \cite{HT2025} through a fixed-point argument for the free boundary.
Recently, \cite{ACJSW2026} constructed an $L^p$-Casimir family of Sadovskii vortices by a direct energy maximizing method and established their orbital stability.
This family is parametrized by $1 < p \le \ift$, and the patch case $p=\infty$ refined the variational characterization in \cite{CJS2025}, while $p=2$ corresponds to the Lamb--Chaplygin dipole.
We recall this variational setting in Theorem~\ref{thm: ACJSW} below.

These results leave open several questions about the geometry of the vortices, or energy maximizers. 
Among them, \cite[Conjecture~1]{CJS2025} conjectured that the variational Sadovskii patch has a \emph{connected} and \emph{convex} core whose free boundary meets the symmetry axis \emph{orthogonally}.
On the other hand, this connectedness and detailed boundary properties were established for the patch constructed by Huang--Tong \cite{HT2025}.
However, it is not known whether the Huang--Tong patch is a variational maximizer, so these results do not settle the above questions.
Analogous questions on boundary behavior at the axis, convexity, and curvature naturally arise for vortices with nonuniform vorticity.

In this paper, we resolve the above conjecture on the variational Sadovskii patch, and establish geometric properties of the Sadovskii family.
We also study the continuity of the variational family by investigating the dependence on the parameter $p$ and the endpoint asymptotics $p \to \ift$ and $p \downarrow 1$.
Numerical computations complement the analysis and provide a quantitative comparison with the Huang--Tong patch.
The main results are stated in Section~\ref{subsec:main-results}.

\subsection{Variational Sadovskii vortices}\label{subsec:setting}
The variational approach to coherent vortices goes back to Kelvin, Arnold, and Benjamin \cite{Kelvin1880,Arnold1966,Benjamin1976}; see also \cite{GS2024} for a brief introduction.
Rearrangement methods and compactness of maximizing sequences have been used to construct steady vortices and prove orbital stability under various constraints \cite{Turkington1983,Burton1987,Burton1988,BNL2013,Burton2021,CLZ2021}.
For the construction with respect to the stream function, we refer to \cite{Norbury1975, Yang1991}.
We now recall the variational framework and the main result of \cite{ACJSW2026}.

Following \cite[Definition~1.1]{ACJSW2026}, a bounded, compactly supported traveling profile $\zeta$ is called a \textit{Sadovskii vortex} if its support contains a neighborhood of a point on the symmetry axis, that is, if there exist $r > 0$ and $\tau \in \bbR$ such that
\begin{equation}\label{eq:touch-config}
\set{\bfx\in\bbR^2:|\bfx-\tau e_1|<r}\subset\supp\zeta.
\end{equation}
We often restrict $\zeta$ to the upper half-plane
$$
\domain := \set{(x_1,x_2)\in\bbR^2:x_2>0}.
$$
Let $1 < p \le \ift$ and $\mu, \sgm > 0$.
In the admissible class
$$
\calK_{\mu,\sgm}(p):= \Set{\omg\geq0:\,\nrm{x_2\omg}_{\lp{1}}\leq\mu,\, \nrm{\omg}_{\lp{p}}\leq\sgm}, 
$$
we define the stream function $\psi[\omg] := (-\lap_{\bbR^2_+})^{-1}\omg$ and the kinetic energy $E(\omg):= \| \nb \psi[\omg]\|_{L^2(\bbR^2_+)}^2/2$.
We consider the energy-maximization problem
\begin{equation}\label{eq:normallized}
\calI_{\mu,\sgm}(p):=
\sup_{\omg\in\calK_{\mu,\sgm}(p)}E(\omg).
\end{equation}
This variational setting can be normalized as $\mu=\sgm=1$ via a scaling with the relation
\begin{equation}\label{eq:en_scaling}
\calI_{\mu,\sgm}(p)
=\calI_{1,1}(p)\mu^{\alp_p}\sgm^{\beta_p},
\quad \textrm{where } \,\,
(\alp_p,\beta_p):=
\begin{cases}
\left(\frac{4p-4}{3p-2},\frac{2p}{3p-2}\right),& 1 < p < \ift,\\[6pt]
\left(\frac43,\frac23\right),& p = \ift.
\end{cases}
\end{equation}

The following theorem summarizes the variational construction and the properties of maximizers of the maximization problem \eqref{eq:normallized}.

\begin{thm}[{\cite[Theorem~6.1]{ACJSW2026}}]\label{thm: ACJSW}
We have the nontrivial sets of maximizers
$$
\calS_{1,1}(p):=\argmax_{\omg\in\calK_{1,1}(p)}E(\omg) \neq \emptyset ,\qquad
\calS_{1,1}^{cen}(p):=\Set{\omg\in\calS_{1,1}(p):\,\int_\domain x_1\omg\,\dd\bfx=0},
$$
with $0 < \calI_{1,1}(p) < \ift$.
Each maximizer $\omg\in\calS_{1,1}(p)$ saturates the constraints $\lnrm{x_2\omg}1=\lnrm{\omg}p=1$, and satisfies the Euler--Lagrange equation
\begin{equation}\label{eq: EL}
\omg(\bfx)=f_p\paren{\psi[\omg](\bfx)-W_px_2}\qd\text{for a.e. }\bfx\in\domain,
\end{equation}
with the two multipliers 
\begin{equation}\label{eq:mult}
W_p:=\alp_p\calI_{1,1}(p),
\qquad
\kpp_p:=\beta_p\calI_{1,1}(p),
\end{equation}
and the vorticity function $f_p:\bbR\to[0,\ift)$ given by
\begin{equation}\label{eq:vort_ftn}
f_p(s)=\begin{cases}
\q \kpp_p^{-\f{1}{p-1}}\max\set{s,0}^{\f{1}{p-1}}&\text{for }\q1<p<\ift,\\
\q\bfone_{\set{s>0}}&\text{for }\q p=\ift.\end{cases}
\end{equation}
Moreover, for a version of $\omega\in\calS^{cen}_{1,1}(p)$ such that \eqref{eq: EL} holds pointwise, the following properties hold:
\begin{itemize}
\item[(i)] The odd-extension 
$\tld\omg(x_1,x_2):=\sgn(x_2)\omg(x_1,|x_2|)$ is a Sadovskii vortex with the traveling speed $W_p$. In particular,  
$$\set{\bfx\in\bbR^2:|\bfx|<C_1}\q\subset\q
\supp\tld\omg\q\subset\q
\set{\bfx\in\bbR^2:|\bfx|<C_2}
$$ for some constants $0<C_1<C_2<\ift$ depending only on $p$. If $p=2$, then $\tld\omg$ is the Lamb--Chaplygin dipole $\omg_L$ normalized as $\lnrm{x_2\omg_L}1=\lnrm{\omg_L}2=1$.  
\item[(ii)] $\omg$ satisfies the Steiner symmetry in $x_1$ in the sense that, for each $x_2>0$, the vorticity $\omg(x_1,x_2)$ is even in $x_1\in\bbR$ and nonincreasing in $|x_1|$.
\item[(iii)] For every $1<r<\ift$ and $0<\beta<1$, we have
$
\psi[\omg]\in L^\ift(\domain)\cap
W^{2,r}_{\rm loc}(\ol\domain)\cap C^{1,\beta}(\ol\domain)$. 
\item[(iv)]If $1<p<\ift$, set
$
m:=\left\lceil\f1{p-1}-1\right\rceil$ and 
$\alp:=\f1{p-1}-m\in(0,1]$. Then 
$$\omg\in C^{m,\alp}_c(\ol\domain)\qd\text{and}\qd 
\psi[\omg]\in
\begin{cases}
C^{m+2,\alp}(\ol\domain),&0<\alp<1,\\
C^{m+2,\beta}(\ol\domain)\quad\text{for every }\beta\in(0,1),
&\alp=1.
\end{cases}
$$
The same conclusions hold on $\bbR^2$ for the odd extensions $\tld\omg$ in (i) and
$\widetilde\psi(x_1,x_2)
:=\sgn(x_2)\psi[\omg](x_1,|x_2|)$.
\end{itemize}
\end{thm}

For the Lamb--Chaplygin dipole, uniqueness in related variational formulations was proved in \cite{Burton1996, Burton2005}, and a variational characterization and orbital stability were established in \cite{AC2022}, with an extension to nonnegative disturbances without a finite-mass condition in \cite{ACJ2025, ACJSW2026}.

\begin{rem}
We emphasize that no $L^1$ constraint is imposed in \eqref{eq:normallized}, so \eqref{eq: EL} contains no flux constant, say $\gamma = 0$.
This property was used in \cite{ACJSW2026} to prove touching.
We use it to prove contractibility of the vortex core in Lemma~\ref{lem: connected core all p}.
\end{rem}

Figure~\ref{fig:intro-vortex-family} below gives a numerical overview of the support geometry and vorticity distribution across this family.

\begin{figure}
\centering
\includegraphics[width=\linewidth]{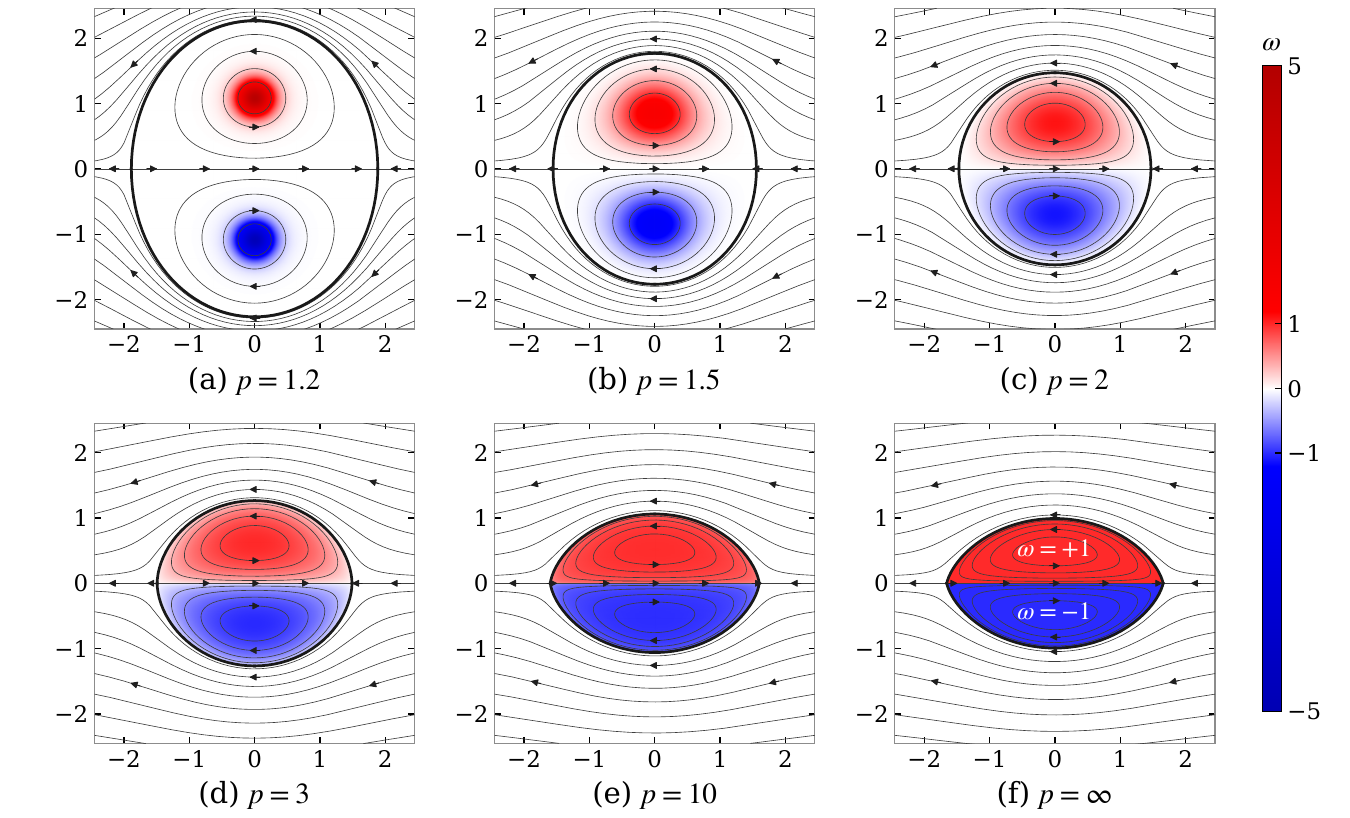}
\caption{Numerical approximations of variational Sadovskii dipoles for $p=1.2,1.5,2,3,10,\ift$, illustrating the computational results summarized in Numerical Results~\ref{obs:numer}. They are obtained by the energy-maximization method in Section~\ref{sec:numer} under the normalization in \eqref{eq:normallized}. The figures were drawn in the moving frame; thin solid curves are streamlines, and arrows indicate the flow direction. The thick solid curves outline the supports and show that they meet along the symmetry axis, even in (a) and (b), where the vorticity is so concentrated that the colored regions appear separated.}
\label{fig:intro-vortex-family}
\end{figure}

\subsection{Main results}\label{subsec:main-results}

Our analytical results are stated in Theorems~\ref{thm: main}--\ref{thm:str_conv}, whose proofs are collected in Section~\ref{sec:main-proofs}.
In short,
\begin{itemize}
    \item Theorem~\ref{thm: main} describes the boundary geometry of vortex supports.
    \item Theorem~\ref{conv:thm} establishes convexity of the patch support.
    \item Theorem~\ref{thm:vor_dist} describes the symmetry and distribution of vorticity within the support.
    \item Theorem~\ref{thm:str_conv} establishes continuous dependence on the parameter $p\in(1,\ift]$ and describes the point-vortex limit as $p\downarrow1$.
    \item Numerical Results~\ref{obs:numer} summarize the computational findings in Section~\ref{sec:numer}.
\end{itemize}

Throughout the rest of the paper, we identify each maximizer $\omg\in\calS_{1,1}(p)$ with its canonical representation $f_p(\psi[\omg] - W_px_2)$, so that \eqref{eq: EL} holds pointwise in $\domain$.
This choice is independent of the almost-everywhere representative of $\omg$.
We then define the \textit{vortex core} in the upper half-plane to be the open positivity set
\begin{equation}\label{eq:vortex-core}
\Omg:=\set{\bfx\in\domain:\omg(\bfx)>0}
=\set{\bfx\in\domain:\psi[\omg](\bfx)-W_px_2>0}.
\end{equation}
Its closure in $\bbR^2$ is the vorticity support, i.e. $\supp\omg=\ol\Omg$.

\mbox{}

We are now ready to introduce our first theorem.

\begin{thm}[Geometry of the vortex core]\label{thm: main}\label{thm: boundary geometry}
Let $1 <  p  \le \ift$ and $\omg \in \calS_{1,1}^{cen}(p)$.
Then the following hold:
\begin{enumerate}[label=(\roman*),ref=\roman*]
\item\label{item:core-shape} There exist $R \in (0, \ift)$ and a function $l\in C([0,R])\cap C^1([0,R))$ such that $l > 0$ on $[0 , R)$, $l(R) = 0$, and
$$
\Omg = \set{(x_1,x_2):0<x_2<R, \,\, |x_1| < l(x_2)}.
$$
In particular, $\Omg$ is \textbf{contractible}.

\item\label{item:core-monotonicity} If $2 < p \le \ift$, then $l'(x_2) < 0$ for $0 < x_2 < R$.

\item\label{item:core-top} The boundary has a nondegenerate quadratic tangency at $(0,R)$.
More precisely, $l$ is strictly decreasing near $R$, and
$$
-l'(x_2) \simeq \frac{1}{l(x_2)} \simeq \frac{1}{\sqrt{R - x_2}} \quad \text{as }\,\, x_2\uparrow R.
$$

\item\label{item:core-contact} The free boundary meets the horizontal axis orthogonally, i.e., $l'(0)=0.$
If $p<\ift$, we have $l\in C^{1,\gmm}([0,R/2])$ for every $\gmm\in(0,1\wedge\frac1{p-1})$, while if $p=\ift$, it holds that
$$
-l'(x_2)\simeq \f{l(0)-l(x_2)}{x_2} \simeq \frac{1}{|\log x_2|}
\qquad\text{as }\,\, x_2\downarrow0.
$$
\end{enumerate}
\end{thm}

We prove these boundary properties in Section~\ref{sec:boundary-geometry}, treating finite $p$ and the patch case separately.

\begin{rem}
The logarithmic contact estimate in Theorem~\ref{thm: main} (\ref{item:core-contact}) agrees with that obtained by Huang--Tong for their constructed patch \cite[Theorem~2.2]{HT2025}.
In particular, $l'$ is continuous at zero but is not H\"older continuous there with any positive exponent.
For every finite $p>1$, however, $l'$ is H\"older continuous by Theorem~\ref{thm: main}(\ref{item:core-contact}).    
\end{rem}

For patches, we further obtain the convexity result.
Together with Theorem~\ref{thm: main}, the following theorem resolves the open question raised in \cite[Conjecture~1]{CJS2025}.

\begin{thm}[Convexity of the Sadovskii patch]\label{conv:thm}
Let $\omg\in\calS_{1,1}^{cen}(\ift)$, and let $l$ and $R$ be given by Theorem~\ref{thm: main}.
Then
$$
l''(x_2)<0 \quad \textrm{on } \,\, (0, R).
$$
Consequently, $\Omg$ and $\ol\Omg$ are \textbf{convex}.
The free boundary $\rd\Omg\cap\domain$ is locally of class $C^{2,\alp}$ for every $0<\alp<1$ and has strictly \textbf{positive curvature}.
\end{thm}

We note that related geometric questions for stationary and uniformly rotating vortices include symmetry \cite{GPSY2021} and free-boundary regularity \cite{HMV2013, HMW2020}, and in particular, there exist analytic nonconvex rotating patches \cite{CG2025}.

For nonpatch type maximizers, the next theorem describes the vorticity distribution inside the core.

\begin{thm}[Vorticity distribution]\label{thm:vor_dist}
Let $1<p<\ift$ and $\omg\in\calS_{1,1}^{cen}(p)$, and let $l$ and $R$ be given by Theorem~\ref{thm: main}.
Then $\omg$ has strict Steiner symmetry in $x_1$ in the following sense: for every $x_2 \in (0,R)$, $\omg(x_1,x_2)$ is even in $x_1$ and \textbf{strictly} decreases in $x_1\in[0,l(x_2)]$. 

Moreover, the following also hold for $p>2$.
\begin{enumerate}[label=(\roman*),ref=\roman*]
\item\label{item:vorticity-vertical} For each fixed $x_1 \in \bbR$, the weighted vorticity $\omg(x_1,x_2)/x_2^{1/(p-1)}$ decreases strictly in $x_2$ within the vortex core.

\item\label{item:vorticity-superlevels} For every $c > 0$ such that the superlevel set $\Omg_c:=\set{\bfx\in\domain:\omg(\bfx)>c} \neq \emptyset$, there exist $0 < r_c < R_c < R$ and $l_c \in C([r_c,R_c])\cap C^1((r_c,R_c))$ such that $l_c(r_c) = l_c(R_c) = 0$, $l_c>0$ on $(r_c,R_c)$, and
$$
\Omg_c = \set{(x_1,x_2):r_c<x_2<R_c,\ |x_1|<l_c(x_2)}.
$$
Hence, $\Omg_c$ is contractible and satisfies $\Omg_c\Subset\Omg$.
Moreover, $\omg$ attains its maximum at a \textbf{unique} interior point of $\Omg$.

\item\label{item:vorticity-boundary} For each nonempty $\Omg_c$ in part~{(\ref{item:vorticity-superlevels})}, the boundary $\rd\Omg_c$ is a smooth simple closed curve and has nondegenerate quadratic tangencies at both axial endpoints:
$$
l_c(x_2)\aeq\sqrt{x_2-r_c}\quad\text{as }x_2\downarrow r_c,
\qquad
l_c(x_2)\aeq\sqrt{R_c-x_2}\quad\text{as }x_2\uparrow R_c.
$$
\end{enumerate}
\end{thm}

\begin{rem}
For $2 < p < \ift$, we have $\omg=c$ on each superlevel boundary $\rd\Omg_c$. The Euler--Lagrange relation \eqref{eq: EL} therefore implies that $\Psi=\psi[\omg]-W_px_2$ is constant along $\rd\Omg_c$. Since $u-W_pe_1=\nb^\perp\Psi$, the relative velocity is tangent to these curves. Thus the smooth closed curves described in Theorem~\ref{thm:vor_dist}(\ref{item:vorticity-boundary}) are closed streamlines in the frame moving with the vortex.
\end{rem}

We now turn to the dependence on the parameter $p$.

\begin{thm}[Continuity of the family $\{ \calS_{1, 1}(p) \}$]\label{thm:str_conv}\label{thm:pvlim}
The maximal energy $\calI_{1,1}(p)$ is continuous for $p\in(1,\ift]$ and $(p-1)\calI_{1,1}(p)\to(16\pi e)^{-1}$ as $p\downarrow1$.
For any sequence $\set{p_n}\subset(1,\ift)$ and any maximizers $\omg_n\in\calS_{1,1}^{cen}(p_n)$, the following hold.
\begin{enumerate}[label=(\roman*),ref=\roman*]
\item\label{item:parameter-strong} \textit{Vorticity convergence:} if $p_n\to p\in(1,\ift]$, the supports of the vortices in $\calS^{cen}_{1,1}(p_n)\cup\calS^{cen}_{1,1}(p)$ lie in a common half ball $B:=\overline{B_R(0)\cap\domain}$. After passing to a subsequence, there exists $\omg\in\calS_{1,1}^{cen}(p)$ such that
$$
\omg_n\longrightarrow\omg\quad\text{in }L^r(B),\qquad\text{for every }1\leq r<\ift.
$$
If $p<\ift$, we also have the uniform convergence on $B$. If $p=2$, the full sequence converges uniformly on $B$ to the normalized Lamb--Chaplygin dipole in Theorem~\ref{thm: ACJSW}(i). If $p=\ift$, write $\omg=\bfone_\Omg$; then $\omg_n\to1$ uniformly on every compact subset of $\Omg$.

\item\label{item:parameter-geometry} \textit{Free-boundary convergence:} in part~(\ref{item:parameter-strong}), set $\Omg_n:=\set{\omg_n>0}$ and $\Omg:=\set{\omg>0}$. Along the same subsequence, the free boundaries of $\Omg_n$ converge to that of $\Omg$ in $C^1$, including the endpoints on the horizontal axis.

\item\label{item:pvlim} \textit{Point-vortex limit:} if $p_n \to 1^+$, then $\omg_n$ converges to the point mass $e^{-1/2}\delta_{(0,e^{1/2})}$ in the sense that
$$
\int_\domain \varphi(\bfx)\omg_n(\bfx)\,\dd\bfx
\longrightarrow e^{-1/2} \varphi(0,e^{1/2})
\quad\text{for every }\,\,\varphi \in C_b(\ol\domain),
$$
where $C_b(\ol\domain)$ denotes the space of bounded continuous functions on $\ol\domain$.
In other words, the odd extension converges to the point-vortex dipole $e^{-1/2}(\delta_{(0,e^{1/2})}-\delta_{(0,-e^{1/2})})$.
\end{enumerate}
\end{thm}

 Desingularization of the point-vortex model has been studied through elliptic and bifurcation methods \cite{SV2010,HM2017} and through the vorticity method \cite{CWZ2020}.
For vortex pairs, concentrated dipoles with prescribed impulse were studied in \cite{Wang2024}, and uniqueness and stability properties were proved in \cite{CQZZ2025}.
In Theorem~\ref{thm:str_conv}(\ref{item:pvlim}), concentration to a point vortex is driven by $p\downarrow 1$, where the proof adapts the axisymmetric argument of \cite[Section~7]{AW26}.
The vorticity concentrates at two points away from the horizontal axis, while the supports remain touching as in \eqref{eq:touch-config}.

\begin{rem}\label{rmk: higher finite convergence}
For finite limiting $p$, the Euler--Lagrange relation \eqref{eq: EL} and elliptic regularity \cite[proof of Lemma~4.1 and Remark~4.2]{ACJSW2026} further strengthen the convergence in part~(\ref{item:parameter-strong}) to $C^{m,\alp}(\ol B)$, whenever $m \ge 0$ is an integer, $0<\alp<1$, and $m + \alp < 1/(p-1)$.
\end{rem}

We now summarize the numerical results obtained in Section~\ref{sec:numer}, where we visualize the energy-maximizing vortices and quantify their approach to the endpoint limits.
The analytical results established above were used to design an efficient numerical scheme for this purpose.
Additional observations include the close agreement between the computed variational patch and the patch of Huang--Tong \cite{HT2025}, and support widths that decrease with height for the tested values of $1 <  p  < 2$.

\begin{numobs}\label{obs:numer}
At $p=2$, the scheme accurately recovers the normalized Lamb--Chaplygin dipole in Theorem~\ref{thm: ACJSW}(i), providing a benchmark for the computations; see Section~\ref{subsec:numerical-lamb}.

\begin{enumerate}[label=(\roman*),ref=\roman*]
\item\label{item:numerical-support} \textbf{\textit{Continuous vortices.}}
For finite $p$, vorticity profiles and streamlines are presented in Sections~\ref{subsubsec:numerical-p-below-two} and~\ref{subsubsec:numerical-p-above-two}.
For $p=1.8,1.5,1.2$, the support widths decrease with height. 
\item\label{item:numerical-patch} \textbf{\textit{Patch comparison ($p=\ift$).}}
We compare the patches computed by energy maximization and by the iteration of Huang--Tong~\cite{HT2025}.
They have free boundaries differing by approximately $7.91\times10^{-6}$ in relative Hausdorff distance on the finest grid; see Section~\ref{subsec:numerical-patch}.
\item\label{item:numerical-patch-limit} \textbf{\textit{Patch approximation ($p \to \infty$).}}
The computed vorticities approach the patch profile in $L^2$ as $p$ increases. For $p=10{,}000$ and $20{,}000$, the relative Hausdorff distances to the computed patch boundary are $\sim 10^{-4}$; see Section~\ref{subsubsec:numerical-patch-limit}.
\item\label{item:numerical-point-limit} \textbf{\textit{Concentration ($p\downarrow1$).}}
The vorticity becomes sharply concentrated away from the horizontal axis, while the two supports remain touching; see Section~\ref{subsec:numerical-point-vortex}.
\end{enumerate}
\end{numobs}

\subsection{Organization of the paper}\label{subsec:organization}

The proofs of our main theorems (Theorems~\ref{thm: main}--\ref{thm:str_conv}) are given in Section~\ref{sec:main-proofs} by collecting results obtained in Sections~\ref{sec:preliminaries}--\ref{sec:asymp}.
Numerical experiments are presented in Section~\ref{sec:numer}.
The individual sections are organized as follows.
\begin{itemize}
    \item Section~\ref{sec:preliminaries} establishes strict Steiner symmetry of the stream function and proves that the vortex core is contractible.
    \item Section~\ref{sec:vertical-monotonicity} proves vertical monotonicity for $2<p\leq\ift$.
    \item Section~\ref{sec:boundary-geometry} examines the free boundary near the coordinate axes, establishing quadratic tangency at the top and orthogonal contact with the horizontal axis.
    \item  Section~\ref{sec:patch-convexity} proves that variational Sadovskii patches have convex cores and free boundaries with strictly positive curvature.
    \item Section~\ref{sec:vorticity-distribution} studies the distribution of vorticity and the geometry of its positive superlevel sets for $2<p<\ift$.
    \item Sections~\ref{sec:parameter-continuity} and ~\ref{sec:asymp} study the continuity of the variational family and the point-vortex limit as $p\downarrow1$, respectively.
    \item In Appendices~\ref{app:convexity-estimates} and ~\ref{app:num-scheme}, we provide the Green function estimates and numerical methods, respectively.
\end{itemize} 

\subsection{Main ideas}\label{subsec:main-ideas}
We discuss the arguments for connectedness, convexity (of the patch), and the unique maximum point of the vorticity distribution.
The starting point of the proof is Steiner symmetry, which makes any nontrivial horizontal section of the core a centered interval.

\medskip

\noindent\textbf{Connectedness.}
To prove connectedness, we need to exclude a possible empty horizontal slice $\{x_2 = h\}$ with nonzero vorticity above it: the case where $|\Omega \cap \{x_2 > h\}| > 0$ with $\{ x_2 = h \} \cap \Omega = \emptyset$, where $\Omega$ is the core of the centered Sadovskii vortex $\omega$.
The key observation concerns the motion of the `upper' part.
For simplicity, let 
\[
\psi := \psi[\omega], \quad \omega_2 := \omega \bfone_{\{ x_2 > h\}}, \quad \textrm{and} \quad \psi_2 := \psi[\omega_2].
\]
Since $\omega$ is a traveling wave, the upper part $\omega_2$ also translates at the same speed, say $W > 0$.
More precisely, we separate the contributions of the upper and lower parts:
\begin{align*}
    W \|\omega_2\|_{L^1(\bbR^2_+)} &= \int_\domain u_1 \omg_2 \, \dd \bfx = \int_\domain \omg_2 \rd_{x_2}\psi \, \dd \bfx \\
    &= \int_{\bbR^2_+} \omega_2 \partial_{x_2}\psi_2 \, \dd \bfx + \int_{\bbR^2_+} \omega_2 \partial_{x_2}(\psi-\psi_2) \, \dd \bfx.
\end{align*}
Here we observe that the lower vorticity induces a `backward' velocity above it (i.e. on $\omega_2$), while its odd reflection induces a `forward' velocity.
Then, under horizontal Steiner symmetry, this backward contribution dominates on $\omega_2$ on average:
\[
\int_{\bbR^2_+} \omega_2 \partial_{x_2}\psi \, \dd \bfx \le \int_{\bbR^2_+} \omega_2 \partial_{x_2}\psi_2 \, \dd \bfx.
\]
Thanks to the symmetry of Green's function, the self-induced term can be rewritten
\begin{align*}
\int_{\bbR^2_+} \omega_2 \partial_{x_2}\psi_2 \, \dd \bfx
&= \frac{1}{2\pi} \iint_{\bbR^2_+ \times \bbR^2_+} \frac{x_2+y_2}{(x_1-y_1)^2+(x_2+y_2)^2} \omega_2(\bfx) \omega_2(\bfy) \, \dd \bfx \, \dd \bfy\\
&\le \frac{1}{2} \|\omega_2\|_{L^1(\bbR^2_+)} \partial_{x_2}\psi_2(0,0),
\end{align*}
where we again use the Steiner symmetry; see the proof of Lemma~\ref{lem: connected core all p}.
Consequently,
\[
W \le \frac{1}{2}\partial_{x_2} \psi_2(0, 0)
\]
We then estimate $\partial_{x_2}\psi_2(0, 0)$ by using the fact that $\psi_2$ is \emph{harmonic} below the slice $\{x_2 = h\}$.
In particular, due to horizontal symmetry,
\[
\partial_{x_2}^2\psi_2(0, x_2) = - \partial_{x_1}^2\psi_2(0, x_2) \ge 0 \quad x_2 \in (0, h),
\]
i.e. $x_2 \mapsto \psi_2(0, x_2)$ is convex.
From the Euler--Lagrange equation \eqref{eq: EL}, we know that $\psi(0, h) \le W h$, and hence
\[
\partial_{x_2} \psi_2(0,0) \le \frac{\psi_2(0, h)}{h} \le \frac{\psi(0, h)}{h} \le W,
\]
which leads to the contradiction $0 < W \le W/2$.

\medskip

\medskip\noindent\textbf{Convexity of the patch.}
By Theorem~\ref{thm: main}(\ref{item:core-shape}), we know that the patch $\Omega$ can be written as
\[
\Omega = \{ \bfx \in \bbR^2_+: 0 < x_2 < R, \,\,|x_1| < l(x_2) \}
\]
and on the boundary,
\begin{equation}\label{eq:bdry_patch}
\psi(l(x_2), x_2) = W_{\infty}x_2.
\end{equation}
Thus convexity of $\Omega$ is equivalent to the concavity of the width function $l$, and our proof strategy is to seek a suitable perturbation $\omega_{\varepsilon}$ defined by the boundary deformation
\[
l_{\varepsilon}(x_2) = l(x_2) + \varepsilon \eta(x_2)
\]
that yields a contradiction whenever $l''(x_2) > 0$ for some $x_2$.
A direct computation shows that the impulse is preserved if $\eta$ satisfies
\begin{equation}\label{eq:impulse_perturb}
\int_0^R x_2 \eta(x_2) \, \dd x_2 = 0,
\end{equation}
and the first variation tells us nothing:
\[
\left.\frac{\dd}{\dd \varepsilon} E(\omega_{\varepsilon}) \right|_{\varepsilon = 0} = 2 \int_0^R \psi(l(x_2), x_2)  \eta(x_2)\, \dd x_2 = 0.
\]

We therefore look for $\eta$ with positive second variation.
The second variation relates the change of `width' with the change of the `stream function' on the boundary:
\[
\left.\frac{1}{2}\frac{\dd^2}{\dd\varepsilon^2}E(\omega_\varepsilon)\right|_{\varepsilon=0}
= \int_0^R x_2\eta(x_2) \left.\frac{\dd}{\dd\varepsilon}
\left(\frac{\psi[\omega_\varepsilon](l_\varepsilon(x_2),x_2)}{x_2}\right) \right|_{\varepsilon=0} \, \dd x_2.
\]
In this formula, $x_2\eta$ records where impulse is added or removed, while the other factor measures the change of the boundary value $\psi/x_2$.
Since $\eta$ satisfies \eqref{eq:impulse_perturb}, the second variation is positive when the change of $\psi/x_2$ is greater on the part being widened than on the part being narrowed.

Another important point is that, when the patch is horizontally widened, this change lowers the original stream function because $\partial_{x_1}\psi < 0$.
Thus the increase caused by the change in vorticity must overcome this loss.
In this regard, dilation gives a reference for comparing these two effects, since
\begin{equation}\label{eq:str_dil}
    \psi[\bfone_{\lambda\Omega}](\lambda\bfx)=\lambda^2\psi(\bfx)
\end{equation}
This scaling gives the coupled effect of perturbing the patch and boundary dilation.

Consequently, if $l''>0$ on some interval, by using \eqref{eq:str_dil} and the Green kernel estimates we construct an impulse preserving deformation.
For this deformation, the gain from changing the vorticity exceeds the loss from moving the boundary, so the second variation is positive.
This contradicts maximality; see Lemma~\ref{lem:patch-convexity} and Appendix~\ref{app:convexity-estimates} for the construction and kernel estimates.

\medskip\noindent\textbf{Vorticity distribution and limiting profiles.}
For $2 < p < \ift$, sublinearity in the Euler--Lagrange equation \eqref{eq: EL} allows us to use a maximum principle for $\rd_{x_2}\Psi/\Psi$, where $\Psi:=\psi[\omg]-W_px_2$, excluding closed nodal curves.
Together with Steiner symmetry and \cite{Cheng1976}, this yields a unique vorticity maximum and contractible positive superlevel sets.

For $p\downarrow1$, we follow \cite[Section~7]{AW26}: matching the sharp atomic energy upper bound with the lower bound by a trial (desingularized) point vortex forces concentration at a unique point.
The strength of the point vortex is determined by variational selection.

\subsection{Open problem: Uniqueness}\label{subsec:open-problems}

A central open question is whether all Sadovskii vortex patches have the same shape, up to scaling and horizontal translation.
This includes the variational patches in \cite{CJS2025,ACJSW2026} and the patch constructed by Huang--Tong \cite{HT2025}; see the numerical comparison in Section~\ref{subsec:numerical-patch}.
In this regard, Del Pino--Musso--Wei \cite{DMW2026} proved nondegeneracy for a normalized Sadovskii patch modulo horizontal translation.
This result was subsequently used in Del Pino--Juneman--Musso--Wei \cite{DJMW2026} to construct colliding vortex rings whose vorticity maximum grows at the optimal rate $t^{4/3}$ conjectured by Childress.
In the rescaled meridional coordinates, the pair of cores converges to that normalized Sadovskii patch as $t \to \infty$.
For finite $p$, one can also ask whether $\calS_{1,1}^{cen}(p)$ consists of a single element, as is known for $p=2$.

\subsection*{Acknowledgments}
G.~Qin has been supported by the National Natural Science Foundation of China (Grant Nos.~12471190 and 12601393).
Y.-J.~Sim has been supported by a KIAS Individual Grant (MG108801) at Korea Institute for Advanced Study.
K.~Woo has been supported by SNF Project 212573 FLUTURA – Fluids, Turbulence, Advection. 

In mid-October 2026, we learned that De Huang and Jiajun Tong were also studying the geometry of variational Sadovskii vortices. The two projects were developed independently and yielded some overlapping results.

Their preprint \cite{HT2026} establishes a duality between their stream-function minimization problem and the vorticity-based energy maximization problem introduced in \cite{ACJSW2026}, whose maximizers we study here.
Both works yield simple connectedness of the core, orthogonal contact with the horizontal axis, and logarithmic contact for patches.
Both also prove strict vertical monotonicity of the core width for $2 < p \le \infty$ and of $\omega/x_2^{p-1}$ for $2 < p < \infty$.
Their paper further establishes free-boundary analyticity away from the horizontal axis and contact regularity for finite $p$.
We obtain further results at the two endpoints: convexity of Sadovskii patches ($p = \infty$) and convergence to a point-vortex dipole as $p \downarrow 1$.

\subsection*{AI Declarations}
The authors used OpenAI’s ChatGPT (most recently GPT-6 Pro) and Codex (GPT-6 Astra) to discuss proof ideas and develop arguments for the four-dimensional rearrangement in Section~\ref{sec:vertical-monotonicity}, Lemma~\ref{lem: connected axial vorticity superlevels}, and the convexity result in Theorem~\ref{conv:thm}.
AI tools were used extensively to implement and debug the numerical code and to edit the English language and cross-references. The authors take full responsibility for the correctness of all mathematical arguments and numerical results.

\section{\texorpdfstring{Contractibility of the vortex core}{Contractibility of the vortex core}}\label{sec:preliminaries}

We prove that the vortex core is contractible for every $1<p\leq\ift$. We first establish strict Steiner symmetry of the stream function and use it to describe the horizontal sections of the core.

The proofs below use the Green function representation of the stream function,
$$
\psi[\omg](\bfx)=\int_\domain G(\bfx,\bfy)\omg(\bfy)\,\dd\bfy,
$$
where $G$ is the half-plane Green function, given for $\bfx,\bfy\in\domain$ by
\begin{equation}\label{eq: half-plane Green function}
G(\bfx,\bfy)=\frac{1}{4\pi}
\log\frac{(x_1-y_1)^2+(x_2+y_2)^2}{(x_1-y_1)^2+(x_2-y_2)^2}.
\end{equation}


\begin{defn}\label{def: Steiner}
We say that a nonnegative function $f$ on $\domain$ is Steiner symmetric if, for each $x_2>0$, the function $f(x_1,x_2)$ is even in $x_1\in\bbR$ and nonincreasing in $|x_1|\in[0,\ift)$. We say that $f$ is strictly Steiner symmetric if, in addition, it decreases strictly in $|x_1|$ wherever it is positive.
\end{defn}

The next lemma shows that the stream function decreases strictly away from the vertical axis, even when the vorticity itself is only nonincreasing.

\begin{lem}\label{lem: strict Steiner}
Let $0\leq\omg\in L^\ift_c(\ol\domain)$ be nonzero. Then $\psi[\omg]>0$ in $\domain$ and $$\psi[\omg]\in W^{2,r}_{\rm loc}(\ol\domain)\cap C^{1,\alp}(\ol\domain)\qd\qd\text{for}\qd 1<r<\ift,\q 0<\alp<1.$$ If $\omg$ is Steiner symmetric, then $\psi[\omg]$ is also strictly Steiner symmetric, with
$$\rd_{x_1}\psi[\omg](x_1,x_2)<0\qd\text{for each }x_1,x_2>0.$$
\end{lem}
\begin{proof}
Positivity follows from the pointwise positivity of the Green function in $\domain$. Elliptic regularity gives $\psi[\omg]\in W^{2,r}_{\rm loc}(\ol\domain)$. The $C^{1,\alp}(\ol\domain)$ regularity follows from Sobolev embedding and the gradient estimate $\nrm{\nb\psi[\omg]}_{C^\alp(\ol\domain)}\lesssim_\alp\nrm{\omg}_{L^1\cap L^\ift}$.

Suppose now that $\omg$ is Steiner symmetric. The identity $\psi[\omg](x_1,x_2)=\psi[\omg](-x_1,x_2)$ follows from the evenness of $\omg$. It remains to show $\rd_{x_1}\psi[\omg](x_1,x_2)<0$ for $x_1,x_2>0$. Writing $\bfy^*=(y_1,-y_2)$, we have
$$\begin{aligned}
2\pi&\rd_{x_1}\psi[\omg](x_1,x_2)\\&=
\int_\domain\f{4x_2y_2(y_1-x_1)}{|\bfx-\bfy|^2|\bfx-\bfy^*|^2}\omg(\bfy)\,\dd\bfy\\
&=\int_0^\ift\int_\bbR \f{4x_2y_2y_1}{(y_1^2+(x_2-y_2)^2)(y_1^2+(x_2+y_2)^2)}\omg(y_1+x_1,y_2)\,\dd y_1\dd y_2\\
&=\int_0^\ift\int_0^\ift\underbrace{\f{4x_2y_2y_1}{(y_1^2+(x_2-y_2)^2)(y_1^2+(x_2+y_2)^2)}}_{>0}\underbrace{\big[\omg(y_1+x_1,y_2)-\omg(-y_1+x_1,y_2)\big]}_{\leq0}\,\dd y_1\dd y_2\\&<0,
\end{aligned}$$
where the strict inequality follows from the fact that $\omg\in L^\ift_c$ is nontrivial. This completes the proof. 
\end{proof}

For $1<p\leq\ift$ and $\omg\in\calS_{1,1}^{cen}(p)$, we use the canonical representation fixed in Section~\ref{subsec:main-results}, so that \eqref{eq: EL} holds pointwise in $\domain$. Theorem~\ref{thm: ACJSW} ensures that $\omg$ is nonzero, bounded, compactly supported, and Steiner symmetric, so Lemma~\ref{lem: strict Steiner} applies. We define
\begin{equation}\label{eq: stream function quotient}
\phi(x_1,x_2):=\begin{cases}
\q\displaystyle\f{\psi[\omg](x_1,x_2)}{x_2}&\qd\text{for }x_2>0,\\
\q \rd_{x_2}\psi[\omg](x_1,0)&\qd\text{for }x_2=0.
\end{cases}
\end{equation}
The following lemma describes the vortex core $\Omg=\set{\omg>0}$ in terms of its horizontal half-width.

\begin{lem}\label{lem: lateral width}
Let $1<p\leq \ift$ and $\omg\in\calS_{1,1}^{cen}(p)$. Then there
exists a unique nonnegative function $l\in C([0,\ift))$ such that
$0<l(0)<\ift$,
$$
\Omg=\set{(x_1,x_2)\in\domain:\,|x_1|<l(x_2)},
$$
and $l\in C^1(A)$, where $\Omg$ is the vortex core defined in \eqref{eq:vortex-core}, and
$A:=\set{x_2>0:\psi[\omg](0,x_2)-W_px_2>0}$. Moreover, the trace
$$
x_1\mapsto\phi(x_1,0)=\rd_{x_2}\psi[\omg](x_1,0)
$$
is even and strictly decreasing on $(0,\ift)$, and $l(0)$ is the unique
positive solution of
\begin{equation}\label{eq: axial characterization of l0}
\rd_{x_2}\psi[\omg](l(0),0)=W_p.
\end{equation}
If $p<\ift$, then $\omg$ is strictly Steiner symmetric.
\end{lem}
\begin{proof}
For $p<\ift$, the strict increase of $f_p$ on $(0,\ift)$, together with \eqref{eq: EL} and Lemma~\ref{lem: strict Steiner}, implies strict Steiner symmetry of $\omg$.

The boundary regularity of $\psi[\omg]$ gives $\phi\in C(\ol\domain)\cap C^1(\domain)$. By Lemma~\ref{lem: strict Steiner}, $\phi$ is positive and strictly Steiner symmetric in $\domain$. To prove strict monotonicity of its trace on the axis $\set{x_2=0}$, we use the layer-cake representation:

$$\begin{aligned}\rd_{x_2}\psi[\omg](x_1,0)
&=\f{1}{\pi}\int_\domain\f{y_2}{(x_1-y_1)^2+y_2^2}
\omg(\bfy)\,\dd\bfy\\&=
\f1\pi\int_0^\ift\int_\bbR \f{y_2}{(x_1-y_1)^2+y_2^2}\omg(y_1,y_2)\,\dd y_1 \dd y_2\\
&=\f1\pi\int_0^\ift\int_\bbR \f{y_2}{(x_1-y_1)^2+y_2^2}
\paren{\int_0^\ift
\bfone_{\set{\omg(y_1,y_2)\geq t}}
\,\dd t}\,\dd y_1 \dd y_2\\
&=\f1\pi\int_0^\ift \int_0^\ift
\paren{\int_\bbR \f{y_2}{(x_1-y_1)^2+y_2^2}
\bfone_{\set{\omg(\cdot,y_2)\geq t}}(y_1)
\,\dd y_1}\dd t\dd y_2\\
&>0.
\end{aligned}$$ For each $t>0$, the set $\set{\omg(\cdot,y_2)\geq t}$ agrees, up to its endpoints, with a centered interval $[-a,a]$ whenever it has positive measure. Hence
$$\int_\bbR \f{y_2}{(x_1-y_1)^2+y_2^2}
\bfone_{\set{\omg(\cdot,y_2)\geq t}}(y_1)
\,\dd y_1=\int_{-a-x_1}^{a-x_1}\f{y_2}{y_1^2+y_2^2}\,\dd y_1$$ is even in $x_1$ and decreases strictly in $|x_1|$, and the same holds for $x_1\mapsto\rd_{x_2}\psi[\omg](x_1,0)$.

Since the nonempty core set $\Omg=\set{\omg>0}$ is given by 
$$\Omg=\set{(x_1,x_2)\in\domain:\phi(x_1,x_2)>W_p},$$
the strict Steiner symmetry up to the axis $\set{x_2=0}$ and the continuity of $\phi$ yield a unique nonnegative lateral half-width $l\in C([0,\ift))$ such that
$$\Omg=\set{(x_1,x_2)\in\domain: x_2>0,\,|x_1|<l(x_2)}.$$ Here $l(x_2)=0$ whenever the horizontal section of $\Omg$ at height $x_2>0$ is empty. Since $\omg$ satisfies Theorem~\ref{thm: ACJSW}(i), we have  $0<l(0)<\ift$ with the relation  
\eqref{eq: axial characterization of l0}. The strict decrease of
$\phi(\cdot,0)$ shows that this solution is unique. For $x_2>0$, we have $l(x_2)>0$ if and only if  $x_2\in A:=\set{x_2>0:\phi(0,x_2)>W_p}$, on which 
$$\phi(l(x_2),x_2)=W_p.$$ Since $\rd_{x_1}\phi=x_2^{-1}\rd_{x_1}\psi[\omg]<0$ at $(l(x_2),x_2)$ by Lemma~\ref{lem: strict Steiner}, the implicit function theorem gives $l\in C^1(A)$. This completes the proof.
\end{proof}

For the half-width $l$ in Lemma~\ref{lem: lateral width}, we now show that $\set{x_2>0:l(x_2)>0}$ is an interval. This implies that the vortex core is contractible.

\begin{lem}\label{lem: connected core all p}
Let $1<p\leq\ift$ and $\omg\in\calS_{1,1}^{cen}(p)$.
Let $l$ be the lateral half-width in Lemma~\ref{lem: lateral width},
and set $R:=\sup\set{x_2>0:l(x_2)>0}$.
Then $R\in(0,\ift)$, $l>0$ on $[0,R)$, $l(R)=0$,
and $l\in C^1((0,R))$.
In particular, the vortex core
$\Omg=\set{(x_1,x_2):0<x_2<R,\ |x_1|<l(x_2)}$ is contractible.
\end{lem}

\begin{proof}
By Lemma~\ref{lem: lateral width} and compactness of the support, $R\in(0,\ift)$ and $l(R)=0$. Suppose that $l(h)=0$ for some $0<h<R$, and write
$$
\psi:=\psi[\omg],\qquad
\omg_2:=\omg\bfone_{\{x_2>h\}},\qquad
\psi_2:=\psi[\omg_2].
$$
Then $\lnrm{\omg_2}1>0$, and \eqref{eq: EL} gives \begin{equation}\label{eq853}
\psi(x_1,h)\leq W_ph\quad\text{for every }x_1\in\bbR. 
\end{equation} The relative stream function $\Psi:=\psi-W_px_2$ is constant along particle trajectories in the moving frame. Particles carrying positive vorticity have $\Psi>0$, whereas $\Psi\leq0$ on $x_2=h$, so they cannot cross this line. The upper part therefore retains the same particles carrying its vorticity while its profile translates horizontally at speed $W_p$. Its horizontal center of vorticity moves at this speed under the full velocity field, so averaging the horizontal fluid velocity $u_1=\rd_{x_2}\psi$ against $\omg_2$ gives
\begin{equation}\label{eq: upper core vertical identity}
W_p=\frac{\displaystyle\int_\domain\omg_2\rd_{x_2}\psi\,\dd\bfx}{\lnrm{\omg_2}1};
\end{equation}
see also \cite[Remark~4.6]{ACJSW2026}.

The lower part contributes a nonpositive average horizontal velocity to the upper part. Indeed, for $x_2>h>y_2>0$ and $a,b>0$, direct integration of \eqref{eq: half-plane Green function} gives
$$
\begin{aligned}
&\int_{-a}^a\int_{-b}^b\rd_{x_2}G(\bfx,\bfy)\,\dd y_1\dd x_1\\
&\quad=\frac1{2\pi}\int_{-a}^a\int_{-b}^b
\left[\frac{x_2+y_2}{(x_1-y_1)^2+(x_2+y_2)^2}
-\frac{x_2-y_2}{(x_1-y_1)^2+(x_2-y_2)^2}\right]\,\dd y_1\dd x_1\\
&\quad=-\frac1{2\pi}\int_{x_2-y_2}^{x_2+y_2}
\log\frac{s^2+(a+b)^2}{s^2+(a-b)^2}\,\dd s\leq0.
\end{aligned}
$$
By Steiner symmetry, for each $c>0$ the horizontal superlevel set is a centered interval:
$$
\set{x_1\in\bbR:\omg(x_1,x_2)>c}
=(-l_c(x_2),l_c(x_2)),\qquad l_c(x_2)\geq0,
$$
up to endpoints, with $l_c(x_2)=0$ for an empty set. Applying the layer-cake representation to $\omg(\bfx)\omg(\bfy)$ at independent levels $c,d>0$, with $a=l_c(x_2)$ and $b=l_d(y_2)$, and integrating over $x_2>h>y_2$ therefore yields
\begin{equation}\label{eq: lower core vertical contribution}
\begin{aligned}
\int_\domain\omg_2\rd_{x_2}(\psi-\psi_2)\,\dd\bfx
= \int_h^\ift\int_0^h\iint_{\bbR^2}
\rd_{x_2}G(\bfx,\bfy)\omg(\bfx)\omg(\bfy)
\,\dd x_1\dd y_1\dd y_2\dd x_2 \le 0.
\end{aligned}
\end{equation}
The Steiner symmetry of $\omg_2$ alone implies that the mean of $\rd_{x_2}\psi_2$ with weight $\omg_2$ is at most $\frac12\rd_{x_2}\psi_2(0,0)$; see \cite[Figure~2]{CJS2025atm} for an intuitive illustration. Indeed, a direct calculation gives
$$
\begin{aligned}
\int_\domain\omg_2\rd_{x_2}\psi_2\,\dd\bfx
&=\frac1{2\pi}\iint_{\domain\times\domain}
\frac{x_2+y_2}{(x_1-y_1)^2+(x_2+y_2)^2}
\omg_2(\bfx)\omg_2(\bfy)\,\dd\bfx\dd\bfy\\
&\leq\frac{\lnrm{\omg_2}1}{2\pi}
\int_\domain\frac{y_2\omg_2(\bfy)}{y_1^2+y_2^2}\,\dd\bfy
=\frac{\lnrm{\omg_2}1}{2}\rd_{x_2}\psi_2(0,0).
\end{aligned}
$$
See also \cite[proof of Lemma~4.5]{CJS2025} and \cite[proof of Lemma~4.9]{ACJSW2026}. Together with \eqref{eq: upper core vertical identity} and \eqref{eq: lower core vertical contribution}, this gives
\begin{equation}\label{eq: upper core vertical bound}
W_p\leq
\frac{\displaystyle\int_\domain\omg_2\rd_{x_2}\psi_2\,\dd\bfx}{\lnrm{\omg_2}1}
\leq\frac12\rd_{x_2}\psi_2(0,0).
\end{equation}

On the other hand, since $\omg_2=0$ in the strip $0<x_2<h$, its stream function $\psi_2$ is harmonic there. For each $x_2\in(0,h)$, Lemma~\ref{lem: strict Steiner} shows that $x_1\mapsto\psi_2(x_1,x_2)$ attains its maximum at $x_1=0$, so $\rd_{x_1}^2\psi_2(0,x_2)\leq0$.
Harmonicity then gives $\rd_{x_2}^2\psi_2(0,x_2)=-\rd_{x_1}^2\psi_2(0,x_2)\geq0$. Thus $x_2\mapsto\psi_2(0,x_2)$ is convex on $[0,h]$, and we obtain
$$
\rd_{x_2}\psi_2(0,0)
\leq\frac{\psi_2(0,h)}h
\leq\frac{\psi(0,h)}h
\leq W_p.
$$
Here the first inequality follows from convexity and $\psi_2(0,0)=0$, the second from $\omg_2\leq\omg$ and positivity of the Green function, and the third from \eqref{eq853}. Together with \eqref{eq: upper core vertical bound}, this implies $0<W_p\leq W_p/2$, a contradiction. Thus $l>0$ on $(0,R)$, and Lemma~\ref{lem: lateral width} gives $l\in C^1((0,R))$. Shrinking each horizontal section to the axis retracts $\Omg$ onto $\{0\}\times(0,R)$, so $\Omg$ is contractible.

\end{proof}


\begin{rem}\label{rmk: connected core general nonlinearity}
The same argument proves contractibility of $\set{\omg>0}$ for any nonzero, nonnegative $\omg\in L^\ift_c(\ol\domain)$ that is Steiner symmetric and satisfies
$$
\omg=f(\psi[\omg]-Wx_2)\quad\text{pointwise in }\domain,
\qquad W>0,
$$
where $f:\bbR\to[0,\ift)$ is locally bounded and Borel measurable, with $f(s)=0$ for $s\leq0$ and $f(s)>0$ for $s>0$. Indeed, the  locally Lipschitz primitive $F(s)=\int_0^s f(t)\,\dd t$ yields the same localized integral identity, and $\set{\omg>0}=\set{\psi[\omg]-Wx_2>0}$. No maximizing property, normalization, or differentiability of $f$ is required.
\end{rem}

\section{Vertical monotonicity for \texorpdfstring{$2<p\leq\infty$}{2 < p ≤ ∞}}\label{sec:vertical-monotonicity}

We prove that the half-width $l$ decreases strictly with height for $2<p\leq\ift$. For $2<p<\ift$, we also prove strict vertical decrease of the weighted vorticity $\omg/x_2^{1/(p-1)}$ inside the core. We begin with a four-dimensional lift and a rearrangement argument.

\subsection{Lift identities}

We treat the vertical coordinate $x_2>0$ as the radial variable in $\bbR^3$. The lift defined below turns $\psi[\omg]/x_2$ into a Newtonian potential of the weighted vorticity $\omg/x_2$ in $\bbR^4$.

\begin{defn}\label{def:lift_profile}
We use capital letters $\bfX,\bfY,\ldots$ for points in $\bbR^4$ and lowercase letters $\bfx,\bfy,\ldots$ for points in $\bbR^2$. Given
$$
\bfX=(s,\bfr)\in\bbR\times\bbR^3,
$$ its projection onto $\ol\domain$ is written as
$$\bfx=(s,r)\in\ol\domain,
\qd\text{where}\qd
r=|\bfr|.$$
We write $\bfe_1=(1,0,0)\in\bbR^3$.
Given $\omg:\domain\to\bbR$, we define its (four-dimensional) lift $\rho_\omg:\bbR^4\to\bbR$ as 
$$\rho_\omg(s,\bfr)=
\begin{cases}
\q|\bfr|^{-1}\omg(s,|\bfr|)&\text{if}\qd|\bfr|\neq0,\\
 0&\text{if}\qd|\bfr|=0.
\end{cases}$$ 
Let $\Phi_4(\bfX):=\paren{4\pi^2|\bfX|^2}^{-1}$ be the fundamental solution of $-\lap$ in $\bbR^4$. Given $\rho:\bbR^4\to\bbR$, we denote the corresponding Newtonian potential as
$\psi_4[\rho]
:=(-\lap_{\bbR^4})^{-1}\rho
=\Phi_4*_{\bbR^4}\rho$. 
We also define 
\begin{equation}\label{0513}
 E_4(\rho):=
\f{1}{2}\int_{\bbR^4}\psi_4[\rho]\rho\,\dd\bfX=
\f{1}{2}\iint_{\bbR^4\times\bbR^4}\Phi_4(\bfX-\bfY)\rho(\bfX)\rho(\bfY)\,\dd\bfX\,\dd\bfY.
\end{equation}
\end{defn}

The next lemma relates the impulse, the $L^p$ integral, and the energy of $\omg$ to the corresponding quantities for its lift. These identities will be used in the rearrangement argument.

\begin{lem}\label{lem: lift identities}
Given $\omg:\domain\to\bbR$ and its four-dimensional lift $\rho_\omg:\bbR^4\to\bbR$ for which the quantities below are finite, we have 
$$\psi_4[\rho_\omg](s,\bfr)=
|\bfr|^{-1}\psi[\omg](s,|\bfr|)\qd\text{for}\qd|\bfr|\neq0.$$ Moreover, given $1<p<\ift$, it holds that 
$$\int_{\bbR^4}\rho_\omg\,\dd\bfX=4\pi\int_\domain x_2\omg\,\dd\bfx,\qd
\int_{\bbR^4}|\bfr|^{p-2}|\rho_\omg|^p\,\dd\bfX=4\pi\int_\domain |\omg|^p\,\dd\bfx,\qd\text{and}\qd
 E_4(\rho_\omg)=4\pi E(\omg).
$$
\end{lem}
\begin{proof}
In the convolution
\begin{equation}\label{eq260818_1}
\begin{aligned}
\psi_4[\rho_\omg](s,\bfr)=
\f{1}{4\pi^2}\int_\bbR\int_{\bbR^3}
\f{1}{|(s,\bfr)-(s',\bfr')|^2}
\rho_\omg(s',\bfr')\, \dd \bfr'\dd s',
\end{aligned}\end{equation} since $\rho_\omg(s',\cdot)$ has the radial symmetry in $\bbR^3$, $\psi_4[\rho_\omg](s,\cdot)$ also possesses the same radial symmetry. Hence, we derive
\begin{equation}\label{eq260818_449}
\begin{aligned}
\psi_4[\rho_\omg](s,\bfr)
&=\psi_4[\rho_\omg](s,|\bfr|\bfe_1)\\
&=\f{1}{4\pi^2}\int_\bbR\int_{\bbR^3}
\f{1}{|(s,|\bfr|\bfe_1)-(s',\bfr')|^2}
\rho_\omg(s',\bfr')\, \dd \bfr'\dd s'\\
&=\f{1}{4\pi^2}\int_\bbR\int_{\bbR^3}
\f{1}{|(s,|\bfr|\bfe_1)-(s',\bfr')|^2}
\rho_\omg(s',|\bfr'|\bfe_1)\, \dd \bfr'\dd s'\\
&=\f{1}{4\pi^2}\int_\bbR\int_0^\ift
\paren{\int_{S^2}
\f{1}{(s-s')^2+\left\lvert |\bfr|\bfe_1-|\bfr'|\alp\right\rvert^2} \dd\sgm(\alp)}
\rho_\omg(s',|\bfr'|\bfe_1)|\bfr'|^2
\, \dd |\bfr'|\dd s',
\end{aligned}\end{equation} where 
$$\begin{aligned}\int_{S^2}
\f{1}{(s-s')^2+\left\lvert |\bfr|\bfe_1-|\bfr'|\alp\right\rvert^2}\,\dd\sgm(\alp)=\f{\pi}{|\bfr||\bfr'|}\log\paren{1+\f{4|\bfr||\bfr'|}{(s-s')^2+(|\bfr|-|\bfr'|)^2}}
\end{aligned}$$ by a straightforward calculation. Plugging this into \eqref{eq260818_449} and recalling the definition of $\rho_\omg$, we conclude that 
\begin{equation}\label{0459}
\psi_4[\rho_\omg](s,\bfr)=\f{1}{|\bfr|}\f{1}{4\pi}\int_0^\ift\int_\bbR\log\paren{1+\f{4|\bfr||\bfr'|}{(s-s')^2+(|\bfr|-|\bfr'|)^2}}\omg(s',|\bfr'|)\,\dd s'
\dd|\bfr'|=|\bfr|^{-1}\psi[\omg](s,|\bfr|).
\end{equation}
 In addition, using spherical coordinates, we derive 
$$\int_{\bbR^4}\rho_\omg\,\dd\bfX=
\int_\bbR\int_{\bbR^3}
|\bfr|^{-1}\omg(s,|\bfr|)\,\dd\bfr\dd s=
4\pi\int_\bbR\int_0^\ift
|\bfr|\omg(s,|\bfr|)\,\dd|\bfr|\dd s
=4\pi\int_\domain x_2\omg\,\dd\bfx 
$$ and 
$$\int_\bbR\int_{\bbR^3}|\bfr|^{p-2}|\rho_\omg|^p\,\dd\bfr\dd s=
\int_\bbR\int_{\bbR^3}
|\bfr|^{-2}|\omg(s,|\bfr|)|^p\,\dd\bfr\dd s=
4\pi\int_\bbR\int_0^\ift
|\omg(s,|\bfr|)|^p\,\dd|\bfr|\dd s
=4\pi\int_\domain|\omg|^p\,\dd\bfx.$$
Lastly, we deduce from \eqref{0459} that
$$\begin{aligned}
 E_4(\rho_\omg)=\f{1}{2}\int_{\bbR^4}\psi_4[\rho_\omg]\rho_\omg\,\dd\bfX&=
\f{1}{2}
\int_{\bbR}\int_{\bbR^3}
|\bfr|^{-2}\psi[\omg](s,|\bfr|)\omg(s,|\bfr|)\,\dd\bfr\dd s\\
&=2\pi\int_\bbR\int_0^\ift
\psi[\omg](s,|\bfr|)\omg(s,|\bfr|)
\,\dd|\bfr|\dd s\\
&=4\pi E(\omg).
\end{aligned} $$
This completes the proof.
\end{proof}

\subsection{Schwarz rearrangement}

At each fixed horizontal coordinate, we rearrange the lifted profile in $\bbR^3$ and then return to the half-plane $\domain$. This defines the rearranged vorticity $\omg^\star$.

\begin{defn}\label{def: schwarz}
Given a nonnegative measurable $\rho:\bbR^4\to\bbR$, let $\rho^\star(s,\cdot)$ be the Schwarz rearrangement of $\rho(s,\cdot)$ in $\bbR^3$ for each $s\in\bbR$. Given a nonnegative measurable $\omg:\domain\to\bbR$, we define $\omg^\star:\domain\to\bbR$ by
$$\omg^\star(s,r):=r\rho_\omg^\star(s,r\bfe_1),\qd(s,r)\in\domain.$$
\end{defn}

\begin{lem}\label{lem: 1D schwarz}
For any nonnegative measurable $\omg:\domain\to\bbR$, we have $\rho^\star_\omg(s,\bfr)=\rho_{\omg^\star}(s,\bfr)$ whenever $\bfr\ne0$.
\end{lem}
\begin{proof} For $\bfr\ne0$, the definitions give
$\rho_{\omg^\star}(s,\bfr)=|\bfr|^{-1}\omg^\star(s,|\bfr|)=\rho^\star_{\omg}(s,|\bfr|\bfe_1)=\rho^\star_\omg(s,\bfr)$.
\end{proof}

We next compare the energy and the weighted $L^p$ integral before and after rearrangement. For $2<p<\ift$, the equality case in the latter comparison will be used to show that a maximizer is unchanged by rearrangement.

\begin{lem}\label{lem: schwarz}
Given a nonnegative measurable $\rho:\bbR^4\to\bbR$ for which the quantities below are finite, we have
\begin{equation}\label{eq260813.0532}
 E_4(\rho^\star)\geq E_4(\rho).
\end{equation}
For each $p\in(2,\ift)$, we have 
$$\int_{\bbR^4}|\bfr|^{p-2}(\rho^\star)^p\,\dd\bfX\leq  \int_{\bbR^4}|\bfr|^{p-2}\rho^p\,\dd\bfX,$$
and the equality holds if and only if 
$$\rho^\star(s,\cdot)=\rho(s,\cdot)\qd\text{a.e. in }\bbR^3,$$ for almost every $s\in\bbR$.
\end{lem}
\begin{proof} 
 In the energy formula \eqref{0513} written as 
$$ E_4(\rho)=\f{1}{8\pi^2}
\int_\bbR\int_\bbR\paren{\iint_{\bbR^3\times\bbR^3}
\f{1}{(s-s')^2+|\bfr-\bfr'|^2}\rho(s,\bfr)\rho(s',\bfr')\,\dd\bfr\dd\bfr'}\,\dd s\dd s',
$$
since the interaction kernel $$\f{1}{(s-s')^2+|\bfr-\bfr'|^2}$$ is strictly decreasing in $|\bfr-\bfr'|$, we apply the Riesz rearrangement inequality to conclude $$ E_4(\rho)\leq E_4(\rho^\star).$$

Let $2<p<\ift$. In the layer-cake representation
$$\begin{aligned}
\int_{\bbR}\int_{\bbR^3}|\bfr|^{p-2}\rho(s,\bfr)^p\,\dd\bfr\dd s&=
\int_{\bbR}\int_{\bbR^3}|\bfr|^{p-2}\int_0^\ift\bfone_{\set{\rho(s,\bfr)>t^{1/p}}}\dd t\,\dd\bfr\dd s\\
&=\int_\bbR\int_0^\ift
\paren{\int_{\set{\rho(s,\cdot)>t^{1/p}}}|\bfr|^{p-2}\dd\bfr}\dd t \dd s,
\end{aligned}
$$ replacing $\set{\rho(s,\cdot)>t^{1/p}}$ with the centered ball $\set{\rho^\star(s,\cdot)>t^{1/p}}$ having the same measure reduces the integral or leaves it unchanged. So we have
$$\int_{\bbR}\int_{\bbR^3}|\bfr|^{p-2}\rho(s,\bfr)^p\,\dd\bfr\dd s\geq \int_{\bbR}\int_{\bbR^3}|\bfr|^{p-2}\rho^\star(s,\bfr)^p\,\dd\bfr\dd s,$$ 
where the equality holds if and only if, for almost every $(s,t)\in\bbR\times(0,\ift)$,
$$\set{\rho(s,\cdot)>t^{1/p}}=\set{\rho^\star(s,\cdot)>t^{1/p}}\qd\text{modulo a null set}.$$ Indeed, it follows from the fact that the centered ball uniquely (up to a null set) minimizes the strictly increasing weight $\bfr\mapsto|\bfr|^{p-2}$. It follows that 
$$\rho(s,\cdot)=\rho^\star(s,\cdot)\qd\text{a.e. in }\bbR^3,$$ for almost every $s\in\bbR$. This completes the proof.
\end{proof}

\subsection{Monotonicity of the core and weighted vorticity}

We now apply these comparisons to a maximizer. For $2<p\leq\ift$, we show that its rearrangement remains admissible and coincides with the original profile. This implies that the half-width $l$ is nonincreasing.

\begin{lem}\label{lem: l is nonincreasing (p>2)}
Let $2<p\leq\ift$ and $\omg\in\calS_{1,1}^{cen}(p)$, and let $l$ be the lateral half-width from Lemma~\ref{lem: connected core all p}. Then we have $$\omg=\omg^\star,$$ and $l$ is nonincreasing on $[0,\ift)$.
\end{lem}
\begin{proof}
By Lemma~\ref{lem: lift identities} and Lemma~\ref{lem: 1D schwarz}, we have
$$
4\pi\int_\domain x_2\omg^\star\,\dd\bfx=
\int_{\bbR^4} \rho_{\omg^\star} \,\dd\bfX=\int_{\bbR^4} \rho_\omg^\star\,\dd\bfX=
\int_{\bbR^4} \rho_\omg\,\dd\bfX
=4\pi\int_\domain x_2\omg\,\dd\bfx.
$$  Similarly, if $2<p<\ift$, we get
\begin{equation}\label{eq260813.0853}
\begin{aligned}
4\pi\int_\domain (\omg^\star)^p\,\dd\bfx=
\int_{\bbR^4}|\bfr|^{p-2}
\paren{\rho_{\omg^\star}}^p\,\dd\bfX&=
\int_{\bbR^4}|\bfr|^{p-2}
\paren{\rho_{\omg}^\star}^p\,\dd\bfX\\
&\leq \int_{\bbR^4}|\bfr|^{p-2}
\paren{\rho_{\omg}}^p\,\dd\bfX=
4\pi\int_\domain\omg^p\,\dd\bfx=4\pi,
\end{aligned}\end{equation} where we used Lemma~\ref{lem: schwarz} to obtain the inequality. This gives $\omg^\star\in\calK_{1,1}(p)$. If $p=\ift$, the same conclusion follows from 
$$\paren{\lnrm{\omg}\ift\leq1\q\imp}\q
\rho_\omg(s,\bfr)\leq|\bfr|^{-1}\q\imp\q
\rho_\omg^\star(s,\bfr)\leq|\bfr|^{-1}
\q\paren{\imp\q\lnrm{\omg^\star}\ift\leq1},
$$  almost everywhere. Indeed, using the equivalence 
$$0\leq f\leq g\qd\impmi\qd \set{f>\lmb}\subset\set{g>\lmb}\qd\text{for every }\lmb>0,$$ we have 
$$\begin{aligned}
\rho_\omg(s,\bfr)\leq|\bfr|^{-1}\q
&\impmi\q\set{\rho_\omg(s,\cdot)>\lmb}
\subset B_{1/\lmb}(0)\qd
\text{for every }\lmb>0\\
&\imp\q \set{\rho_\omg^\star(s,\cdot)>\lmb}
\subset B_{1/\lmb}(0)\qd
\text{for every }\lmb>0\\
&\impmi\q \rho_\omg^\star(s,\bfr)\leq|\bfr|^{-1}.
\end{aligned}$$
Lemma~\ref{lem: schwarz} gives
$$4\pi E(\omg^\star)= E_4(\rho_{\omg^\star})= E_4(\rho_{\omg}^\star)\geq  E_4(\rho_{\omg})=4\pi E(\omg).$$  
Thus $\omg^\star$ maximizes the kinetic energy in $\calK_{1,1}(p)$. By Theorem~\ref{thm: ACJSW}(ii), $\omg$ is even in $x_1$. Since the rearrangement is performed at each fixed $x_1$, it preserves this evenness, so $\omg^\star\in\calS_{1,1}^{cen}(p)$.

\medskip For the remainder of the proof, we distinguish the cases $2<p<\ift$ and $p=\ift$.\medskip

\noindent\textbf{Case I: $2<p<\ift$}

By Theorem~\ref{thm: ACJSW}, we have $\lnrm{\omg^\star}p=\lnrm{\omg}p=1$, i.e.,
$$\int_{\bbR^4}|\bfr|^{p-2}
\paren{\rho_{\omg}^\star}^p\,\dd\bfX=\int_{\bbR^4}|\bfr|^{p-2}
\paren{\rho_{\omg}}^p\,\dd\bfX$$ in \eqref{eq260813.0853}. Lemma~\ref{lem: schwarz} then gives the equality
$$\rho_{\omg^\star}(s,\cdot)=
\rho_\omg^\star(s,\cdot)=\rho_\omg(s,\cdot),\qd
\text{a.e. in }\bbR^3,$$ for almost every $s\in\bbR$. This gives that
\begin{equation}\label{0847}
\omg(s,r)=\omg^\star(s,r)=r\rho^\star_{\omg}(s,r\bfe_1)\qd\text{for a.e. }r\in(0,\ift),
\end{equation}
 for every $s\in S\subset\bbR$ with $|\bbR\setminus S|=0$. We recall that $\omg$ was identified with its canonical representation $f_p(\psi[\omg]-W_px_2)$ by which it possesses the continuity $\omg\in C^{\f{1}{p-1}}_c(\ol\domain)$. For each $s\in S$, as the nonincreasing $r\mapsto\rho^\star_\omg(s,r\bfe_1)$ and the continuous $r\mapsto r^{-1}\omg(s,r)$ coincide almost everywhere, we conclude that they coincide everywhere, i.e.,
$$\omg(s,r)=\omg^\star(s,r)=r\rho^\star_\omg(s,r\bfe_1)\qd\text{for each }(s,r)\in S\times(0,\ift).$$ That is, for each $s\in S$, the function $r\mapsto r^{-1}\omg(s,r)$ is nonincreasing, which can be extended to all $s\in\bbR$ by the continuity of $\omg$. Therefore, by writing \begin{equation}\label{822}
\Omg=\set{(x_1,x_2)\in\domain:\,x_2>0,\,|x_1|<l(x_2)}
\end{equation} where $l\in C([0,\ift))$ is the lateral half-width given in Lemma~\ref{lem: lateral width}, we conclude that $l$ is nonincreasing in $[0,\ift)$. Indeed, this can be shown directly by
$$\begin{aligned}
0<r_1<r_2,\q |s|<l(r_2)\q&\impmi\q
\omg(s,r_2)>0\\&\imp\q r_1^{-1}\omg(s,r_1)\geq r_2^{-1}\omg(s,r_2)>0\\&\imp\q 
|s|<l(r_1)\\&\imp\q
l(r_1)\geq l(r_2).
\end{aligned}$$

\noindent\textbf{Case II: $p=\ift$}\par\nopagebreak[4]

We first recall the canonical representation $\omg=\bfone_\Omg$ where $$\Omg:=\set{\psi[\omg]-W_px_2>0}.$$ As $\omg^\star\in\calS_{1,1}(p)$ has the patch form $\omg^\star=\bfone_{\Omg^\star}$ a.e., the nonincreasing function 
$r\mapsto\rho^\star_\omg(s,r\bfe_1)=\rho_{\omg^\star}(s,r\bfe_1)$ takes the form 
$$\rho^\star_\omg(s,r\bfe_1)=r^{-1}\bfone_{(0,h(s))}(r)$$ for some $h(s)\geq0$, for almost every $s\in\bbR$. Here, each $\lmb>0$ satisfies
$$\begin{aligned}
|\set{\rho_{\omg}^\star(s,\cdot)>\lmb}|
&=|\set{\bfr\in\bbR^3:\,|\bfr|<\lmb^{-1}\bfone_{(0,h(s))}(|\bfr|)}|\\
&=|\set{\bfr\in\bbR^3:\,|\bfr|<h(s),\,|\bfr|<\lmb^{-1}}|\\
&=4\pi\int_0^{\min\set{h(s),\lmb^{-1}}}r^2\,\dd r
\end{aligned}$$ and 
$$\begin{aligned}
|\set{\rho_{\omg}(s,\cdot)>\lmb}|&=
|\set{\bfr\in\bbR^3:\,|\bfr|<\lmb^{-1}\bfone_{\Omg_s}(|\bfr|)}|\\
&=|\set{\bfr\in\bbR^3:\,|\bfr|\in\Omg_s,\,|\bfr|<\lmb^{-1}}|\\
&=4\pi\int_{\Omg_s\cap(0,\lmb^{-1})}r^2\,\dd r,
\end{aligned}$$ where $\Omg_s:=\set{r>0:\,(s,r)\in\Omg}$. As
$|\set{\rho_{\omg}^\star(s,\cdot)>\lmb}|=|\set{\rho_{\omg}(s,\cdot)>\lmb}|$, we conclude that $\Omg_s=(0,h(s))$ modulo a null set. By the continuity of the lateral half-width $l\in C([0,\ift))$ in \eqref{822}, this again gives that $l$ is nonincreasing. Indeed, if $0<r_1<r_2$ and $l(r_1)<l(r_2)$, the continuity of $l$ guarantees that there exists an interval $(a,b)\subset(l(r_1),l(r_2))$ such that, for every $s\in(a,b)$, the set $\Omg_s$ does not intersect a neighborhood of $r_1$ but contains a neighborhood of $r_2$. This means that $\Omg_s$ does not coincide with $(0,h(s))$ for each $s\in(a,b)$, which is a contradiction. Since $l$ is nonincreasing, \eqref{822} again gives that $$\Omg_s=(0,h(s))\qd\text{for each }s\in\bbR,$$ which means $\omg=\omg^\star$.
 \medskip

In both cases, we have $\omg=\omg^\star$ and $l$ is nonincreasing on $[0,\ift)$. This completes the proof.
\end{proof}

\begin{samepage}
To obtain strict decrease of the half-width $l$, we show that $\psi[\omg]/x_2$ has a strictly negative vertical derivative. The boundary relation then gives $l'<0$, and the Euler--Lagrange relation gives strict decrease of the weighted vorticity $\omg/x_2^{1/(p-1)}$ inside the core for finite $p$.

\begin{lem}\label{lem: strict decrease of lateral width}
Let $2<p\leq\ift$ and $\omg\in\calS_{1,1}^{cen}(p)$, and let $l$ and $R$ be as in Lemma~\ref{lem: connected core all p}. Then $l'(x_2)<0$ for $0<x_2<R$. If $p<\ift$, then
$$
\rd_{x_2}\left(\omg/x_2^{1/(p-1)}\right)<0
\qquad\text{in }\Omg.
$$
\end{lem}
\end{samepage}
\begin{proof}
Let $\phi$ be defined by \eqref{eq: stream function quotient} and set $F:=\phi-W_p$. The canonical representation, the description of the core in Lemma~\ref{lem: lateral width}, and the continuity of $\psi[\omg]$ give
$$F(l(x_2),x_2)=0\qquad(0<x_2\leq R).$$
For $0<x_2<R$, differentiating this identity gives
$$l'(x_2)=-\f{\rd_{x_2}F(l(x_2),x_2)}{\rd_{x_1}F(l(x_2),x_2)},$$ where Lemma~\ref{lem: strict Steiner} guarantees $\rd_{x_1}F=x_2^{-1}\rd_{x_1}\psi[\omg]<0$ at $(l(x_2),x_2)$.

It suffices to show that 
$\rd_{x_2}F<0$ in $\domain$. For $p=\ift$, let $a:=l(0)$ and define
$$
h(y_1):=\sup\set{y_2\in(0,R):\,|y_1|<l(y_2)}
\qquad (|y_1|<a),
$$
with $h(\pm a):=0$. Then
$$
\Omg
=
\set{(y_1,y_2):\,|y_1|<a,\ 0<y_2<h(y_1)},
$$
where $h$ is bounded, even, positive on $(-a,a)$, and
nonincreasing on $[0,a)$. After rescaling the horizontal support to
$[-1,1]$, the proof of \cite[Lemma~3.2]{HT2025}, in particular its
formula for $\rd_{x_2}F$, applies verbatim and gives
$$
\rd_{x_2}F<0.
$$ The continuity of the upper profile is not used in this part of the proof. For $2<p<\ift$, we adapt the kernel argument in \cite[Lemma~{3.2}]{HT2025}. We first write
$$\begin{aligned}
\f{\psi[\omg](x_1,x_2)}{x_2}
&=\f1{4\pi}\iint_\Omg \underbrace{\f{y_2}{x_2}\log\paren{1+\f{4x_2y_2}{|\bfx-\bfy|^2}}}_{=-\rd_{y_2}K(\bfx,\bfy)}\underbrace{\f{1}{y_2}\omg(y_1,y_2)}_{\rho_\omg(y_1,y_2\bfe_1)}\,\dd y_2\dd y_1\\
&=-\f1{4\pi}\iint_\Omg\rd_{y_2}K(\bfx,\bfy)\rho_\omg(y_1,y_2\bfe_1)\,\dd y_2\dd y_1,
\end{aligned}$$ where the kernel $K(\bfx,\bfy)$ satisfies 
$$K(\bfx,(y_1,0))=0
\qd\text{and}\qd\rd_{x_2}K(\bfx,\bfy)>0$$ (see the proof of \cite[Lemma~{3.2}]{HT2025}). Observe that 
$$\rho_\omg(y_1,y_2\bfe_1)=
\kpp_p^{-\f1{p-1}}
y_2^{-1}\paren{\psi[\omg](y_1,y_2)-W_py_2}^{\f{1}{p-1}}>0\qd\text{for each }(y_1,y_2)\in\Omg,$$ implying that $y_2\mapsto\rho_\omg(y_1,y_2\bfe_1)$ is continuously differentiable in $\Omg$, and Lemma~\ref{lem: l is nonincreasing (p>2)} shows that it is nonincreasing in $y_2$. It tends to zero at the upper endpoint of each nonempty vertical slice of $\Omg$. Near the axis $\set{x_2=0}$, we have $\rho_\omg(y_1,y_2\bfe_1)=\calO(y_2^{-\f{p-2}{p-1}})$ as $y_2\downarrow0$, while
$K(\bfx,\bfy)=\calO(y_2^3)$ (see the kernel formula in the proof of \cite[Lemma~{3.2}]{HT2025}). Integration by parts in the vertical slice
$\set{y_2>0:\,(y_1,y_2)\in\Omg}$ 
is justified and yields
$$\f{\psi[\omg](x_1,x_2)}{x_2}=\f1{4\pi}\iint_\Omg K(\bfx,\bfy)\rd_{y_2}\rho_\omg(y_1,y_2\bfe_1)\,\dd y_2\dd y_1$$ and so 
$$\rd_{x_2}F(\bfx)=\f1{4\pi}\iint_\Omg
\underbrace{\rd_{x_2}K(\bfx,\bfy)}_{>0}\underbrace{\rd_{y_2}\rho_\omg(y_1,y_2\bfe_1)}_{\leq0}\,\dd y_2\dd y_1\leq0.$$ 
If $\rd_{x_2}F=0$, then $\rd_{y_2}\rho_\omg(y_1,y_2\bfe_1)=0$ for $(y_1,y_2)\in\Omg$, implying, by its vanishing at the upper endpoint of each vertical slice, that $\rho_\omg=0$ in $\domain$. This is a contradiction, and hence we conclude $\rd_{x_2}F<0$.

This proves $l'(x_2)<0$ for $0<x_2<R$. For $2<p<\ift$, set $q:=1/(p-1)$. The canonical representation gives $\omg/x_2^q=\kpp_p^{-q}F^q$ in $\Omg$. Since $F>0$ there, differentiating in $x_2$ yields
$$
\rd_{x_2}\left(\omg/x_2^q\right)
=\kpp_p^{-q}qF^{q-1}\rd_{x_2}F<0
\qquad\text{in }\Omg.
$$ 
\end{proof}

\section{Boundary geometry at the coordinate axes}\label{sec:boundary-geometry}

We prove the boundary properties in Theorem~\ref{thm: main}(\ref{item:core-top})--(\ref{item:core-contact}). We begin with quadratic tangency at the top. We then turn to the horizontal axis, where the proofs of orthogonal contact differ for finite $p$ and for patches.

\subsection{Quadratic tangency at the top}
Near the top $(0,R)$, we write the free boundary as a graph $x_2=h(x_1)$. We estimate its slope first, then translate the resulting quadratic behavior into estimates for the lateral half-width $l$.

\begin{lem}\label{lem: quadratic opening at the top}
Let $1<p\leq\ift$ and $\omg\in\calS^{cen}_{1,1}(p)$, and let $l$ and $R$ be as in Lemma~\ref{lem: connected core all p}. Then there
exists $\delta>0$ such that $l$ is strictly decreasing on
$(R-\delta,R)$ and
$$
-l'(x_2)\aeq\f1{l(x_2)}\aeq\f1{\sqrt{R-x_2}}
\qquad\text{as }x_2\uparrow R.
$$
\end{lem}
\begin{proof}
In the notation of the proof of \cite[Lemma~4.3]{CJS2025atm}, the axial section of the core is $(R_1,R_2)=(0,R)$.
Hence \textit{(Claim~3)} in its proof gives directly
$$
\rd_{x_2}\psi[\omg](0,R)<0.
$$
Consequently, $\Psi:=\psi[\omg]-W_px_2$ satisfies
\begin{equation}\label{eq: vertical nondegeneracy at top}
\rd_{x_2}\Psi(0,R)
=\rd_{x_2}\psi[\omg](0,R)-W_p<0.
\end{equation}

By Theorem~\ref{thm: ACJSW}(iii), $\Psi$ is of class $C^{1,\beta}$
near $(0,R)$ for every $\beta\in(0,1)$. The implicit function theorem
applied to $\Psi=0$ at $(0,R)\in\domain$ now gives $\eps>0$ and a function
$h\in C^1((-\eps,\eps))$ such that
$$
h(0)=R,
\qquad
\Psi(x_1,h(x_1))=0
\qd\text{for }x_1\in(-\eps,\eps).
$$
The function $h$ is even since $\Psi$ is even. To obtain the asserted
behavior of $l$ near $R$, we first show that
$-h'(x_1)\aeq x_1$ for $0<x_1<\eps$. Indeed, differentiating the above identity gives
\begin{equation}\label{356}
-h'(x_1)
=\f{-\rd_{x_1}\Psi(x_1,h(x_1))}
{-\rd_{x_2}\Psi(x_1,h(x_1))}.
\end{equation}
Thus it is enough to bound the denominator away from zero and to show
that the numerator is comparable to $x_1$. After decreasing $\eps$ if
necessary, continuity and
\eqref{eq: vertical nondegeneracy at top} give
\begin{equation}\label{eq: vertical derivative comparable at top}
-\rd_{x_2}\Psi(x_1,h(x_1))\aeq1
\qd\text{for }x_1\in(-\eps,\eps).
\end{equation}
It remains to prove 
\begin{equation}\label{eq: horizontal derivative comparable at top}
-\rd_{x_1}\Psi(x_1,h(x_1))\aeq x_1
\qd\text{for }x_1\in(0,\eps).
\end{equation}
Suppose first that $p<\ift$. By Theorem~\ref{thm: ACJSW}(iv),
$\Psi$ is of class $C^2$ near $(0,R)$.
In the notation of the proof of
\cite[Lemma~4.3]{CJS2025atm}, we have $(R_1,R_2)=(0,R)$.
Taking $s=R_2=R$ in the strict inequality established in
\textit{(Claim~1)} of that proof gives directly
\begin{equation}\label{eq: horizontal second derivative at top}
\rd_{x_1}^2\Psi(0,R)
=\rd_{x_1}^2\psi[\omg](0,R)<0.
\end{equation}

Evenness gives $\rd_{x_1}\Psi(0,R)=h'(0)=0$. Since $\Psi\in C^2$ and $h\in C^1$, Taylor expansion along the boundary graph yields
$$
\rd_{x_1}\Psi(x_1,h(x_1))
=\rd_{x_1}^2\Psi(0,R)x_1+o(x_1),
$$
which, together with \eqref{eq: horizontal second derivative at top},
proves \eqref{eq: horizontal derivative comparable at top} in
this case.

It remains to consider $p=\ift$, when $\omg=\bfone_{\Omg}$. Define
$$
F(x_1,x_2):=\f{\psi[\omg](x_1,x_2)}{x_2}-W_\ift.
$$
By Lemma~\ref{lem: strict decrease of lateral width}, $l$ is strictly decreasing. Thus the free boundary can be written as an even, nonincreasing upper profile, to which the estimates of \cite{HT2025} apply after rescaling.
The second estimate in \cite[Lemma~4.1]{HT2025}, after rescaling,
gives directly
$$
-\rd_{x_1}\psi[\omg](x_1,x_2)
=-x_2\rd_{x_1}F(x_1,x_2)\lesssim x_1.
$$
For the reverse bound near $(0,R)$, we use the following formula, obtained by integrating the Green kernel in $y_1$: for $x_1,x_2>0$,
$$
\begin{aligned}
-\rd_{x_1}\psi[\omg](x_1,x_2)
=\f1{4\pi}\int_0^R
\log\left(1+
\f{16x_1x_2y_2l(y_2)}
{\big((x_1-l(y_2))^2+(x_2-y_2)^2\big)
 \big((x_1+l(y_2))^2+(x_2+y_2)^2\big)}
\right)\dd y_2,
\end{aligned}
$$ as in
\cite[formula~(A.6)]{HT2025}. Fix an interval $I=[a,b]\Subset(0,R)$. On $I$, both $y_2$ and
$l(y_2)$ are bounded above and away from zero. 
For $(x_1,x_2)$ sufficiently close to $(0,R)$, the fraction inside the logarithm is therefore bounded below by $cx_1$ for some $c>0$. Restricting the $y_2$-integral to $I$ and using the local
estimate $\log(1+cx_1)\gtrsim x_1$ as $x_1\downarrow0$, we obtain
$$
-\rd_{x_1}\psi[\omg](x_1,h(x_1))
\gtrsim x_1.
$$
Since $\rd_{x_1}\Psi=\rd_{x_1}\psi[\omg]$, this proves
\eqref{eq: horizontal derivative comparable at top} also for
$p=\ift$.

Plugging
\eqref{eq: vertical derivative comparable at top}--
\eqref{eq: horizontal derivative comparable at top} into the identity \eqref{356} gives
$$
-h'(x_1)
\aeq x_1\qd\text{and so}\qd 
R-h(x_1)=\int_0^{x_1}-h'(s)\,\dd s\aeq x_1^2
\qd\text{for }x_1\in(0,\eps).
$$
In particular, $h$ is strictly decreasing in $(0,\eps)$. Its local inverse agrees with the lateral half-width $l$, yielding
$$
R-x_2\aeq l(x_2)^2
\qd\text{and}\qd
-l'(x_2)=\f1{-h'(l(x_2))}
\aeq\f1{l(x_2)}\aeq\f1{\sqrt{R-x_2}}
\qd\text{as }x_2\uparrow R.
$$

This completes the proof.
\end{proof}

\subsection{Orthogonal contact for finite \texorpdfstring{$p$}{p}}

On the horizontal axis $\set{x_2=0}$, the relative stream function $\psi[\omg]-W_px_2$ vanishes identically, so its zero set does not locate the contact points. We therefore use the quotient $\phi=\psi[\omg]/x_2$ from \eqref{eq: stream function quotient}, for which the boundary relation $\phi=W_p$ extends to the axis.

\begin{lem}\label{lem: orthogonal contact finite}
Let $1<p<\ift$ and $\omg\in\calS^{cen}_{1,1}(p)$, and let $l$ and $R$ be as in Lemma~\ref{lem: connected core all p}. Then
$
l\in C^{1,\gmm}([0,R/2])$ for every 
$\gmm\in\left(0,\,1\wedge\f1{p-1}\right)$. Moreover, $l'(0)=0$, so the free boundary meets the horizontal axis orthogonally.
\end{lem}
\begin{proof}
Fix $\gmm\in(0,1\wedge\f1{p-1})$. By Theorem~\ref{thm: ACJSW}(iv), we have
$$\omg\in C^{\gmm}(\ol\domain)
\qd\text{and}\qd
\psi[\omg]\in C^{2,\gmm}(\ol\domain).$$
Lemma~\ref{lem: lateral width} shows that $\rd_{x_2}\psi[\omg](s,0)$ is even in $s$ and decreases in $|s|$. To apply the implicit function theorem at the contact point, we need the strict derivative sign
\begin{equation}\label{425}
\rd_{s}\rd_{x_2}\psi[\omg](s,0)<0\qd\text{for }s>0.
\end{equation}
Indeed, the same layer-cake calculation gives
$$\begin{aligned}
\rd_s\rd_{x_2}\psi[\omg](s,0)
&=\f{1}{\pi}\int_\domain\rd_s\left[\f{y_2}{(y_1-s)^2+y_2^2}\right]
\omg(\bfy)\,\dd\bfy\\
&=\f{1}{\pi}\int_\domain\f{2y_2(y_1-s)}{((y_1-s)^2+y_2^2)^2}\omg(\bfy)\,\dd\bfy\\
&=\f{1}{\pi}\int_\domain\f{2y_2(y_1-s)}{((y_1-s)^2+y_2^2)^2}
\paren{\int_0^\ift
\bfone_{\set{\omg(y_1,y_2)\geq t}}
\,\dd t} \,\dd\bfy\\&=
\f{1}{\pi}\int_0^\ift\int_0^\ift
\paren{\int_\bbR \f{2y_2(y_1-s)}{((y_1-s)^2+y_2^2)^2}\bfone_{\set{\omg(\cdot,y_2)\geq t}}(y_1)\,\dd y_1}\dd t \dd y_2
\end{aligned}$$ where, as the set $\set{\omg(\cdot,y_2)\geq t}$ is a centered interval $[-a,a]$ whenever it has positive measure, 
$$\begin{aligned}
\int_\bbR \f{2y_2(y_1-s)}{((s-y_1)^2+y_2^2)^2}\bfone_{\set{\omg(\cdot,y_2)\geq t}}\,\dd y_1&=\int_{-a-s}^{a-s}\f{2y_2y_1}{(y_1^2+y_2^2)^2}\,\dd y_1\\
&=-\f{y_2}{(a-s)^2+y_2^2}+\f{y_2}{(a+s)^2+y_2^2}\\
&<0.
\end{aligned}$$
Define
$$\phi(x_1,x_2):=\int_0^1\rd_{x_2}\psi[\omg](x_1,\tht x_2)\,\dd\tht
=\begin{cases}
\q\displaystyle\f{\psi[\omg](x_1,x_2)}{x_2}&\qd\text{for }x_2>0,\\
\q \rd_{x_2}\psi[\omg](x_1,0)&\qd\text{for }x_2=0
\end{cases}$$ as in \eqref{eq: stream function quotient}. Let $\widetilde\psi$ be the odd extension of $\psi[\omg]$ across $\set{x_2=0}$. The odd-extension assertion in Theorem~\ref{thm: ACJSW}(iv) shows that
$$
\widetilde\phi(x_1,x_2):=\int_0^1
\rd_{x_2}\widetilde\psi(x_1,\tht x_2)\,\dd\tht
$$
is an even $C^{1,\gmm}$ extension of $\phi$ across $\set{x_2=0}$. Moreover, $\phi$ has the strict Steiner symmetry up to the axis; in particular, by Lemma~\ref{lem: strict Steiner} and \eqref{425},
$$\rd_{x_1}\phi(x_1,x_2)<0\qd\text{for }x_1>0,x_2\geq0.$$ As the lateral half-width $l\in C([0,\ift))\cap C^1((0,R))$ satisfies
\begin{equation}\label{1249}
\phi(l(x_2),x_2)=W_p\qd\text{for each }x_2\in[0,R]
\end{equation}
and $l>0$ on $[0,R)$, continuity and compactness give
\begin{equation}\label{1251}
\inf_{x_2\in[0,R/2]}
\left(-\rd_{x_1}\phi(l(x_2),x_2)\right)>0.
\end{equation}
The implicit function theorem applied to $\widetilde\phi(x_1,x_2)=W_p$ gives local $C^{1,\gmm}$ graphs near $(l(x_2),x_2)$ for $x_2\in[0,R/2]$. By uniqueness, these graphs agree with $l$. A finite covering of $[0,R/2]$ therefore gives $l\in C^{1,\gmm}([0,R/2])$.

Since $\widetilde\phi$ is even in $x_2$, we have
\begin{equation}\label{1252}
\rd_{x_2}\phi(l(0),0)=0.
\end{equation}
Differentiating \eqref{1249} at $x_2=0$ and using \eqref{1251}--\eqref{1252}, we obtain
$$
l'(0)=-\f{\rd_{x_2}\phi(l(0),0)}{\rd_{x_1}\phi(l(0),0)}=0.
$$
This completes the proof.

\end{proof}

\begin{rem}[Orthogonal contact of atmosphere boundaries]\label{rmk: atmosphere orthogonal contact}
The outer boundary of a nonempty atmosphere has orthogonal contact with the horizontal axis $\set{x_2=0}$, provided the dipole has Steiner symmetry and a simply connected core in $\domain$ \cite[Definition~2.1 and Theorem~4.1]{CJS2025atm}. Indeed, the streamline argument in \cite[proof of Theorem~4.4]{CJS2025atm} separates the core from the axis, so the odd stream function is harmonic near the contacts and $\phi=\psi[\omg]/x_2$ is even and analytic there. Since $\rd_{x_1}\phi\ne0$ by \eqref{425} and symmetry, the implicit function argument of Lemma~\ref{lem: orthogonal contact finite} gives an analytic outer half-width $L$. Differentiating its boundary relation $\phi(L(x_2),x_2)=W$ for the traveling speed $W$, as in \eqref{1249}, and evaluating directly at $(L(0),0)$ gives $L'(0)=0$.
\end{rem}

\subsection{Logarithmic contact in the patch case}

For a patch, the vorticity jumps across the free boundary, so we cannot differentiate the boundary relation at the axis as in Lemma~\ref{lem: orthogonal contact finite}. Instead, we estimate the slope for $x_2>0$ and then pass to the axis. The required estimates for $\psi[\omg]/x_2$ come from \cite{HT2025}; we first recall their notation. Let
$$
\begin{aligned}
\bbV&:=\set{g\in C([-1,1]):\ g\text{ is even and }g(\pm1)=0},\\
\bbM_0&:=\set{g\in\bbV:\ g>0\text{ on }(-1,1)
\text{ and }g\text{ is nonincreasing on }[0,1]}.
\end{aligned}
$$
For $g\in\bbM_0$, let
$$
\Omg_g:=\set{(y_1,y_2):\ |y_1|<1,\ 0<y_2<g(y_1)}
$$
and define
$$
\begin{aligned}
\Phi_g(\bfx)&:=\psi[\bfone_{\Omg_g}](\bfx)=\f1{2\pi}\int_{-1}^1\int_0^{g(y_1)}
\log\f{|(x_1,-x_2)-\bfy|}{|\bfx-\bfy|}\,\dd y_2\dd y_1,\\
c(g)&:=\rd_{x_2}\Phi_g(1,0),
\qquad
F(\bfx;g):=\f{\Phi_g(\bfx)}{x_2}-c(g).
\end{aligned}
$$
At the axis $\set{x_2=0}$, $F(\bfx;g)$ is understood through its continuous
extension
$$
F(x_1,0;g):=\rd_{x_2}\Phi_g(x_1,0)-c(g).
$$
We use the following estimates from \cite[Lemmas~4.1--4.4]{HT2025}: for $x_1,x_2>0$, 
\begin{equation}\label{eq: HT upper derivative estimates}
\begin{split}
0<-F_{x_1}(x_1,x_2;g)
&\lesssim 1+\log\paren{1+\f{g(0)}{x_2}},\\
0<-F_{x_2}(x_1,x_2;g)&\lesssim1.
\end{split}
\end{equation}
If, in addition, $g(x)\geq d(1-|x|)$ on $[-1,1]$ for some $d>0$,
then, for $0<x_1\leq1$ and $x_2>0$,
\begin{equation}\label{eq: HT lower derivative estimates}
\begin{split}
-F_{x_1}(x_1,x_2;g)
&\gtrsim_d
\f{x_1}{1+(x_2+g(0))^2}
\log\paren{1+\f1{(1-x_1)^2+x_2^2}},\\
-F_{x_2}(x_1,x_2;g)
&\gtrsim_d\f1{\max\set{1,x_2^3}}.
\end{split}
\end{equation}

\begin{lem}\label{lem: orthogonal contact infinity}
Let $\omg\in\calS^{cen}_{1,1}(\ift)$, and let $l$ and $R$ be as in Lemma~\ref{lem: connected core all p}. Then  
$$
-l'(x_2)\aeq
\f{l(0)-l(x_2)}{x_2}\aeq
\f{1}{|\log x_2|}
\quad\text{as }x_2\downarrow0.
$$ In particular, the free boundary extends to the axis as a $C^1$ curve and meets it orthogonally.
\end{lem}
\begin{proof}
Set $a:=l(0)$. By Lemma~\ref{lem: strict decrease of lateral width}, $l$ maps
$[0,R]$ strictly decreasingly onto $[0,a]$. Let
$h:[0,a]\to[0,R]$ be its inverse,
$$
h(l(x_2))=x_2\qquad (0\leq x_2\leq R),
$$
and extend $h$ evenly to $[-a,a]$. Thus $h(a)=0$, and the upper
free boundary is the graph $x_2=h(x_1)$. The inverse-function theorem
gives $h\in C^1((0,a))$.

We normalize the horizontal support to the interval $[-1,1]$. Define
$$
f(x):=\f1a h(ax),\qquad
\widehat\psi(x_1,x_2):=\f1{a^2}
\psi[\omg](ax_1,ax_2),\qquad
\widehat W:=\f{W_\ift}{a}.
$$
The boundary relation established in
Lemma~\ref{lem: lateral width} (and used in the proof of
Lemma~\ref{lem: strict decrease of lateral width}) is
$$
\psi[\omg](x_1,h(x_1))-W_\ift h(x_1)=0
\qquad (|x_1|\leq a),
$$
with its endpoint values understood by continuity. Moreover,
$\rd_{x_2}\psi[\omg](a,0)=W_\ift$. Under the above scaling,
$\widehat\psi=\Phi_f$ and $\widehat W=c(f)$. Indeed, the first
identity follows by scaling the half-plane Green kernel, while the
second follows from
$$
\rd_{x_2}\widehat\psi(1,0)
=\f1a\rd_{x_2}\psi[\omg](a,0)=\f{W_\ift}{a}.
$$
Consequently, the scaled boundary relation is precisely
\begin{equation}\label{eq: normalized fixed point relation}
F(x,f(x);f)=0\qquad (-1\leq x\leq1).
\end{equation}
The strict decrease of $l$ implies that $f$ is even, positive in
$(-1,1)$, and strictly decreasing on $(0,1)$. Hence $f\in\bbM_0$.

We next derive directly from the boundary relation the bound $f(x)\gtrsim 1-|x|$
required in \eqref{eq: HT lower derivative estimates}. Put
$$
Q_f(x):=F(x,0;f)=\rd_{x_2}\Phi_f(x,0)-c(f).
$$
We have $Q_f(1)=0$. To make the horizontal-slice calculation
explicit, set
$$
P_f(s):=\rd_{x_2}\Phi_f(s,0).
$$
For $0<y_2<f(0)=R/a$, the horizontal slice of $\Omg_f$ at height
$y_2$ is $(-r(y_2),r(y_2))$, where
$$
r(y_2):=\bigl(f|_{[0,1]}\bigr)^{-1}(y_2)
=\f1a l(ay_2).
$$
The last identity records the scaling relation between the normalized
inverse profile and the original lateral half-width. Applying the
axis formula from Lemma~\ref{lem: lateral width} to $\bfone_{\Omg_f}$
and then integrating first in the horizontal variable gives
$$
P_f(s)=\f1\pi\int_0^{f(0)}\int_{-r(y_2)}^{r(y_2)}
\f{y_2}{(s-y_1)^2+y_2^2}\,\dd y_1\dd y_2.
$$
Differentiating this identity for $0<s<1$ yields, exactly as in the
layer-cake computation leading to \eqref{425},
$$
-P_f'(s)=\f1\pi\int_0^{f(0)}
\left[
\f{y_2}{(r(y_2)-s)^2+y_2^2}
-\f{y_2}{(r(y_2)+s)^2+y_2^2}
\right]\dd y_2.
$$
Since $c(f)=P_f(1)$, the fundamental theorem of calculus now gives
$$
\begin{aligned}
Q_f(x)
={}&\f1\pi\int_0^{f(0)}\int_x^1
\left[
\f{y_2}{(r(y_2)-s)^2+y_2^2}
-\f{y_2}{(r(y_2)+s)^2+y_2^2}
\right]\dd s\dd y_2.
\end{aligned}
$$
The expression in brackets is positive whenever $s,y_2,r(y_2)>0$.
Fix a compact interval $I\Subset(0,f(0))$. Since $r$ is continuous
and positive on $I$, this expression has a positive minimum on
$I\times[1/2,1]$. Hence, if $1/2\leq x<1$, restricting the two
integrals to $y_2\in I$ and $s\in[x,1]$ gives
$$
Q_f(x)\gtrsim1-x.
$$
If $0\leq x\leq1/2$, we instead restrict the $s$-integral to
$[1/2,1]$ and obtain $Q_f(x)\gtrsim1$, which is stronger than the
same desired estimate. Combining the two cases proves
\begin{equation}\label{eq: Qf linear lower bound}
Q_f(x)\gtrsim1-x\qquad (0\leq x<1).
\end{equation}
On the other hand, \eqref{eq: normalized fixed point relation}, the
sign of $F_{x_2}$, and its upper bound in
\eqref{eq: HT upper derivative estimates} give
$$
Q_f(x)
=F(x,0;f)-F(x,f(x);f)
=\int_0^{f(x)}-F_{x_2}(x,s;f)\,\dd s
\lesssim f(x).
$$
It follows from \eqref{eq: Qf linear lower bound} and evenness that,
for some $d>0$ depending on $f$,
\begin{equation}\label{eq: cone bound for normalized profile}
f(x)\geq d(1-|x|)\qquad (-1\leq x\leq1).
\end{equation}

We may therefore apply both \eqref{eq: HT upper derivative estimates}
and \eqref{eq: HT lower derivative estimates}. Since $f$ is bounded,
they first give, along the free boundary,
\begin{equation}\label{eq: HT vertical derivative on boundary}
-F_{x_2}(x,f(x);f)\aeq1\qquad (0<x<1).
\end{equation}
Differentiating \eqref{eq: normalized fixed point relation} yields
\begin{equation}\label{eq: normalized profile derivative}
-f'(x)=
\f{-F_{x_1}(x,f(x);f)}{-F_{x_2}(x,f(x);f)}.
\end{equation}
The first estimate in \eqref{eq: HT upper derivative estimates},
\eqref{eq: cone bound for normalized profile}, and
\eqref{eq: HT vertical derivative on boundary} imply, for
$1/2\leq x<1$,
\begin{align}\label{eq: first upper derivative of f}
-f'(x)&\lesssim 1+\log\paren{1+\f{f(0)}{f(x)}}\\
&\lesssim 1+\log\paren{1+\f{f(0)}{d(1-x)}}\\
&\lesssim\log\paren{1+\f1{1-x}}.
\end{align}
Using the elementary estimate
$$
\int_0^t\log\paren{1+\f1s}\,\dd s
\aeq t\log\paren{1+\f1t}
\qquad (0<t\leq1/2),
$$
we obtain
\begin{equation}\label{eq: upper bound for normalized profile}
f(x)\lesssim(1-x)\log\paren{1+\f1{1-x}}
\qquad (1/2\leq x<1).
\end{equation}
We now return to the first estimate in
\eqref{eq: HT lower derivative estimates}. Using
\eqref{eq: upper bound for normalized profile}, for $1/2\leq x<1$
we obtain
$$
\begin{aligned}
-F_{x_1}(x,f(x);f)
&\gtrsim
\log\paren{1+\f1{(1-x)^2+f(x)^2}}\\
&\gtrsim
\log\paren{1+\f1{1-x}}.
\end{aligned}
$$
Together with the upper bound for $-F_{x_2}$ and
\eqref{eq: normalized profile derivative}, this gives the reverse
inequality to \eqref{eq: first upper derivative of f}. We conclude
that
\begin{align}\label{eq: endpoint bounds for normalized profile}
-f'(x)&\aeq\log\paren{1+\f1{1-x}}
\aeq\log\paren{\f1{1-x}},\\
f(x)&\aeq(1-x)\log\paren{1+\f1{1-x}}\aeq(1-x)\log\paren{\f1{1-x}}
\end{align}
as $x\uparrow1$.

We now return to the original variables. Put $s:=a-x_1$. Since
$x=x_1/a=1-s/a$ and
$$
f'(x)=h'(ax),
$$
the fixed scale $a$ can be absorbed into the comparison constants in
\eqref{eq: endpoint bounds for normalized profile}. We therefore obtain
$$
-h'(a-s)\aeq|\log s|,
\qquad
h(a-s)\aeq s|\log s|
$$
as $s\downarrow0$.

It remains to recover the lateral profile $l$ from its inverse $h$.
For $x_2>0$, set
$$
t=t(x_2):=a-l(x_2).
$$
Then $t(x_2)\downarrow0$ as $x_2\downarrow0$, and the identity
$h(l(x_2))=x_2$ becomes
$$
x_2=h(a-t)\aeq t|\log t|
$$
Taking logarithms gives $\log x_2=\log t+\log|\log t|+\calO(1)$. Since $\log|\log t|=o(|\log t|)$ as $t\downarrow0$, we have
$$|\log t|\aeq|\log x_2|.$$
This yields 
$$
-l'(x_2)=\f{1}{-h'(l(x_2))}=\f{1}{-h'(a-t)}
\aeq\f1{|\log t|}\aeq \f1{|\log x_2|}.
$$ 
Moreover, substituting $|\log t|\aeq|\log x_2|$ back into $x_2\aeq t|\log t|$ yields 
$$
a-l(x_2)=t\aeq\f{x_2}{|\log x_2|}.
$$
These estimates imply $l'(0)=0$ and $l'(x_2)\to0$ as $x_2\downarrow0$. Together with $l\in C^1((0,R))$ from Lemma~\ref{lem: connected core all p}, this gives $l\in C^1([0,R))$ and completes the proof.
\end{proof}

\section{Convexity and positive curvature of variational Sadovskii patches}\label{sec:patch-convexity}
Fix $\omg\in\calS^{cen}_{1,1}(\ift)$, and let $l$ and $R$ be as in Lemma~\ref{lem: connected core all p}. The vortex core is
$$
 \Omg=\{(x_1,x_2):0<x_2<R,\ |x_1|<l(x_2)\}.
$$
In this section, we prove that the core is convex and its free boundary in $\{x_2>0\}$ has strictly positive curvature. We show that, if $l$ is not concave, there exists a variation that preserves the constraints and strictly increases the energy, contradicting maximality.

\subsection{Boundary estimates}\label{subsec:patch-boundary-estimates}

We now prove the boundary estimates that will be used to prove the convexity and positive curvature of the Sadovskii patches.

Let $\omg\in\calS^{cen}_{1,1}(\ift)$, and write $\psi:=\psi[\omg]$. Lemma~\ref{lem: strict Steiner} gives $\rd_{x_1}\psi<0$ for $x_1,x_2>0$. More precisely, using the relation $\rd_{x_1}G(\bfx,\bfy)=-\rd_{y_1}G(\bfx,\bfy)$ and integrating in $y_1$, we obtain
\begin{equation}\label{conv:P-integral}
 \begin{aligned}
 -\rd_{x_1}\psi(x_1,x_2)
 &=\int_0^R\int_{-l(s)}^{l(s)}
 \rd_{y_1}G((x_1,x_2),(y_1,s))\,\dd y_1\,\dd s\\
 &=\int_0^R\{G((x_1,x_2),(l(s),s))
             -G((x_1,x_2),(-l(s),s))\}\,\dd s>0
 \qqd(x_1,x_2>0).
 \end{aligned}
\end{equation}

\begin{lem}\label{conv:estimates}
Let $\omg\in\calS_{1,1}^{cen}(\ift)$, with vortex core $\Omg$, and let $l$ and $R$ be as in Lemma~\ref{lem: connected core all p}. Then the free boundary $\rd\Omg\cap\domain$ is locally of class $C^{2,\alp}$ for every $0<\alp<1$, and $l''(x_2)=\calO(x_2^{-1})$ as $x_2\downarrow0$. Moreover, 
\begin{equation}\label{conv:slope-first}
 \f{\dd}{\dd x_2}\big|(l(x_2),x_2)\big|<0\qquad(0<x_2<R).
\end{equation}
In particular, for each $s\in(0,R)$, 
\begin{equation}\label{conv:reflected-order}
 \f{\dd}{\dd x_2}
 \f{G((l(x_2),x_2),(-l(s),s))}{x_2}>0
 \qquad(0<x_2<R).
\end{equation}
\end{lem}
\begin{proof}[Proof of Lemma~\ref{conv:estimates}]
\textbf{Step I} establishes local $C^{2,\alp}$ regularity of the free boundary. In \textbf{Steps II}--\textbf{VI}, we prove the bound $l''(x_2)=\calO(x_2^{-1})$ by rescaling near the horizontal axis. \textbf{Step VII} establishes \eqref{conv:slope-first}, and \textbf{Step VIII} deduces \eqref{conv:reflected-order}.

\medskip\noindent\textbf{Step I: Local regularity of the free boundary.}
Write $\Psi:=\psi-W_\ift x_2$ and $\phi:=\psi/x_2$. Since $\phi=W_\ift$ on $\rd\Omg\cap\domain$, the vertical monotonicity $\rd_{x_2}\phi<0$ established in the proof of Lemma~\ref{lem: strict decrease of lateral width} gives
\begin{equation}\label{418}
 \rd_{x_2}\Psi=x_2\rd_{x_2}\phi<0\qquad\text{on }\rd\Omg\cap\domain.
\end{equation}
Applying the local argument in \cite[proof of Theorem~5.2]{HT2025} to $-\lap\Psi=\bfone_{\{\Psi>0\}}$ with \eqref{418}, we obtain local analyticity of the free boundary, including at the top $(0,R)$. In particular, the asserted local $C^{2,\alp}$ regularity follows.


\medskip\noindent\textbf{Step II: Rescaling near $x_2=0$ and estimating $\nb\Psi$.}
To control $l''(x_2)$ as $x_2\downarrow0$, we enlarge the boundary segment near $(l(x_2),x_2)$ by a factor of $1/x_2$. This allows us to apply local regularity estimates on a fixed ball as the boundary point $(l(x_2),x_2)$ approaches the horizontal axis as $x_2\downarrow0$.

We write a nearby boundary point $(l(y_2),y_2)$ in the form
$$(l(y_2),y_2)=(l(x_2),x_2)+x_2\bfz\qquad\text{for }\bfz=(z_1,z_2)\in\bbR^2.$$ The second component of the above equation is $y_2=x_2+x_2z_2$; substituting this into the first component gives
$$
 z_1=\f{l(x_2+x_2z_2)-l(x_2)}{x_2}=:\calL(z_2).$$
Since $\calL''(0)=x_2l''(x_2)$, it remains to prove $|\calL''(0)|\lesssim1$ uniformly as $x_2\downarrow0$.
The following estimate determines the factor used to rescale $\Psi$ in \textbf{Step III}.

\medskip\noindent\textit{(Claim 1) We have
$
-\Psi_{x_1}(\bfy)\simeq|\nb\Psi(\bfy)|\simeq x_2|\log x_2|
$ uniformly for $\bfy\in B_{x_2/4}(\bfx)$ and all sufficiently small $x_2>0$, where $\bfx=(l(x_2),x_2)$.}

\medskip\noindent\textit{Proof of (Claim 1).} By Lemma~\ref{lem: orthogonal contact infinity}, we can choose a sufficiently small $0<\delta<R$ such that
$$
 l(s)\ge l(0)/2>0,\qquad |l'(s)|\le1\qquad(0\le s\le\delta).
$$
We take $x_2>0$ sufficiently small that $2x_2<\delta$. We first prove the lower bound $-\phi_{x_1}(\bfy)\gtrsim|\log x_2|$ uniformly for $\bfy\in B_{x_2/4}(\bfx)$. Using \eqref{conv:P-integral}, we write
$$
-\phi_{x_1}(\bfy)=\f1{4\pi y_2}\int_0^R
\log\left(1+
\f{16y_1y_2s\,l(s)}
{\big((y_1-l(s))^2+(y_2-s)^2\big)
 \big((y_1+l(s))^2+(y_2+s)^2\big)}
\right)\dd s\geq\f1{4\pi y_2}\int_{2x_2}^\delta\cdots\dd s.
$$
We will show that the fraction inside the logarithm is bounded below by $C y_2/s$ on the interval $[2x_2,\delta]$.
For $2x_2\le s\le\delta$, the bound $|l'|\le1$ and $|\bfy-\bfx|<x_2/4$ give
$$
\begin{aligned}
 |y_1-l(s)|
 &\le |y_1-l(x_2)|+|l(x_2)-l(s)|\\
 &\le x_2/4+|x_2-s|\lesssim s,\\
 |y_2-s|&\le 5x_2/4+s\lesssim s,
\end{aligned} 
$$ uniformly in $x_2$. Thus $(y_1-l(s))^2+(y_2-s)^2\lesssim s^2$. On the same interval, $(y_1+l(s))^2+(y_2+s)^2\lesssim1$ and $y_1l(s)\gtrsim1$. Hence the fraction inside the logarithm is bounded below by $C y_2/s$. Also, $0<y_2/s\le5/8$, so $\log(1+C y_2/s)\gtrsim y_2/s$. Therefore,
$$
-\phi_{x_1}(\bfy)\gtrsim\f1{y_2}\int_{2x_2}^\delta
\log\left(1+C\f{y_2}{s}\right)\dd s
\gtrsim\int_{2x_2}^\delta\f{\dd s}{s}
=|\log x_2|+\log(\delta/2)\aeq|\log x_2|\qquad\text{as }x_2\downarrow0.
$$
Combining this lower bound with the upper bounds in \eqref{eq: HT upper derivative estimates} gives
$$
 -\phi_{x_1}(\bfy)\aeq|\log x_2|,\qquad
 |\phi_{x_2}(\bfy)|\lesssim 1.
$$
Since $\phi(\bfx)=W_\ift$, integrating these derivative bounds along the segment from $\bfx$ to $\bfy$ gives
$$
 |\phi(\bfy)-W_\ift|\lesssim|\bfy-\bfx|\,|\log x_2|
 \lesssim x_2|\log x_2|.
$$
Finally, $y_2\simeq x_2$ on $B_{x_2/4}(\bfx)$, so the identities $\Psi_{x_1}(\bfy)=y_2\phi_{x_1}(\bfy)$ and $\Psi_{x_2}(\bfy)=\phi(\bfy)-W_\ift+y_2\phi_{x_2}(\bfy)$ prove \textit{(Claim 1)}.

\medskip\noindent\textbf{Step III: Uniform estimates for $U$ and $H$.}
To make the gradient bounds from \textit{(Claim 1)} in \textbf{Step II} independent of $x_2$, define
$$
 U(\bfz):=\f{\Psi(\bfx+x_2\bfz)-\Psi(\bfx)}{x_2^2|\log x_2|}\qquad(\bfz\in B_{1/4}(0)).
$$
Since $\Psi(\bfx)=0$, the rescaled free boundary satisfies $U(\calL(z_2),z_2)=0$. \textit{(Claim 1)} in \textbf{Step II} and the equation $-\lap\Psi=\bfone_{\{\Psi>0\}}$ give, uniformly on $B_{1/4}(0)$,
$$
 U(0)=0,\qquad |\nb U|\simeq1,\qquad
 -\rd_{z_1}U\simeq1,\qquad
 -\lap U=\f1{|\log x_2|}\bfone_{\{U>0\}}.
$$
By Lemma~\ref{lem: strict Steiner} and rescaling, $U\in W^{2,r}_{\rm loc}(B_{1/4}(0))$ for every $1<r<\ift$. Since $U(0)=0$ and $|\nb U|\lesssim1$, $U$ is uniformly bounded on $B_{1/4}(0)$; its equation also gives $|\lap U|\lesssim1$. The interior $W^{2,r}$ estimate \cite[Theorem~9.11]{GT2001} therefore gives
$$
 \nrm{U}_{W^{2,r}(B_{1/8}(0))}
 \lesssim_r\nrm{U}_{L^r(B_{1/4}(0))}
 +\nrm{\lap U}_{L^r(B_{1/4}(0))}
 \lesssim_r1\qquad(1<r<\ift).
$$
Fix $0<\alp<1$. Applying Sobolev embedding for $r>2/(1-\alp)$ yields a $C^{1,\alp}$ bound for $U$ on $B_{1/8}(0)$, which is uniform in $x_2$.

Since $-\rd_{z_1}U\simeq1$, the equation
$$
 U(z_1,z_2)=t\qquad(|t|\ll1)
$$
defines the graph $z_1=H(z_2,t)$ by the implicit function theorem. In particular,
$$
 U(H(z_2,t),z_2)=t,\qquad H(z_2,0)=\calL(z_2).
$$
The uniform $C^{1,\alp}$ bound for $U$ and the lower bound for $-\rd_{z_1}U$ give a uniform $C^{1,\alp}$ bound for $H$ on a fixed neighborhood $Q$ of $(0,0)$, independent of $x_2$. Since $H_t=1/U_{z_1}<0$, we also have
\begin{equation}\label{eq:patch-hodograph-bounds}
 -H_t\simeq1,\qquad |H_{z_2}|\lesssim1
 \qquad\text{on }\ol Q,
\end{equation}
uniformly in $x_2$.

Since $H(z_2,0)=\calL(z_2)$, it remains to bound $H_{z_2z_2}(0,0)$. In \textbf{Steps IV} and \textbf{V}, we derive an elliptic equation for $H_{z_2}$; \textbf{Step VI} then applies the Schauder estimate.

\medskip\noindent\textbf{Step IV: Rewriting the Poisson equation in divergence form.}
Substituting $z_1=H(z_2,t)$ into the equation for $U$ gives
\begin{equation}\label{521}
 -(\lap U)(H(z_2,t),z_2)=\f1{|\log x_2|}\bfone_{\{t>0\}}\qquad(t\ne0).
\end{equation}
The right-hand side of \eqref{521} is independent of $z_2$. In \textbf{Step V}, we therefore differentiate in $z_2$ to eliminate it.

We now rewrite \eqref{521} as a divergence-form equation for $H$ in the variables $(z_2,t)$. For $t\ne0$, both $U$ and $H$ are smooth. Differentiating $U(H(z_2,t),z_2)=t$ gives, with the derivatives of $U$ evaluated at $(H(z_2,t),z_2)$,
$$
 U_{z_1}=\f1{H_t},\qd\text{and so}\qd
 U_{z_2}=-U_{z_1}H_{z_2}=-\f{H_{z_2}}{H_t}.
$$
By the chain rule,
$$\begin{aligned}
 -(\lap U)(H(z_2,t),z_2)
 &=\f{H_t^2H_{z_2z_2}-2H_{z_2}H_tH_{z_2t}+(1+H_{z_2}^2)H_{tt}}{H_t^3}\\
 &=\rd_{z_2}\paren{\f{H_{z_2}}{H_t}}
 +\rd_t\paren{-\f{1+H_{z_2}^2}{2H_t^2}}.
\end{aligned}$$
Thus we can rewrite \eqref{521} as
\begin{equation}\label{5001}
 \nb_{z_2,t}\cdot\bfF=\f1{|\log x_2|}\bfone_{\{t>0\}}\qquad(t\ne0).
\end{equation}
Since the flux
$
 \bfF:=\left(\f{H_{z_2}}{H_t},-\f{1+H_{z_2}^2}{2H_t^2}\right)
$ is continuous on $Q$, the equation \eqref{5001} holds weakly throughout $Q$, even across $t=0$.

\medskip\noindent\textbf{Step V: A uniformly elliptic equation for $H_{z_2}$.}
We derive a uniformly elliptic equation for $H_{z_2}$, so that the Schauder estimate in \textbf{Step VI} can bound $H_{z_2z_2}(0,0)$.

To differentiate \eqref{5001} in $z_2$ throughout $Q$, we first verify that $H_{z_2}\in H^1_{\rm loc}(Q)$. \textbf{Step III} gives $U\in W^{2,r}_{\rm loc}(B_{1/4}(0))$. The map $T(z_2,t)=(H(z_2,t),z_2)$ is locally in $C^1$, and so the identities
$$
 H_t=\f1{U_{z_1}}\circ T,\qquad
 H_{z_2}=-\f{U_{z_2}}{U_{z_1}}\circ T
$$
together with \eqref{eq:patch-hodograph-bounds} give $H\in W^{2,r}_{\rm loc}(Q)$ for every $1<r<\ift$ by the Sobolev chain rule. Taking $r=2$, we obtain $v:=H_{z_2}\in H^1_{\rm loc}(Q)$.

Write $\bfF(z_2,t)=\calF(\nb H(z_2,t))$, where $\nb=\left(\rd_{z_2},\rd_t\right)$ and
$$
 \calF(r_1,r_2):=\left(\f{r_1}{r_2},-\f{1+r_1^2}{2r_2^2}\right),\qquad -D\calF(r_1,r_2)=\f1{-r_2^3}
 \begin{pmatrix}r_2^2&-r_1r_2\\-r_1r_2&1+r_1^2\end{pmatrix}.
$$
The Sobolev chain rule now gives, almost everywhere in $Q$,
$$
 -\rd_{z_2}\bfF=\bfA\cdot\nb v,\qquad\text{where}\qd \bfA:=-D\calF(\nb H).
$$
Since the right-hand side of \eqref{5001} is independent of $z_2$, differentiating in $z_2$ in the weak sense gives
\begin{equation}\label{eq:patch-tangential-equation}
 \operatorname{div}(\bfA\cdot\nb v)=0\qquad\text{weakly in }Q.
\end{equation}
The $C^{1,\alp}$ bound for $H$ and \eqref{eq:patch-hodograph-bounds} give a uniform $C^{0,\alp}$ bound for $\bfA$. The same bounds also give uniform ellipticity:
$$
 \xi^T\bfA\xi=
 \f{(H_t\xi_1-H_{z_2}\xi_2)^2+\xi_2^2}{-H_t^3}\simeq|\xi|^2\qquad(\xi\in\bbR^2),
$$
with constants independent of $x_2$.

\medskip\noindent\textbf{Step VI: A uniform bound for $H_{z_2z_2}(0,0)$.}
By \textbf{Step V}, $v=H_{z_2}\in H^1_{\rm loc}(Q)$ is a weak solution of \eqref{eq:patch-tangential-equation} with uniformly elliptic coefficients $\bfA\in C^{0,\alp}(\ol Q)$. Since the coefficient bounds, the neighborhood $Q$, and the bound $|v|\lesssim1$ are independent of $x_2$, \cite[Corollary~8.36]{GT2001} gives a uniform $C^{1,\alp}$ bound for $v$ near $(0,0)$. In particular,
$$
 x_2|l''(x_2)|=|\calL''(0)|=|H_{z_2z_2}(0,0)|\lesssim1.
$$
This proves the asserted bound $l''(x_2)=\calO(x_2^{-1})$ as $x_2\downarrow0$.

\medskip\noindent\textbf{Step VII: Proof of \eqref{conv:slope-first}.}
In the quadrant $\{x_1,x_2>0\}$, set $f:=-\rd_{x_1}\psi>0$ and
$$
 w:=x_2\{x_2\phi_{x_1}-x_1\phi_{x_2}\}
 =x_2\rd_{x_1}\psi-x_1\rd_{x_2}\psi+\f{x_1\psi}{x_2}.
$$
Differentiating $\Psi(l(x_2),x_2)=0$ and using $\phi=W_\ift$ on the free boundary give
\begin{equation}\label{conv:w-boundary}
 w(l(x_2),x_2)=-f(l(x_2),x_2)\{l(x_2)l'(x_2)+x_2\}.
\end{equation} 
Since $f>0$ on the quadrant, \eqref{conv:slope-first} is equivalent to $w(l(x_2),x_2)>0$ for $0<x_2<R$. Indeed, we will prove $w>0$ in the quadrant.

All volume integrals below are restricted to $\{x_1,x_2>0\}$, and boundary integrals are over $\rd\Omg\cap\{x_1,x_2>0\}$. Since $-\lap\psi=\bfone_\Omg$, the definitions of $f$ and $w$ give, in the sense of distributions,
$$\begin{aligned}
 -\lap f&=-\rd_{x_1}\bfone_\Omg,\\
 -\lap w+\f{2w}{x_2^2}
 &=x_2\rd_{x_1}\bfone_\Omg-x_1\rd_{x_2}\bfone_\Omg
   +\f{x_1}{x_2}\bfone_\Omg.
\end{aligned}$$
By the definition of distributional derivatives and Green's theorem, for each $\zeta\in C^\ift_c(\{x_1,x_2>0\})$,
$$
 \langle\rd_{x_j}\bfone_\Omg,\zeta\rangle
 =-\int_\Omg\rd_{x_j}\zeta\,\dd\bfx
 =-\int_{\rd\Omg}\nu_j\zeta\,\dd S,
 \qquad \nu=-\f{\nb\Psi}{|\nb\Psi|}.
$$
Here $\nu$ is the outward unit normal: $\Omg=\{\Psi>0\}$ by \eqref{eq:vortex-core}, and $\nb\Psi\ne0$ on the free boundary by \eqref{418}, so $-\nb\Psi$ points toward the exterior. On the free boundary, $f=-\Psi_{x_1}$ and $w=x_2\Psi_{x_1}-x_1\Psi_{x_2}$. Using these identities and testing the two equations above with $\zeta$ gives
\begin{equation}\label{conv:weak-equations}
\begin{aligned}
 \int\nb f\cdot\nb\zeta\,\dd\bfx
 &=\int_{\rd\Omg}\f{f\zeta}{|\nb\Psi|}\,\dd S,\\
 \int\nb w\cdot\nb\zeta\,\dd\bfx+2\int\f{w\zeta}{x_2^2}\,\dd\bfx
 &=\int_{\rd\Omg}\f{w\zeta}{|\nb\Psi|}\,\dd S
   +\int_\Omg\f{x_1\zeta}{x_2}\,\dd\bfx.
\end{aligned}
\end{equation}
For a fixed $\eta\in C^\ift_c(\{x_1,x_2>0\})$, we put $\zeta=\eta^2/f$ in the first equation of \eqref{conv:weak-equations}; this is justified since $f>0$ on the quadrant $\{x_1,x_2>0\}$. We then obtain
\begin{equation}\label{conv:comparison-bound}
 \int|\nb\eta|^2\,\dd\bfx
 -\int_{\rd\Omg}\f{\eta^2}{|\nb\Psi|}\,\dd S
 =\int\left|\nb\eta-\f{\eta}{f}\nb f\right|^2\,\dd\bfx\ge0.
\end{equation}
We will use \eqref{conv:comparison-bound} to show that the negative part $w_-:=\max\{-w,0\}$ vanishes.

We introduce smooth cutoff functions $\set{\chi_n}_{n\in\bbN}$ to test the second equation of \eqref{conv:weak-equations} with $-\chi_n^2w_-$. We require them to vanish near the bottom axis $\set{x_2=0}$, where the coefficient $2/x_2^2$ is singular. Specifically, take $0\le\chi_n\le1$ such that
$$\begin{aligned}
 \chi_n(\bfx)&=
 \begin{cases}
  1,& x_2\ge2/n\ \text{ and }\ |\bfx|\le n,\\
  0,& x_2\le1/n\ \text{ or }\ |\bfx|\ge2n,
 \end{cases}\\
 |\nb\chi_n(\bfx)|&\lesssim n\bfone_{\{1/n<x_2<2/n\}}
+\f 1n\bfone_{\{n<|\bfx|<2n\}}.
\end{aligned}$$

\medskip\noindent\textit{(Claim 2) For every $n\in\bbN$, we have 
$2\int\chi_n^2w_-^2/x_2^2\,\dd\bfx
 \le\int w_-^2|\nb\chi_n|^2\,\dd\bfx.
$}

\medskip\noindent\textit{Proof of (Claim 2).}
By Lemma~\ref{lem: strict Steiner}, $\psi\in W^{2,2}_{\rm loc}(\domain)\cap C^1(\domain)$, so $w\in H^1_{\rm loc}(\domain)\cap C(\domain)$. Since $\psi$ is even in $x_1$, we have $w(0,x_2)=0$ for $x_2>0$. Together with the cutoff properties, this gives zero boundary trace and hence $\chi_nw_-,\chi_n^2w_-\in H^1_0(\{x_1,x_2>0\})$. By $H^1$ approximation and continuity of traces on the free boundary, we may therefore take $\zeta=-\chi_n^2w_-$ in the second equation of \eqref{conv:weak-equations} and $\eta=\chi_nw_-$ in the inequality \eqref{conv:comparison-bound}.

Expanding the derivatives of $\chi_nw_-$ gives
$$
 \nb w\cdot\nb(-\chi_n^2w_-)
 =|\nb(\chi_nw_-)|^2-w_-^2|\nb\chi_n|^2.
$$
Substituting this into the second equation of \eqref{conv:weak-equations} with $\zt=-\chi_n^2w_-$  and applying \eqref{conv:comparison-bound} with $\eta=\chi_nw_-$ give
$$\begin{aligned}
 2\int\f{\chi_n^2w_-^2}{x_2^2}\,\dd\bfx
 &=\int w_-^2|\nb\chi_n|^2\,\dd\bfx-\underbrace{\left(
 \int|\nb(\chi_nw_-)|^2\,\dd\bfx
 -\int_{\rd\Omg}\f{\chi_n^2w_-^2}{|\nb\Psi|}\,\dd S
 \right)}_{\ge0\q\text{ by \eqref{conv:comparison-bound}}}
 -\underbrace{\int_\Omg\f{x_1}{x_2}\chi_n^2w_-\,\dd\bfx}_{\ge0}\\
 &\le\int w_-^2|\nb\chi_n|^2\,\dd\bfx.
\end{aligned}$$
This proves \textit{(Claim 2)}.

\medskip\noindent\textit{(Claim 3) We have
$\int w_-^2|\nb\chi_n|^2\,\dd\bfx\longrightarrow0$ as $n\to\ift$. Consequently, $w_-=0$.}

\medskip\noindent\textit{Proof of (Claim 3).}
Since $\phi_{x_2}<0$ in the quadrant, we have
$$ 
 w=-x_2f-x_1x_2\phi_{x_2}\ge-x_2f\qquad\text{and so}\qquad w_-\le x_2f.
$$
On $1/n<x_2<2/n$, we have $n^2x_2^2\le4$, and on $n<|\bfx|<2n$, we have $x_2^2/n^2\le4$. Thus $w_-\le x_2f$ and the bound for $\nb\chi_n$ give
$$
 \int w_-^2|\nb\chi_n|^2\,\dd\bfx
 \le C\int_{\{x_2<2/n\}}f^2\,\dd\bfx
       +C\int_{\{|\bfx|>n\}}f^2\,\dd\bfx.
$$
Also, $\int f^2\,\dd\bfx\le\int_\domain|\nb\psi|^2\,\dd\bfx=2E(\omg)<\ift.$
Both integrals tend to zero because $f\in L^2$. Since $\chi_n\to1$, \textit{(Claim 2)} and Fatou's lemma give $\int w_-^2/x_2^2\,\dd\bfx=0$, and hence $w_-=0$.\medskip

The second equation in \eqref{conv:weak-equations} then says $(-\lap+2/x_2^2)w\ge0$ weakly, and the term $(x_1/x_2)\bfone_\Omg$ rules out $w\equiv0$. The local strong minimum principle therefore gives $w>0$ throughout the quadrant. By \eqref{conv:w-boundary}, this proves $ll'+x_2<0$ and hence \eqref{conv:slope-first}.

\medskip\noindent\textbf{Step VIII: Proof of \eqref{conv:reflected-order}.}
Fix $0<s<R$ and write $A(x_2)=(l(x_2)+l(s))^2+x_2^2+s^2$. By \eqref{conv:slope-first},
$A'(x_2)=2\{(l(x_2)+l(s))l'(x_2)+x_2\}<0$.
Using the Green function formula \eqref{eq: half-plane Green function} and the identity $\tanh^{-1}(z)=\f12\log\f{1+z}{1-z}=z\int_0^1(1-z^2u^2)^{-1}\,\dd u$, we have
$$
 \f{G((l(x_2),x_2),(-l(s),s))}{x_2}
 =\f{s}{\pi A(x_2)}\int_0^1
 \f{\dd u}{1-\left(\f{2x_2s}{A(x_2)}\right)^2u^2}.
$$
The denominator $1-\left(\f{2x_2s}{A(x_2)}\right)^2u^2$ stays positive for $0<u<1$ by the definition of $A(x_2)$. Since $A'<0$, differentiating the above representation therefore proves \eqref{conv:reflected-order}.
\end{proof}

Appendix~\ref{app:convexity-estimates} then uses this lemma and the boundary relation to establish \eqref{conv:kernel-order}.

\subsection{Convexity and positive curvature}\label{subsec:patch-convexity-proof}

\begin{lem}[Convexity and positive curvature]\label{lem:patch-convexity}
Let $\omg\in\calS_{1,1}^{cen}(\ift)$, with vortex core $\Omg$, and let $l$ and $R$ be as in Lemma~\ref{lem: connected core all p}. Then $l''(x_2)<0$ for $0<x_2<R$. Consequently, $\Omg$ and $\ol\Omg$ are convex, and the free boundary $\rd\Omg\cap\domain$ has strictly positive curvature.
\end{lem}
\begin{proof}
\medskip\noindent\textbf{Step I: Boundary identities and an integrable bound.}
For $\lmb>0$, define the dilated core
$$
 \lmb\Omg:=\set{\bfx\in\domain:\bfx/\lmb\in\Omg}
 =\set{\bfx\in\domain:0<x_2<\lmb R,\ |x_1|<\lmb l(x_2/\lmb)}.
$$
We compute the first-order changes at $\lmb=1$ of its half-width and of the stream function evaluated on its boundary. We then obtain the integrable bound needed in \textbf{Step II} and a second identity for \textbf{Step III}.
At a fixed height $0<x_2<R$, let
$$
 D(x_2):=\left.\rd_\lmb\{\lmb l(x_2/\lmb)\}\right|_{\lmb=1}
 =l(x_2)-x_2l'(x_2).
$$
We first record the properties of $D$ needed below. From \eqref{conv:slope-first} and $l(R)=0$, we deduce 
\begin{equation}\label{1127}
 D(x_2)>\f{l(x_2)^2+x_2^2}{l(x_2)}\ge R\qquad(0<x_2<R),
\end{equation}
while integration by parts and the impulse constraint give
\begin{equation}\label{conv:weights}
\begin{aligned}
\int_0^RD\,\dd x_2
&=\int_0^Rl\,\dd x_2-\int_0^Rx_2l'\,\dd x_2\\
&=2\int_0^Rl\,\dd x_2-[x_2l(x_2)]_0^R
 =2\int_0^Rl\,\dd x_2<\ift,\\
\int_0^Rx_2D(x_2)\,\dd x_2
&=\int_0^Rx_2l(x_2)\,\dd x_2-\int_0^Rx_2^2l'(x_2)\,\dd x_2\\
&=3\int_0^Rx_2l(x_2)\,\dd x_2-[x_2^2l(x_2)]_0^R=\f32.
\end{aligned}
\end{equation}
Here $2\int_0^Rx_2l(x_2)\,\dd x_2=1$ is the impulse constraint.
Since
$$
 \left(\f1D\right)'=-\f{D'}{D^2}= \f{x_2l''}{D^2},
$$
the desired inequality $l''<0$ is equivalent to $(1/D)'<0$.

Write $\psi:=\psi[\omg]$. For evaluation at the right boundary point $(l(x_2),x_2)$, define
$$
 G_l(x_2,t):=\f{1}{x_2}\sum_\pm
 G((l(x_2),x_2),(\pm l(t),t)).
$$

\medskip\noindent\textit{(Claim 1) For $0<x_2<R$, we have
\begin{equation}\label{conv:average-rows}
 W_\ift
 =\int_0^RG_l(x_2,t)D(t)\,\dd t
   +\f{\rd_{x_1}\psi(l(x_2),x_2)D(x_2)}{x_2}.
\end{equation}}

\medskip\noindent\textit{Proof of (Claim 1).} We compute the change in $\psi$ evaluated on the dilated boundary, first by scaling and then by differentiating its Green function representation.
Using the scaling invariance $G(\lmb\bfx,\lmb\bfz)=G(\bfx,\bfz)$ from \eqref{eq: half-plane Green function}, we obtain
\begin{equation}\label{819}
\begin{aligned}
 \psi[\bfone_{\lmb\Omg}](\bfx)
 &=\int_0^{\lmb R}\int_{-\lmb l(t/\lmb)}^{\lmb l(t/\lmb)}
 G(\bfx,(y_1,t))\,\dd y_1\,\dd t\\
 &=\lmb^2\int_\Omg G(\bfx,\lmb\bfz)\,\dd\bfz
 =\lmb^2\psi(\bfx/\lmb).
\end{aligned}\end{equation}
By $\psi(l(x_2/\lmb),x_2/\lmb)=W_\ift x_2/\lmb$, the choice $\bfx=(\lmb l(x_2/\lmb),x_2)$ in \eqref{819} gives
\begin{equation}\label{conv:dilated-boundary-value}
 \psi[\bfone_{\lmb\Omg}](\lmb l(x_2/\lmb),x_2)
 =\lmb^2\psi(l(x_2/\lmb),x_2/\lmb)
 =\lmb W_\ift x_2.
\end{equation}

On the other hand, applying Leibniz's rule to differentiate the Green function representation in \eqref{819} gives
\begin{equation}\label{conv:dilation-derivative}
 \left.\rd_\lmb\psi[\bfone_{\lmb\Omg}](\bfx)\right|_{\lmb=1}
 =\int_0^R\sum_\pm G(\bfx,(\pm l(t),t))D(t)\,\dd t.
\end{equation}
Using \eqref{conv:dilated-boundary-value} and \eqref{conv:dilation-derivative}, the chain rule gives
$$\begin{aligned}
 W_\ift x_2
 &=\left.\f{\dd}{\dd\lmb}
 \psi[\bfone_{\lmb\Omg}](\lmb l(x_2/\lmb),x_2)\right|_{\lmb=1}\\
 &=\left.\rd_\lmb\psi[\bfone_{\lmb\Omg}](l(x_2),x_2)\right|_{\lmb=1}
 +(\rd_{x_1}\psi)(l(x_2),x_2)D(x_2)\\
 &=x_2\int_0^RG_l(x_2,t)D(t)\,\dd t
 +(\rd_{x_1}\psi)(l(x_2),x_2)D(x_2).
\end{aligned}$$
Dividing by $x_2$ gives \eqref{conv:average-rows}. This proves \textit{(Claim 1)}.\medskip

We now establish an integrable bound that will be used in \textbf{Step II}.

\medskip\noindent\textit{(Claim 2) For $0<x_2<R$, we have
\begin{equation}\label{conv:average-finite}
 \begin{aligned}
 &|\rd_{x_1}\psi(l(x_2),x_2)|D(x_2)^2
   +x_2D(x_2)\int_0^RG_l(x_2,t)D(t)\,\dd t\\
 &\qqd\le C(1+x_2)D(x_2)\in L^1(0,R).
 \end{aligned}
\end{equation}}

\medskip\noindent\textit{Proof of (Claim 2).} Write $\Psi:=\psi-W_\ift x_2$. Differentiating $\Psi(l(x_2),x_2)=0$ gives
$$
 (\rd_{x_1}\Psi)(l(x_2),x_2)l'(x_2)
 +(\rd_{x_2}\Psi)(l(x_2),x_2)=0.
$$
Using this relation and $D=l-x_2l'$, we obtain
\begin{equation}\label{conv:boundary-weight-bound}
\begin{aligned}
 -(\rd_{x_1}\psi)(l(x_2),x_2)D(x_2)
 &=-l\rd_{x_1}\Psi+x_2l'\rd_{x_1}\Psi\\
 &=-l\rd_{x_1}\Psi-x_2\rd_{x_2}\Psi\\
 &=l|\rd_{x_1}\Psi|+x_2|\rd_{x_2}\Psi|\le C.
\end{aligned}
\end{equation}
Here all derivatives on the right are evaluated at $(l(x_2),x_2)$. We used $\rd_{x_1}\Psi=\rd_{x_1}\psi<0$ from Lemma~\ref{lem: strict Steiner} and $\rd_{x_2}\Psi<0$ from \eqref{418}. The bound follows from the boundedness of $l$, $x_2$, and $\nb\Psi$, the last again given by Lemma~\ref{lem: strict Steiner}.
Now \eqref{conv:average-rows} gives
$$
 x_2\int_0^RG_l(x_2,t)D(t)\,\dd t
 =W_\ift x_2+|\rd_{x_1}\psi(l(x_2),x_2)|D(x_2).
$$
Thus the left-hand side of \eqref{conv:average-finite} equals
$$
 2|\rd_{x_1}\psi(l(x_2),x_2)|D(x_2)^2+W_\ift x_2D(x_2),
$$ which is bounded by $C(1+x_2)D(x_2)$ by \eqref{conv:boundary-weight-bound}. The integrability $(1+x_2)D(x_2)\in L^1(0,R)$ follows from \eqref{conv:weights}. This proves \textit{(Claim 2)}. \medskip

We finally record the identity used in \textbf{Step III} to prove $(1/D)'<0$.

\medskip\noindent\textit{(Claim 3) For $0<x_2<R$, we have
\begin{equation}\label{conv:reciprocal-row}
 \f{\rd_{x_1}\psi(l(x_2),x_2)}{x_2}
 +\int_0^RG_l(x_2,t)\,\dd t
 =\f2{x_2}\int_0^RG((l(x_2),x_2),(-l(t),t))\,\dd t.
\end{equation}
The right-hand side has strictly positive derivative.}

\medskip\noindent\textit{Proof of (Claim 3).} Combining \eqref{conv:P-integral} with the definition of $G_l$ cancels the terms with source $(l(t),t)$ and gives \eqref{conv:reciprocal-row}. The strict positivity of its derivative follows from \eqref{conv:reflected-order}. This proves \textit{(Claim 3)}.

\medskip\noindent\textbf{Step II: The second variation.}
We choose $f$ that is bounded, measurable, and compactly supported in $(0,R)$, with $\int_0^Rx_2D(x_2)f(x_2)\,\dd x_2=0$, and put
$$
 \omg_\eps
 :=\bfone_{\{0<x_2<R,\ |x_1|<l(x_2)+\eps D(x_2)f(x_2)\}}.
$$
The compact support of $f$ ensures that $l+\eps Df>0$ on $(0,R)$ for sufficiently small $|\eps|$. We have
$$
 \int_\domain x_2\omg_\eps\,\dd\bfx
 =2\int_0^Rx_2(l+\eps Df)\,\dd x_2=1.
$$
Since $0\le\omg_\eps\le1$, we have $\omg_\eps\in\calK_{1,1}(\ift)$ and $E(\omg_\eps)\le E(\omg)=\calI_{1,1}(\ift)$. 

Set $l_\eps(x_2):=l(x_2)+\eps D(x_2)f(x_2)$. The Green function representation of the energy \cite[(2.4) and Proposition~2.6]{ACJSW2026} gives
\begin{equation}\label{conv:energy-green}
 E(\omg_\eps)=\f12\int_0^R\int_0^R
 \int_{-l_\eps(x_2)}^{l_\eps(x_2)}\int_{-l_\eps(t)}^{l_\eps(t)}
 G((x_1,x_2),(y_1,t))\,\dd y_1\,\dd x_1\,\dd t\,\dd x_2.
\end{equation}
Applying Leibniz's rule to the horizontal integration limits in \eqref{conv:energy-green} gives
\begin{equation}\label{conv:energy-first}
 \f{\dd}{\dd\eps}E(\omg_\eps)
=2\int_0^R\psi[\omg_\eps](l_\eps(x_2),x_2)
                  D(x_2)f(x_2)\,\dd x_2.
\end{equation}
At $\eps=0$, the boundary relation $\psi[\omg](l(x_2),x_2)=W_\ift x_2$ gives
$$
 \left.\f{\dd}{\dd\eps}E(\omg_\eps)\right|_{\eps=0}
 =2W_\ift\int_0^Rx_2D(x_2)f(x_2)\,\dd x_2=0.
$$
To differentiate \eqref{conv:energy-first} once more, write
$$
 \psi[\omg_\eps](l_\eps(x_2),x_2)
 =\int_0^R\int_{-l_\eps(t)}^{l_\eps(t)}
 G((l_\eps(x_2),x_2),(y_1,t))\,\dd y_1\,\dd t.
$$
The $C^1$ regularity of the potential and the integrable bound $C\{1+|\log|x_2-t||\}$ for the boundary kernels, uniform for small $|\eps|$ on the compact support of $f$, justify differentiation.
Applying Leibniz's rule to the integration limits and the chain rule to $l_\eps(x_2)$, and using the definition of $G_l$, gives the identity below. Since $\omg$ maximizes the energy among admissible perturbations, the second derivative at $\eps=0$ is nonpositive:
\begin{equation}\label{conv:average-second}
\begin{aligned}
 0\geq \left.\f12\f{\dd^2}{\dd\eps^2}E(\omg_\eps)\right|_{\eps=0}
 &=\int_0^R\rd_{x_1}\psi(l(x_2),x_2)D(x_2)^2f(x_2)^2\,\dd x_2\\
 &\quad+\iint_{(0,R)^2}x_2G_l(x_2,t)D(x_2)f(x_2)D(t)f(t)\,\dd x_2\,\dd t.
\end{aligned}
\end{equation}

Any bounded $f$ with $\int_0^Rx_2Df\,\dd x_2=0$ admits uniformly bounded, compactly supported approximations converging almost everywhere and satisfying the same constraint. The bound \eqref{conv:average-finite} then extends the quadratic inequality in \eqref{conv:average-second} to every such bounded $f$ by dominated convergence.

\medskip\noindent\textbf{Step III: Strict concavity and positive curvature.}
Set
\begin{equation}\label{conv:variation-row}
 \begin{aligned}
 g_f(x_2)&:=\f{\rd_{x_1}\psi(l(x_2),x_2)D(x_2)f(x_2)}{x_2}
                  +\int_0^RG_l(x_2,t)D(t)f(t)\,\dd t\\
 &=W_\ift f(x_2)+\int_0^RG_l(x_2,t)D(t)
                           \{f(t)-f(x_2)\}\,\dd t.
 \end{aligned}
\end{equation}
Here $f$ is any bounded function in $C^1_{\rm loc}(0,R)$. With this definition, the quadratic expression in \eqref{conv:average-second} equals $\int_0^Rx_2D(x_2)f(x_2)g_f(x_2)\,\dd x_2$. The second equality in \eqref{conv:variation-row} follows from \eqref{conv:average-rows}:
$$
 \f{\rd_{x_1}\psi(l(x_2),x_2)D(x_2)}{x_2}
 =W_\ift-\int_0^RG_l(x_2,t)D(t)\,\dd t.
$$

To justify differentiation, fix a compact subinterval for $x_2$. Near $t=x_2$,
$$
 G_l=\calO(1+|\log|t-x_2||),\qquad
 \rd_{x_2}G_l=\calO(|t-x_2|^{-1}),\qquad
 f(t)-f(x_2)=\calO(|t-x_2|).
$$
Thus $\rd_{x_2}G_l\{f(t)-f(x_2)\}-G_lf'(x_2)$ has at most a logarithmic singularity. Since $D$ is locally bounded and belongs to $L^1(0,R)$, these bounds justify differentiation under the integral and give $g_f\in C^1_{\rm loc}(0,R)$. Using \eqref{conv:average-rows}, we obtain
\begin{equation}\label{conv:variation-derivative}
 \begin{aligned}
 g_f'(x_2)&=\f{\rd_{x_1}\psi(l(x_2),x_2)D(x_2)}{x_2}f'(x_2)\\
 &\qd+\int_0^R\rd_{x_2}G_l(x_2,t)D(t)
                           \{f(t)-f(x_2)\}\,\dd t.
 \end{aligned}
\end{equation}
Suppose that $1/D$ is not nonincreasing. We will show that this contradicts \eqref{conv:average-second}. To this end, we seek $f$ with $\int_0^Rx_2Df\,\dd x_2=0$ such that $f,g_f, 1/D$ strictly increase on a common interval.

\medskip\noindent\textit{(Claim 4) The derivative $\left(1/D\right)'=x_2l''D^{-2}$ belongs to $L^1(0,R)$.}

\medskip\noindent\textit{Proof of (Claim 4).} Since $\left(1/D\right)'$ is continuous in $(0,R)$, it suffices to check the behavior at the endpoints $0$ and $R$. As $x_2\downarrow0$, the bound $l''(x_2)=\calO(x_2^{-1})$ (by Lemma~\ref{conv:estimates}) and $D\ge R$ (by \eqref{1127}) give $|\left(1/D\right)'|\lesssim1$.
As $x_2\uparrow R$, the $C^{2,\alp}$ regularity of the free boundary from Lemma~\ref{conv:estimates} bounds the absolute curvature:
$$
 \f{|l''(x_2)|}{(1+l'(x_2)^2)^{3/2}}\lesssim1.
$$
Moreover, Lemma~\ref{lem: quadratic opening at the top} gives $-l'(x_2)\aeq(R-x_2)^{-1/2}$. Since $D=l-x_2l'\ge x_2|l'|$, we obtain
$$
 \left|\left(\f1D\right)'\right|
 =\f{x_2|l''|}{D^2}
 \lesssim\f{(1+l'^2)^{3/2}}{|l'|^2}
 \lesssim (R-x_2)^{-1/2}
 \qquad\text{as }x_2\uparrow R.
$$
These integrable endpoint bounds prove \textit{(Claim 4)}.\medskip

We now define $f$ by the two relations
\begin{equation}\label{conv:test}
 f'=\max\{\left(1/D\right)',0\},\qquad
 \int_0^Rx_2D(x_2)f(x_2)\,\dd x_2=0.
\end{equation}
By \textit{(Claim 4)}, $f$ is bounded. It is also $C^1_{\rm loc}$ and nondecreasing, and it is nonconstant by the contradiction assumption on $1/D$.

\medskip\noindent\textit{(Claim 5) The functions $f$ and $g_f$ are nondecreasing on $(0,R)$, and $f'>0$ and $g_f'>0$ on a common nonempty open subinterval.}

\medskip\noindent\textit{Proof of (Claim 5).} By \eqref{conv:test}, we have
$\left(f-1/D\right)'=\max\{-\left(1/D\right)',0\}\ge0$.
Hence $$\left(f-1/D\right)(t)-\left(f-1/D\right)(x_2)$$ has the sign of $t-x_2$ whenever it is nonzero. As proved in Appendix~\ref{app:convexity-estimates}, the kernel $\rd_{x_2}G_l(x_2,t)$ also has the same sign as $t-x_2$ for $x_2,t\in(0,R)$ with $t\ne x_2$. Whenever $f'=0$, this sign and the monotonicity of $f$ give $g_f'\ge0$ by \eqref{conv:variation-derivative}.
To treat the points where $f'>0$, we observe $g_{1/D}$:
$$\begin{aligned}
 g_{1/D}(x_2)
 &=\f{\rd_{x_1}\psi(l(x_2),x_2)}{x_2}
   +\int_0^RG_l(x_2,t)\,\dd t\\
 &=\f2{x_2}\int_0^RG((l(x_2),x_2),(-l(t),t))\,\dd t.
\end{aligned}$$
Suppose $f'(x_2)>0$, which means $f'(x_2)=(1/D)'(x_2)>0$. Recalling \eqref{conv:variation-derivative}, we get
$$\begin{aligned}
 g_f'(x_2)-g_{1/D}'(x_2)
 &=\f{\rd_{x_1}\psi(l(x_2),x_2)D(x_2)}{x_2}
 \underbrace{\left\{f'(x_2)-\left(\f1D\right)'(x_2)\right\}}_{=0\text{ by }\eqref{conv:test}}\\
 &\quad+\int_0^R\rd_{x_2}G_l(x_2,t)D(t)
 \{\left(f-\f1D\right)(t)-\left(f-\f1D\right)(x_2)\}\,\dd t\ge0.
\end{aligned}$$
The integral is nonnegative because $\rd_{x_2}G_l(x_2,t)$ has the sign of $t-x_2$ and $f-1/D$ is nondecreasing. Since \textit{(Claim 3)} in \textbf{Step I} says $g_{1/D}'>0$, we have $g_f'\ge g_{1/D}'>0$ wherever $f'>0$. Together with the first case, this proves that $g_f$ is nondecreasing. The continuity of $f'$ and the nonconstancy of $f$ then give a nonempty open interval on which both $f'>0$ and $g_f'>0$. This proves \textit{(Claim 5)}.\medskip

From \eqref{conv:average-second} and \eqref{conv:variation-row}, we have
\begin{equation}\label{1224}
 0\ge\int_0^Rx_2D(x_2)f(x_2)g_f(x_2)\,\dd x_2.
\end{equation}
Since \eqref{conv:average-finite} and the boundedness of $f$ give the integrability
$$
 \int_0^Rx_2D(x_2)|g_f(x_2)|\,\dd x_2<\ift,
$$ we can apply Fubini's theorem to rewrite \eqref{1224} as
$$\begin{aligned}
0&\geq \int_0^Rx_2D(x_2)f(x_2)g_f(x_2)\,\dd x_2\\
      &=\f23\underbrace{\left(\int_0^RtD(t)\,\dd t\right)}_{=\f32\text{ by }\eqref{conv:weights}}
 \left(\int_0^Rx_2D(x_2)f(x_2)g_f(x_2)\,\dd x_2\right)\\
 &\qquad\qquad\qquad-\f23\underbrace{\left(\int_0^Rx_2D(x_2)f(x_2)\,\dd x_2\right)}_{=0\text{ by }\eqref{conv:test}}
 \left(\int_0^RtD(t)g_f(t)\,\dd t\right)\\
 &=\f13\iint_{(0,R)^2}x_2tD(x_2)D(t)
 \{f(x_2)-f(t)\}\{g_f(x_2)-g_f(t)\}\,\dd x_2\,\dd t. \end{aligned}$$ However, by \textit{(Claim 5)}, the last double integral is strictly positive, a contradiction. This proves that $1/D$ is nonincreasing.\medskip

For strict concavity, apply \eqref{conv:variation-derivative} with $f=1/D$:
$$\begin{aligned}
 g_{1/D}'(x_2)
 &=\f{\rd_{x_1}\psi(l(x_2),x_2)D(x_2)}{x_2}\left(\f1D\right)'(x_2)\\
 &\qd+\underbrace{\int_0^R\rd_{x_2}G_l(x_2,t)D(t)
\paren{\f1{D(t)}-\f1{D(x_2)}}\,\dd t}_{\le0}.
 \end{aligned}$$
Indeed, $D(t)>0$ and
$$
 \rd_{x_2}G_l(x_2,t)
 \paren{\f1{D(t)}-\f1{D(x_2)}}\le0
 \qquad(t\ne x_2),
$$
because $\rd_{x_2}G_l(x_2,t)$ has the sign of $t-x_2$, whereas $1/D$ is nonincreasing. Combining this with $g_{1/D}'>0$ from \textit{(Claim 3)} in \textbf{Step I}, we obtain
$$
 0<g_{1/D}'(x_2)
 \le\f{\rd_{x_1}\psi(l(x_2),x_2)D(x_2)}{x_2}\left(\f1D\right)'(x_2).
$$
Since $\rd_{x_1}\psi(l(x_2),x_2)<0$ and $D>0$, this implies
\begin{equation}\label{conv:target}
 \left(\f1D\right)'=\f{x_2l''}{(l-x_2l')^2}<0.
\end{equation}
By continuity, $l$ is concave on $[0,R]$, so $\Omg$ and $\ol \Omg$ are convex. Moreover, away from the top $(0,R)$, the curvature of the free boundary $\rd\Omg\cap\domain$ is $-l''/(1+l'^2)^{3/2}>0$. It remains to check the top point $(0,R)$, where we use the graph $x_2=h(x_1)$. Lemma~\ref{conv:estimates} gives $h\in C^{2,\alp}$ near $0$, and evenness gives $h'(0)=0$. Differentiating $\Psi(x_1,h(x_1))=0$ then yields
$$
 h''(0)=\lim_{x_1\downarrow0}\f{h'(x_1)-h'(0)}{x_1}
 =-\lim_{x_1\downarrow0}
 \f{\rd_{x_1}\Psi(x_1,h(x_1))}
 {x_1\rd_{x_2}\Psi(x_1,h(x_1))}<0.
$$
The strict sign follows from \eqref{eq: horizontal derivative comparable at top} and \eqref{eq: vertical nondegeneracy at top}. Thus the curvature at $(0,R)$ is $-h''(0)>0$.
\end{proof}

\section{Vorticity distribution for \texorpdfstring{$2<p<\infty$}{2 < p < ∞}}\label{sec:vorticity-distribution}

At each height $x_2\in(0,R)$, strict Steiner symmetry places the largest vorticity on the vertical axis $\set{x_1=0}$. We first study the axial profile $x_2\mapsto\omg(0,x_2)$. The derivative signs in Lemma~\ref{lem: connected axial vorticity superlevels}, combined with horizontal monotonicity, then give the unique maximum of $\omg$ and the geometry of the positive superlevel sets $\Omg_c$ in Lemma~\ref{lem: positive superlevel geometry}.

\begin{lem}[Axial derivative signs]
\label{lem: connected axial vorticity superlevels}
Let $2<p<\ift$ and let $\omg\in\calS^{cen}_{1,1}(p)$. Let $l$ and
$R$ be the lateral half-width and its upper endpoint given by
Lemma~\ref{lem: connected core all p}. Set $\Psi:=\psi[\omg]-W_px_2$. There exists a unique
$r_*\in(0,R)$ such that
$$
\rd_{x_2}\Psi(0,r)>0\quad(0<r<r_*),\qquad
\rd_{x_2}\Psi(0,r_*)=0,
\qquad
\rd_{x_2}\Psi(0,r)<0\quad(r_*<r<R).
$$
Moreover,
$$
\rd_{x_1}^2\Psi(0,r)<0\qquad(0<r<R).
$$
Consequently, for every $c>0$, the axial superlevel set
$$
A_c:=\set{x_2\in(0,R):\ \omg(0,x_2)>c}
$$
is either empty or an open interval compactly contained in $(0,R)$.
\end{lem}

\begin{proof}
Set
$$
\Psi:=\psi[\omg]-W_px_2.
$$
Then $r\mapsto\Psi(0,r)$ belongs to $C([0,R])$,
$\Psi(0,0)=\Psi(0,R)=0$, and $\Psi(0,r)>0$ for $r\in(0,R)$.
Since the restriction of the vorticity function $f_p$ to $[0,\ift)$ maps bijectively onto $[0,\ift)$, the canonical representation \eqref{eq: EL}
gives
$$
A_c=\set{r\in(0,R):\ \Psi(0,r)>f_p^{-1}(c)},\qd c>0.
$$
We first show that the axial profile $r\mapsto\Psi(0,r)$ is nondecreasing up to some $r_*\in(0,R)$ and nonincreasing afterwards. We then rule out additional zeros of $\rd_{x_2}\Psi(0,r)$ to obtain the strict signs. Finally, we prove $\rd_{x_1}^2\Psi(0,r)<0$, which will give nondegenerate quadratic contact of the level boundaries $\rd\Omg_c$.

\medskip\noindent\textbf{Step I: The quotient equation.}
We first claim that there exists
$r_*\in(0,R)$ such that
\begin{equation}\label{154}
	r\mapsto\Psi(0,r)\ \text{is nondecreasing on }[0,r_*]
\quad\text{and nonincreasing on }[r_*,R].
\end{equation}
Suppose, to the contrary, that no such $r_*$ exists. Then the axial
derivative must return from a negative to a positive value: there are
$0<r_1<r_2<R$ such that
\begin{equation}\label{eq: forbidden axial derivative sign return}
\rd_{x_2}\Psi(0,r_1)<0<\rd_{x_2}\Psi(0,r_2).
\end{equation}
Put $q:=1/(p-1)\in(0,1)$. By
Theorem~\ref{thm: ACJSW}(iv),
$\Psi\in C^{2,\alp}(\Omg)$ for some $\alp\in(0,1)$. Hence the
Euler--Lagrange equation holds pointwise in $\Omg=\set{\Psi>0}$:
\begin{equation}\label{eq: semilinear Psi equation}
-\lap\Psi=\kpp_p^{-q}\Psi^q.
\end{equation}
Since $\Psi>0$ in $\Omg$ and $s\mapsto\kpp_p^{-q}s^q$ is smooth for $s>0$,
repeated interior Schauder estimates give $\Psi\in C^\ift(\Omg)$. Differentiating the equation in
$x_2$, we obtain
\begin{equation}\label{eq: differentiated Psi equation}
-\lap\rd_{x_2}\Psi
=q\kpp_p^{-q}\Psi^{q-1}\rd_{x_2}\Psi.
\end{equation}
Since $\Psi>0$ in $\Omg$, we may set
$$
Z:=\f{\rd_{x_2}\Psi}{\Psi}.
$$
Combining
\eqref{eq: semilinear Psi equation} and
\eqref{eq: differentiated Psi equation} with
the product rule $\lap\rd_{x_2}\Psi
=\lap(\Psi Z)$ gives
$$
\begin{aligned}
-qZ\lap\Psi
&=-\lap\rd_{x_2}\Psi
=-\lap(\Psi Z)\\
&=-\Psi\lap Z-2\nb\Psi\cdot\nb Z-Z\lap\Psi.
\end{aligned}
$$
Equivalently,
\begin{equation}\label{eq: quotient equation for Z}
\Psi\lap Z+2\nb\Psi\cdot\nb Z
=(q-1)Z\lap\Psi
=(1-q)\kpp_p^{-q}\Psi^qZ
\qquad\text{in }\Omg.
\end{equation}
Notice that
\eqref{eq: forbidden axial derivative sign return} is equivalent to
\begin{equation}\label{eq: forbidden axial sign return}
Z(0,r_1)<0<Z(0,r_2).
\end{equation}
The factor $1-q>0$ in \eqref{eq: quotient equation for Z} will force the two sign regions below to approach the core boundary.
Choose  $\eps>0$ small enough so that 
$$Z(0,r_1)<-\eps<\eps<Z(0,r_2).$$
Let $E_1$ be the connected component of $\set{Z<-\eps}$ containing
$(0,r_1)$, and let $E_2$ be the connected component of
$\set{Z>\eps}$ containing $(0,r_2)$.

Neither component is compactly contained in $\Omg$. Indeed, if
$E_1\Subset\Omg$, then $Z=-\eps$ on $\rd E_1$, so $Z$ attains a minimum
at some interior point, at which it holds that $\nb Z=0$ and $\lap Z\geq0$,
whereas \eqref{eq: quotient equation for Z} gives
$$
0\leq \Psi\lap Z
=(1-q)\kpp_p^{-q}\Psi^qZ<0,
$$
a contradiction. If $E_2\Subset\Omg$, then $Z$ similarly attains a
maximum at some interior point at which
$$
0\geq \Psi\lap Z
=(1-q)\kpp_p^{-q}\Psi^qZ>0,
$$
which is again impossible.
 
Since $\Omg$ is bounded, both $E_1$ and $E_2$ must approach
$\rd\Omg$. Since open connected subsets of the plane are path
connected, each component $E_i$ contains paths from its axial point $(0,r_i)$ to
points arbitrarily close to the boundary.

\medskip\noindent\textbf{Step II: Boundary behavior and axial unimodality.}
We now determine which parts of the boundary these components can approach and use their order along the axis to rule out \eqref{eq: forbidden axial sign return}.
The evenness of $Z$ implies that the two components are symmetric
about the $x_2$-axis, so we may restrict the argument to the right
half-domain $\Omg\cap\set{x_1\geq0}$. The strict decrease in
Lemma~\ref{lem: lateral width} and the
characterization \eqref{eq: axial characterization of l0} give
\begin{equation}\label{eq: axial derivative on bottom}
\rd_{x_2}\Psi(x_1,0)
=\rd_{x_2}\psi[\omg](x_1,0)-W_p>0
\qd\text{for}\qd 0\leq x_1<l(0).
\end{equation}
On the right free boundary, differentiating
$\Psi(l(r),r)=0$ yields
\begin{equation}\label{eq: axial derivative on free boundary}
\rd_{x_2}\Psi(l(r),r)
=-\rd_{x_1}\Psi(l(r),r)l'(r)<0
\qquad (0<r<R),
\end{equation}
where we used Lemma~\ref{lem: strict Steiner} and
Lemma~\ref{lem: strict decrease of lateral width}.
Equation~\eqref{eq: vertical nondegeneracy at top} gives the same
inequality at $(0,R)$. Since $\rd_{x_2}\Psi$ is continuous up to the
boundary and $\Psi>0$ in $\Omg$, the right-half portion of $E_2$ can
approach the boundary only through the bottom part $\ol{\rd\Omg\cap\rd\domain}$, while that of
$E_1$ can do so only through the lateral free boundary $\ol{\rd\Omg\cap\domain}$. Since $r_1<r_2$, planar separation and $E_1\cap E_2=\0$ leave only the possibility that both $E_1$ and $E_2$ approach the same bottom corner $(a,0)$ with $a=l(0)$, i.e.,
$$ (a,0)\in\ol E_1\cap\ol E_2. $$

We will rule this out by cutting off a thin bottom strip. Set
$$
F_+:=\rd_{x_2}\Psi-\eps\Psi,
\qquad
F_-:=\rd_{x_2}\Psi+\eps\Psi.
$$
In $\Omg$, these functions satisfy
$$
F_+=\Psi(Z-\eps),\qquad F_-=\Psi(Z+\eps).
$$
Since $\Psi(\cdot,0)\equiv0$,
equation~\eqref{425} gives
$$
\rd_{x_1}F_+(a,0)=\rd_{x_1}F_-(a,0)
=\rd_{x_1x_2}\Psi(a,0)<0.
$$
Using the $C^{2,\alp}$ odd extension of $\Psi$ across
$\set{x_2=0}$ given in Theorem~\ref{thm: ACJSW}(iv), the implicit
function theorem therefore gives unique functions $x_+$ and $x_-$
near $0$ such that
$$
F_+(x_+(x_2),x_2)=0,
\qquad
F_-(x_-(x_2),x_2)=0,
\qquad\text{and}\qquad
\lim_{x_2\downarrow0}x_\pm(x_2)=a.
$$
By the continuity of $\rd_{x_1}F_\pm$ and the
convergence $l(x_2)\to a$, we may choose small $\dlt>0$ such that, for each $x_2\in(0,\dlt)$, the functions $F_\pm(\cdot,x_2)$ decrease strictly in $[l(x_2)-\dlt,l(x_2)]$, and $$l(x_2)-\dlt<x_+(x_2)<x_-(x_2)\leq l(x_2).$$ 
This means that, for each $x_2\in(0,\dlt)$ and $x_1\in(l(x_2)-\dlt,l(x_2)),$
$$\begin{aligned}
Z(x_1,x_2)>\eps
&\quad\impmi\quad l(x_2)-\dlt<x_1<x_+(x_2),\\
Z(x_1,x_2)<-\eps
&\quad\impmi\quad x_-(x_2)<x_1<l(x_2).
\end{aligned}
$$ Therefore, for small enough $x_2>0$, any curve in $E_1$, which starts from $(0,r_1)$ and approaches $(a,0)$, must meet the set $(x_-(x_2),l(x_2))\times\set{x_2}$, while any curve in $E_2$ from $(0,r_2)$ approaching $(a,0)$ must meet $(l(x_2)-\dlt,x_+(x_2))\times\set{x_2}$. This means that two curves need to intersect inside $\Omg$, which is impossible by $E_1\cap E_2=\0$. We therefore conclude that \eqref{154} holds for some $r_*\in(0,R)$.

\medskip\noindent\textbf{Step III: The nodal set of the vertical derivative.}
Set $V:=\rd_{x_2}\Psi$. By \eqref{154} and evenness in $x_1$, an additional zero $V(0,r_0)=0$ with $r_0\ne r_*$ would satisfy $\nb V(0,r_0)=0$. We therefore show that $V=0$ and $\nb V=0$ cannot hold simultaneously in $\Omg$. Equations~\eqref{eq: axial derivative on bottom}, \eqref{eq: axial derivative on free boundary}, and \eqref{eq: vertical nondegeneracy at top}, together with evenness in $x_1$, give
$$
V(x_1,0)>0\qd (|x_1|<a),\qquad
V<0\qd\text{on }\rd\Omg\cap\domain,
$$
and hence
\begin{equation}\label{eq: boundary zeros of V}
\set{\bfx\in\rd\Omg:V(\bfx)=0}
=\set{(-a,0),(a,0)}.
\end{equation}
By \eqref{eq: axial characterization of l0}, \eqref{425}, and evenness in $x_1$,
\begin{equation}\label{eq: derivatives of V at contacts}
V(a,0)=0,\qquad
\rd_{x_1}V(a,0)<0,\qquad
\rd_{x_1}V(-a,0)=-\rd_{x_1}V(a,0)>0.
\end{equation}

By Theorem~\ref{thm: ACJSW}(iv), $V$ extends as a $C^1$ function across $\set{x_2=0}$. For sufficiently small $\dlt,\eps>0$,
$$
\rd_{x_1}V(x_1,r)<0
\qquad (|x_1-a|<\dlt,\ 0\leq r<\eps),
$$
$$
V(a-\dlt,r)>0>V(l(r),r)
\qquad (0<r<\eps).
$$
Consequently, there is a unique $x_0\in C^1([0,\eps))$ such that
$$
x_0(0)=a,\qquad
a-\dlt<x_0(r)<l(r),\qquad
V(x_0(r),r)=0
\qquad (0<r<\eps),
$$
and
\begin{equation}\label{eq: zeros of V near contact}
\begin{aligned}
&\set{(x_1,r)\in\Omg:
|x_1-a|<\dlt,\ 0<r<\eps,\ V(x_1,r)=0}\\
&\qquad=\set{(x_0(r),r):0<r<\eps}.
\end{aligned}
\end{equation}
Evenness gives \eqref{eq: zeros of V near contact} near $(-a,0)$ with $x_0(r)$ replaced by $-x_0(r)$ and $|x_1-a|$ by $|x_1+a|$.

Equation~\eqref{eq: differentiated Psi equation} gives
$$
-\lap V=q\kpp_p^{-q}\Psi^{q-1}V,\qquad
q\kpp_p^{-q}\Psi^{q-1}\in C^\ift(\Omg).
$$
By \cite[Theorem~2.5]{Cheng1976}, the points satisfying $V=0$ and $\nb V=0$ are isolated. At each such point $P$, there is an integer $k_P\geq2$ such that
$$
\#\set{\bfx\in\rd B_\rho(P):V(\bfx)=0}
=2k_P\geq4
\qquad (0<\rho\ll1).
$$
The integer $2k_P$ is also the number of nodal arcs meeting at $P$. By \eqref{eq: boundary zeros of V}, critical zeros cannot accumulate at the boundary away from $(\pm a,0)$. Equation~\eqref{eq: derivatives of V at contacts} and continuity of $\nb V$ exclude accumulation at those two points as well. Thus
$$
\set{\bfx\in\Omg:V(\bfx)=0,\ \nb V(\bfx)=0}
=\set{P_1,\ldots,P_n},
\qquad n<\ift.
$$

\medskip\noindent\textit{(Claim 1) The set $\set{V=0}\cap\Omg$ contains no simple closed curve.}

\medskip\noindent\textit{Proof of (Claim 1).} Suppose that a simple closed curve in $\set{V=0}\cap\Omg$ bounds a region $D$. Lemma~\ref{lem: connected core all p} gives simple connectedness of $\Omg$, so $D\Subset\Omg$. With $Z=V/\Psi$, equation~\eqref{eq: quotient equation for Z} gives
$$
\nb\cdot(\Psi^2\nb Z)
=(1-q)\kpp_p^{-q}\Psi^{q+1}Z
\quad\text{in }D,\qquad
Z=0\quad\text{on }\rd D.
$$
Multiplying by $Z$ and integrating by parts, we obtain
$$
\int_D\Psi^2|\nb Z|^2
+(1-q)\kpp_p^{-q}\int_D\Psi^{q+1}Z^2=0.
$$
Since $0<q<1$ and $\Psi>0$ on $\ol D$,
$$
Z=0\quad\text{in }D
\quad\imp\quad
D\subset
\set{\bfx\in\Omg:V(\bfx)=0,\ \nb V(\bfx)=0}
=\set{P_1,\ldots,P_n},
$$
which is impossible. This proves \textit{(Claim 1)}.

\medskip\noindent\textit{(Claim 2) If $\bfx\in\Omg$ and $V(\bfx)=0$, then $\nb V(\bfx)\ne0$.}

\medskip\noindent\textit{Proof of (Claim 2).} We use \textit{(Claim 1)} and \eqref{eq: boundary zeros of V} to rule out the points $P_1,\ldots,P_n$ by counting arcs. Split the closure of $\set{V=0}\cap\Omg$ at $P_1,\ldots,P_n$ and $(\pm a,0)$. The local structure in \cite[Theorem~2.5]{Cheng1976} and \eqref{eq: zeros of V near contact}, together with compactness, gives finitely many arcs $\gamma_1,\ldots,\gamma_m$ such that
$$
\ol{\set{\bfx\in\Omg:V(\bfx)=0}}
=\bigcup_{j=1}^m\gamma_j([0,1]),
$$
$$
\set{\gamma_j(0),\gamma_j(1)}
\subset\set{(-a,0),(a,0),P_1,\ldots,P_n},
$$
with the arcs disjoint away from their endpoints. Let $s\geq1$ be the number of connected components of this union. 
{
We have
$$
m=n+2-s\leq n+1.
$$
Indeed, by \textit{(Claim 1)}, each connected component contains one fewer arc than vertices, and the vertices are $P_1,\ldots,P_n$ and $(\pm a,0)$. Also,
$$
2m=1+1+\sum_{i=1}^n2k_{P_i}\geq2+4n.
$$
This counts the two ends of each arc: one arc ends at each of $(\pm a,0)$ by \eqref{eq: zeros of V near contact} and evenness, and $2k_{P_i}\geq4$ arcs meet at each $P_i$ by \cite[Theorem~2.5]{Cheng1976}.
Therefore
$$
2+4n\leq2m\leq2+2n
\quad\imp\quad n=0.
$$
In particular,
$$
\bfx\in\Omg,\quad V(\bfx)=0
\quad\imp\quad \nb V(\bfx)\neq0.
$$
This proves \textit{(Claim 2)}.

\medskip\noindent\textbf{Step IV: Strict derivative signs and axial superlevel sets.}
We now use \textit{(Claim 2)} in \textbf{Step III} to make the axial derivative signs strict.
By \eqref{154} and evenness in $x_1$,
$$
V(0,r)\geq0\qd (0<r<r_*),\qquad
V(0,r)\leq0\qd (r_*<r<R),\qquad
\rd_{x_1}V(0,r)=0.
$$
Suppose that $V(0,r_0)=0$ for some $r_0\in(0,R)\setminus\set{r_*}$. By \eqref{154}, the function $r\mapsto V(0,r)$ is nonnegative or nonpositive near $r_0$, so it has a local minimum or maximum there. Together with evenness in $x_1$, this gives
$$
\begin{aligned}
&V(0,r_0)=0,\qquad
r_0\in(0,R)\setminus\set{r_*}\\
&\qquad\imp\quad
\rd_{x_2}V(0,r_0)=0,\qquad
\rd_{x_1}V(0,r_0)=0,
\end{aligned}
$$
contradicting \textit{(Claim 2)} in \textbf{Step III}. Together with continuity, this proves
$$
V(0,r)>0\qd (0<r<r_*),\qquad
V(0,r_*)=0,\qquad
V(0,r)<0\qd (r_*<r<R).
$$

The strict axial derivative signs now give the asserted superlevel intervals. For $0<c<\omg(0,r_*)$, there are unique $r_c,R_c$ satisfying
$$
0<r_c<r_*<R_c<R,\qquad
\Psi(0,r_c)=\Psi(0,R_c)=f_p^{-1}(c).
$$
Hence
$$
A_c
=\set{r\in(0,R):\Psi(0,r)>f_p^{-1}(c)}
=(r_c,R_c)\Subset(0,R).
$$
For $c\geq\omg(0,r_*)$, we have $A_c=\varnothing$.

Finally, we prove $\rd_{x_1}^2\Psi(0,r)<0$ for $0<r<R$. This is the nondegeneracy needed for the quadratic tangencies in Lemma~\ref{lem: positive superlevel geometry}. Lemma~\ref{lem: strict Steiner} and evenness in $x_1$ give
$$
-\rd_{x_1}\Psi>0
\quad\text{in }\Omg\cap\set{x_1>0},
\qquad
-\rd_{x_1}\Psi(0,r)=0
\quad (0<r<R).
$$
Differentiating \eqref{eq: semilinear Psi equation},
$$
-\lap\big(-\rd_{x_1}\Psi\big)
=q\kpp_p^{-q}\Psi^{q-1}
\big(-\rd_{x_1}\Psi\big)>0
\quad\text{in }\Omg\cap\set{x_1>0}.
$$
Applying the boundary point lemma to $-\rd_{x_1}\Psi$ in $\Omg\cap\set{x_1>0}$ at $(0,r)$ yields
$$
-\rd_{x_1}^2\Psi(0,r)
=\lim_{h\downarrow0}
\frac{-\rd_{x_1}\Psi(h,r)}{h}>0
\qquad (0<r<R).
$$
}
\end{proof}

{
Lemma~\ref{lem: connected axial vorticity superlevels} and strict Steiner symmetry give the following description of the positive superlevel sets.

\begin{lem}[Geometry of positive superlevel sets]\label{lem: positive superlevel geometry}
Let $2<p<\ift$ and $\omg\in\calS_{1,1}^{cen}(p)$, and let $l$, $R$, and $r_*$ be as in Lemma~\ref{lem: connected axial vorticity superlevels}. Then $(0,r_*)$ is the unique maximum point of $\omg$.
For every $0<c<\omg(0,r_*)$, there exist $0<r_c<r_*<R_c<R$ and $l_c\in C([r_c,R_c])\cap C^\ift((r_c,R_c))$ such that $l_c(r_c)=l_c(R_c)=0$, $l_c>0$ on $(r_c,R_c)$, and
$$
\Omg_c:=\set{\bfx\in\domain:\omg(\bfx)>c}
=\set{(x_1,x_2):r_c<x_2<R_c,\ |x_1|<l_c(x_2)}.
$$
The set $\Omg_c$ is contractible and compactly contained in $\Omg$. Its boundary $\rd\Omg_c$ is a smooth simple closed curve with nondegenerate quadratic tangencies at $(0,r_c)$ and $(0,R_c)$, and
$$
l_c(x_2)\aeq\sqrt{x_2-r_c}\quad\text{as }x_2\downarrow r_c,
\qquad
l_c(x_2)\aeq\sqrt{R_c-x_2}\quad\text{as }x_2\uparrow R_c.
$$
\end{lem}
\begin{proof}
Put $\Psi:=\psi[\omg]-W_px_2$. Lemma~\ref{lem: connected axial vorticity superlevels}, strict Steiner symmetry from Lemma~\ref{lem: lateral width}, and \eqref{eq: EL} give the unique maximum and the stated representation of $\Omg_c$, including continuity of $l_c$ at the endpoints. This representation gives contractibility, while continuity of $\omg$ and boundedness of $\Omg$ give $\Omg_c\Subset\Omg$. By the proof of Lemma~\ref{lem: connected axial vorticity superlevels}, $\Psi\in C^\ift(\Omg)$; Lemmas~\ref{lem: connected axial vorticity superlevels} and~\ref{lem: strict Steiner} also give $\nb\Psi\ne0$ on $\rd\Omg_c$. The implicit function theorem therefore gives the asserted regularity of $l_c$ and the smooth simple closed boundary. Near $(0,r_c)$ and $(0,R_c)$, write this boundary as $x_2=h_-(x_1)$ and $x_2=h_+(x_1)$, respectively, with $h_-(0)=r_c$ and $h_+(0)=R_c$.
Evenness and implicit differentiation, together with Lemma~\ref{lem: connected axial vorticity superlevels}, give
$$
h_-'(0)=h_+'(0)=0,\qquad
h_-''(0)=-\f{\rd_{x_1}^2\Psi(0,r_c)}{\rd_{x_2}\Psi(0,r_c)}>0,\qquad
h_+''(0)=-\f{\rd_{x_1}^2\Psi(0,R_c)}{\rd_{x_2}\Psi(0,R_c)}<0.$$
Taylor expansion and the inverse relation between $h_\pm$ and $l_c$ for $x_1>0$ give the asserted quadratic tangencies and square-root behavior.
\end{proof}
}

\section{Continuity in the parameter \texorpdfstring{$p$}{p}}\label{sec:parameter-continuity}

We study convergence of maximizers and their free boundaries as $p_n\to p\in(1,\ift]$. We begin with uniform estimates for $p$ bounded away from $1$. These bounds allow us to compare the $L^{p_n}$ and $L^p$ norms and then the maximal energies as $p_n\to p$.

\subsection{Uniform estimates}

\begin{lem}\label{lem: uniform estimates} For each $\dlt\in(0,\ift)$, there exists $C=C(\dlt)>0$ such that, for any $p\in[1+\dlt,\ift]$ and $\omg\in\calS_{1,1}^{cen}(p)$, we have
$$\lnrm{\omg}{1}+\lnrm{\omg}\ift+\sup_{\bfx\in\supp\omg}\abs{\bfx}\q\leq\q C.$$
\end{lem}
\begingroup
\allowdisplaybreaks[4]
\begin{proof}
We first establish a uniform lower bound $\calI_0\in(0,1)$ for the maximal energy $\calI_{1,1}(p)$. We choose a small ball
$A\Subset\domain$ such that 
$\bfone_A\in\calK_{1,1}(p)$ and
\begin{equation}\label{eq: uniform energy lower bound}
\calI_0:= E(\bfone_A)\leq\calI_{1,1}(p)
\qd\text{for every}\q p\in(1,\ift].
\end{equation}
Let $\dlt>0,\q p\in[1+\dlt,\ift]$, and $\omg\in\calS_{1,1}^{cen}(p)$. First, if $p=\ift$, we have $\nrm{\omg}_{L^\ift(\domain)}=1$ and
$$\lnrm\omg1+\sup_{\bfx\in\supp\omg}\abs{\bfx}<C$$ for some uniform constant $C>0$; see \cite[Lemma~{A.6}]{ACJSW2026}. Thus, it remains to deal with the case $p\in[1+\dlt,\ift)$.\medskip

\noindent\textbf{Step I: Uniform bound on $\q\nrm{\omg}_{L^\ift(\bbR^2_+)}\q$ for $p\in[1+\dlt,\ift)$.}\medskip 

Using \eqref{eq: EL} and \eqref{eq:mult}, we obtain
\begin{equation}\label{eq:260403_3}
\begin{aligned}
\nrm{\omg}_{L^\ift(\domain)}\,&\leq\,
\nrm{\paren{\psi[\omg]-W_px_2}_+}_{L^\ift(\domain)}^{\f{1}{p-1}}
\paren{\f{2p}{3p-2}\calI_{1,1}(p)}^{-\f{1}{p-1}}\\
&\leq\,\paren{1+\nrm{\paren{\psi[\omg]-W_px_2}_+}_{L^\ift(\domain)}}^{1/\dlt}
\paren{\f{2}{3}\calI_0}^{-1/\dlt}
\end{aligned}\end{equation} where $\calI_0$ is given in \eqref{eq: uniform energy lower bound}. It remains to estimate $\nrm{\paren{\psi[\omg]-W_px_2}_+}_{L^\ift(\domain)}$. For this, we use \cite[Lemma~{2.3}]{ACJSW2026}: for some constant $C_p>0$ depending only on $p$, any nonnegative $\eta\in \lp{p}$ with $x_2\eta\in \lp{1}$ satisfies
\begin{equation}\label{eq:260403_4}
\psi[\eta](\bfx)\leq C_p x_2^{\f{p-1}{2p-1}}
\nrm{x_2\eta}_{\lp{1}}^{\f{p-1}{2p-1}}
\nrm{\eta}_{\lp{p}}^{\f{p}{2p-1}}
\qd\text{for any}\q \bfx\in\domain
\end{equation}
which, combined with the fact that $\nrm{x_2\omg}_{\lp{1}}=\nrm{\omg}_{\lp{p}}=1$, leads to  
\begin{align*}
\nrm{\paren{\psi[\omg]-W_px_2}_+}_{L^\ift(\domain)}\,\leq\, \sup_{s\geq0}\paren{C_ps^{\f{p-1}{2p-1}}-W_ps}\,&=\, C_p^{\f{2p-1}{p}}W_p^{-\f{p-1}{p}}\left[\paren{\f{p-1}{2p-1}}^{\f{p-1}{p}}-\paren{\f{p-1}{2p-1}}^{\f{2p-1}{p}}\right]\\
&\leq\, C_p^{\f{2p-1}{p}}W_p^{-\f{p-1}{p}}\\
&=\,C_p^{\f{2p-1}{p}}\paren{\f{4p-4}{3p-2}\calI_{1,1}(p)}^{-\f{p-1}{p}}\\
&\leq\,(1+C_p)^2\paren{\f{4\dlt}{1+3\dlt}\calI_0}^{-\f{p-1}{p}}\\
&\leq\,(1+C_p)^2\min\left\{\f{1}{2},\f{4\dlt}{1+3\dlt}\calI_0\right\}^{-1}\\
&\lesssim_\dlt (1+C_p)^2.
\end{align*} by a direct calculation. Applying this to \eqref{eq:260403_3}, we conclude 
$$\nrm{\omg}_{L^\ift(\domain)}\,\lesssim_\dlt\, (1+(1+C_p)^2)^{1/\dlt},$$ and hence it remains to show the following claim.
\medskip

\noindent\textit{(Claim 1) In the estimate \eqref{eq:260403_4}, if $\eta\geq0$ and $\nrm{x_2\eta}_{\lp{1}}=\nrm{\eta}_{\lp{p}}=1$, the constant $C_p$ can be chosen to satisfy $\displaystyle\sup_{p\in[1+\dlt,\ift)}C_p<\ift.$} \medskip

To verify that the constant can be chosen uniformly, we revisit the proof of \cite[Lemma~{2.3}]{ACJSW2026}.
For $L>0$, we set 
\begin{equation}\label{eq:260403_7}\begin{aligned}
\psi[\eta](\bfx)=(-\lap_\domain)^{-1}\eta&=\f{1}{4\pi}
\int_\domain\log\paren{1+\f{4x_2y_2}{|\bfx-\bfy|^2}}\eta(\bfy)\dd\bfy\\&=\int_{|\bfx-\bfy|>L}\cdots\dd\bfy+\int_{|\bfx-\bfy|\leq L}\cdots\dd\bfy\\&=:(I)+(II),\end{aligned}\end{equation}
where \begin{equation}\label{eq:260403_6}(I)\leq \f{1}{\pi L^2}x_2\int_\domain y_2\eta(\bfy)\dd\bfy=\f{1}{\pi L^2}x_2< \f{1}{L^2}x_2.\end{equation} For $(II)$, we use the following elementary inequality: for every $\alp\in(0,1]$ and $t>0$,
$$
\log(1+t)=\int_0^t\f{\dd s}{1+s}
\leq\int_0^t s^{\alp-1}\,\dd s
=\alp^{-1}t^\alp,
$$
where we used $(1+s)^{-1}\leq s^{\alp-1}$ for $s>0$. It follows that
$$\begin{aligned}
(II)\,\leq\q \f{4^\alp}{4\pi}\alp^{-1}x_2^\alp\int_{|\bfx-\bfy|\leq L}\f{ y_2^\alp}{|\bfx-\bfy|^{2\alp}}\eta(\bfy)\dd\bfy\qd\text{for each}\q \alp\in(0,1],
\end{aligned}$$ and for $q,q'\in(1,\ift)$ satisfying $1/q+1/q'=1$ and $\alp q,\alp q'<1$, we get 
\begin{equation}\label{eq:260403_5}\begin{aligned}
(II)\,&\leq\,\f{4^\alp}{4\pi}\alp^{-1}x_2^\alp \paren{\int_{|\bfy|\leq L}\f{1}{|\bfy|^{2\alp q}}\dd\bfy}^{1/q}\nrm{x_2^\alp\eta}_{L^{q'}(\domain)}\\
&=\,\f{4^\alp}{4\pi}\alp^{-1}x_2^\alp \paren{2\pi\int_0^L\f{1}{r^{2\alp q-1}}\dd r}^{1/q}\nrm{x_2^\alp\eta}_{L^{q'}(\domain)}\\
&=\,\f{4^\alp}{4\pi}\alp^{-1}x_2^\alp\paren{\f{2\pi L^{2-2\alp q}}{2-2\alp q}}^{1/q}\nrm{x_2^\alp\eta}_{L^{q'}(\domain)}\\
&\leq\,\f{4^\alp}{4\pi}\alp^{-1}x_2^\alp\paren{\f{2\pi L^{2-2\alp q}}{2-2\alp q}}^{1/q}\underbrace{\nrm{x_2\eta}^\alp_{\lp{1}}\left\|\eta^{(1-\alp)q'/(1-\alp q')}\right\|^{(1-\alp q')/q'}_{\lp{1}}}_{(*)}
\end{aligned}\end{equation} By the normalized constraints, we have $(*)=1$ provided that $(1-\alp)q'/(1-\alp q')=p$, i.e.,
$$q'=\f{p}{1+(p-1)\alp}\qd\text{and}\qd q=\f{p}{(p-1)(1-\alp)}.$$ Under this choice, we henceforth restrict $\alp$ to $(0,\f{p-1}{2p-1})$ to guarantee $\alp q, \alp q'<1$, which justifies \eqref{eq:260403_5} and gives 
\begin{equation}\label{eq:260406_1}
\begin{aligned}
(II)\,&\leq\, \f{4^\alp}{4\pi}\alp^{-1}x_2^\alp\paren{\f{2\pi L^{2-2\alp q}}{2-2\alp q}}^{1/q}\\
&=\, \underbrace{\f{4^\alp}{4\pi}\pi^{1/q}}_{<1}\alp^{-1}x_2^\alp\f{L^{2/q-2\alp}}{(1-\alp q)^{1/q}}\\
&\leq\,\calA(p,\alp)\cdot L^{2/q-2\alp}x_2^\alp
\qd\qd\text{where}\qd \calA(p,\alp)=\alp^{-1}(1/q-\alp)^{-1/q},\end{aligned}    
\end{equation} using that $\alp<1/2$ and $1/q<1.$ Applying \eqref{eq:260403_6} and \eqref{eq:260406_1} to \eqref{eq:260403_7} gives the following: for any $\alp\in\paren{0,\f{p-1}{2p-1}}$, with $q=\f{p}{(p-1)(1-\alp)}$, we have 
\begin{equation}\label{eq:260407_1}
\psi[\eta](\bfx)\,\leq\, L^{-2}x_2+\calA(p,\alp)\cdot L^{2/q-2\alp}x_2^\alp,\qd\text{for any}\q L>0.
\end{equation} For fixed $\alp$, the right-hand side attains its minimum at $$L=L_p:=\big[\calA(p,\alp)m\big]^{\f{-1}{2m+2}}_{\,}\cdot x_2^{\f{p}{2(2p-1)}}\qd\text{where}\qd m:=1/q-\alp\in(0,1).$$ With this choice, inequality \eqref{eq:260407_1} becomes
$\q\psi[\eta](\bfx)\,\leq\, \calB(p,\alp)x_2^{\f{p-1}{2p-1}}\q$ where
\begin{align*}
\calB(p,\alp):&=\calA(p,\alp)^{\f{1}{m+1}}\left[m^{\f{1}{m+1}}+m^{-\f{m}{m+1}}\right]\\
&\leq 2\calA(p,\alp)^{\f{1}{m+1}}m^{-\f{m}{m+1}}\\
&=2\underbrace{\paren{\alp^{-1}}^{\f{1}{m+1}}}_{<\,\alp^{-1}}\underbrace{m^{-\f{1/q+m}{m+1}}}_{\leq\,m^{-1}}\\
&\leq\, 2\alp^{-1}m^{-1}\\
&=\, 2\alp^{-1}\paren{\f{p}{2p-1}}\paren{\f{p-1}{2p-1}-\alp}^{-1}.
\end{align*}
Now we choose $\alp=\f{p-1}{2(2p-1)}\in\paren{0,\f{p-1}{2p-1}}$ to get
$$
\calB(p,\alp)\,\leq\, 8\paren{\f{2p-1}{p-1}}\paren{\f{p}{2p-1}}\paren{\f{2p-1}{p-1}}
\lesssim_\dlt\,1.$$ Hence we get
$\psi[\eta](\bfx)\,\lesssim_\dlt\,x_2^{\f{p-1}{2p-1}}$ as desired. This completes the proof of \textit{(Claim 1)} and \textbf{Step I}.
\medskip\medskip

\noindent\textbf{Step II: Uniform bound on $\q\lnrm{\omg}{1}\q$ for $p\in[1+\dlt,\ift)$.}\medskip

We first record that
\begin{equation}\label{eq260408_4}
\lnrm{\omg}{\ift}\,\lesssim_\dlt\,1\qd\text{and}\qd W_p\,\gtrsim_\dlt\,1,
\end{equation}
where the first relation is from \textbf{Step I} and the second follows from \eqref{eq:mult} and \eqref{eq: uniform energy lower bound}. We will first estimate
the vertical extent of $\supp\omg=\ol{\set{\psi[\omg]-W_px_2>0}}$, which will be used in the dyadic decomposition below. 
We recall the estimate (2.9) in \cite[Lemma~{2.3}]{ACJSW2026}:
\begin{equation}\label{eq260408_5}
\lnrm{\psi[\eta]}\ift\lesssim
\lnrm{x_2\eta}1^{\f23}\lnrm{\eta}\ift^{\f13}
\end{equation}
for every nonnegative $\eta\in L^\ift(\domain)$ such that $x_2\eta\in L^1(\domain)$. Applying \eqref{eq260408_5} to $\omg$ and using \textbf{Step I}, we obtain
$$
\lnrm{\psi[\omg]}\ift
\lesssim\lnrm{x_2\omg}1^{\f23}\lnrm{\omg}\ift^{\f13}
\lesssim_\dlt1.
$$
Since $\psi[\omg]\geq W_px_2$ on $\supp\omg$ by \eqref{eq: EL}, it follows from \eqref{eq260408_4} that
\begin{equation}\label{eq:260408_1}
\sup_{\bfx\in\supp\omg}x_2
\leq W_p^{-1}\lnrm{\psi[\omg]}\ift<\calD_\dlt
\end{equation}
for some constant $\calD_\dlt>0$ depending only on $\dlt$.
Thus, by dyadically splitting the integral domain, we have 
\begin{align*}
\lnrm{\omg}{1}\,=\,\int_{x_2<\calD_\dlt}\omg\,\dd\bfx\,&=\,\sum_{n\geq0}\int_{\calD_\dlt/2^{n+1}\leq\, x_2\,<\,\calD_\dlt/2^n}\omg\,\dd\bfx\\
&\leq\, \sum_{n\geq0}\int_{\calD_\dlt/2^{n+1}\leq\, x_2\,<\,\calD_\dlt/2^n}\omg\f{\psi[\omg]}{W_px_2}\,\dd\bfx\\
&\lesssim_\dlt\,\sum_{n\geq0}2^n\int_{\calD_\dlt/2^{n+1}\leq\, x_2\,<\,\calD_\dlt/2^n}\omg\cdot\psi[\omg]\,\dd\bfx\\
&\leq\, \sum_{n\geq0}2^n\int_\domain\paren{\int_{\calD_\dlt/2^{n+1}\leq\, x_2\,<\,\calD_\dlt/2^n}G(\bfx,\bfy)\omg(\bfx)\dd\bfx}\omg(\bfy)\dd\bfy\\
&\lesssim_\dlt\,\sum_{n\geq0}2^n\int_\domain\paren{\int_{\calD_\dlt/2^{n+1}\leq\, x_2\,<\,\calD_\dlt/2^n}G(\bfx,\bfy)\dd\bfx}\omg(\bfy)\dd\bfy
\end{align*} where $G(\bfx,\bfy)=(4\pi)^{-1}\log\paren{1+4x_2y_2|\bfx-\bfy|^{-2}}$ denotes Green's function of $\domain$ (see \eqref{eq:260403_7}). We now apply \cite[(2.6) in Proposition~{2.1}]{ACJSW2026}:
$$\int_{0<x_2\leq\alp}G(\bfx,\bfy)\dd\bfx\,\lesssim\, y_2^{1/2}\alp^{3/2}\qd\text{for each}\q \bfy\in\bbR^2_+,\,\alp>0$$ and obtain that
$$\lnrm{\omg}1 \,\lesssim_\dlt\,
\sum_{n\geq0}2^{-n/2}\int_\domain y_2^{1/2}\omg(\bfy)\,\dd\bfy
\,\lesssim\, \lnrm{x_2\omg}{1}^{1/2}\lnrm{\omg}{1}^{1/2}=\lnrm{\omg}{1}^{1/2}, 
$$ and therefore we conclude $\lnrm\omg1\lesssim_\dlt1$. This completes the proof of \textbf{Step II}.\medskip

\noindent\textbf{Step III: Uniform bound on $\q\sup_{\bfx\in\supp\omg}|\bfx|\q\q$ for $p\in[1+\dlt,\ift)$.}\medskip

Since we already have \eqref{eq:260408_1}, it remains to estimate $\sup_{\bfx\in\supp\omg} \abs{x_1}.$ We start by observing that, given $(x_1,x_2)\in\domain$, the mean value theorem gives us
\begin{equation}\label{eq260408_2}
\begin{aligned}
\f{\psi[\omg](x_1,x_2)}{x_2}\,&=\,\f{\psi[\omg](x_1,x_2)-\psi[\omg](x_1,0)}{x_2}\\
&=\,\rd_{x_2}\psi[\omg](x_1,\hat{x_2})\\
&\leq\,\sup_{s\geq0}\big|\rd_{x_2}\psi[\omg](x_1,s)\big|
\end{aligned}
\end{equation}
for some $0<\hat{x_2}<x_2$. Here, for each $s\geq0$, we have 
\begin{equation}\label{eq260408_3}
\begin{aligned}
\big|\rd_{x_2}\psi[\omg](x_1,s)\big|\,&\lesssim\,\int_\domain\f{1}{|(x_1,s)-\bfy|}\omg(\bfy)\dd\bfy\\
&=\,\int_{|(x_1,s)-\bfy|>r}\cdots\dd\bfy+\int_{|(x_1,s)-\bfy|\leq r}\cdots\dd\bfy\\
&\lesssim\,r^{-1}\lnrm{\omg}{1}+r^{1/3}\nrm{\omg}_{L^3(B_r(x_1,s))}\\
&\lesssim_\dlt r^{-1}+r^{1/3}\nrm{\omg}_{L^1(B_r(x_1,s))}^{1/3}\qd\text{for any}\q\q r>0,
\end{aligned}
\end{equation} using $\lnrm{\omg}{\ift},\lnrm\omg1\lesssim_\dlt 1$ in \textbf{Step I} and \textbf{Step II}. Here, to deal with $\nrm{\omg}_{L^1(B_r(x_1,s))}$ in the last line, we observe the relation
$$\abs{t}\omg(t,x_2)\leq\ii0\ift\omg(s,x_2)\dd s\qd\text{for any}\q t\in\bbR,\,x_2>0,$$ which follows from the Steiner symmetry of $\omg\in\calS_{1,1}^{cen}(p)$; see Theorem~\ref{thm: ACJSW}(ii). Using this and assuming further $|x_1|>r,$ we obtain
\begin{align*}
\nrm{\omg}_{L^1(B_r(x_1,s))}\,&\leq\,\nrm{\omg}_{L^1([x_1-r,x_1+r]\times[0,\ift])}\\
&=\,\ii0\ift\ii{x_1-r}{x_1+r} \omg(t,x_2)\,\dd t \dd x_2\\
&\leq\, \ii0\ift\ii{x_1-r}{x_1+r} \abs{t}^{-1}\paren{\ii0\ift\omg(s,x_2)\dd s}\dd t\dd x_2\\
&=\, \f{1}{2}\lnrm{\omg}{1}\ii{x_1-r}{x_1+r} \abs{t}^{-1}\dd t\\
&=\,\f{1}{2}\lnrm{\omg}{1}\ii{\abs{x_1}-r}{\abs{x_1}+r} t^{-1}\dd t\\
&\lesssim_\dlt\,\f{r}{|x_1|-r},
\end{align*} using $\lnrm\omg1\lesssim_\dlt1$ in \textbf{Step II} again. Applying this to \eqref{eq260408_3}, we go back to \eqref{eq260408_2} to get 
$$\begin{aligned}
\f{\psi[\omg](x_1,x_2)}{W_px_2}\,&\leq\,\calE_\dlt\paren{r^{-1}+r^{2/3}\paren{\abs{x_1}-r}^{-1/3}}\qd\text{given any}\q\q 0<r<|x_1|,
\end{aligned}$$ where we also used $W_p\gtrsim_\dlt 1$ in \eqref{eq260408_4} and $\calE_\dlt>0$ is a constant depending only on $\dlt$. Then, by choosing $r=r_\dlt:=2{\calE_\dlt}$, we get
$$\f{\psi[\omg](x_1,x_2)}{W_px_2}\,<\,1\qd\qd\text{for any}\q 
(x_1,x_2)\in\domain\q\q\text{with}\q\q|x_1|>r_\dlt+r_\dlt^5.$$
Consequently, for any $\bfx\in\bbR^2_+$, we have 
$$|x_1|>r_\dlt+r_\dlt^5\qd\imp\qd
\psi[\omg](\bfx)<W_px_2\qd\imp\qd
\bfx\notin\supp\omg=\ol{\set{\psi[\omg]>W_px_2}},
$$ and therefore 
$$\sup_{\bfx\in\supp\omg} \abs{x_1}\,\lesssim_\dlt\,1.$$ This completes the proof of \textbf{Step III} and Lemma~\ref{lem: uniform estimates}.
\end{proof}
\endgroup

\subsection{Continuity of the maximal energy in \texorpdfstring{$p$}{p}}

To compare $L^p$ norms for different values of $p$, we first record the following elementary fact.

\begin{lem}\label{lem: real sequence}
Let $\set{p_n}\subset(0,\ift)$ satisfy $p_n\to p\in(0,\ift)$, and let $\set{a_n}\subset[0,\ift)$ be bounded. Then
$$\left|a_n^{p_n}-a_n^p\right|\to0\qd\text{as}\q n\to\ift.$$
\end{lem}
\begin{proof} 
Suppose to the contrary. After passing to a subsequence (still denoted by $\set{a_n}$ and $\set{p_n}$), there exists $\eps_0>0$ such that
$$\left|a_n^{p_n}-a_n^p\right|\geq\eps_0.$$
Since $\set{a_n}$ is bounded, after passing to a further subsequence, still denoted by $\set{a_n}$ and $\set{p_n}$, we may assume that $a_n\to a$ for some $a\in[0,\ift)$. If $a=0$, then we have 
$$\left|a_n^{p_n}-a_n^p\right|\to 0,$$ a contradiction. If $a>0$, we observe 
$$
a_n^{p_n}-a_n^p
=a_n^p
\left(e^{(p_n-p)\log a_n}-1\right)\to0,
$$
because $\log a_n$ is bounded for sufficiently large $n$. This is again a contradiction.
\end{proof}

We now use Lemmas~\ref{lem: uniform estimates} and~\ref{lem: real sequence} to prove continuity of the maximal energy.

\begin{lem}\label{lem: energy convergence}
Let $\set{p_n}\subset(1,\ift)$ satisfy $p_n\to p\in(1,\ift]$. Then
$$\calI_{1,1}(p_n)\to\calI_{1,1}(p)\qd\text{as}\q n\to\ift.$$ 
\end{lem}
\begin{proof}
Let $\set{p_n}\subset(1,\ift)$ satisfy $p_n\to p\in(1,\ift]$. We fix any $\omg\in\calS_{1,1}^{cen}(p)$ and observe that $a_n:=\nrm{\omg}_{L^{p_n}(\domain)}\to\lnrm\omg p=1$ (due to $\omg\in L^1\cap L^\ift(\domain)$; Lemma~\ref{lem: uniform estimates}) and $\omg\in\calK_{1,a_n}(p_n)$. Then we obtain
\begin{equation}\label{eq:260403_1}
\calI_{1,1}(p)=E(\omg)\leq \calI_{1,a_n}(p_n)=\calI_{1,1}(p_n)\cdot a_n^{\beta_{p_n}},\qd\text{hence}\qd \liminf_{n\to\ift}\calI_{1,1}(p_n)\geq \calI_{1,1}(p),
\end{equation} using \eqref{eq:en_scaling} and the resulting convergence $\bt_{p_n}\to\bt_p$. 
\medskip

It remains to show
\begin{equation}\label{eq:260403_2}
\limsup_{n\to\ift}\calI_{1,1}(p_n)\leq\calI_{1,1}(p).
\end{equation}
We fix any sequence $\set{\omg_n}$ satisfying $\omg_n\in\calS_{1,1}^{cen}(p_n)$ and denote $\nrm{\omg_n}_{\lp{p}}=:b_n$.
\medskip

\noindent\textit{(Claim) We have $b_n\to1$ as $n\to\ift$.}
\medskip 

If $p\in(1,\ift)$, the convergence $b_n\to1$ follows directly by observing that
$$|b_n^p-1|\,\leq\, \int_\domain|\omg_n(\bfx)^p-\omg_n(\bfx)^{p_n}|\dd\bfx\to0,$$ where we used Lebesgue's dominated convergence theorem. Indeed, the integrand $|\omg_n^p-\omg_n^{p_n}|$ tends to $0$ by Lemma~\ref{lem: real sequence} (with Lemma~\ref{lem: uniform estimates}) and is bounded as
$$\begin{aligned}
\abs{\omg_n^p-\omg_n^{p_n}}\,&\leq\, \paren{\lnrm{\omg_n}\ift^{p}+\lnrm{\omg_n}\ift^{p_n}}\cdot \bfone_{\supp\omg_n}(\cdot)\\
&\lesssim C_\dlt^p\cdot\bfone_{B_\dlt}(\cdot)\in \lp{1},
\end{aligned}$$ where $C_\dlt>1$ is the constant $C(\dlt)>1$ in Lemma~\ref{lem: uniform estimates} and $B_\dlt:=\set{\bfx\in\domain:\abs{\bfx}<C_\dlt}$.
If $p=\ift,$ we first observe that
$$1=\nrm{\omg_n}_{L^{p_n}(\domain)}\leq|\supp\omg_n|^{1/p_n}\nrm{\omg_n}_{L^\ift(\domain)}\leq 
|B_\dlt|^{1/p_n}b_n\qd\imp\qd \liminf_{n\to\ift}b_n\geq1.$$ By \eqref{eq: EL} and \eqref{eq:mult}, we have
$$b_n=\nrm{\omg_n}_{L^\ift(\domain)}\leq \nrm{\psi[\omg_n]}_{L^\ift(\domain)}^{\f{1}{p_n-1}}\paren{\f{2p_n}{3p_n-2}\calI_{1,1}(p_n)}^{-\f{1}{p_n-1}},$$ where the energy $\calI_{1,1}(p_n)$ is bounded from below by \eqref{eq: uniform energy lower bound} and $\nrm{\psi[\omg_n]}_{L^\ift(\domain)}$ is bounded by \eqref{eq260408_5} and Lemma~\ref{lem: uniform estimates}. Thus, we conclude 
$$\limsup_{n\to\ift}b_n\leq1,$$ and this completes the proof of \textit{(Claim)}.
\medskip\medskip 

Using \textit{(Claim)} and $\omg_n\in\calK_{1,b_n}(p)$, we obtain \eqref{eq:260403_2} as
$$\calI_{1,1}(p_n)=E(\omg_n)\leq \calI_{1,b_n}(p)=\calI_{1,1}(p)\cdot b_n^{\beta_p}\qd\text{and so}\qd \limsup_{n\to\ift}\calI_{1,1}(p_n)\leq \calI_{1,1}(p).$$ This completes the proof.
\end{proof}

\subsection{Convergence of maximizers}

Using the energy continuity in Lemma~\ref{lem: energy convergence}, we now obtain subsequential convergence to a maximizer at the limiting exponent.

\begin{lem}\label{lem: strong convergence}
Let $\set{p_n}\subset(1,\ift)$ satisfy $p_n\to p\in(1,\ift]$, and let $\omg_n\in\calS_{1,1}^{cen}(p_n)$ for each $n$. After passing to a subsequence, there exists $\omg\in\calS_{1,1}^{cen}(p)$ such that the following hold.
\begin{enumerate}[label=(\roman*),ref=\roman*]
\item\label{item:convergence-finite} \textit{Finite limiting exponents:} if $p<\ift$, then
$$
\lnrm{x_2(\omg_n-\omg)}1
+\lnrm{\omg_n-\omg}p\longrightarrow0.
$$

\item\label{item:convergence-patch} \textit{Patch limit:} if $p=\ift$, then for every $1\leq r<\ift$, 
$$
\lnrm{x_2(\omg_n-\omg)}1
+\lnrm{\omg_n-\omg}r\longrightarrow0.
$$
\end{enumerate}
\end{lem} 
\begin{proof}
By Lemma~\ref{lem: energy convergence} and \textit{(Claim)} in its proof, the sequence $\set{\omg_n}$ satisfies
$$\lnrm{x_2\omg_n}1=1,\qd\lnrm{\omg_n}p\to1,\qd\text{and}\qd E(\omg_n)=\calI_{1,1}(p_n)\to\calI_{1,1}(p).$$ We may therefore apply \cite[Theorem~{5.2}]{ACJSW2026} to obtain a subsequence (still denoted by $\set{p_n}$ and $\set{\omg_n}$), a sequence $\set{y_n}\subset\bbR$, and a maximizer $\omg\in\calS_{1,1}^{cen}(p)$ satisfying
$\nrm{x_2(\omg_n(\cdot-y_n{e}_1)-\omg)}_{\lp{1}}\to0$ while 
$$\begin{cases}
\q p\in(1,\ift)&\imp\qd\omg_n(\cdot-y_n{e}_1)\to\omg\qd\text{in}\q \lp{p},\\
\q p=\ift&\imp\qd\omg_n(\cdot-y_n{e}_1)\weakto^*\omg \qd\text{in}\q
L^\ift(\domain).
\end{cases}$$\medskip

 It remains to show that we can replace $y_n$ by $0$. To this end, we establish the following two claims. Hereafter, we will use the relation
 $$\lnrm{\omg_n}{1}+\lnrm{\omg}{1}+\lnrm{\omg_n}\ift+\lnrm{\omg}\ift+\sup_{\bfx\in\supp\omg_n}\abs{\bfx}+\sup_{\bfx\in\supp\omg}\abs{\bfx}\q\lesssim_p\q1$$ without further comment, which follows from Lemma~\ref{lem: uniform estimates}.
\medskip

\noindent\textit{(Claim 1) We have $y_n\to0$ as $n\to\ift$.}\medskip

From $\lnrm{x_2\paren{\omg_n-\omg(\cdot+y_n{e}_1)}}1\to0$ and $\supp\omg_n\cup\supp\omg\subset\ol{\set{\bfx\in\bbR^2_+:|\bfx|<R_p}}$ for some constant $0<R_p<\ift$ depending only on $p\in(1,\ift]$ (by Lemma~\ref{lem: uniform estimates}), we infer that the sequence $\set{y_n}$ is bounded. Indeed, if $\abs{y_n}\to\ift$ along a subsequence, then $\supp\omg(\cdot+y_n{e}_1)$ is eventually disjoint from $\supp\omg_n$, and hence
$$\lnrm{x_2\paren{\omg_n-\omg(\cdot+y_n{e}_1)}}{1}
=\lnrm{x_2\omg_n}1+\lnrm{x_2\omg}1=2,$$
a contradiction. Passing to a further subsequence, suppose that $y_n\to y$. The continuity of horizontal translations in $L^1(\domain)$ gives
$$
\lnrm{x_2\paren{\omg(\cdot+y_n{e}_1)-\omg(\cdot+y{e}_1)}}1\to0,
$$
and therefore
$$
\lnrm{x_2\paren{\omg_n-\omg(\cdot+y{e}_1)}}1\to0.
$$
If $y\neq0$, the Steiner symmetry of $\omg_n$ and $\omg$ (see Theorem~\ref{thm: ACJSW}(ii)) gives a contradiction as follows: from the relation 
$$\nrm{x_2\omg(\cdot+y{e}_1)}_{L^1(\set{x_1\geq0})}\leftarrow
\nrm{x_2\omg_n}_{L^1(\set{x_1\geq0})}=
\nrm{x_2\omg_n}_{L^1(\set{x_1\leq0})}
\to\nrm{x_2\omg(\cdot+y{e}_1)}_{L^1(\set{x_1\leq0})},$$ we have
$$
\nrm{x_2\omg}_{L^1(\set{x_1\leq y})}
=\nrm{x_2\omg}_{L^1(\set{x_1\geq y})}
=\nrm{x_2\omg}_{L^1(\set{x_1\leq -y})}\qd\text{and hence}\qd \nrm{x_2\omg}_{L^1(\set{|x_1|\leq|y|})}=0.
$$ In view of the Steiner symmetry of $\omg$, we conclude $y=0$. This completes the proof of \textit{(Claim 1)}.\medskip\medskip

\noindent\textit{(Claim 2) We have $\q\lnrm{\omg_n-\omg_n(\cdot-y_n{e}_1)}{1}\lesssim_p \abs{y_n}.$}\medskip

Indeed, by putting $\eta_n:=\omg_n-\omg_n(\cdot-y_n{e}_1),$ we have
\begin{equation}\label{eq260409_1}
\begin{aligned}
\lnrm{\eta_n}{1}\,&\leq\,\paren{\sup_{\bfx\in\supp\omg_n} x_2}\cdot\paren{\sup_{x_2>0}\int_\bbR \abs{\eta_n(x_1,x_2)}\dd x_1}\\
&\lesssim_p\,{\sup_{x_2>0}\abs{H_n(x_2)\triangle\widehat H_n(x_2)}},\end{aligned}
\end{equation} where
$$H_n(x_2)=\set{(x_1,z):\, x_1\in\bbR,\,0<z<\omg_n(x_1,x_2)} 
\qd\text{and}\qd
\widehat H_n(x_2)=\set{(x_1+y_n,z):(x_1,z)\in H_n(x_2)}.$$
If the slice $\omg_n(\cdot,x_2)$ is zero, then
$H_n(x_2)=\widehat H_n(x_2)=\varnothing$, and there is nothing to prove.
Otherwise, the strict Steiner symmetry of $\psi[\omg_n]$ in
Lemma~\ref{lem: strict Steiner}, together with the Euler--Lagrange equation
\eqref{eq: EL}, implies that $x_1\mapsto\omg_n(x_1,x_2)$ is continuous
and strictly decreasing for $x_1>0$ wherever it is positive. Hence, its
restriction to that interval has an inverse, which we denote by
$$
x_1=\omg_n^{-1}(z,x_2),
\qquad 0<z<\omg_n(0,x_2).
$$
Accordingly,
$$H_n(x_2)=\set{(x_1,z):\,0<z<\omg_n(0,x_2),\,
|x_1|<\omg_n^{-1}(z,x_2)}.$$
Hence, the layer-cake representation gives
$$
\abs{H_n(x_2)\triangle\widehat H_n(x_2)}
=\ii0{\omg_n(0,x_2)}\paren{\int_{\calI_n}\dd x_1}\dd z,
$$
where
$$
\calI_n
=\paren{-\omg_n^{-1}(z,x_2),\omg_n^{-1}(z,x_2)}
\triangle
\paren{-\omg_n^{-1}(z,x_2)+y_n,
\omg_n^{-1}(z,x_2)+y_n}
$$
has length at most $2\abs{y_n}$. Therefore,
$$
\abs{H_n(x_2)\triangle\widehat H_n(x_2)}
\leq2\omg_n(0,x_2)\abs{y_n}
\leq2\lnrm{\omg_n}\ift\abs{y_n}.
$$
Plugging this into \eqref{eq260409_1} gives
$$\lnrm{\eta_n}1\,\lesssim_p\,\lnrm{\omg_n}\ift\abs{y_n}\,\lesssim_p\,\abs{y_n}.$$
This completes the proof of \textit{(Claim 2)}.\medskip

Using \textit{(Claim 1)} and \textit{(Claim 2)}, we have
$$\begin{aligned}\lnrm{x_2(\omg_n-\omg)}1\,&\leq\,\lnrm{x_2(\omg_n-\omg_n(\cdot-y_n{e}_1))}1+\lnrm{x_2(\omg_n(\cdot-y_n{e}_1)-\omg)}1\\
&\leq\,\paren{\sup_{\bfx\in\supp\omg_n} x_2}\lnrm{\omg_n-\omg_n(\cdot-y_n{e}_1)}1+\lnrm{x_2(\omg_n(\cdot-y_n{e}_1)-\omg)}1\\
&\lesssim_p |y_n|+\lnrm{x_2(\omg_n(\cdot-y_n{e}_1)-\omg)}1\to0
\end{aligned}$$ as desired. For the case of $p\in(1,\ift)$, we have $\omg_n\to\omg$ in $\lp p$ as 
$$\begin{aligned}
\lnrm{\omg_n-\omg}p\,&\leq\,
\lnrm{\omg_n-\omg_n(\cdot-y_n{e}_1)}p+
\lnrm{\omg_n(\cdot-y_n{e}_1)-\omg}p\\
&\leq\, \lnrm{\omg_n}\ift^{(p-1)/p}\lnrm{\omg_n-\omg_n(\cdot-y_n{e}_1)}1^{1/p}+\lnrm{\omg_n(\cdot-y_n{e}_1)-\omg}p\\
&\lesssim_p\,\lnrm{\omg_n-\omg_n(\cdot-y_n{e}_1)}1^{1/p}+\lnrm{\omg_n(\cdot-y_n{e}_1)-\omg}p\\
&\to0.
\end{aligned}$$
For the case $p=\ift,$ observe that the uniform support and $L^\ift$ bounds recorded above give
$$
\begin{aligned}
\lnrm{\omg_n-\omg}1
&\leq \nrm{\omg_n-\omg}_{L^1(\set{\bfx\in\domain:\,0<x_2<\eta})}
+\eta^{-1}\lnrm{x_2(\omg_n-\omg)}1\\
&\lesssim_p \eta+\eta^{-1}\lnrm{x_2(\omg_n-\omg)}1,
\end{aligned}
$$ for any $\eta\in(0,1)$. Since $\lnrm{x_2(\omg_n-\omg)}1\to0$, we first let $n\to\ift$ and then $\eta\downarrow0$ to obtain $\lnrm{\omg_n-\omg}1\to0$. Hence
$$
\lnrm{\omg_n-\omg}r^r\leq\lnrm{\omg_n-\omg}\ift^{r-1}\lnrm{\omg_n-\omg}1\to0.
$$
This holds for every $1\leq r<\ift$ along the same subsequence and completes the proof.
\end{proof}

We next strengthen the convergence in Lemma~\ref{lem: strong convergence} using stream function estimates and the Euler--Lagrange relation.

\begin{lem}\label{lem: stronger field convergence}
Let $\set{p_n}\subset(1,\ift)$ satisfy $p_n\to p\in(1,\ift]$, and let $\omg_n\in\calS_{1,1}^{cen}(p_n)$ for each $n$. After passing to a subsequence, there exists $\omg\in\calS_{1,1}^{cen}(p)$ such that
$$
\omg_n\to\omg\quad\text{in }L^r(\domain)\quad(1\leq r<\ift).
$$
If $p<\ift$, the uniform convergence on $\ol\domain$ holds. For every $0<\alp<1$, we have
\begin{equation}\label{eq: stronger stream convergence}
\psi[\omg_n]\to\psi[\omg]
\quad\text{in }C^{1,\alp}(\ol\domain).
\end{equation}
\end{lem}
\begin{proof}
By Lemma~\ref{lem: uniform estimates}, there is $R>0$ such that the supports of all vortices in $\calS_{1,1}^{cen}(p_n)\cup\calS_{1,1}^{cen}(p)$ lie in $B_R(0)$; their $L^\ift$ norms are also uniformly bounded. Choose a subsequence and a limiting maximizer $\omg$ as in Lemma~\ref{lem: strong convergence}, and put $\eta_n=\omg_n-\omg$. For finite $p$, Lemma~\ref{lem: strong convergence}(\ref{item:convergence-finite}) gives $\lnrm{\eta_n}p\to0$. The common support and $L^\ift$ bounds, together with H\"older's inequality, give
$$
\begin{cases}
\displaystyle
\lnrm{\eta_n}r\leq \Abs{B_R(0)\cap\domain}^{1/r-1/p}\lnrm{\eta_n}p\longrightarrow0,
&1\leq r\leq p,\\[2mm]
\displaystyle
\lnrm{\eta_n}r^r\leq\lnrm{\eta_n}\ift^{r-p}\lnrm{\eta_n}p^p\longrightarrow0,
&p<r<\ift.
\end{cases}
$$
Thus the same subsequence converges to $\omg$ in every finite $L^r$. For $p=\ift$, this convergence follows directly from Lemma~\ref{lem: strong convergence}(\ref{item:convergence-patch}).

Since the supports lie in $B_R(0)$, we have $\lnrm{x_2\eta_n}1\leq R\lnrm{\eta_n}1\to0$. Applying \eqref{eq260408_5}, which is \cite[(2.9) in Lemma~2.3]{ACJSW2026}, to $|\eta_n|$ gives
\begin{equation}\label{eq: compact source potential bound}
\lnrm{\psi[\eta_n]}\ift
\leq\lnrm{\psi[|\eta_n|]}\ift
\lesssim\lnrm{x_2\eta_n}1^{2/3}\lnrm{\eta_n}\ift^{1/3}\longrightarrow0.
\end{equation}
Applying the Biot--Savart law to the odd extension $\tld\eta_n$ of $\eta_n$, we have, for every $\rho>0$,
$$
\abs{\nb\psi[\eta_n](\bfx)}
\lesssim\paren{\int_{|\bfx-\bfy|<\rho}+\int_{|\bfx-\bfy|\geq\rho}}
\frac{\abs{\tld\eta_n(\bfy)}}{|\bfx-\bfy|}\,\dd\bfy\lesssim\rho\lnrm{\eta_n}\ift+\rho^{-1}\lnrm{\eta_n}1.
$$
Choosing $\rho=(\lnrm{\eta_n}1/\lnrm{\eta_n}\ift)^{1/2}$ when $\eta_n\not\equiv0$ gives
$$
\lnrm{\nb\psi[\eta_n]}\ift\lesssim\lnrm{\eta_n}1^{1/2}\lnrm{\eta_n}\ift^{1/2}\longrightarrow0.
$$
The uniform $L^1\cap L^\ift$ bound on $\eta_n$ also gives a uniform log-Lipschitz bound on $\nb\psi[\eta_n]$, hence a uniform $C^\beta(\ol\domain)$ bound for each $0<\beta<1$. For $0<\alp<\beta<1$, interpolation between the $L^\ift$ and $C^\beta$ norms gives
$$
\|\nb\psi[\eta_n]\|_{C^\alp(\ol\domain)}
\lesssim_{\alp,\beta}\lnrm{\nb\psi[\eta_n]}\ift^{1-\alp/\beta}
\|\nb\psi[\eta_n]\|_{C^\beta(\ol\domain)}^{\alp/\beta}\longrightarrow0.
$$
{
Together with \eqref{eq: compact source potential bound}, this proves \eqref{eq: stronger stream convergence}.

For finite $p$, Lemma~\ref{lem: energy convergence} and \eqref{eq:mult} give $W_{p_n}\to W_p$ and $\kpp_{p_n}\to\kpp_p>0$. The Euler--Lagrange relation \eqref{eq: EL} and the uniform convergence of the stream functions then imply uniform convergence of $\omg_n$ to $\omg$ on $\overline{B_R(0)\cap\domain}$. The common support bound extends this convergence to $\ol\domain$.
}
\end{proof}

\subsection{Convergence of the free boundaries}\label{subsec:free-boundary-convergence}
{
We now use Lemma~\ref{lem: stronger field convergence} to prove convergence of the free boundaries, including their endpoints on the horizontal axis. Here convergence of curves in $C^1$ means convergence of their local graph representations in $C^1$ on fixed coordinate intervals.

\begin{lem}\label{lem: free boundary convergence}
Let $\set{p_n}\subset(1,\ift)$ satisfy $p_n\to p\in(1,\ift]$, and let $\omg_n\in\calS_{1,1}^{cen}(p_n)$ for each $n$. Suppose that $\omg_n\to\omg\in\calS_{1,1}^{cen}(p)$ along a subsequence as in Lemma~\ref{lem: stronger field convergence}, and set $\Omg_n:=\set{\omg_n>0}$ and $\Omg:=\set{\omg>0}$.
Along the same subsequence, the free boundaries of $\Omg_n$ converge to that of $\Omg$ in $C^1$, including the endpoints on the horizontal axis. If $p=\ift$, then $\omg=\bfone_\Omg$ and $\omg_n\to1$ uniformly on every compact subset of $\Omg$.
\end{lem}
}
\begin{proof}
We work along the subsequence in the statement. Write $\Psi_n=\psi[\omg_n]-W_{p_n}x_2$ and $\Psi=\psi[\omg]-W_px_2$. Lemma~\ref{lem: energy convergence} and \eqref{eq:mult} give $W_{p_n}\to W_p$ and $\kpp_{p_n}\to\kpp_p>0$. By \eqref{eq: stronger stream convergence}, $\Psi_n\to\Psi$ in $C^1$ on compact subsets of $\ol\domain$.

We first prove that $\omg_n\to1$ uniformly on compact subsets of $\Omg$ when $p=\ift$. For each compact set $\Omg'\Subset\Omg$, we have $\min_{\Omg'}\Psi>0$ since $\Psi>0$ on $\Omg$. Thus $\Psi_n/\kpp_{p_n}\simeq_{\Omg'}1$ on $\Omg'$ for all large $n$. Since $1/(p_n-1)\to0$, the Euler--Lagrange relation \eqref{eq: EL} gives
$$
\omg_n=\left(\frac{\Psi_n}{\kpp_{p_n}}\right)^{1/(p_n-1)}\longrightarrow1
\qquad\text{uniformly on }{\Omg'}.
$$

We next prove Hausdorff convergence of the free boundaries for every $p\in(1,\ift]$. Let $l_n,R_n$ and $l,R$ be given by Lemma~\ref{lem: connected core all p}, and set
$$
\Gamma_n:=\ol{\rd\Omg_n\cap\domain},\qquad
\Gamma:=\ol{\rd\Omg\cap\domain}.
$$
Since $\Psi_n$ and $\Psi$ vanish on the horizontal axis, the quotients $\Psi_n/x_2$ and $\Psi/x_2$ have the continuous extensions
$$
\Phi_n(x_1,x_2):=\int_0^1\rd_{x_2}\Psi_n(x_1,t x_2)\,\dd t,
\qquad
\Phi(x_1,x_2):=\int_0^1\rd_{x_2}\Psi(x_1,t x_2)\,\dd t
\qquad(x_2\geq0).
$$
These integral representations and \eqref{eq: stronger stream convergence} give
$$
\nrm{\Phi_n-\Phi}_{L^\ift(\ol\domain)}
\leq\nrm{\rd_{x_2}\psi[\omg_n]-\rd_{x_2}\psi[\omg]}_{L^\ift(\ol\domain)}
+|W_{p_n}-W_p|\longrightarrow0.
$$
Note that $\Psi$ is harmonic and nonpositive on $\domain\setminus\ol\Omg$. If it vanished at a point there, the strong maximum principle would force it to vanish in a neighborhood, contradicting the strict horizontal monotonicity in Lemma~\ref{lem: strict Steiner}. Together with the trace characterization in Lemma~\ref{lem: lateral width}, this shows that $\set{\Phi=0}=\Gamma$ in $\ol\domain$; the same argument gives $\set{\Phi_n=0}=\Gamma_n$. The strict horizontal monotonicity, including at $x_2=0$, and \eqref{eq: vertical nondegeneracy at top} at $(0,R)$ show that $\Phi$ takes both signs arbitrarily close to every point of $\Gamma$ in $\ol\domain$.

For nonempty compact sets $A,B\subset\bbR^2$, the Hausdorff distance is defined by
$$
\operatorname{dist}(\bfx,B):=\inf_{\bfy\in B}|\bfx-\bfy|,\qquad
d_H(A,B):=\max\left\{
\sup_{\bfx\in A}\operatorname{dist}(\bfx,B),\quad
\sup_{\bfy\in B}\operatorname{dist}(\bfy,A)
\right\}.
$$
To prove $d_H(\Gamma_n,\Gamma)\to0$, we verify the two terms in this definition separately.

First, we claim that
$$
\sup_{\bfx\in\Gamma_n}\operatorname{dist}(\bfx,\Gamma)\longrightarrow0.
$$
Otherwise, the common support bound (see Lemma~\ref{lem: uniform estimates})  would give, along a subsequence, points $\bfx_n\in\Gamma_n$ with $\bfx_n\to\bfx\in\ol\domain$ and $\operatorname{dist}(\bfx_n,\Gamma)\geq\eps$ and $\operatorname{dist}(\bfx,\Gamma)\geq\eps$ for some $\eps>0$. However, $\Phi_n(\bfx_n)=0$ and uniform convergence give $\Phi(\bfx)=0$, so $\bfx\in\Gamma$, a contradiction.

For the reverse direction, we claim that
$$
\sup_{\bfx\in\Gamma}\operatorname{dist}(\bfx,\Gamma_n)\longrightarrow0.
$$
Otherwise, compactness of $\Gamma$ gives, along a subsequence, a point $\bfx\in\Gamma$ and $\eps>0$ such that $\operatorname{dist}(\bfx,\Gamma_n)\geq\eps$. By the sign change of $\Phi$ near every point of $\Gamma$ established above, choose fixed points $\bfy_+,\bfy_-\in B_{\eps/2}(\bfx)\cap\ol\domain$ such that
$$
\Phi(\bfy_+)>0>\Phi(\bfy_-).
$$
Uniform convergence $\Phi_n\to\Phi$ gives $\Phi_n(\bfy_+)>0>\Phi_n(\bfy_-)$ for all large $n$. The intermediate value theorem on the line segment joining $\bfy_+$ and $\bfy_-$ then gives a point $\bfz\in\Gamma_n\cap B_{\eps/2}(\bfx)$, contradicting $\operatorname{dist}(\bfx,\Gamma_n)\geq\eps$. This proves Hausdorff convergence of the free boundaries $d_H(\Gmm_n,\Gmm)\to0$. In particular, $R_n\to R$, since $|R_n-R|\leq d_H(\Gamma_n,\Gamma)$.

We now prove $C^1$ convergence of $\Gmm_n$ to $\Gmm$. In \textbf{Steps I and II}, we consider the part away from the horizontal axis, in $\bbR\times[\dlt,\ift)$ for $0<\dlt\ll R$, while \textbf{Step III} addresses the part near the horizontal axis. To represent the boundary $\Gmm_n$, we use the lateral width $x_1=l_n(x_2)$ on the right side and its inverse graph $x_2=h_n(x_1)$ near the top $(0,R)$, with corresponding limiting graphs $l$ and $h$ for $\Gmm$. 

{
\medskip\noindent\textbf{Step I: The top graphs.}
At the limiting top $(0,R)$, symmetry and \eqref{eq: vertical nondegeneracy at top} give $\rd_{x_1}\Psi(0,R)=0$ and $\rd_{x_2}\Psi(0,R)<0$. 
Since $R_n\to R$ and $\Psi_n\to\Psi$ in $C^1$, the implicit function theorem allows the inverse representations $x_2=h_n(x_1), h(x_1)$ on a common interval $x_1\in[-\eps,\eps]$, with $0<\eps\ll 1$ independent of $n$ for all sufficiently large $n$. Hausdorff convergence and continuity of $h$ then give $h_n\to h$ uniformly on $[-\eps,\eps]$. By the differentiated boundary identity 
$$
h_n'(x_1)=\frac{\rd_{x_1}\Psi_n(x_1,h_n(x_1))}{-\rd_{x_2}\Psi_n(x_1,h_n(x_1))},
$$ where the denominator is uniformly bounded away from zero by  
$$-\rd_{x_2}\Psi_n(x_1,h_n(x_1))\to 
-\rd_{x_2}\Psi(x_1,h(x_1))\simeq 
-\rd_{x_2}\Psi(0,R)>0 \quad \text{uniformly in } x_1\in[-\eps,\eps],$$ 
we have $h_n'\to h'$ uniformly on $[-\eps,\eps]$, proving $C^1$ convergence of the top graphs $h_n\to h$. 

\medskip\noindent\textbf{Step II: The lateral widths away from the bottom.}
Step I establishes $C^1$ convergence of $\Gmm_n$ on the top portion of $\Gamma$ represented by $h|_{[-\eps,\eps]}$. It remains to treat the lateral portions above height $\delta$. Choose a fixed $b$ with $h(\eps)<b<R$. Then $h_n(\eps)<b<R_n$ for all large $n$, so the lateral graphs over $[\delta,b]$ cover the remaining portions on the right and overlap the top graphs. Hausdorff convergence and continuity of $l$ give $l_n\to l$ uniformly on $[\delta,b]$. The differentiated boundary identity is
$$
l_n'(x_2)=\frac{\rd_{x_2}\Psi_n(l_n(x_2),x_2)}{-\rd_{x_1}\Psi_n(l_n(x_2),x_2)}.
$$
By Lemma~\ref{lem: strict Steiner}, the limiting denominator $-\rd_{x_1}\Psi$ is strictly positive on the compact graph $\set{(l(x_2),x_2):\delta\leq x_2\leq b}$. Hence the uniform convergence of $l_n$ and the $C^1$ convergence of $\Psi_n$ guarantee that the denominator is uniformly bounded away from zero for all large $n$. Since the numerators also converge uniformly, we have $l_n'\to l'$ uniformly on $[\delta,b]$. This proves $l_n\to l$ in $C^1([\delta,b])$. 

\medskip\noindent\textbf{Step III: The lateral widths near the bottom.}
Finally, we establish the convergence of the lateral widths including the horizontal axis. Hausdorff convergence and continuity of $l$ give $l_n\to l$ uniformly on $[0,b]$, so it remains to prove uniform convergence of $l_n'$ there. At the contacts $(\pm l(0),0)$, however, $\nb\Psi=0$ because of \eqref{eq: axial characterization of l0} and $\Psi(\cdot,0)=0$. We therefore use the boundary identity for $\Phi_n=\Psi_n/x_2$ near these points:
$$\Phi_n(l_n(x_2),x_2)=\Phi(l(x_2),x_2)=0\quad\text{for } x_2\in[0,b].$$ 
Step II essentially gives convergence of $l_n'$ on every compact subinterval of $(0,R)$. Since $l'$ is continuous at zero and $l_n'(0)=l'(0)=0$ by Lemmas~\ref{lem: orthogonal contact finite} and~\ref{lem: orthogonal contact infinity}, it suffices to show that the slopes remain uniformly small near $x_2=0$, namely,
\begin{equation}\label{40708_1}
l_n'(y_n)\longrightarrow l'(0)=0\qquad\text{for every }y_n\downarrow0.       
\end{equation}
Fix such a sequence. Hausdorff convergence gives $l_n(y_n)\to l(0)$, and differentiating $\Phi_n(l_n(y),y)=0$ gives
\begin{equation}\label{eq: contact slope quotient}
|l_n'(y_n)|=
\frac{|\rd_{x_2}\Phi_n(l_n(y_n),y_n)|}{-\rd_{x_1}\Phi_n(l_n(y_n),y_n)}.
\end{equation}
For finite $p$, we will show that the numerator tends to zero while the denominator stays bounded away from zero. For $p=\ift$, the numerator remains bounded and the denominator diverges.}

Both cases use the following bound for the numerator, which extends the patch bound in \cite[Lemma~4.4]{HT2025} to signed vorticities: for every $\eta\in L^\ift_c(\ol\domain)$, we have
\begin{equation}\label{eq: uniform vertical quotient derivative}
\nrm{\rd_{x_2}\left(\frac{\psi[\eta]}{x_2}\right)}_{L^\ift(\domain)}
\lesssim\lnrm{\eta}\ift,
\end{equation} which follows from the fact that the differentiated Green kernel has a uniformly bounded $L^1$ norm, with an $\calO(|\bfx-\bfy|^{-1})$ singularity and $\calO(|\bfy|^{-3})$ decay.

To estimate the denominator, we use a layer-cake representation with a nonnegative kernel: for $c>0$, let $l_{n,c}(x_2)$ be the half-width of $\set{\omg_n(\cdot,x_2)>c}$, with value zero for an empty set. Applying the horizontal integration in \eqref{conv:P-integral} to each superlevel set and then integrating in $c$ gives
\begin{equation}\label{eq: horizontal quotient layer cake}
-\rd_{x_1}\Phi_n(x_1,x_2)
=\int_0^\ift\int_0^\ift
\frac{G((x_1-l_{n,c}(t),x_2),(0,t))-G((x_1+l_{n,c}(t),x_2),(0,t))}{x_2}\,\dd t\,\dd c,
\end{equation}
and the integrand is nonnegative for $x_1>0$.
\begin{itemize}
\item[\textbf{(i)}] \textbf{Finite $p$ case.}
Applying \eqref{eq: uniform vertical quotient derivative} to $\eta=\omg_n-\omg$ and using Lemma~\ref{lem: stronger field convergence} gives
$$
\nrm{\rd_{x_2}\Phi_n-\rd_{x_2}\Phi}_{L^\ift(\domain)}
\lesssim\lnrm{\omg_n-\omg}\ift\longrightarrow0.
$$
The even $C^1$ extension of $\Phi$ in the proof of Lemma~\ref{lem: orthogonal contact finite} gives $\rd_{x_2}\Phi(l(0),0)=0$. Thus the numerator $|\rd_{x_2}\Phi_n(l_n(y_n),y_n)|$ in \eqref{eq: contact slope quotient} tends to zero.

It remains to show that the denominator in \eqref{eq: contact slope quotient} is bounded away from zero.
{
We use $l(R)=0<l(0)$ to choose a closed interval $I\Subset(0,R)$ of positive length near $R$ such that $l(t)<l(0)/2$ on $I$ (this choice ensures that $l_n(t)<l_n(y_n)$ throughout $I$ for all large $n$). Choose $d>0$ such that $Q:=[-d,d]\times I\Subset\Omg$. Uniform convergence $\omg_n\to\omg$ on $Q$ gives a fixed rectangular block below all the vorticity profiles:
$$
\omg,\,\omg_n\geq c_0\bfone_Q
\qquad\text{for all large }n.
$$
Here $c_0>0$ is independent of $n$. The block bound gives $d\leq l_{n,c}(x_2)\leq l_n(x_2)$ for $0<c<c_0$ and $x_2\in I$. Since $l(x_2)<l(0)/2$ on $I$, the uniform convergence $l_n\to l$ on $I$ and $l_n(y_n)\to l(0)$ further give $l_n(x_2)<l_n(y_n)$ for all large $n$.

In \eqref{eq: horizontal quotient layer cake}, we first restrict the $t$-integral from $(0,\ift)$ to $I$, keeping all levels $c>0$. This gives a lower bound. Rewriting the restricted contribution in terms of $\omg_n$, we obtain
$$
-\rd_{x_1}\Phi_n(l_n(y_n),y_n)\geq\frac1{y_n}\int_I\int_{-l_n(t)}^{l_n(t)}
\bigl[-\rd_{x_1}G((l_n(y_n),y_n),(y_1,t))\bigr]
\omg_n(y_1,t)\,\dd y_1\,\dd t.
$$
For $t\in I$ and $y_1\in[-l_n(t),l_n(t)]$, we have $y_1\leq l_n(t)<l_n(y_n)$, and the direct differentiation using \eqref{eq: half-plane Green function} gives positivity of this kernel.
We may therefore restrict the $y_1$-integral to $[-d,d]$ and use $\omg_n\geq c_0$ on $Q=[-d,d]\times I$ to obtain a further lower bound
}
$$
\begin{aligned}
-\rd_{x_1}\Phi_n(l_n(y_n),y_n)&\geq\frac{c_0}{y_n}\int_I\int_{-d}^{d}
\bigl[-\rd_{x_1}G((l_n(y_n),y_n),(y_1,t))\bigr]\,\dd y_1\,\dd t\\
&=-c_0\rd_{x_1}\left(\frac{\psi[\bfone_Q]}{x_2}\right)(l_n(y_n),y_n).
\end{aligned}
$$ which is the contribution of the fixed block evaluated at the point $(l_n(y_n),y_n)$, tending to $(l(0),0)$. Since $Q$ stays away from the horizontal axis, we may pass to the limit in its Green function integral. After integration in $y_1$ as in \eqref{conv:P-integral}, a direct calculation using \eqref{eq: half-plane Green function} shows that the right-hand side converges to
$$
\frac{c_0}{\pi}\int_I t\left(\frac1{(l(0)-d)^2+t^2}-\frac1{(l(0)+d)^2+t^2}\right)\,\dd t>0.
$$
Hence the denominator $-\rd_{x_1}\Phi_n(l_n(y_n),y_n)$ in \eqref{eq: contact slope quotient} is bounded below uniformly for all large $n$. Together with the vanishing numerator, this proves \eqref{40708_1}. \medskip

\item[\textbf{(ii)}] \textbf{Infinite $p$ case.}
Applying \eqref{eq: uniform vertical quotient derivative} to $\eta=\omg_n$ and using Lemma~\ref{lem: uniform estimates} gives
$$
|\rd_{x_2}\Phi_n(l_n(y_n),y_n)|\lesssim\lnrm{\omg_n}\ift\lesssim1.
$$
It remains to show that the denominator diverges. Note that
$$
l_{n,c}(t)\longrightarrow l(t)
\qquad(0<t<R,\ 0<c<1),
$$
since $\omg_n\to1$ uniformly on every compact subset of $\Omg$ and $l_{n,c}(t)\leq l_n(t)\to l(t)$. 

We now evaluate the integrand in \eqref{eq: horizontal quotient layer cake} at $(x_1,x_2)=(l_n(y_n),y_n)$. For each fixed $0<t<R$ and $0<c<1$, the limits $l_n(y_n)\to l(0)$, $y_n\to0$, and $l_{n,c}(t)\to l(t)$, together with a direct calculation from \eqref{eq: half-plane Green function}, give the pointwise limit
$$
\frac{t}{\pi}\left(\frac1{(l(0)-l(t))^2+t^2}-\frac1{(l(0)+l(t))^2+t^2}\right)\sim \f{1}{\pi t}\qquad(t\downarrow0).
$$ where we used $l(t)-l(0)=o(t)$ in Lemma~\ref{lem: orthogonal contact infinity}. Thus the displayed limit is not integrable near $t=0$. Applying Fatou's lemma to the nonnegative integrand in \eqref{eq: horizontal quotient layer cake} on $(0,1)\times(0,R)$ in the $(c,t)$ variables gives the divergence of the denominator. Together with the uniform bound for the numerator, this again proves \eqref{40708_1}.
\end{itemize}

\medskip
In both cases, the conclusion \eqref{40708_1} holds for every sequence $y_n\downarrow0$. This completes the proof of Lemma~\ref{lem: free boundary convergence}.
\end{proof}

\section{The point-vortex limit as \texorpdfstring{$p\downarrow1$}{p ↓ 1}}\label{sec:asymp}

We follow the argument of \cite[Section~7]{AW26}, using the half-plane Green function to obtain the sharp energy asymptotics and identify the limiting point-vortex dipole.
The proof of Theorem~\ref{thm:str_conv}(\ref{item:pvlim}) is completed in Section~\ref{sec:main-proofs}.

Throughout this section, we always consider $\omg_p \in \calS_{1, 1}^{cen}(p)$ unless otherwise stated.
For simplicity, we define
\[
\varepsilon := p-1, \quad \psi_p := \psi[\omega_p], \quad \Omega_p := \{ \omega_p > 0 \}, \quad M_p := \|\omega_p\|_1,
\]
and, for $f, g$ with $E(f), E(g)< \infty$, we denote
\[
E_{\rm int}(f,g) := \f12\iint_{\domain\times\domain} G(\bfx,\bfy)f(\bfx)g(\bfy)\,\dd\bfx\,\dd\bfy.
\]
Lastly, for finite measures $\varrho_n, \varrho$ on $X \in \{\ol\domain,\bbR^2\}$, we write
\[
\varrho_n \weakto \varrho \quad \Longleftrightarrow \quad \int_X \varphi\, \dd \varrho_n \to \int_X \varphi\, \dd \varrho, \quad \textrm{for all }\,\varphi \in C_b(X),
\]
where $C_b(X)$ denotes the space of bounded continuous functions on $X$.

The main result of this section is the following.

\begin{lem}\label{lem:p1_mass}
As $p\downarrow1$, we have
\[
(p-1)\calI_{1,1}(p) \to \frac{1}{16\pi e},\qquad
\|\omega_p\|_1 \to e^{-1/2},\quad W_p \to \frac{1}{4\pi e},
\]
and
\[
\omg_p \, \dd\bfx \weakto e^{-1/2} \delta_{(0,e^{1/2})}
\quad \text{on } \ol\domain.
\]
\end{lem}

To prove Lemma~\ref{lem:p1_mass}, we begin by introducing basic inequalities.

\begin{lem}\label{lem:p1_estimates}
\begin{enumerate}
    \item For $\bfx, \bfy \in \domain$, 
\begin{equation}\label{eq:p1_kernel}
\frac{G(\bfx,\bfy)}{x_2} \le \frac{1}{\pi} \min \left\{ \frac{1}{|\bfx - \bfy|}, \frac{y_2}{|\bfx - \bfy|^{2}} \right\}.
\end{equation}

\item For $f, g$ with finite energy, we have
\begin{equation}\label{eq:p1_int_1}
\left| E_{\rm int}(f,g) \right| \le \sqrt{E(f) E(g)}.
\end{equation}

\item If $d_0 := \dist(\supp f,\supp g) > 0$, then
\begin{equation}\label{eq:p1_int_2}
E_{\rm int}(f,g) \le \frac{\lnrm{x_2 f}1 \lnrm{x_2 g}1}{2\pi d_0^2}.
\end{equation}

\item For nonnegative $g\in L^1(\bbR^2)$ and $\lambda > 0$,
\begin{equation}\label{eq:p1_weak_potential}
\left|\left\{\bfx\in\bbR^2: \int_{\bbR^2}\frac{g(\bfy)}{|\bfx-\bfy|}\,\dd\bfy>\lambda \right\}\right| \le \frac{8\pi}{\lambda^2}\|g\|_1^2.
\end{equation}

\end{enumerate}
\end{lem}

\begin{proof}
\textit{(1)}
Let $d:= |\bfx - \bfy|$.
By \eqref{eq: half-plane Green function} and $\log(1+t) \le t$, we have
\[
4\pi G(\bfx,\bfy) = \log\left(1 + \frac{4x_2 y_2}{d^2}\right) \le \frac{4x_2 y_2}{d^2}.
\]
Since $y_2 \le x_2 + d$, we also have
\[
4\pi G(\bfx,\bfy) \le 2 \log\left(1 + \frac{2x_2}{d}\right) \le \frac{4x_2}{d}.
\]
This proves \eqref{eq:p1_kernel}.

\noindent \textit{(2)} \eqref{eq:p1_int_1} directly follows from the Cauchy--Schwarz inequality.

\noindent \textit{(3)}
If $d_0 > 0$, then \eqref{eq:p1_kernel} gives $G(\bfx,\bfy) \le x_2 y_2/(\pi d_0^2)$ on $\supp f \times \supp g$.
Integrating this bound yields \eqref{eq:p1_int_2}.

\noindent \textit{(4)} We may assume that $g \not\equiv 0$, and set $L := 2\|g\|_1/\lambda$.
For every $\bfx \in \bbR^2$, note that
\[
\int_{|\bfx-\bfy|\ge L}\frac{g(\bfy)}{|\bfx-\bfy|}\,\dd\bfy \le \frac{\|g\|_1}{L} = \frac{\lambda}{2}.
\]
This with  Chebyshev's inequality and Fubini's theorem yields
\begin{align*}
\left|\left\{\bfx:\int_{\bbR^2}\frac{g(\bfy)}{|\bfx - \bfy|} \, \dd\bfy > \lambda\right\}\right|
&\le \left|\left\{\bfx:\int_{|\bfx - \bfy| < L}\frac{g(\bfy)}{|\bfx - \bfy|} \, \dd\bfy > \frac{\lambda}{2}\right\}\right| \\
&\le \frac{2}{\lambda}\int_{\bbR^2}\int_{|\bfx - \bfy| < L}\frac{g(\bfy)}{|\bfx - \bfy|} \, \dd\bfy \, \dd\bfx \\
&= \frac{2}{\lambda}\|g\|_1 \int_{|\bfz| < L}\frac{\dd\bfz}{|\bfz|} = \frac{8\pi}{\lambda^2}\|g\|_1^2.
\end{align*}
\end{proof}

We also recall the sharp Hardy--Littlewood--Sobolev inequality \cite{LL2001}.
\begin{lem}
For $0 < s < 2$ and nonnegative $h \in L^{4/(4-s)}(\bbR^2)$, we have
\begin{equation}\label{eq:HLS}
\iint_{\bbR^2 \times \bbR^2} \frac{h(\bfx) h(\bfy)}{|\bfx - \bfy|^s} \, \dd\bfx \, \dd\bfy
\le C_s \|h\|_{L^{4/(4-s)}(\bbR^2)}^2, \quad C_s := \frac{\pi^{s/2}}{1 - s/2}.
\end{equation}
\end{lem}

\subsection{Sharp lower bound for \texorpdfstring{$\calI_{1,1}(p)$}{I(1,1)(p)}}

\begin{lem}\label{lem:p1_area}
There exist $p_0 \in (1, 4/3)$ and $A, w_0 >0$ such that
\begin{equation}\label{eq:areap1}
W_p \ge w_0 \quad \textrm{and} \quad |\Omega_p| \le A
\end{equation}
for $p \in (1, p_0)$.
Moreover,
\begin{equation}\label{eq:p1_low}
    \liminf_{p \downarrow 1} (p-1)\calI_{1, 1}(p) \ge \frac{1}{16\pi e}.
\end{equation}
\end{lem}

\begin{proof}
We first prove \eqref{eq:p1_low}.
We fix $R > 1$ and set
\[
a_p := \pi^{-1/2}R^{-p/(2\eps)}, \quad \eta_p:= R^{1/\eps}\bfone_{B_{a_p}((0,R))}.
\]
For $p$ sufficiently close to $1$, we have $\overline{B_{a_p}((0,R))} \subset \domain$ and  $\lnrm{\eta_p}1 = R^{-1}$,  $\lnrm{x_2\eta_p}1 = \lnrm{\eta_p}p = 1$.
By change of variables in \eqref{eq: half-plane Green function}, we see that
\[
E(\eta_p) = \f1{4\pi R^2} \log\f1{a_p} + O(1) = \f{p}{p-1} \f{\log R}{8\pi R^2} + O(1).
\]
Thus, \eqref{eq:p1_low} holds by taking $R = e^{1/2}$ in the above.
Since $W_p = 4\eps \calI_{1,1}(p)/(3p-2)$ from \eqref{eq:mult}, we obtain $W_p\ge w_0 > 0$ for $p$ close to $1$.

It remains to bound $|\Omega_p|$.
We fix a small $a \in (0,1)$ and decompose
$$
f := \omg_p \bfone_{\set{\omg_p\le a}},\quad g:= \omg_p - f.
$$
For any $L>0$, by splitting the integral at $|\bfx - \bfy| = L$ and using \eqref{eq:p1_kernel},
$$
\f{\psi[f](\bfx)}{x_2} \le 2 aL + \f1{\pi L^2}\int_\domain y_2f(\bfy)\,\dd\bfy \le 2aL + \f1{\pi L^2}.
$$
Taking $L=a^{-1/3}$, we obtain
$$
\left\|\f{\psi[f]}{x_2}\right\|_\infty\le 3a^{2/3}.
$$
Choose $a$ so that $3a^{2/3}<w_0/2$.
Since $\psi_p/x_2 > W_p$ on $\Omega_p$, it follows that
$$
\f{\psi[g]}{x_2} >  \frac{w_0}{2} \quad\text{on }\,\,\Omega_p.
$$
By the first bound in \eqref{eq:p1_kernel},
$$
\Omega_p \subset \left\{ \bfx:\int_\domain\f{g(\bfy)}{|\bfx-\bfy|}\,\dd\bfy> \f{\pi w_0}{2} \right\}.
$$
We extend $g$ by zero to $\bbR^2$.
Since
\[
\|g\|_1 \le a^{1-p}\int_\domain \omg_p^p\,\dd\bfx = a^{-\eps},
\]
we apply \eqref{eq:p1_weak_potential} with $\lambda=\pi w_0/2$ to obtain
\[
|\Omega_p| \le \frac{32}{\pi w_0^2}a^{-2\eps} \le \frac{32}{\pi w_0^2}a^{-2(p_0-1)}=:A.
\]
The lemma is proved.
\end{proof}

\subsection{Tightness and limiting measure}

\begin{lem}\label{lem:p1_cpt_0}
Let $p_k \to 1^+$ and $\omg_k \in \calS_{1,1}^{cen}(p_k)$, and write
$$
\varepsilon_k:=p_k-1,\quad I_k := \calI_{1,1}(p_k), \quad \dd\rho_k:=x_2 \omg_k\,\dd\bfx, \quad \dd\sigma_k := \omg_k^{p_k}\,\dd\bfx.
$$
There exist $c, C>0$ such that, for large $k$,
\begin{equation}\label{eq:p1_bdd}
c \le \lnrm{\omg_k}1 \le C, \quad c\le \eps_k I_k \le C.
\end{equation}
\end{lem}

\begin{proof}
   The Green's function satisfies
\[
G(\bfx,\bfy) \le \frac{1}{2\pi}\log_+\frac{1}{|\bfx-\bfy|} + \frac{x_2y_2}{\pi}, \quad \textrm{where }\,\, \log_+t := \max \{ \log t, 0 \}.
\]
Since
\[
\left\|\log_+\f1{|\cdot|}\right\|_{L^q(\bbR^2)} \lesssim  q \quad \textrm{for }\,\, q \ge 1,
\]
by H\"older's inequality we have
\[
I_k \le Cp_k'\lnrm{\omg_k}1 + C, \quad p_k':=\f{p_k}{p_k-1}.
\]
This with $\lnrm{ \omg_k }1 \le A^{\eps_k/p_k} $ and \eqref{eq:p1_low} yields \eqref{eq:p1_bdd}.
\end{proof}

\begin{lem}\label{lem:p1_cpt}
Under the same assumptions as in Lemma~\ref{lem:p1_cpt_0}, after passing to a subsequence, $\rho_k \weakto \rho$ and $\sigma_k \weakto \sigma$ for some positive measures $\rho, \sigma$ such that
\[
\rho(\ol\domain) = \sigma(\ol\domain) = 1, \quad \rho \le x_2 \sigma, \quad \sigma(\partial\domain) = 0.
\]
\end{lem}

\begin{proof}
We apply the concentration--compactness alternative \cite{Lions1984} to $\omega_k^{p_k}$.
For a measurable set $D$, the scaling identity and the formula for $\beta_p$ in \eqref{eq:en_scaling} give
\begin{equation}\label{eq:p1_restr_en}
E(\omg_k\bfone_D)\le I_k\sigma_k(D)^{\theta_k}, \quad \theta_k : =\f{\beta_{p_k}}{p_k} = \f2{3p_k-2}\to2,
\end{equation}
since $\lnrm{x_2\omg_k\bfone_D}1 \le 1$.

\medskip
\noindent\textit{Vanishing.}
Suppose that
$$
\delta_k := \sup_{\bfa\in\bbR^2}\sigma_k(B_2(\bfa))\to0.
$$
For $|\bfx-\bfy|<1$, we have $B_1(\bfx) \subset B_2(\bfx) \cap B_2(\bfy)$.
Hence
$$
\int_{\bbR^2} \bfone_{B_2(\bfa)}(\bfx)\bfone_{B_2(\bfa)}(\bfy)\,\dd\bfa = |B_2(\bfx)\cap B_2(\bfy)| \ge\pi\bfone_{\{|\bfx-\bfy|<1\}}.
$$
Also, by Fubini's theorem and $\sigma_k(\ol\domain)=1$,
$$
\begin{aligned}
\int_{\bbR^2}\sigma_k(B_2(\bfa))\,\dd\bfa =\int_\domain\omg_k(\bfx)^{p_k} \int_{\bbR^2}\bfone_{\{|\bfx-\bfa|<2\}}\,\dd\bfa\,\dd\bfx = 4\pi.
\end{aligned}
$$
By using these with \eqref{eq:p1_restr_en}, we obtain
$$
\begin{aligned}
\f12\iint_{\substack{\bfx,\bfy\in\domain\\|\bfx-\bfy|<1}} G(\bfx,\bfy)\omg_k(\bfx)\omg_k(\bfy)\,\dd\bfx\,\dd\bfy \le \f1\pi \int_{\bbR^2}E(\omg_k\bfone_{B_2(\bfa)})\,\dd\bfa \le &\f{I_k}\pi  \int_{\bbR^2}\sigma_k(B_2(\bfa))^{\theta_k}\,\dd\bfa\\
&\le\f{I_k}\pi\delta_k^{\theta_k-1} \int_{\bbR^2}\sigma_k(B_2(\bfa))\,\dd\bfa =4I_k\delta_k^{\theta_k-1}.
\end{aligned}
$$
For the remaining pairs,
$$
G(\bfx,\bfy) =\f1{4\pi}\log\left(1+\f{4x_2y_2}{|\bfx-\bfy|^2}\right)  \le\f{x_2y_2}\pi \quad\text{if }|\bfx-\bfy|\ge1.
$$
Therefore, 
$$
\f12\iint_{\substack{\bfx,\bfy\in\domain\\|\bfx-\bfy|\ge1}}
G(\bfx,\bfy)\omg_k(\bfx)\omg_k(\bfy)\,\dd\bfx\,\dd\bfy \le\f1{2\pi} \left(\int_\domain x_2\omg_k(\bfx)\,\dd\bfx\right)^2 =\f1{2\pi}.
$$
Since $\theta_k\to2$ and $I_k\to\ift$ by \eqref{eq:p1_bdd}, we conclude that
$$
1=\f{E(\omg_k)}{I_k} \le 4\delta_k^{\theta_k-1}+\f1{2\pi I_k}\to0,
$$
a contradiction.

\medskip
\noindent\textit{Dichotomy.}
Suppose that $\omg_k =  f_k +  g_k +  h_k$, where $f_k, g_k$ are restrictions to sets at distance $d_k \to \ift$, and
$$
b_{k,1}:=\lnrm{f_k}{p_k}^{p_k}\to\lambda,\quad b_{k,2}:=\lnrm{g_k}{p_k}^{p_k}\to1-\lambda,\quad b_{k,0}:=\lnrm{h_k}{p_k}^{p_k}\to0
$$
for some $0<\lambda < 1$.
By \eqref{eq:p1_restr_en},
$$
E(f_k)\le I_kb_{k,1}^{\theta_k},\quad E(g_k)\le I_kb_{k,2}^{\theta_k},\quad E(h_k)\le I_kb_{k,0}^{\theta_k}.
$$
Since $0\le f_k+g_k\le\omg_k$, we have $E(f_k+g_k)\le I_k$.
By \eqref{eq:p1_int_1} and \eqref{eq:p1_int_2},
$$
\begin{aligned}
E_{\rm int}(h_k,f_k+g_k) &\le\sqrt{E(h_k)E(f_k+g_k)} \le I_kb_{k,0}^{\theta_k/2},\\
E_{\rm int}(f_k,g_k) &\le\f{\lnrm{x_2f_k}1\lnrm{x_2g_k}1}{2\pi d_k^2} \le\f1{2\pi d_k^2}.
\end{aligned}
$$
Consequently, for any such decomposition with $d_k > 0$,
\begin{equation}\label{eq:p1_split_en}
1 \le b_{k,1}^{\theta_k} + b_{k,2}^{\theta_k} + b_{k,0}^{\theta_k} + 2b_{k,0}^{\theta_k/2} + \frac{1}{\pi d_k^2 I_k} \to \lambda^2 + (1-\lambda)^2 < 1 \quad \textrm{as }\,\, k \to \infty,
\end{equation}
where the last convergence is due to $\theta_k \to 2$, $d_k \to \infty$, and $I_k \to \infty$.
This is a contradiction.

\medskip
\noindent\textit{Tightness of $\sigma_k$.}
There are consequently centers $\bfa_k\in\ol\domain$ such that the following holds: for every $\eta>0$, there exists $R_\eta > 0$ with
\begin{equation}\label{eq:Reta}
\sigma_k(B_{R_\eta}(\bfa_k)^c)\le\eta \quad\text{for large }k.
\end{equation}
We show that $\{\bfa_k\}_k$ is bounded.
For any measurable $D$, by H\"older's inequality and the second inequality in \eqref{eq:areap1} of Lemma~\ref{lem:p1_area}, we have
\begin{equation}\label{eq:p1_transfer}
\int_{D \cap \domain} \omg_k \, \dd \bfx \le |D \cap \{\omg_k > 0\}|^{\eps_k / p_k} \sigma_k(D)^{1/p_k} \le A^{\eps_k / p_k} \sigma_k(D)^{1/p_k}.
\end{equation}
We fix $0< \eta < \min\{1/2, c/2\}$, where $c$ is the constant in \eqref{eq:p1_bdd}, and set $R:=R_\eta$ from \eqref{eq:Reta}.
Since $A^{\eps_k/p_k}\eta^{1/p_k}\to\eta$, for sufficiently large $k$, we may assume that
$$
\sigma_k(B_R(\bfa_k)) \ge 1 - \eta > 1/2, \quad \int_{B_R(\bfa_k) \cap \domain} \omg_k \, \dd \bfx \ge c-A^{\eps_k/p_k}\eta^{1/p_k}\ge c/2.
$$
We set $\bfa_k=(a_{k,1},a_{k,2})$.
Since the centered maximizer $\omega_k$ is even in $x_1$ and $\sigma_k(\ol\domain) \le 1$, it is not difficult to verify that $|a_{k,1}| < R$.
The impulse constraint also yields
$$
1 = \int_\domain x_2\omg_k(\bfx)\,\dd\bfx \ge (a_{k,2}-R)_+   \int_{B_R(\bfa_k) \cap \domain} \omg_k \, \dd \bfx\ge \frac{c}{2}(a_{k,2}-R)_+.
$$
Consequently, $|\bfa_k|\le C_0$ for some fixed $C_0$.
Since $\{\bfa_k\}$ is bounded, $\sigma_k$ is tight.

\medskip
\noindent\textit{Tightness of $\rho_k$ and weak limits.}
By \eqref{eq: half-plane Green function} and $|\bfx - \bfy^*| \le |\bfx - \bfy| + 2y_2$, we have
\[
2\pi G(\bfx,\bfy) \le \log_+\frac{1}{|\bfx - \bfy|} + 2y_2.
\]
Then by H\"older's inequality,
\[
\psi_{p_k}(\bfx) \le \frac{1}{\pi} + C p_k' \sigma_k(B_1(\bfx))^{1/p_k}.
\]
In particular, $\|\psi_{p_k}\|_\infty \le C/\eps_k$.
Since $W_{p_k} \ge w_0$ and $\kpp_{p_k} \ge c/\eps_k$, \eqref{eq: EL} implies $x_2 \le C/\eps_k$ on $\{\omg_k > 0\}$ and
\[
\omg_k(\bfx)^{\eps_k} \le C \left( \eps_k + \sigma_k(B_1(\bfx))^{1/p_k} \right).
\]
By tightness of $\sigma_k$, we can choose $L > 0$ so that the right-hand side is at most $1/2$ for $|\bfx| \ge L + 1$ and large $k$.
Then by the second inequality in \eqref{eq:areap1}, we obtain
\[
\rho_k(B_{L + 1}(0)^c) \le \frac{CA}{\eps_k} 2^{-1/\eps_k} \to 0.
\]
Thus, modulo subsequences, $\rho_k \weakto \rho$ and $\sigma_k \weakto \sigma$, where $\rho(\ol\domain) = \sigma(\ol\domain) = 1$.
For $0 \le F \in C_c(\ol\domain)$, by H\"older's inequality
\[
\int_{\ol\domain} F \, \dd\rho_k \le (A \|x_2 F\|_\infty)^{\eps_k/p_k} \left( \int_{\ol\domain} x_2 F \, \dd\sigma_k \right)^{1/p_k}.
\]
By letting $k \to \ift$, we prove $\rho \le x_2 \sigma$.

\medskip
\noindent\textit{No mass on the boundary, i.e. $\sigma(\rd\domain) = 0$.}
Set $b_0 := \sigma(\rd\domain)$.
Since $\rho \le x_2 \sigma$ and $\rho(\ol\domain) = 1$, we have $b_0 < 1$.
We may choose $s > 0$ such that $\sigma(\{ x_2 = s\}) = \sigma(\{ x_2 = 2s\}) = 0$, and set
\[
D_1 := \{x_2 \le s\}, \quad D_2 := \{x_2 \ge 2s\}, \quad D_0 := \{s < x_2 < 2s\}.
\]
Clearly, $\dist (D_1, D_2) \ge s$.
We now apply \eqref{eq:p1_split_en} with $b_{k,i}:=\sigma_k(D_i)$ and $s$ in place of $d_k$.
Since $\sigma_k(D_i)\to\sigma(D_i)$, by letting $k \to \ift$, we obtain
\[
1 \le \sigma(D_1)^2 + \sigma(D_2)^2 + \sigma(D_0)^2 + 2\sigma(D_0).
\]
Finally, in the limit $s \to 0$, we find $1 \le b_0^2 + (1-b_0)^2$, and then this proves $b_0=0$ since $b_0<1$.
\end{proof}

\subsection{Matching upper bound}

We keep the notation of Lemma~\ref{lem:p1_cpt} in the following two results.

\begin{lem}[Atomic energy]\label{lem:p1_loc_atom}
Let $0 \le  f_k \le \omg_k$ be supported in a fixed compact subset $K$ of $\ol\domain$, and suppose that
$$
\lnrm{f_k} 1 \to \Gamma, \quad \lnrm{f_k}{p_k}^{p_k} \to b.
$$
Then $0 \le \Gamma \le  b \le 1$, and
\begin{equation}\label{eq:p1_loc_atom_en}
\limsup_{k \to \ift} \eps_k E(f_k) \le \mathcal{E}(\Gamma, b), \quad \mathcal{E}(\Gamma,b) := \f{\Gamma^2}{8\pi} \log\f b\Gamma
\end{equation}
for $\Gamma>0$, with $\mathcal{E}(0,b):=0$.
Moreover,
\begin{equation}\label{eq:p1_atom_opti}
0 \le \mathcal{E}(\Gamma,b) \le \f{b^2}{16\pi e},
\end{equation}
and, for $b>0$, equality in the upper bound holds only when
$\Gamma = b e^{-1/2}$.
\end{lem}

\begin{proof}
We set
\[
m_k := \lnrm{f_k}1, \quad b_k := \lnrm{f_k}{p_k}^{p_k}.
\]
Note that by H\"older's inequality, 
\[
m_k \le A^{\eps_k/p_k}b_k^{1/p_k},
\]
and hence $\Gamma \le b$.
For $\bfx, \bfy \in \supp f_k \subset K$, we have $|\bfx - \bfy^*| \le C_K$, where $\bfy^*:=(y_1,-y_2)$.
Thus
\[
E(f_k) \le Cm_k^2 + \frac{1}{4\pi} \iint_{\domain\times\domain} \log\frac{1}{ |\bfx-\bfy| }f_k(\bfx)  f_k(\bfy)\,\dd\bfx\,\dd\bfy.
\]
We apply \eqref{eq:HLS} to the zero extension of $f_k$, choosing $s_k = 4 \eps_k/ p_k$ so that $ \frac{4}{4 - s_k} = p_k$.
Then
\[
\iint_{\domain \times \domain} \frac{f_k(\bfx) f_k(\bfy)}{|\bfx - \bfy|^{s_k}} \, \dd \bfx \, \dd \bfy \le C_{s_k} b_k^{2/p_k}, \quad C_{s_k} = \frac{\pi^{s_k/2}}{1 - s_k/2}.
\]
Therefore, for $m_k > 0$, Jensen's inequality with respect to the normalized density $f_k/m_k$ yields
\begin{align*}
\iint_{\domain \times \domain} \log \frac{1}{|\bfx - \bfy|} f_k(\bfx) f_k(\bfy) \, \dd \bfx \, \dd \bfy & \le \frac{m_k^2}{s_k} \log \left( \frac{1}{m_k^2} \iint_{\domain \times \domain} \frac{f_k(\bfx) f_k(\bfy)}{|\bfx - \bfy|^{s_k}} \, \dd \bfx \, \dd \bfy \right)\\
& \le \frac{m_k^2}{s_k} \left(  \log C_{s_k} + \log \frac{ b_k^{2/p_k}}{m_k^2} \right),    
\end{align*}
where $\log C_{s_k} = O(s_k)$.
Consequently,
\[
\eps_k E(f_k) \le \frac{m_k^2}{8\pi} \log b_k - \frac{p_km_k^2}{8\pi} \log m_k + C \eps_k m_k^2.
\]
If $\Gamma > 0$, passing to the limit yields \eqref{eq:p1_loc_atom_en}.
If $\Gamma = 0$, it is enough to show that $\eps_k E(f_k) \to \mathcal{E}(0, b) = 0$.
Since $b_k \le 1$, the above estimate shows
\[
0 \le \eps_kE(f_k) \le \frac{p_k m_k^2}{8\pi} \log \frac{1}{m_k} + C\eps_k m_k^2 \to 0,
\]
where we use $m_k \to 0$ and $m_k^2 \log(1/m_k) \to 0$.

Finally, by writing $\Gamma = b t$ for $b > 0$, we see \eqref{eq:p1_atom_opti} follows from the fact that
\[
\max_{0 \le t\le1} t^2\log\frac{1}{t} = \frac{1}{2e}
\]
can be attained only at $t = e^{-1/2}$.
\end{proof}

\begin{prop}\label{prop:p1_atom_upper}
Let $\rho, \sigma$ be weak limits obtained in Lemma~\ref{lem:p1_cpt}.
Let $\{\bfa_j\}$ be the set of atoms of $\sigma$.
For $\bfa_j = (a_j, R_j) \in \domain$, set
\[
m_j := \rho(\{\bfa_j\}), \quad b_j := \sigma(\{\bfa_j\}), \quad \Gamma_j := \frac{m_j}{R_j}.
\]
Then
\begin{equation}\label{eq:p1_atom_up}
\limsup_{k \to \ift} \eps_k I_k \le \sum_j \mathcal{E}(\Gamma_j, b_j).
\end{equation}
\end{prop}

\begin{proof}
\textit{(Step 1: Decomposition)}
Let us begin by separating finitely many large atoms from the remaining measure.
We first take nested compact sets $K_n \Subset \domain$ exhausting $\domain$ such that
\[
\rho(\rd K_n) = \sigma(\rd K_n) = 0, \quad \sigma(K_n^c) \to 0.
\]
We now fix $n \ge 1$, $\eta \in (0, 1)$, and define the finite set of indices
\[
J_{n}(\eta) := \{ j: \bfa_j \in K_n, \, \sigma(\{\bfa_j \}) = b_j > \eta \}.
\]
Choose $\tau > 0$ such that the closed balls $\overline{B_\tau(\bfa_j)}$, $j \in J_n(\eta)$, are pairwise disjoint and
\begin{equation}\label{eq:bdry}
\overline{B_\tau(\bfa_j)} \subset K_n^\circ, \quad \rho(\rd B_\tau(\bfa_j)) = \sigma(\rd B_\tau(\bfa_j)) = 0.
\end{equation}
We then decompose $\omega_k = f_k + g_k + h_k$, where
\begin{align*}
    f_{k,j} := \omg_k \bfone_{B_\tau(\bfa_j)}, \quad f_k := \sum_{j \in J_n(\eta)} f_{k,j},\\
g_k := \omg_k \bfone_{K_n \setminus \bigcup_{j \in J_n(\eta)} B_\tau(\bfa_j)}, \quad h_k := \omg_k \bfone_{K_n^c}.
\end{align*}

\mbox{}

\noindent \textit{(Step 2: Energy bound for $g_k$)}
We first bound the energy of the small atom part $g_k$ using the threshold $\eta$.
Since $\sigma(\partial K_n) = \sigma(\partial B_\tau(\bfa_j)) = 0$, we see $g_k^{p_k} \, \dd\bfx \weakto \sigma^0$, where
\[
\sigma^0 := \sigma \big|_{K_n \setminus \bigcup_{j \in J_n(\eta)} B_\tau(\bfa_j)}.
\]
Since $K_n$ is compact,
\[
\lim_{r \to 0} \sup_{\bfx \in K_n} \sigma^0(B_{3r}(\bfx)) = \sup_{\bfx \in K_n} \sigma^0(\{\bfx\}) \le \eta.
\]
For fixed $\zeta > 0$, we may choose $r > 0$ such that
\[
\sup_{\bfx \in K_n} \sigma^0 (B_{3r}(\bfx)) \le \eta + \zeta.
\]
Then we take finitely many `centers' $\bfx_i \in K_n$ such that
\[
|\bfx_i - \bfx_j| \ge r \quad \text{for } i \neq j, \quad K_n \subset \bigcup_i B_r(\bfx_i).
\]
For each $i$, choose $r_i \in (2r,3r)$ so that $B_i := B_{r_i}(\bfx_i)$ satisfies $\sigma^0(\rd B_i) = 0$.
Then $\sigma^0(B_i) \le \eta + \zeta$ and $\sum_i \bfone_{B_i} \le C$.
Since $r_i > 2r$, every pair $\bfy_1, \bfy_2 \in K_n$ with $|\bfy_1 - \bfy_2| < r$ must satisfy $\bfy_1, \bfy_2 \in B_i$ for some $i$.
Defining
\[
b_{k,i} := \lnrm{g_k \bfone_{B_i}}{p_k}^{p_k},
\]
we have
\[
\sum_i b_{k,i} \le C, \quad \limsup_{k \to \ift} \max_i b_{k,i} \le \eta + \zeta.
\]
We split $E(g_k)$ at distance $|\bfx - \bfy| = r$.
On $\{|\bfx - \bfy| < r \} $, \eqref{eq:p1_restr_en} implies
\begin{align*}
\frac{1}{2} \iint_{\substack{\bfx, \bfy \in \domain\\|\bfx - \bfy| < r}} G(\bfx, \bfy) g_k(\bfx) g_k(\bfy) \, \dd \bfx \, \dd \bfy \le \sum_i E(g_k \bfone_{B_i}) \le I_k \left( \max_i b_{k,i} \right)^{\theta_k - 1} \sum_i b_{k,i}.
\end{align*}
On the other hand, from the impulse constraint with $G(\bfx, \bfy) \lesssim x_2y_2|\bfx - \bfy|^{-2}$, we have
\[
\frac{1}{2} \iint_{\substack{\bfx, \bfy \in \domain\\|\bfx - \bfy| \ge r}} G(\bfx, \bfy) g_k(\bfx) g_k(\bfy) \, \dd \bfx \, \dd \bfy \lesssim r^{-2}.
\]
Hence, multiplying by $\eps_k$, taking $k \to \ift$, and then $\zeta \to 0$, we obtain
\[
\limsup_{k \to \ift} \eps_k E(g_k) \le C \eta.
\]
Here and below, $C$ is independent of $n, \eta, \tau$.

\mbox{}

\noindent \textit{(Step 3: Remaining terms)}
First, note that
\[
E(h_k) \le I_k \sigma_k(K_n^c)^{\theta_k}
\]
by \eqref{eq:p1_restr_en}.
Since $\sigma_k(K_n^c) \to \sigma(K_n^c)$ ($\sigma(\rd K_n) = 0$), 
\[
\limsup_{k \to \ift} \eps_k E(h_k) \le C \sigma(K_n^c)^2.
\]
On the other hand, from \eqref{eq:p1_int_2} and $\supp f_{k, i} \cap \supp f_{k, j} = \emptyset$, $i \neq j$, we see
\[
\eps_k E_{\rm int}(f_{k,i}, f_{k,j}) \to 0 \quad \text{for } i \neq j.
\]
Moreover, by \eqref{eq:p1_int_1},
\begin{align*}
\limsup_{k \to \ift} \eps_k E_{\rm int}(f_k, g_k) &\le C \sqrt{\eta},\\
\limsup_{k \to \ift} \eps_k E_{\rm int}(h_k, f_k + g_k) &\le C \sigma(K_n^c).
\end{align*}
We therefore verify that
\[
\limsup_{k \to \ift} \eps_k I_k \le \sum_{j \in J_n(\eta)} \limsup_{k \to \ift} \eps_k E(f_{k,j}) + C \left( \sqrt{\eta} + \sigma(K_n^c) \right).
\]

\mbox{}

\noindent \textit{(Step 4: Atomic energy bound)}
Since $\overline{B_\tau(\bfa_j)} \subset \domain$, by weak convergence together with \eqref{eq:bdry}, we deduce
\begin{align*}
\lnrm{f_{k,j}}1 = \int_{B_\tau(\bfa_j)} \frac{1}{x_2} \, \dd\rho_k &\to \int_{B_\tau(\bfa_j)} \frac{1}{x_2} \, \dd\rho,\\
\lnrm{f_{k,j}}{p_k}^{p_k} &\to \sigma(B_\tau(\bfa_j)).
\end{align*}
By Lemma~\ref{lem:p1_loc_atom},
\[
\limsup_{k \to \ift} \eps_k E(f_{k,j}) \le \mathcal{E} \left( \int_{B_\tau(\bfa_j)} \frac{1}{x_2}  \dd\rho, \quad \sigma(B_\tau(\bfa_j)) \right).
\]
Observe that, as $\tau \to 0$, $\int_{B_\tau(\bfa_j)} \frac{1}{x_2}  \dd\rho \to \Gamma_j$ and $\sigma(B_\tau(\bfa_j)) \to b_j$.
Thus we obtain
\[
\limsup_{k \to \ift} \eps_k I_k \le \sum_{j \in J_n(\eta)} \mathcal{E}(\Gamma_j, b_j) + C \left( \sqrt{\eta} + \sigma(K_n^c) \right).
\]
Finally, by letting $\eta \to 0$, and then $n \to \infty$, we prove \eqref{eq:p1_atom_up}.
\end{proof}

We are now ready to prove the main result of this section.

\begin{proof}[Proof of Lemma~\ref{lem:p1_mass}]
We fix an arbitrary sequence $p_k \to 1^+$, and let $\omega_k := \omega_{p_k}$.
Up to a subsequence, we may take the weak limits $\rho$ and $\sigma$ given by Lemma~\ref{lem:p1_cpt}.
By combining \eqref{eq:p1_low}, \eqref{eq:p1_atom_up}, and \eqref{eq:p1_atom_opti}, we see
\begin{align*}
 \frac{1}{16\pi e} \le \liminf_{k \to \ift} \eps_k I_k \le \limsup_{k \to \ift} \eps_k I_k
 \le \sum_j \mathcal{E}(\Gamma_j, b_j) \le \frac{1}{16\pi e} \sum_j b_j^2 \le \frac{1}{16\pi e},
\end{align*}
that is, equality holds throughout the above inequalities.
Since $\sum_j b_j \le 1$ and $\sum_j b_j^2 = 1$, it is not difficult to see that there exists a $j_0$ such that $b_{j_0} = 1$.
Moreover, the equality 
\[
\mathcal{E}(\Gamma_{j_0}, b_{j_0}) = \frac{1}{16\pi e}
\]
then yields $\Gamma_{j_0} = e^{-1/2}$ by the last assertion in Lemma~\ref{lem:p1_loc_atom}.

Since $b_{j_0} = 1$, we have $\sigma = \delta_{\bfa_{j_0}}$.
Then from the relation $\rho \le x_2 \sigma$ in Lemma~\ref{lem:p1_cpt}, we see
\begin{equation}\label{eq:p1_atom_meas}
\rho = \sigma = \delta_{\bfa_{j_0}}.
\end{equation}
Since the centered maximizer $\omega_k$ is even in $x_1$, this yields $\bfa_{j_0} = (0,R_{j_0})$.
Since $m_{j_0} = 1$, we have
\[
R_{j_0} = \frac{m_{j_0}}{\Gamma_{j_0}} = e^{1/2}.
\]
We fix an open ball $B$ centered at $\bfa_{j_0}$ such that $\overline B \subset \domain$.
For $F \in C_b(\ol\domain)$, we verify
\begin{align*}
\int_B F \omg_k \, \dd\bfx = \int_B \frac{F}{x_2} \, \dd\rho_k &\to e^{-1/2} F(0,e^{1/2}),\\
\int_{\domain \setminus B} \omg_k \, \dd\bfx &\le A^{\eps_k/p_k} \sigma_k(B^c)^{1/p_k} \to 0,
\end{align*}
where the second line follows from \eqref{eq:p1_transfer}.
Together with \eqref{eq:p1_atom_meas}, this proves both measure convergences along the subsequence. Testing the first one with $F = 1$ yields $M_{p_k} \to e^{-1/2}$.
Since every sequence $p_k \to 1^+$ has such a subsequence, both measure convergences hold as $p \downarrow 1$, and
\begin{equation}\label{eq:p1_en_mass}
(p - 1) \calI_{1,1}(p) \to \frac{1}{16\pi e}, \quad M_p \to e^{-1/2}.
\end{equation}
Finally, \eqref{eq:mult} implies  $W_p =  4 (3p-2)^{-1} (p - 1) \calI_{1,1}(p) \to (4\pi e)^{-1}$.
\end{proof}

\section{Proofs of the main results}\label{sec:main-proofs}
We assemble the results of Sections~\ref{sec:preliminaries}--\ref{sec:asymp} to prove Theorems~\ref{thm: main}--\ref{thm:str_conv} in the order stated.

\begin{proof}[Proof of Theorem~\ref{thm: main}]
Fix $1<p\leq\ift$ and $\omg\in\calS_{1,1}^{cen}(p)$. Lemmas~\ref{lem: lateral width} and~\ref{lem: connected core all p} give $R\in(0,\ift)$ and $l\in C([0,R])\cap C^1((0,R))$ with the stated positivity, endpoint values, and description of $\Omg$. They also give contractibility of $\Omg$. Lemmas~\ref{lem: orthogonal contact finite} and~\ref{lem: orthogonal contact infinity} extend the $C^1$ regularity of $l$ to $x_2=0$, proving part~(\ref{item:core-shape}).

For $2<p\leq\ift$, Lemma~\ref{lem: strict decrease of lateral width} gives $l'<0$ on $(0,R)$, which is part~(\ref{item:core-monotonicity}). Lemma~\ref{lem: quadratic opening at the top} proves the quadratic tangency and the comparisons in part~(\ref{item:core-top}). Finally, Lemmas~\ref{lem: orthogonal contact finite} and~\ref{lem: orthogonal contact infinity} give $l'(0)=0$ and, respectively, the H\"older regularity for finite $p$ and the logarithmic estimates for $p=\ift$ in part~(\ref{item:core-contact}).
\end{proof}

\begin{proof}[Proof of Theorem~\ref{conv:thm}]
Lemma~\ref{conv:estimates} gives local $C^{2,\alp}$ regularity of $\rd\Omg\cap\domain$ for every $0<\alp<1$. Lemma~\ref{lem:patch-convexity} gives $l''<0$ on $(0,R)$, convexity of $\Omg$ and $\ol\Omg$, and strictly positive curvature of the free boundary, including at $(0,R)$. These are all the asserted conclusions.
\end{proof}

\begin{proof}[Proof of Theorem~\ref{thm:vor_dist}]
The strict Steiner symmetry assertion follows from Lemma~\ref{lem: lateral width}. For $2<p<\ift$, part~(\ref{item:vorticity-vertical}) follows from Lemma~\ref{lem: strict decrease of lateral width}, and parts~(\ref{item:vorticity-superlevels})--(\ref{item:vorticity-boundary}) follow from Lemma~\ref{lem: positive superlevel geometry}.
\end{proof}

\begin{proof}[Proof of Theorem~\ref{thm:str_conv}]
The continuity of $\calI_{1,1}(p)$ follows from Lemma~\ref{lem: energy convergence}, and its asymptotic behavior as $p\downarrow1$ follows from Lemma~\ref{lem:p1_mass}. The common support bound in part~(\ref{item:parameter-strong}) follows from Lemma~\ref{lem: uniform estimates}, and the subsequential convergence follows from Lemma~\ref{lem: stronger field convergence}. When $p=2$, Theorem~\ref{thm: ACJSW}(i) gives $\calS_{1,1}^{cen}(2)=\set{\omg_L|_\domain}$. Every subsequence therefore has a further subsequence converging uniformly on $B$ to $\omg_L$, which proves uniform convergence of the full sequence.

Applying Lemma~\ref{lem: free boundary convergence} to the subsequence and limiting maximizer in part~(\ref{item:parameter-strong}) gives the free-boundary convergence in part~(\ref{item:parameter-geometry}) and, when $p=\ift$, the local uniform convergence $\omg_n\to1$ asserted in part~(\ref{item:parameter-strong}). Part~(\ref{item:pvlim}) follows from the measure convergence in Lemma~\ref{lem:p1_mass}.
\end{proof}

\section{Numerical simulations}
\label{sec:numer}

{
We numerically approximate the Sadovskii vortices by \textbf{projected energy
ascent}, using the core geometry and vorticity symmetry established in
Theorems~\ref{thm: main} and~\ref{thm:vor_dist}
to guide the computation. We first test the method against the
Lamb--Chaplygin dipole, then compute finite-$p$ vortices and compare
the variational patch with the patch obtained by the iteration of Huang--Tong.
Section~\ref{subsec:numerical-endpoint-limits} brings together the computations
for the two endpoint limits. We outline the method below and give the
details in Appendix~\ref{app:num-scheme}.

\medskip\paragraph{Objective function and constraints.}
By Theorem~\ref{thm: ACJSW}(ii), each vortex
$\omg\in\calS_{1,1}^{cen}(p)$ is Steiner symmetric in $x_1$.
For finite $p$, Theorem~\ref{thm:vor_dist} gives strict decrease in
$|x_1|$ within the core. Combining Steiner symmetry with the layer-cake
representation gives
$$\set{\omg(\cdot,s)>c}=\paren{-l_c(s),l_c(s)},\qquad c\geq0,\,s>0,$$  where $l_c(s)$ is the horizontal
half-width. We can write the energy in terms of $l_c(s)$. Carrying out the integrations in
$x_1$ and $y_1$ removes the logarithmic singularity and gives the
explicit kernel \eqref{eq:num-scheme-kernel}, which remains continuous
when the two vertical coordinates coincide. For finite $p$, the
normalization constraints are linear in $l_c(s)$, as seen in their
discrete form \eqref{eq:num-scheme-normalizations}, so they can be
enforced directly in the projection. Appendix~\ref{app:num-scheme-energy}
gives the discretization and the resulting energy \eqref{eq:num-scheme-energy}.
}

\medskip\paragraph{Projection and EL correction.}
The uniform estimates in Lemma~\ref{lem: uniform estimates} motivate
restricting the admissible class to bounded ranges of $s$, $c$, and
$l_c(s)$. After each step toward larger energy $E(\omg)$, we adjust the computed
curves to satisfy the normalization constraints and remain within these
ranges. This adjustment is the width projection \eqref{eq:num-width-projection}
in Appendix~\ref{app:num-scheme-projection}.

For finite $p$, irregularities in the level curves near $\omg=0$ may persist after
projection while having little effect on the energy or normalization
constraints. We use the Euler--Lagrange relation
\eqref{eq: EL} to help reduce these irregularities through the map
\begin{equation}\label{eq:num-el-map}
\omg\longmapsto \kpp^{-1/(p-1)}
\bigl(\psi[\omg]-Wx_2\bigr)_+^{1/(p-1)}.
\end{equation}
Following the multiplier formulas \eqref{eq:mult} obtained from
the Pohozaev identities, we use the numerical approximations
\[
W=\frac{4p-4}{3p-2}E_h,\qquad
\kpp=\frac{2p}{3p-2}E_h,
\]
where $E_h$ is the
discrete energy of the input vorticity at each application of the map.
We call the correction based on this map the \textbf{EL correction}.
Reconstructing the level curves from the smoother relative stream
function $\psi[\omg]-Wx_2$ helps resolve their behavior near the free
boundary. Sections~\ref{app:num-scheme-el-correction}
and~\ref{app:num-scheme-final} of Appendix~\ref{app:num-scheme} describe the correction during iteration
and the final reconstruction, respectively.

\subsection{Lamb--Chaplygin dipole (\texorpdfstring{$p=2$}{p = 2})}
\label{subsec:numerical-lamb}

By Theorem~\ref{thm: ACJSW}(i), the unique maximizer in
$\calS_{1,1}^{cen}(2)$ is the Lamb--Chaplygin dipole $\omg_L$, normalized by
$\|x_2\omg_L\|_{L^1(\domain)}=\|\omg_L\|_{L^2(\domain)}=1$.
We use the explicit formula \eqref{eq:num-exact-lamb} for $\omg_L$ to
measure the error without prescribing the shape of the iterates.

\subsubsection{Pure energy maximization without EL correction}
Here $N_s=256$ and $N_c=256$ count the equal subintervals in the vertical variable
$s\in[0,2.2]$ and the vorticity level $c\in[0,1.5]$, respectively. We start with the initial guess
\eqref{eq:num-p2-input}, shown in 
Figure~\ref{fig:num-p2-pure-input}:\par
\begingroup
\setlength{\intextsep}{6pt}
\begin{figure}[!ht]
\centering
\captionsetup{skip=4pt}
\includegraphics[width=0.45\linewidth,trim={0 0 0 14bp},clip]{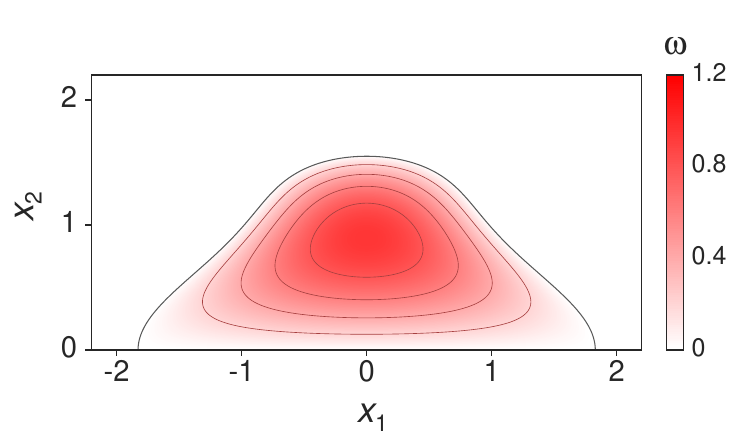}
\caption{The initial guess $\omg_{\rm ini}$ in
\eqref{eq:num-p2-input}.}
\label{fig:num-p2-pure-input}
\end{figure}
\endgroup

\noindent We write $L^{\rm fin}=(L_{i,k}^{\rm fin})$ for
the values at the last iteration and $\omg_{\rm fin}$ for the vorticity
obtained from them. Figure~\ref{fig:num-p2-pure} shows $\omg_{\rm fin}$ after $240$ iterations. We compare $\omg_{\rm fin}$ with the normalized Lamb--Chaplygin dipole $\omg_L$ through the
$L^2$ error $\|\omg_{\rm fin}-\omg_L\|_{L^2(\domain)}$, which decreases from
$1.4094\times10^{-2}$ after $60$ iterations to $3.3480\times10^{-3}$
after $240$ iterations.
\textbf{Pure energy maximization gives an accurate approximation of the
Lamb--Chaplygin dipole without EL correction.}

\begin{figure}
\centering
\begin{subfigure}[b]{0.46\textwidth}
\centering
\includegraphics[width=\linewidth]{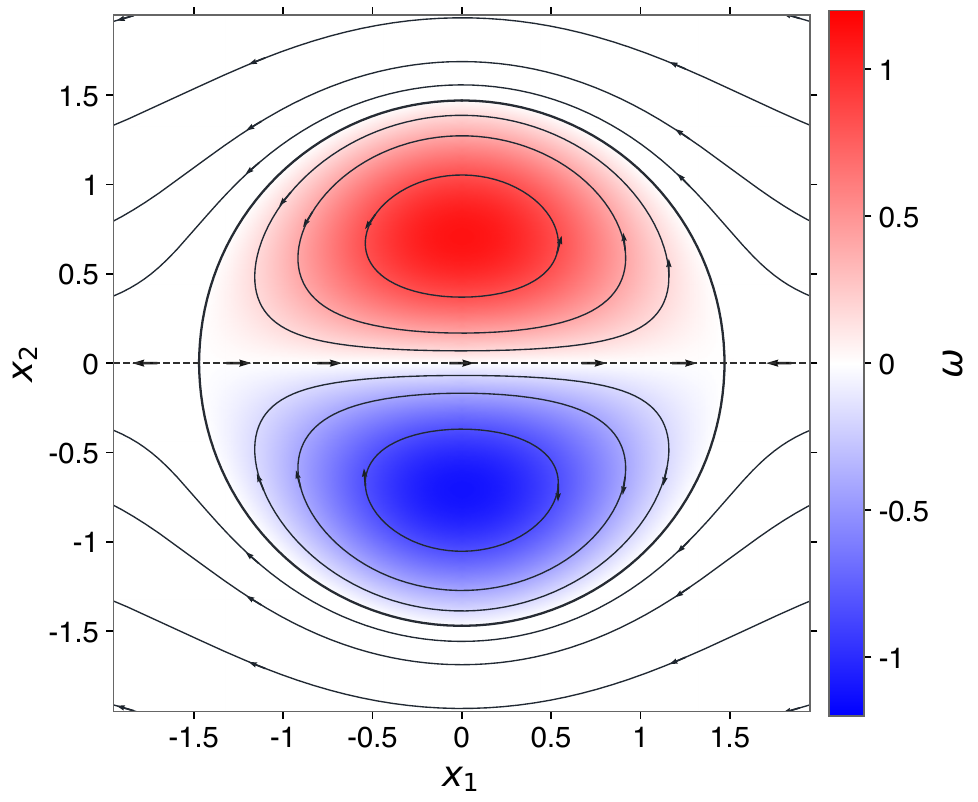}
\caption{Vorticity and relative streamlines.}
\end{subfigure}\hfill
\begin{subfigure}[b]{0.52\textwidth}
\centering
\includegraphics[width=\linewidth]{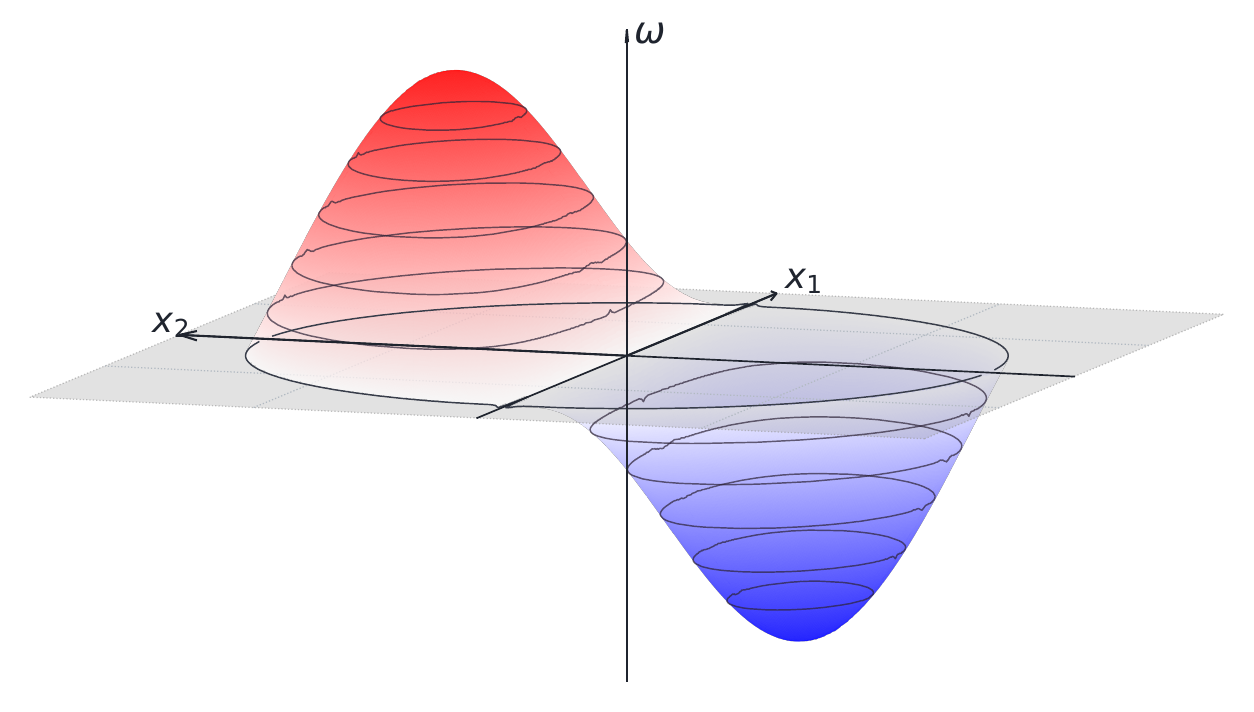}
\caption{Vorticity surface and relative streamlines.}
\end{subfigure}
\caption{Vorticity $\omg_{\rm fin}$ after $240$ iterations of pure
energy ascent. Relative streamlines are level curves of the computed
relative stream function $\psi[\omg_{\rm fin}]-W_{\rm fin}x_2$,
where $W_{\rm fin}=E_h(L^{\rm fin})$.
In (b), the streamlines are projected vertically onto the vorticity surface.}
\label{fig:num-p2-pure}
\end{figure}

\subsubsection{EL-assisted iteration and final reconstruction}
During EL-assisted iteration, we apply the EL map \eqref{eq:num-el-map}
after each projected energy step, extract the resulting superlevel widths,
and project them onto the constraints. We take a weighted average of
these projected EL widths and those from the immediately preceding
projected energy step, reducing the EL weight as needed to keep the
energy nondecreasing between iterations; see \eqref{eq:num-el-relaxation}
in Appendix~\ref{app:num-scheme-el-correction}.
For the final reconstruction \eqref{eq:num-final-el}, we apply the EL map
once to the last iterate and use the resulting vorticity directly,
without converting it back to widths or projecting it again.

\textbf{In these tests, EL-assisted iteration reaches comparable accuracy
in fewer iterations, while the final EL reconstruction further reduces
the error.} On the same grid and from the same initial guess, $60$ EL-assisted
iterations and $240$ pure energy iterations give nearly equal $L^2$
errors before reconstruction. Applying the final EL map reduces both
errors to below $3\times10^{-4}$; see Table~\ref{tab:num-p2-methods} below.
\begin{table}[H] 
\centering
{\small
\begin{tabular}{lrrr}
\hline
Method & Iterations & $\|\omg_{\rm fin}-\omg_L\|_2$ & $\|\omg_{\rm fin}^{\rm EL}-\omg_L\|_2$\\
\hline
Pure energy ascent & 60 & $1.4094\times10^{-2}$ & ---\\
Pure energy ascent & 240 & $3.3480\times10^{-3}$ & $1.4322\times10^{-4}$\\
EL-assisted ascent & 60 & $3.1802\times10^{-3}$ & $2.7809\times10^{-4}$\\
\hline
\end{tabular}\par}
\caption{Comparison of pure energy maximization and EL-assisted iteration
on the $256\times256$ grid, with the same initial guess \eqref{eq:num-p2-input}.}
\label{tab:num-p2-methods}
\end{table}

\noindent At the scale shown in Figure~\ref{fig:num-p2-pure}, the final EL
reconstruction after $60$ EL-assisted iterations is visually almost
indistinguishable from the pure energy result. With $240$ EL-assisted iterations on a finer $384\times384$ grid and the
same initial guess \eqref{eq:num-p2-input}, the final EL reconstruction
has a smaller $L^2$ error of $2.9267\times10^{-5}$.

\subsubsection{Dependence on the initial guess}
We also test three other initial guesses, one with wider support, one with
taller support, and a tent profile, as given in
\eqref{eq:num-p2-additional-inputs}.
Figure~\ref{fig:num-p2-initial} compares the four initial guesses with
their final EL reconstructions. After $60$ EL-assisted iterations and the final reconstruction, all four
$L^2$ errors relative to the Lamb--Chaplygin dipole are below $3.1\times10^{-4}$.
\textbf{The final EL reconstructions are robust to the choice of initial guess
among the four profiles tested.}

\begin{figure}
\centering
\includegraphics[width=\textwidth]{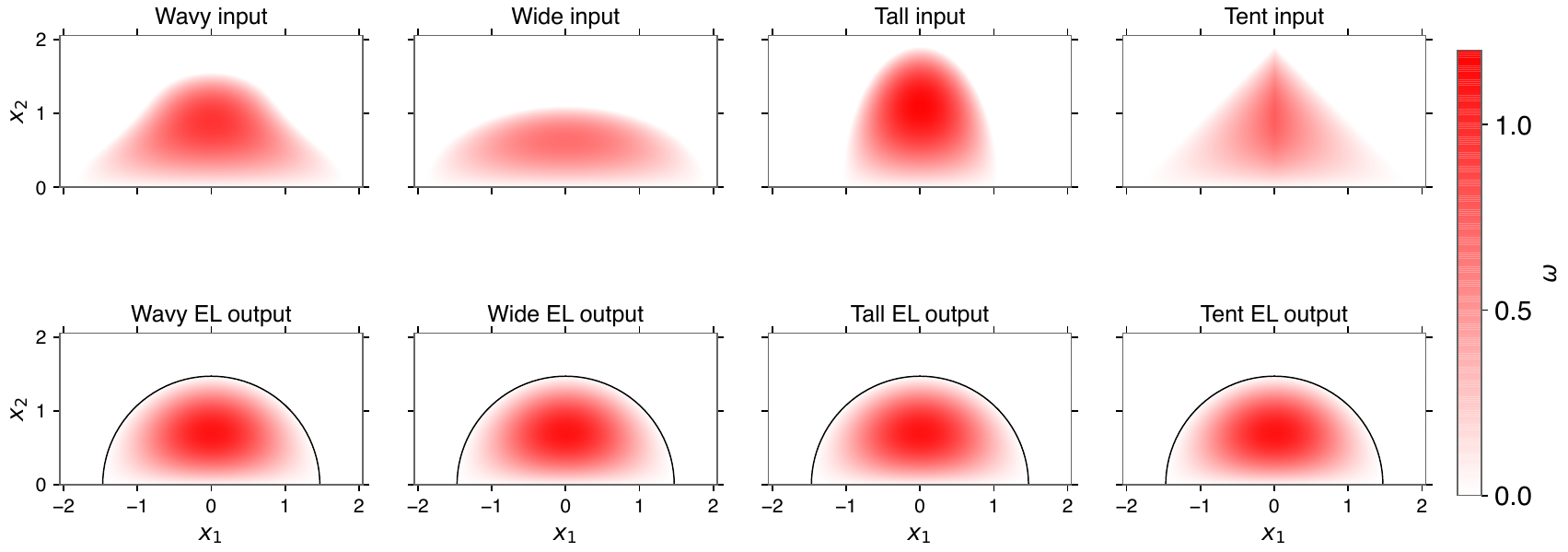}
\caption{Dependence on the initial guess on the $256\times256$ grid.
Top: initial guesses $\omg_{\rm ini}$.
Bottom: the corresponding $\omg_{\rm fin}^{\rm EL}$ after $60$ EL-assisted iterations.
Black curves are the computed free boundaries.}
\label{fig:num-p2-initial}
\end{figure}

\subsection{Sadovskii vortices for finite \texorpdfstring{$p$}{p}}
\label{subsec:numerical-finite-p}

Following the Lamb--Chaplygin dipole tests in Section~\ref{subsec:numerical-lamb},
we use EL-assisted energy ascent and a final EL reconstruction for
general finite $p\neq2$. Write $s=x_2$ and $q=1/(p-1)$.
The geometric results established in this paper guide the initial guesses
and the restrictions imposed during projection, which we specify below.

For each selected $p$, we show, from left to right, the dipole with
relative streamlines, the centerline profile $\omg(0,x_2)$, and the
vorticity surface. The relative streamlines are level curves of
$\psi_{\rm fin}-W_{\rm fin}x_2$, where $\psi_{\rm fin}$ is computed
from the last width iterate as in \eqref{eq:num-final-el}.
{They are plotted as in
Figure~\ref{fig:num-p2-pure}.
Without an explicit solution for comparison, we assess the approximations
through the normalization constraints, EL residuals, and grid refinement.

We measure the EL residual in the relative $L^2$ norm.
\begin{equation}\label{eq:num-relative-el-l2}
\varepsilon_{\rm EL}:=
\frac{\left\|\omg_{\rm fin}^{\rm EL}
-\kpp_{\rm fin}^{-q}
\bigl(\psi[\omg_{\rm fin}^{\rm EL}]-W_{\rm fin}x_2\bigr)_+^q
\right\|_{L^2(\domain)}}{\|\omg_{\rm fin}^{\rm EL}\|_{L^2(\domain)}}.
\end{equation}
The final reconstruction uses the potential and multiplier estimates
from the last iterate.
To evaluate \eqref{eq:num-relative-el-l2}, we use the reconstructed
vorticity $\omg_{\rm fin}^{\rm EL}$ itself as the source and recompute
its Green potential on a Cartesian grid, keeping $W_{\rm fin}$ and
$\kpp_{\rm fin}$ fixed; see Appendix~\ref{app:num-scheme-final}.
}
\subsubsection{The case \texorpdfstring{$1<p<2$}{1 < p < 2}}
\label{subsubsec:numerical-p-below-two}

For $p=1.8,1.5,1.2$, we continue to use the vorticity-level widths
$L_{i,k}=l_{c_k}(s_i)$ from the Lamb--Chaplygin dipole tests.
Projection enforces the two normalization constraints and
$0\le L_{i,k+1}\le L_{i,k}\le L_{\max}$, with a chosen upper bound
$L_{\max}$. No ordering in $s$ is imposed.

We use the same two initial guesses, $\omg_{\rm ini}^{(0)}$ and
$\omg_{\rm ini}^{(1)}$, for all three values of $p$.
Figure~\ref{fig:num-below-inputs} shows them before projection; their
formulas are given in \eqref{eq:num-below-inputs} in
Appendix~\ref{app:num-scheme-inputs}.
The first has semicircular support. The second widens near $s=1$,
which allows us to test whether the final support narrows as $s$
increases without imposing this property.

\begin{figure}
\centering
\includegraphics[width=.96\textwidth]{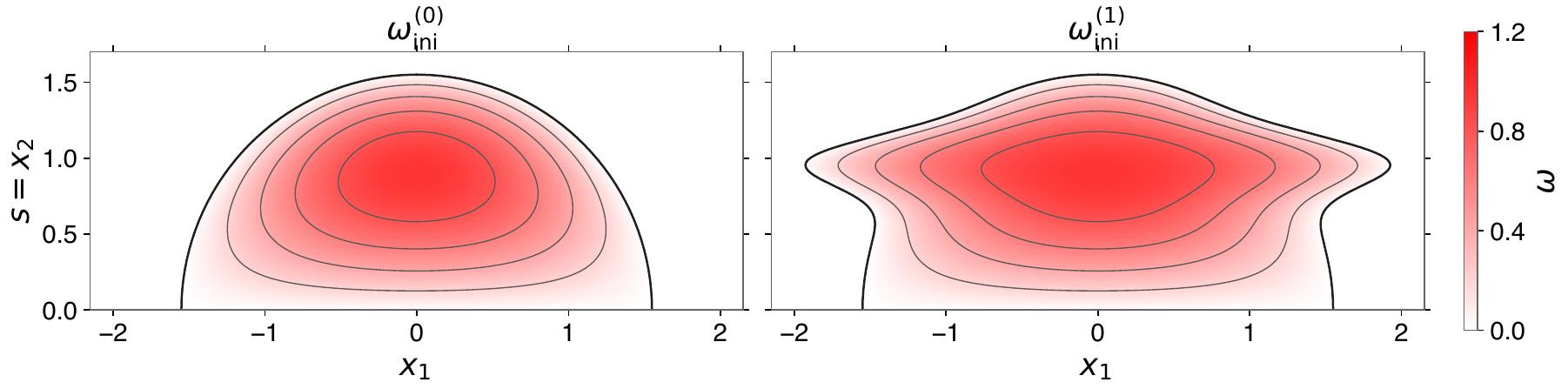}
\caption{The initial guesses \eqref{eq:num-below-inputs}, before
discretization and projection. Thick curves mark the support boundaries;
thin curves are vorticity contours.}
\label{fig:num-below-inputs}
\end{figure}

Figures~\ref{fig:num-p1p8-profile}--\ref{fig:num-p1p2-profile} show the
final EL reconstructions from $\omg_{\rm ini}^{(0)}$ after $200$ iterations.
Table~\ref{tab:num-below-refinement} below summarizes the relative $L^2$
EL residuals under grid refinement:
\begin{table}
\centering
\begin{tabular}{ccr}
\hline
$p$ & $N_s\times N_c$ & $\varepsilon_{\rm EL}$\\
\hline
1.8 & $64\times48$ & $8.8360\times10^{-4}$\\
    & $96\times72$ & $3.8298\times10^{-4}$\\
\hline
1.5 & $64\times48$ & $6.6569\times10^{-3}$\\
    & $96\times72$ & $4.5504\times10^{-3}$\\
\hline
1.2 & $64\times48$ & $4.9472\times10^{-2}$\\
    & $96\times96$ & $2.5643\times10^{-2}$\\
    & $128\times128$ & $1.2815\times10^{-2}$\\
    & $192\times192$ & $5.6053\times10^{-3}$\\
\hline
\end{tabular}
\caption{Relative $L^2$ EL residual \eqref{eq:num-relative-el-l2} under
grid refinement, after $200$ iterations and final reconstruction.
All residuals use the same $801\times601$ evaluation grid.}
\label{tab:num-below-refinement}
\end{table}

\begin{figure}
\centering
\numprofiletriptych
{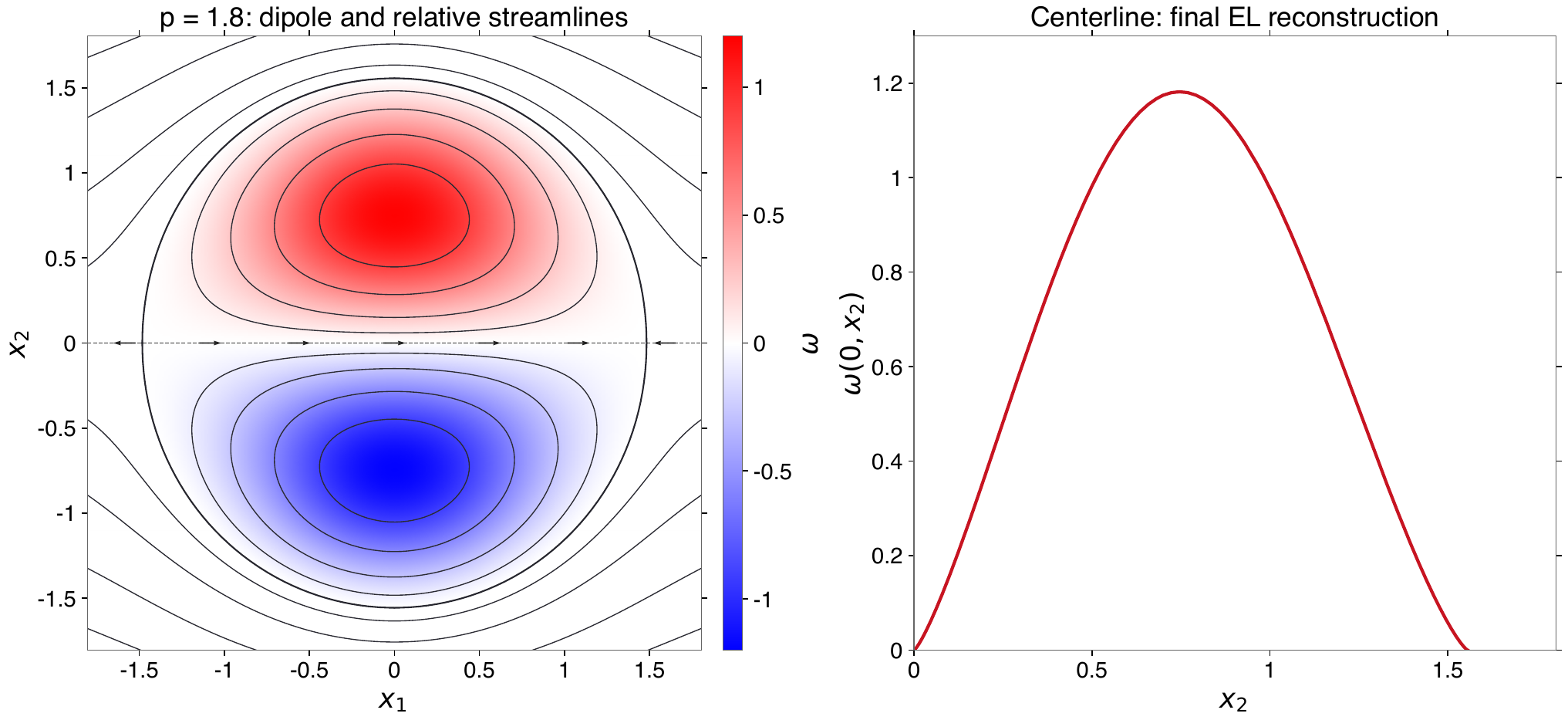}
{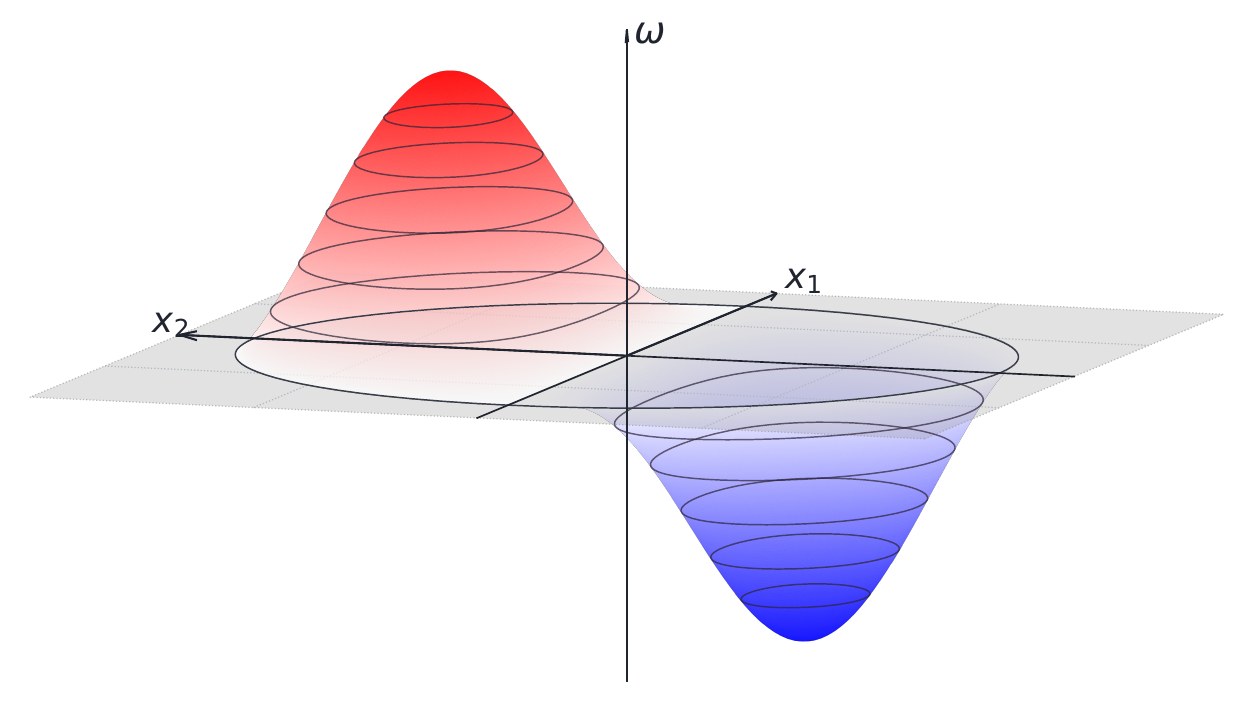}
{458.553963bp}{517bp}
\caption{The $p=1.8$ approximation after $200$ iterations on the
$96\times72$ grid and final EL reconstruction.}
\label{fig:num-p1p8-profile}
\end{figure}

\begin{figure}
\centering
\numprofiletriptych
{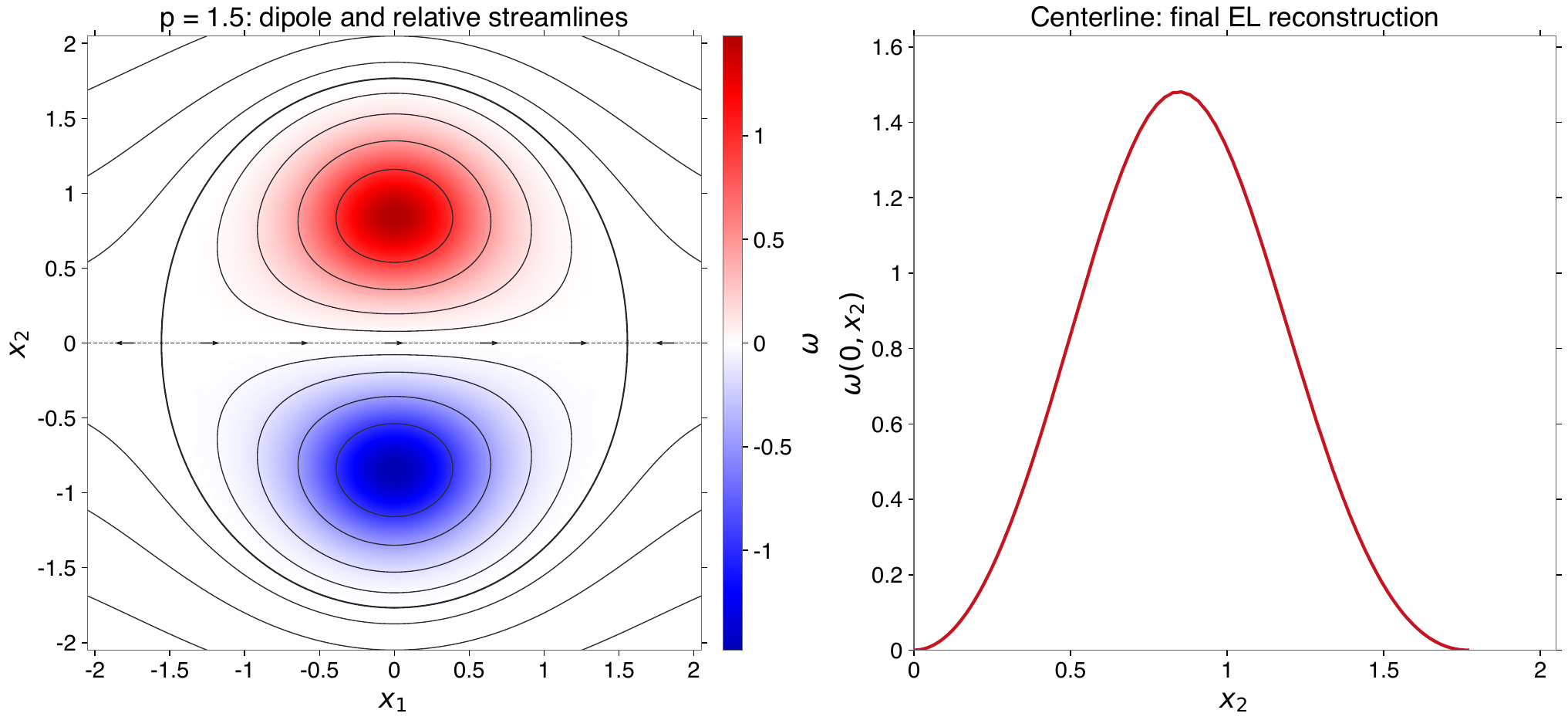}
{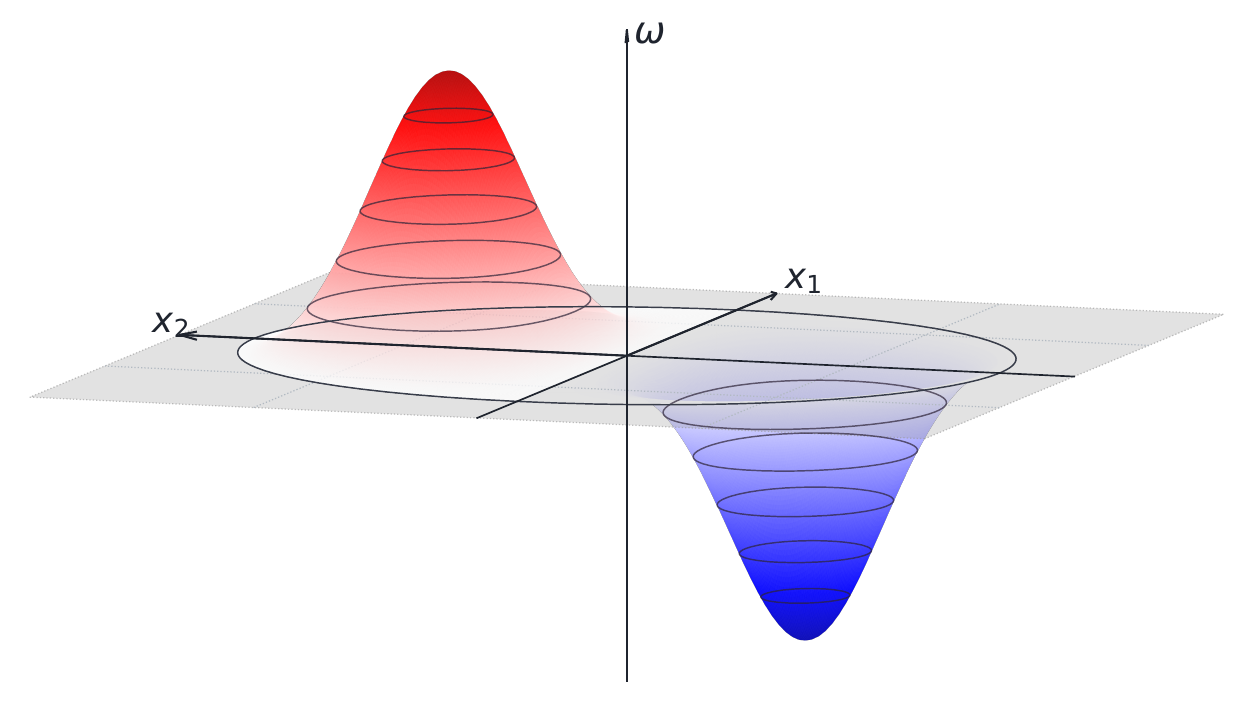}
{458.553963bp}{517bp}
\caption{The $p=1.5$ approximation after $200$ iterations on the
$96\times72$ grid and final EL reconstruction.}
\label{fig:num-p1p5-profile}
\end{figure}

\begin{figure}
\centering
\numprofiletriptych
{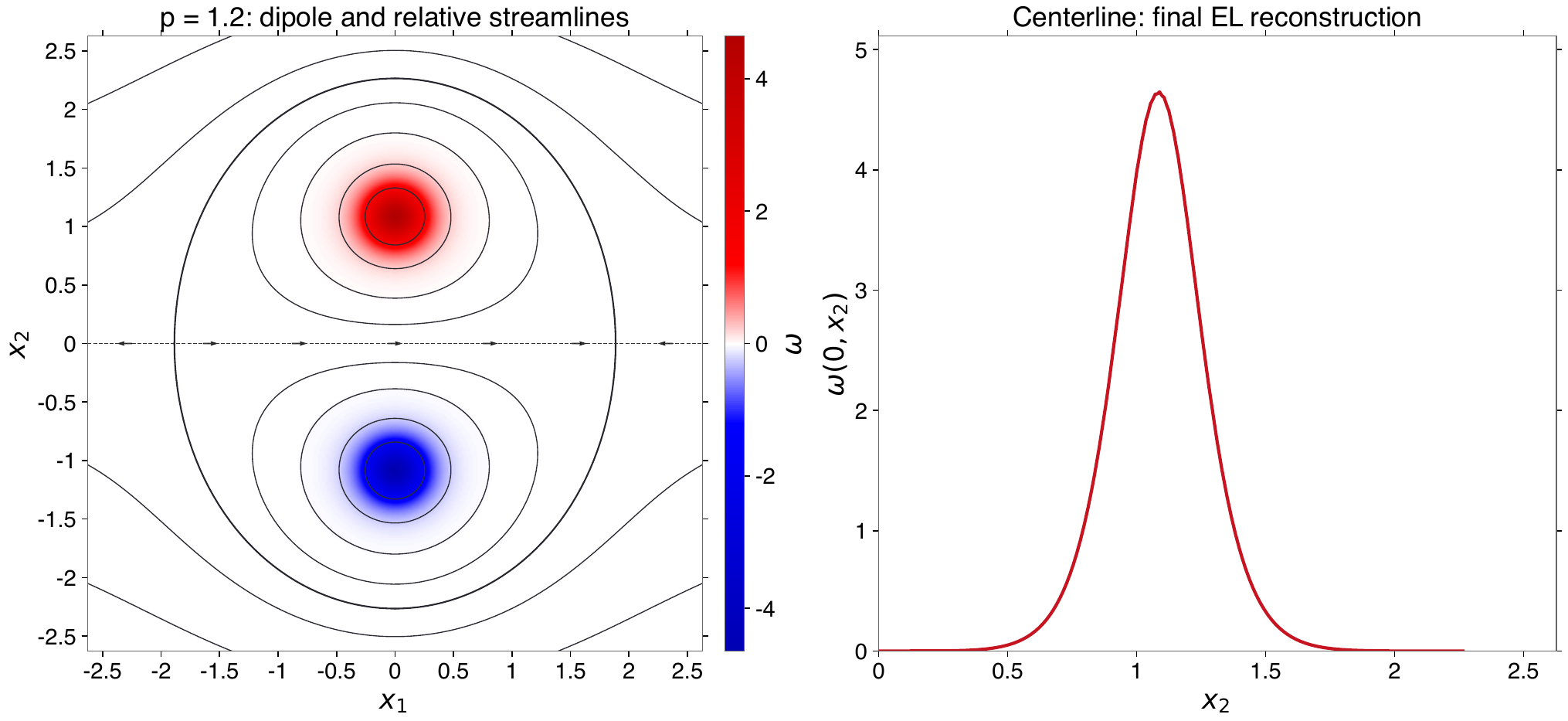}
{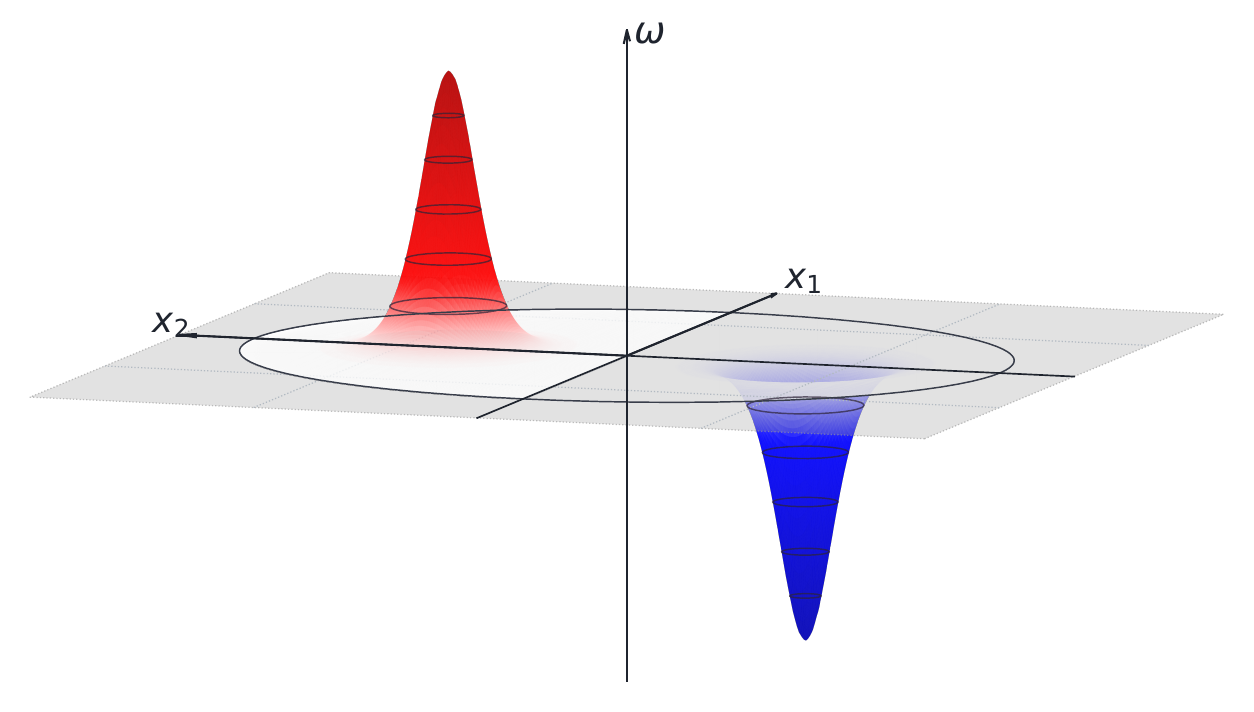}
{468.285517bp}{506bp}
\caption{The $p=1.2$ approximation after $200$ iterations on the
$192\times192$ grid and final EL reconstruction.}
\label{fig:num-p1p2-profile}
\end{figure}

The final approximations are robust to the choice between the two
initial guesses. \textbf{In both cases, the resulting support half-widths $l(s)$
decrease in $s$, although no monotonicity in $s$ is imposed.}
An analytic proof of this monotonicity remains open for $1<p<2$.

Figures~\ref{fig:num-p1p8-profile}--\ref{fig:num-p1p2-profile} also show
increasingly concentrated vorticity as $p$ decreases toward $1$,
consistent with the point-vortex limit in Theorem~\ref{thm:str_conv}(\ref{item:pvlim}). We investigate this
concentration quantitatively in Section~\ref{subsec:numerical-point-vortex}.

\subsubsection{The case \texorpdfstring{$p>2$}{p > 2}}
\label{subsubsec:numerical-p-above-two}
In addition to the normalization,
width bounds, and level ordering in Appendix~\ref{app:num-scheme-projection},
we require $\omg(x_1,s)/s^q$ to be nonincreasing in $s$,
as implied by Theorem~\ref{thm:vor_dist}(\ref{item:vorticity-vertical}).
To express this condition, we use levels $d$ of $\omg/s^q$, with
\begin{equation}\label{eq:num-weighted-widths}
m_d(s):=l_{d s^q}(s),\qquad
\left\{x_1:\frac{\omg(x_1,s)}{s^q}>d\right\}
=(-m_d(s),m_d(s)).
\end{equation}
For the discrete unknowns $M_{i,k}=m_{d_k}(s_i)$, we impose
\begin{equation}\label{eq:num-weighted-order}
0\le M_{i,k}\le2.2,\qquad
M_{i,k+1}\le M_{i,k},\qquad M_{i+1,k}\le M_{i,k}.
\end{equation}
Here $2.2$ is an empirically chosen upper bound on the widths.
We apply these conditions together with the two normalization constraints
\eqref{eq:num-scheme-weighted-normalizations} to the initial input,
each energy-ascent trial, and the widths obtained from the EL map.

For $p=2.2,3,5$, we use the unnormalized initial profiles
\begin{equation}\label{eq:num-weighted-input}
\omg_{{\rm ini},p}(x_1,s)
=1.6s^q\left(1-\frac{x_1^2+s^2}{1.55^2}\right)_+.
\end{equation}
For each fixed $x_1$, $\omg_{{\rm ini},p}(x_1,s)/s^q$ is nonincreasing
in $s$, as required by the projection.
Figures~\ref{fig:num-p2p2-profile}--\ref{fig:num-p5-profile} show the
results after $200$ iterations, using $128\times128$ cells for $p=2.2$
and $128\times96$ for $p=3,5$. Table~\ref{tab:num-weighted-refinement} below summarizes the relative $L^2$
EL residuals under grid refinement.

\begin{table}[H]
\centering
\begin{tabular}{crr}
\hline
$p$ & $N_s\times N_d$ & $\varepsilon_{\rm EL}$\\
\hline
2.2 & $96\times80$ & $4.6523\times10^{-4}$\\
2.2 & $128\times128$ & $3.0095\times10^{-4}$\\
\hline
3 & $64\times48$ & $1.6244\times10^{-3}$\\
3 & $96\times64$ & $4.6361\times10^{-4}$\\
3 & $128\times96$ & $4.0134\times10^{-4}$\\
\hline
5 & $64\times48$ & $4.2151\times10^{-3}$\\
5 & $96\times64$ & $2.4030\times10^{-3}$\\
5 & $128\times96$ & $1.7091\times10^{-3}$\\
\hline
\end{tabular}
\caption{Relative $L^2$ EL residual \eqref{eq:num-relative-el-l2} after
$200$ iterations and final EL reconstruction, evaluated on the same
$801\times601$ grid.
The solver grid $N_s\times N_d$ is distinct from this evaluation grid.
All runs use \eqref{eq:num-weighted-input}.}
\label{tab:num-weighted-refinement}
\end{table}

\begin{figure}
\centering
\numprofiletriptych
{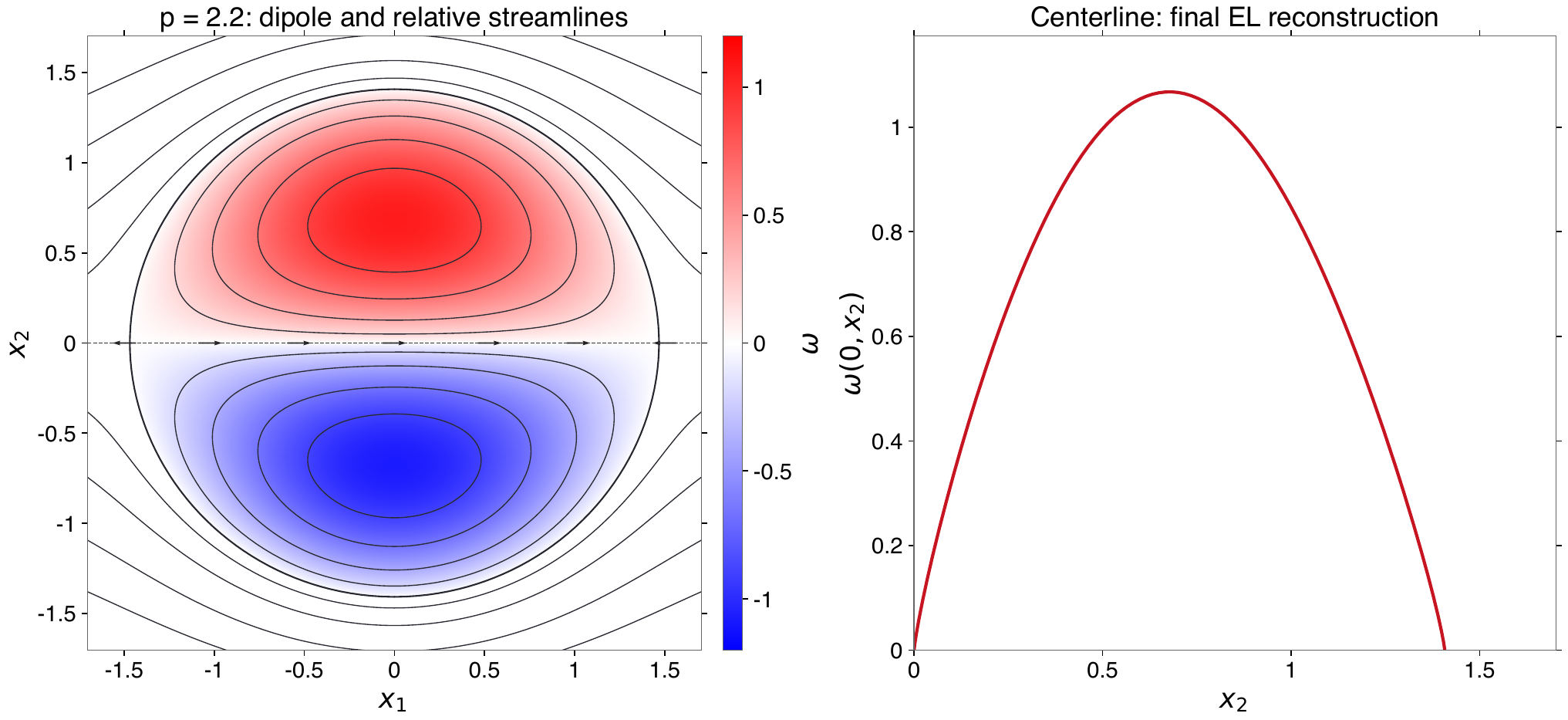}
{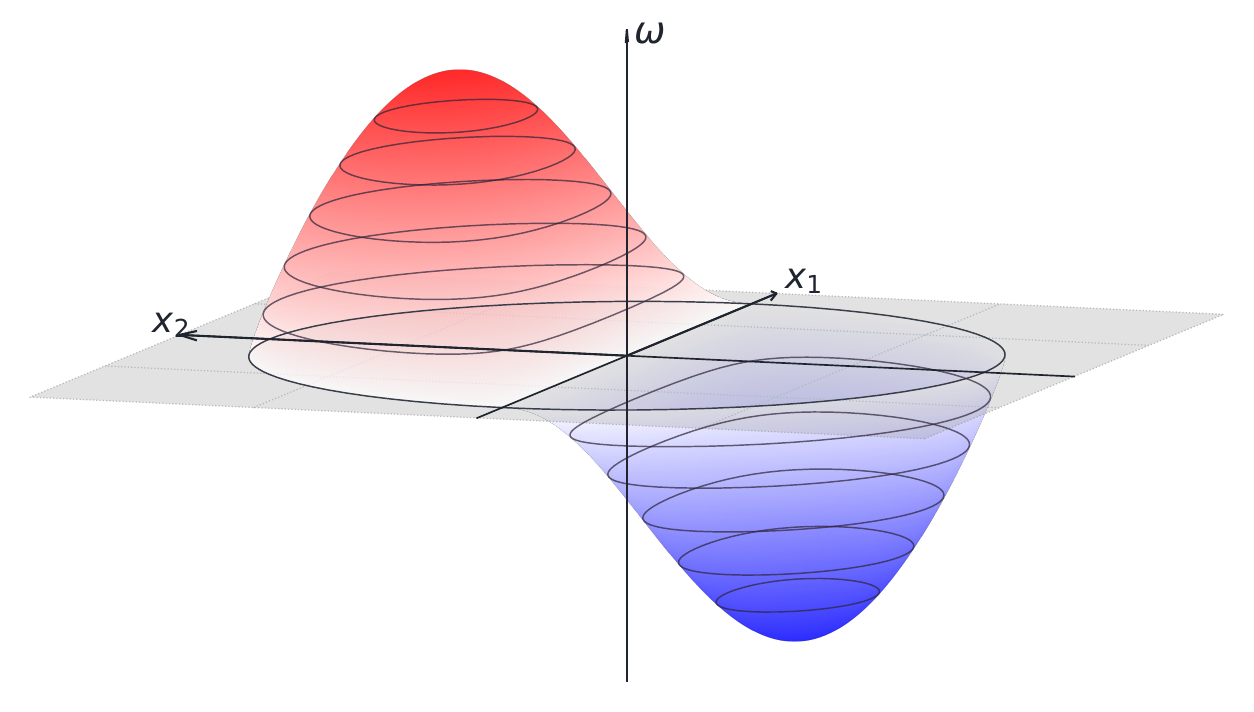}
{458.553963bp}{517bp}
\caption{The $p=2.2$ approximation after $200$ iterations on the
$128\times128$ grid and final EL reconstruction.}
\label{fig:num-p2p2-profile}
\end{figure}

\begin{figure}
\centering
\numprofiletriptych
{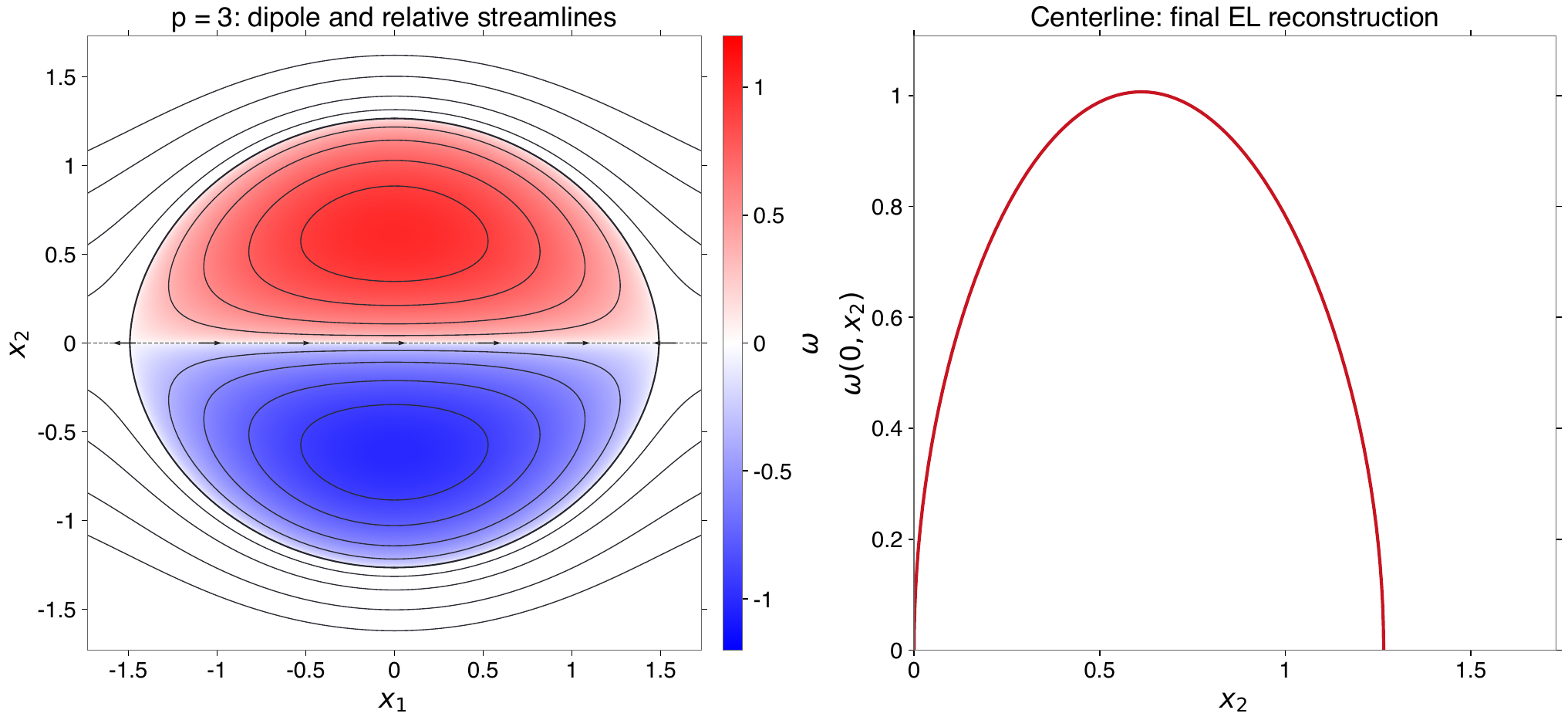}
{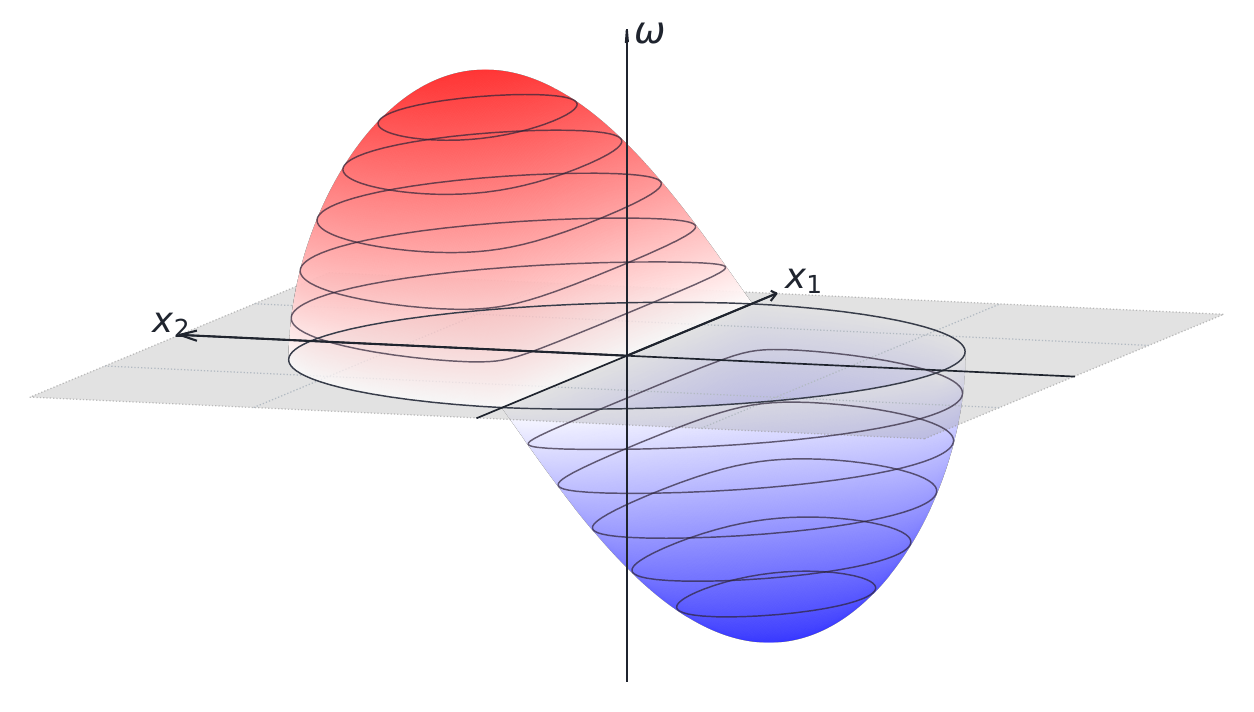}
{458.553963bp}{517bp}
\caption{The $p=3$ approximation after $200$ iterations on the
$128\times96$ grid and final EL reconstruction.}
\label{fig:num-p3-profile}
\end{figure}

\begin{figure}
\centering
\numprofiletriptych
{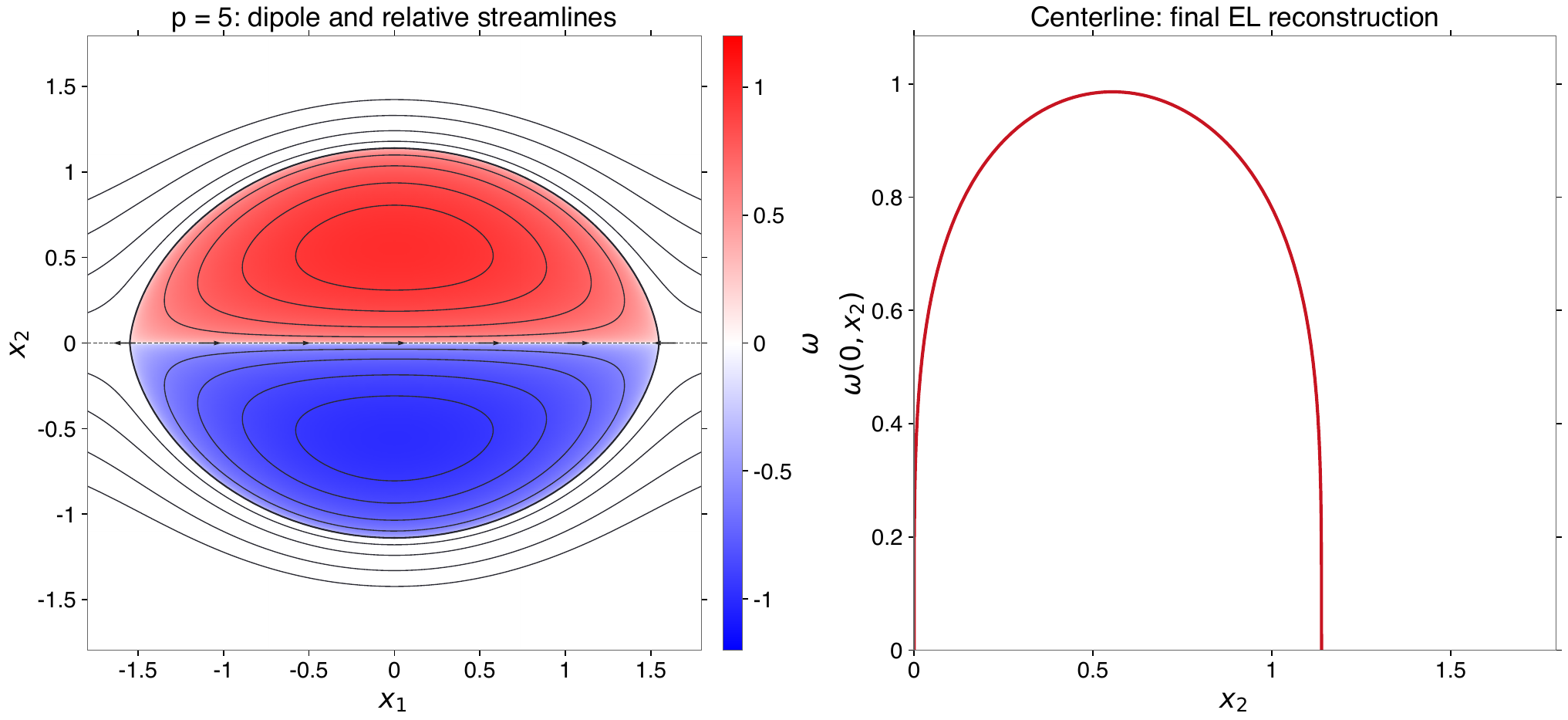}
{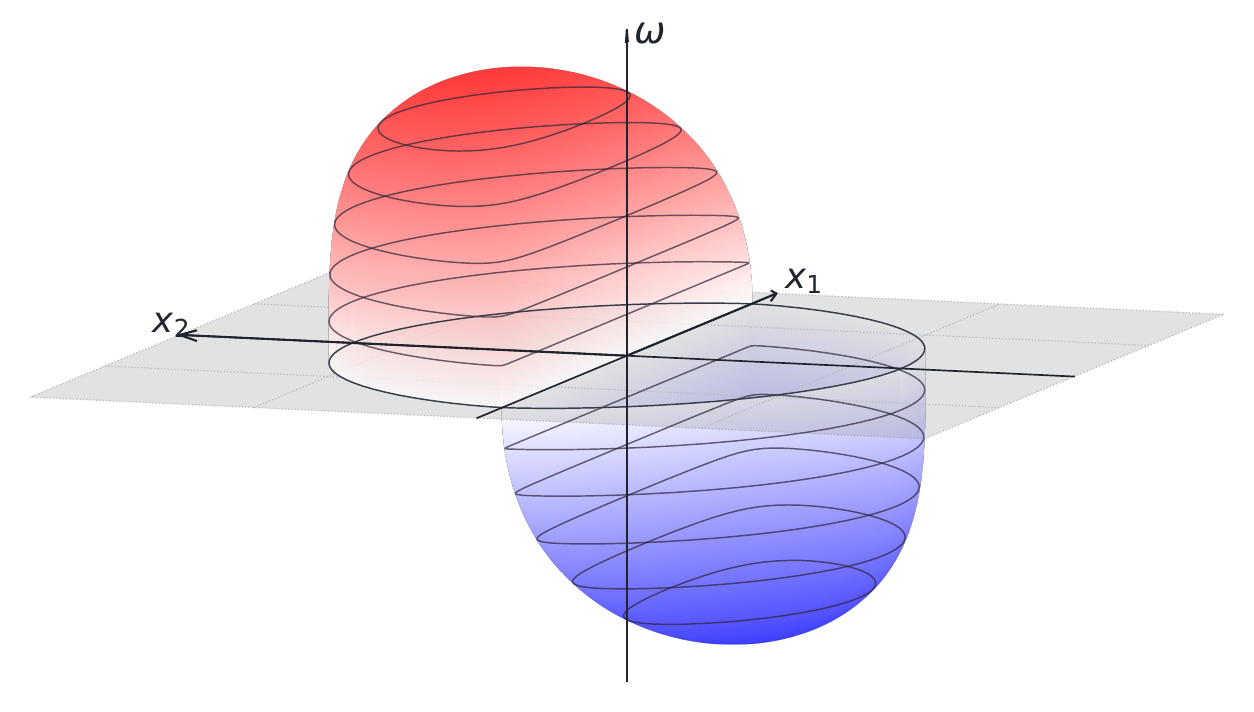}
{458.553963bp}{517bp}
\caption{The $p=5$ approximation after $200$ iterations on the
$128\times96$ grid and final EL reconstruction.
The steep rise from $x_2=0$ is continuous; here $q=1/4$.}
\label{fig:num-p5-profile}
\end{figure}

\subsection{Sadovskii vortex patch (\texorpdfstring{$p=\ift$}{p = ∞})}
\label{subsec:numerical-patch}

We compare the patch obtained by energy maximization with one computed
by our independent implementation of the iteration of Huang--Tong~\cite{HT2025}, which uses the EL free-boundary
relation. To examine the energy principle independently, \textbf{we apply no EL
correction during our computation or after its final step}.

We first perform energy maximization using the lateral width $l(s)$
defined in Theorem~\ref{thm: boundary geometry}(\ref{item:core-shape}).
To resolve the top $(0,R)$ more accurately, we then replace the boundary
near the top by a polynomial graph $x_2=h(x_1)$ with $h'(0)=0$ and
$h''(0)<0$, motivated by the quadratic tangency in
Theorem~\ref{thm: boundary geometry}(\ref{item:core-top}). We impose concavity only on
this portion and continue the energy maximization locally.
Figure~\ref{fig:num-patch-ht} illustrates the top
corner of the piecewise-linear approximation of $l$ and the improved
boundary obtained using $h$.
Appendix~\ref{app:num-scheme-patch-energy} describes the boundary
optimization, and \eqref{eq:num-scheme-ht-update} gives the update of Huang--Tong.

\begin{figure}
\centering
\includegraphics[width=.5\textwidth]{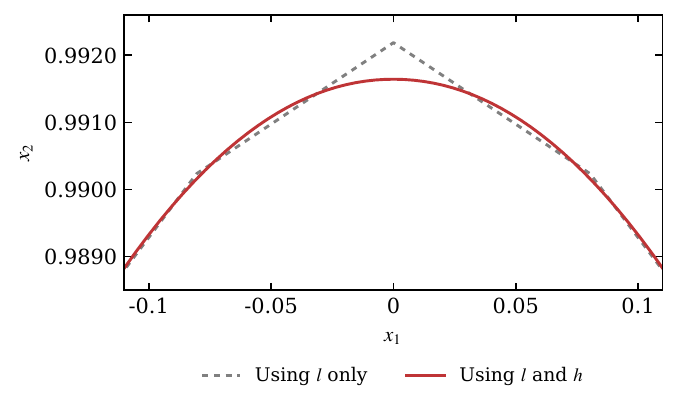}
\caption{Patch boundaries near the top $(0,R)$ obtained by energy
maximization: using $l$ alone (dotted), and after further local
optimization using $h$ (solid).}
\label{fig:num-patch-ht}
\end{figure}

Figure~\ref{fig:num-patch-dipoles} shows the patches obtained by energy
maximization and by the iteration of Huang--Tong, with relative streamlines
$\psi-Wx_2=\mathrm{constant}$ in their respective moving frames.
For our patch, we compute $W_{\rm fin}=\frac43E_h$ solely
from the energy, following \eqref{eq:mult}, whereas the
iteration of Huang--Tong determines $W$ from the EL free-boundary
condition $\psi-Wx_2=0$.

\begin{figure}
\centering
\includegraphics[width=\textwidth]{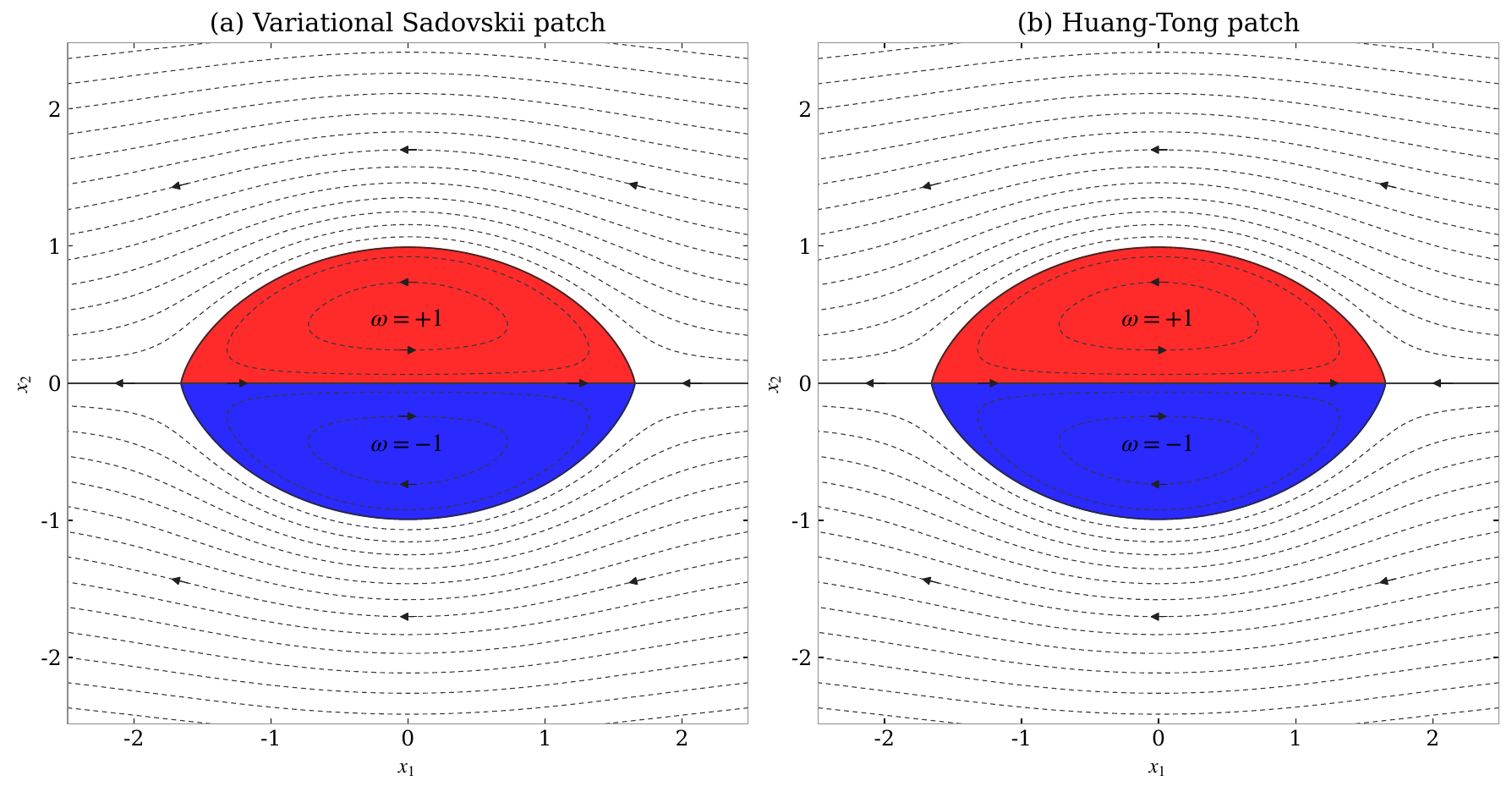}
\caption{Patches computed by energy maximization (left)
and the iteration of Huang--Tong (right), in the same
impulse normalization. Dashed curves are relative streamlines.}
\label{fig:num-patch-dipoles}
\end{figure}

\textbf{The patch obtained by energy maximization nearly coincides with
that computed by the iteration of Huang--Tong.} To quantify this agreement, let $\Omg$ and $\Omg_{\rm HT}$ denote the upper patches obtained by our
energy maximization and by the iteration of Huang--Tong, respectively,
both normalized to unit impulse; the rescaling of the latter patch is described
in Appendix~\ref{app:num-scheme-ht}. 

\noindent We measure two relative differences:
\begin{equation}\label{eq:num-patch-distances}
\delta_A:=\frac{|\Omg\triangle\Omg_{\rm HT}|}{|\Omg_{\rm HT}|},
\qquad
\delta_\Gamma:=\frac{d_H(\Gamma,\Gamma_{\rm HT})}{a_{\rm HT}},
\end{equation}
where $d_H$ denotes the Hausdorff distance and $a_{\rm HT}$ is the
horizontal half-width of $\Omg_{\rm HT}$ at $x_2=0$.
Here $\Gamma$ and $\Gamma_{\rm HT}$ are the free boundaries of $\Omg$ and
$\Omg_{\rm HT}$, respectively, including their endpoints on $x_2=0$.
Table~\ref{tab:num-patch-refinement} reports these differences under grid
refinement.

\textbf{The computed patch is robust across the four initial guesses tested.} On the $N_s=1024$ grid, we test the initial guesses in
Figure~\ref{fig:num-patch-initial}, with formulas in
Appendix~\ref{app:num-scheme-patch-energy}. The maximum pairwise relative
symmetric difference among the four final patches is below
$4.4\times10^{-7}$, and the relative Hausdorff distance is below
$3.7\times10^{-6}$.

\begin{table}
\centering
\begin{tabular}{ccc}
\hline
$N_s$ & $\delta_A$ & $\delta_\Gamma$ (approx.)\\
\hline
$512$  & $6.46\times10^{-5}$ & $1.52\times10^{-4}$\\
$1024$ & $2.03\times10^{-5}$ & $3.65\times10^{-5}$\\
$2048$ & $2.22\times10^{-5}$ & $1.92\times10^{-5}$\\
$4096$ & $5.36\times10^{-6}$ & $7.91\times10^{-6}$\\
\hline
\end{tabular}
\caption{Grid refinement.}
\label{tab:num-patch-refinement}
\end{table}

\begin{figure}
\centering
\captionsetup{skip=6pt}
\includegraphics[width=0.8\textwidth]{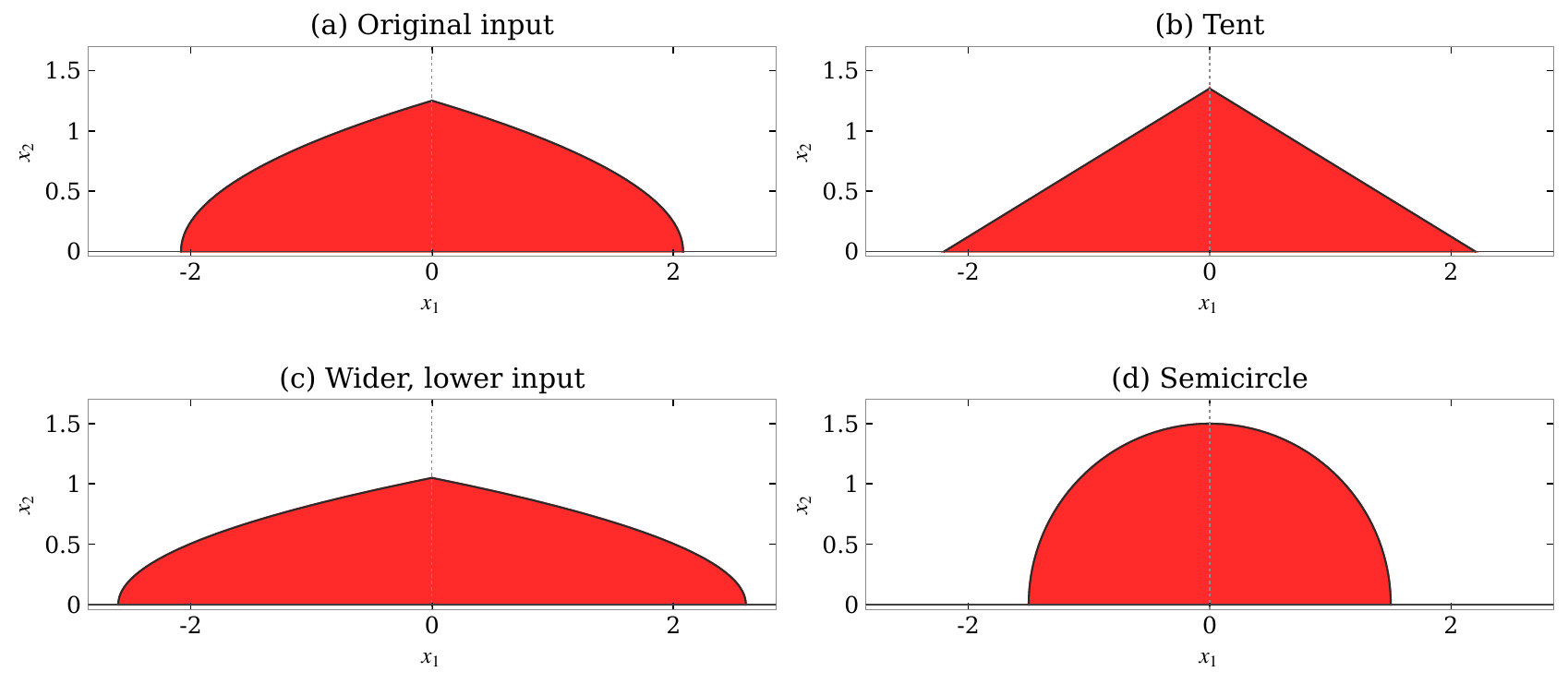}
\caption{Initial patches before projection.}
\label{fig:num-patch-initial}
\end{figure}

\subsection{Endpoint limits: \texorpdfstring{$ p \to \infty$}{p → ∞} and \texorpdfstring{$ p \downarrow 1$}{p ↓ 1}}
\label{subsec:numerical-endpoint-limits}

We now investigate both endpoint limits in
Theorem~\ref{thm:str_conv}(\ref{item:parameter-strong})--(\ref{item:pvlim}).
We compare large-$p$ vortices with the computed variational patch and
examine concentration and support geometry as $p\downarrow1$.

\subsubsection{Approach to the Sadovskii patch as \texorpdfstring{$p\to\ift$}{p → ∞}}
\label{subsubsec:numerical-patch-limit}

As $p\to\ift$, Theorem~\ref{thm:str_conv}(\ref{item:parameter-strong})--(\ref{item:parameter-geometry}) gives subsequential convergence to a variational Sadovskii patch, with uniform convergence of the vorticity on compact subsets of the limiting core and $C^1$ convergence of the free boundaries. We compare the computed
finite-$p$ vorticities and their free boundaries with the computed Sadovskii patch $\bfone_{\Omg}$ obtained by energy maximization with
$N_s=4096$ in Section~\ref{subsec:numerical-patch}.
For the finite-$p$ computations, we use the weighted levels $d$ from
\eqref{eq:num-weighted-widths}, concentrating the level cells near $d=1$.
Appendix~\ref{app:num-scheme-large-p} gives the level choice
\eqref{eq:num-large-p-levels} and the initial profile used in these tests.
We denote the final EL reconstruction
by $\omg_{\mathrm{fin},p}^{\rm EL}$. \textbf{The computed finite-$p$ vortices approach the Sadovskii patch as
$p$ increases} (Figures~\ref{fig:num-patch-limit-profiles}
and~\ref{fig:num-patch-limit-surfaces}). 
\begin{figure}
\centering
\captionsetup{skip=6pt}
\includegraphics[width=\linewidth]{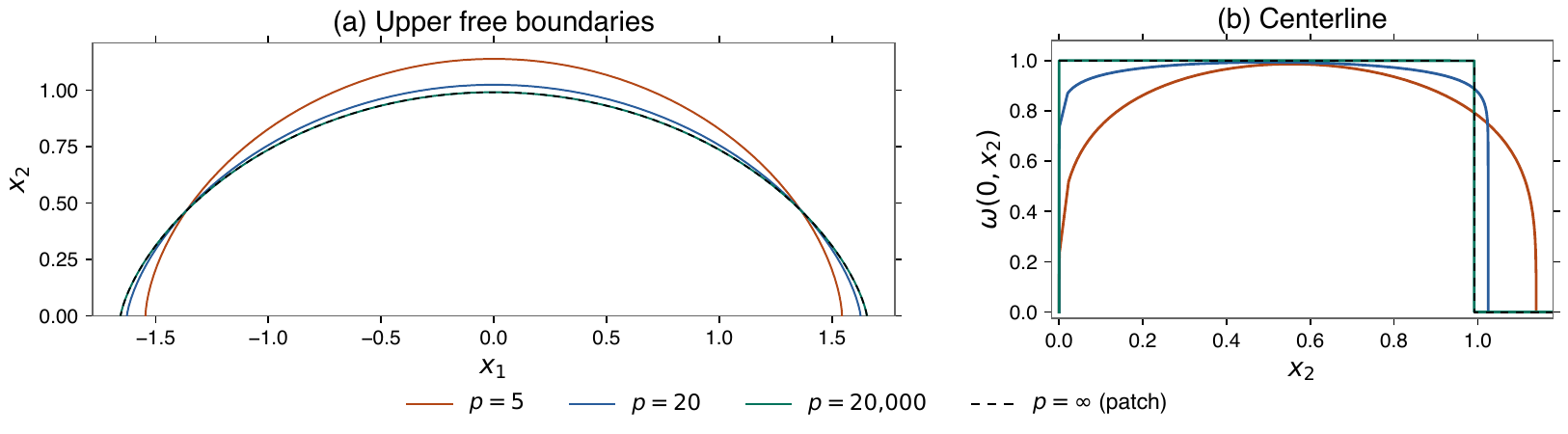}
\caption{\q}
\label{fig:num-patch-limit-profiles}
\end{figure}

\clearpage
\begin{figure}
\centering
\captionsetup{skip=6pt}
\includegraphics[width=0.9\linewidth]{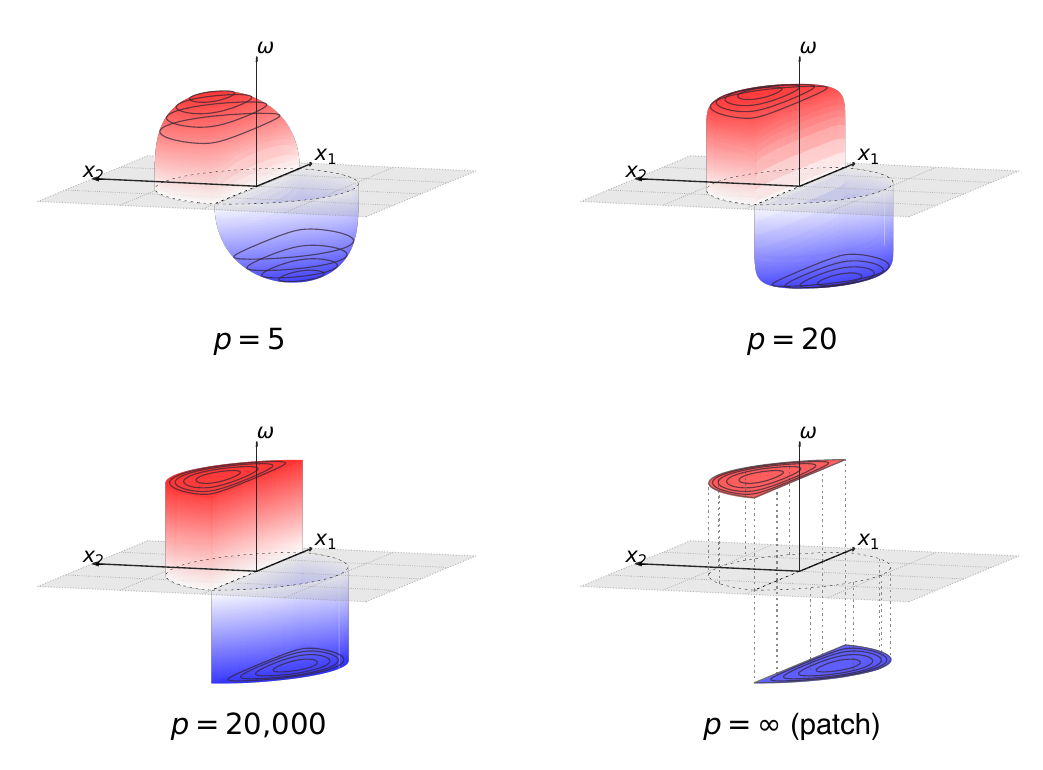}
\caption{Vorticity surfaces on the same scale, with relative streamlines.
Thin dashed curves in the $x_1x_2$-plane outline the supports.
The patch's vertical dashed lines indicate the jump in vorticity.}
\label{fig:num-patch-limit-surfaces}
\end{figure}

To quantify this approach, set
$\Omg_p=\{\omg_{\mathrm{fin},p}^{\rm EL}>0\}$ and let
$\Gamma_p^{\rm EL}=\ol{\rd\Omg_p\cap\domain}$ and
$\Gamma=\ol{\rd\Omg\cap\domain}$ denote the free boundaries, including their endpoints on the horizontal axis.
Table~\ref{tab:num-patch-limit-l2} reports the relative $L^2$ distance of vorticity and Hausdorff distances of free boundaries, defined as
\begin{equation}\label{eq:num-patch-limit-distances}
D_p:=
\frac{\bigl\|\omg_{\mathrm{fin},p}^{\rm EL}-\bfone_{\Omg}
      \bigr\|_{L^2(\domain)}}
     {\|\bfone_{\Omg}\|_{L^2(\domain)}},
\qquad H_p:=\frac{d_H(\Gamma_p^{\rm EL},\Gamma)}{l(0)},
\end{equation}
where $l(0)$ is the horizontal half-width of the computed patch at the axis.
We trace $\Gamma_p^{\rm EL}$ from the zero relative stream function, using the quotient in \eqref{eq:num-boundary-quotient} to include the axis contacts. Appendix~\ref{app:num-boundary-distances} describes the distance measurement.

\begin{table}
\centering
\begin{tabular}{lrrrrrr}
\hline
$p$   & $5$ & $20$ & $100$ & $1{,}000$ & $10{,}000$ & $20{,}000$\\
\hline
$D_p$ & $3.76\times10^{-1}$ & $1.74\times10^{-1}$ & $7.91\times10^{-2}$ & $2.53\times10^{-2}$ & $7.59\times10^{-3}$ & $5.19\times10^{-3}$\\
$H_p$ & $8.93\times10^{-2}$ & $2.00\times10^{-2}$ & $3.89\times10^{-3}$ & $3.94\times10^{-4}$ & $1.16\times10^{-4}$ & $1.29\times10^{-4}$\\
\hline
\end{tabular}
\caption{Relative $L^2$ distances $D_p$ and approximate relative Hausdorff distances $H_p$ to the computed patch. Each finite-$p$ run uses $N_s\times N_d=640\times64$ and $120$ EL-assisted iterations, where the large $N_s$ was chosen to resolve the rapid change of the lateral width near the top. Both distances use the resulting fields and boundaries in their original coordinates, without additional normalization or fitting.}
\label{tab:num-patch-limit-l2}
\end{table}
\clearpage

The smallest boundary distances remain sensitive to grid refinement, so these computations do not resolve a convergence rate. For the runs in Table~\ref{tab:num-patch-limit-l2}, the relative $L^2$ EL residuals \eqref{eq:num-relative-el-l2} range from $3.49\times10^{-3}$ to $8.14\times10^{-3}$.

\subsubsection{Approach to a point-vortex dipole as \texorpdfstring{$p\downarrow1$}{p ↓ 1}}
\label{subsec:numerical-point-vortex}

Theorem~\ref{thm:str_conv}(\ref{item:pvlim}) states that the Sadovskii vortices in
$\calS_{1,1}^{cen}(p)$ converge in the sense of measures to the point mass
$e^{-1/2}\delta_{(0,e^{1/2})}$ as $p\downarrow1$.
Its odd extension is a point-vortex dipole. To investigate this numerically, we use local coordinates to resolve the increasingly
narrow region of large vorticity:
\[
x_1=\varepsilon X,\qquad x_2=h+\varepsilon Y,\qquad
\omg(x_1,x_2)=A f(X,Y).
\]
The parameters $A,h,\varepsilon>0$ are adjusted using the two
normalization constraints and energy maximization. We update the local
profile $f$ by energy ascent, using the EL map as a correction.
Appendix~\ref{app:num-scheme-concentration} describes the scale
adjustment during EL correction.

For the final EL reconstruction $\omg_{\mathrm{fin},p}^{\rm EL}$, let $M_p$ denote
the total circulation in the upper half-plane,
and let $z_p$ be the
$x_2$-coordinate of a point $(0,z_p)$ where the vorticity attains
its maximum. The concentration radius $r_p$ is the radius of the disk centered
at $(0,z_p)$ that contains $90\%$ of the total circulation.
We also compare $16\pi e(p-1)E_h$ with the limit $1$ given by the energy asymptotic in Theorem~\ref{thm:str_conv}, where $E_h$ is the last discrete energy before the final EL reconstruction.

The support behaves differently. As above, write $\Gamma_p^{\rm EL}=\ol{\rd\Omg_p\cap\domain}$ for the free boundary of $\Omg_p=\{\omg_{\mathrm{fin},p}^{\rm EL}>0\}$. Let $\Gamma_*$ denote the closure of the separatrix $\set{\psi_*-W_*x_2=0}$ in $x_2>0$.
Here $\psi_*$ and $W_*$ are the stream function and traveling speed of
the limiting point-vortex dipole $e^{-1/2}(\delta_{(0,e^{1/2})}-\delta_{(0,-e^{1/2})})$. Their explicit formulas are given in
\eqref{eq:num-point-streamfunction} in Appendix~\ref{app:num-scheme-concentration}.
We measure the relative Hausdorff distance
\begin{equation}\label{eq:num-point-boundary-distance}
H_p^*:=d_H(\Gamma_p^{\rm EL},\Gamma_*)/l_*(0),
\end{equation}
where $l_*(0)=\sqrt{3}e^{1/2}$ is the horizontal half-width of the separatrix $\Gamma_*$ at the axis. Both curves include their endpoints on the horizontal axis.
Figure~\ref{fig:num-point-concentration} compares the concentration, energy, and boundary diagnostics, with the rescaled energy approaching $1$.
\textbf{As $p\downarrow1$, the computed vorticity concentrates while its free boundary approaches the limiting separatrix $\Gamma_*$ in Hausdorff distance.} Figure~\ref{fig:num-point-support} shows this convergence trend directly in the boundary curves.
\begin{figure}
\centering
\captionsetup{skip=6pt}
\includegraphics[width=0.85\linewidth]{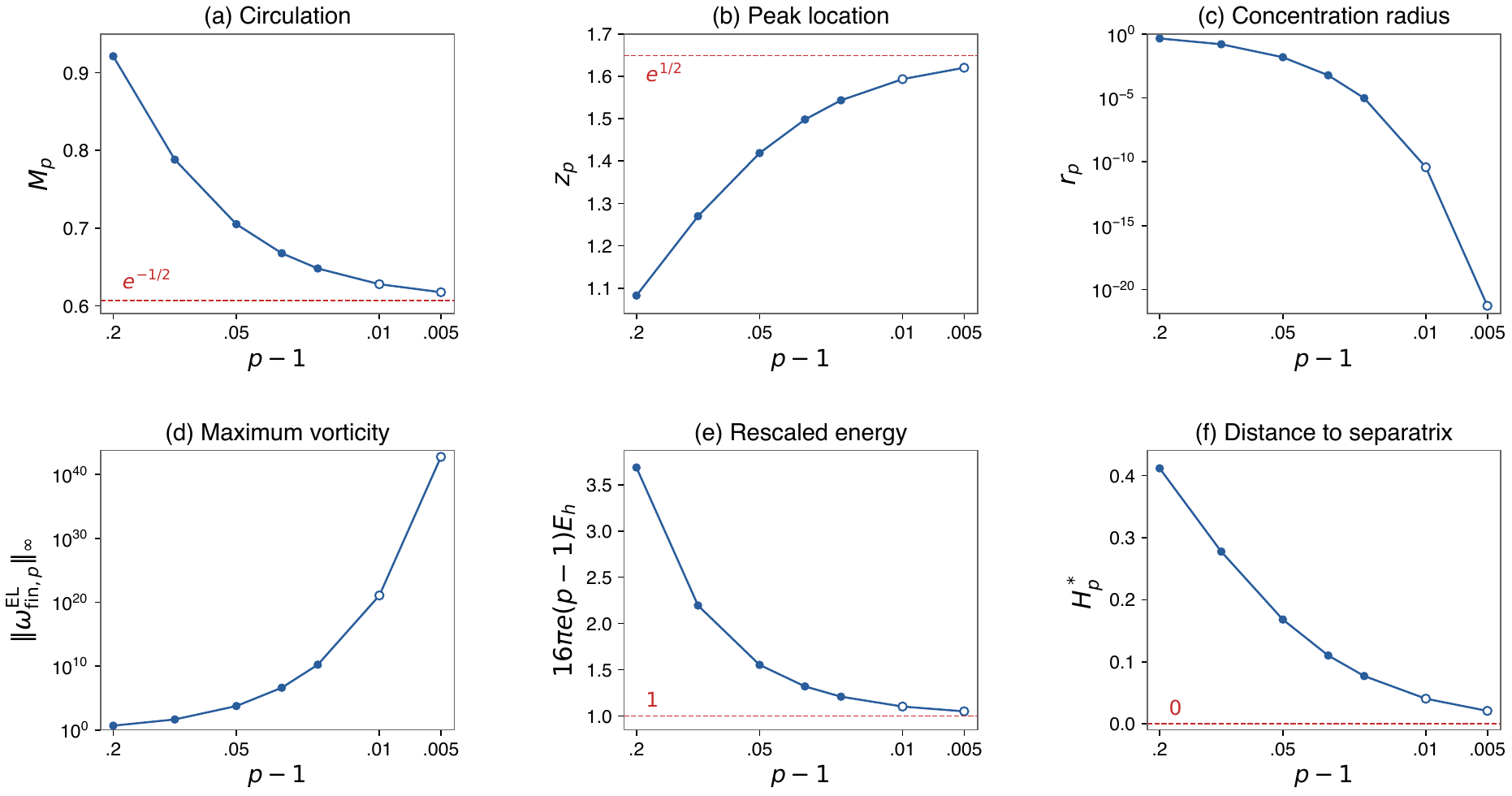}
\caption{Concentration, rescaled energy, and distance to the separatrix as $p\downarrow1$. Open circles ($p=1.01,1.005$) illustrate the qualitative trend only; see Appendix~\ref{app:num-scheme-concentration}.}
\label{fig:num-point-concentration}
\end{figure}

\begin{figure}
\centering
\includegraphics[width=.62\linewidth]{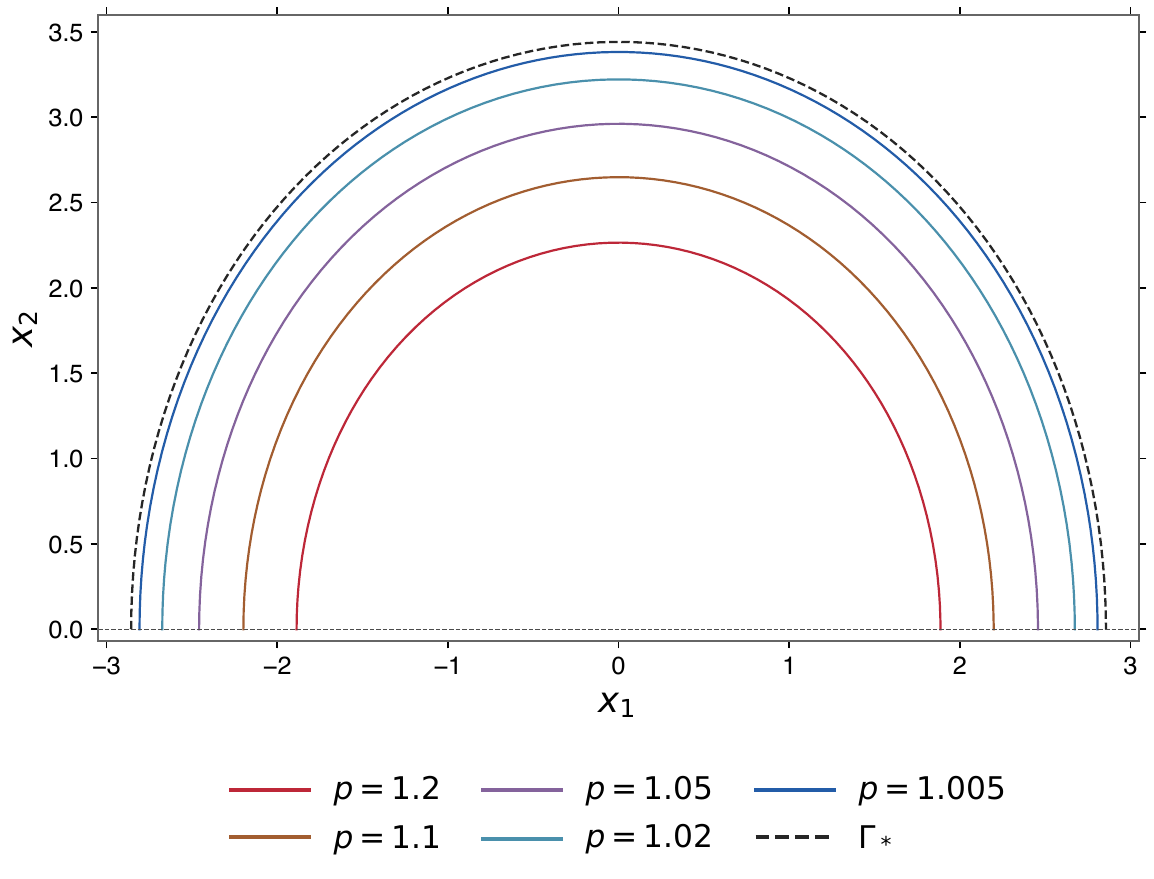}
\caption{Computed free boundaries $\Gamma_p^{\rm EL}$ and the limiting separatrix $\Gamma_*$ (dashed). The latter is defined by $\psi_*-W_*x_2=0$, where $\psi_*$ and $W_*$ are given in \eqref{eq:num-point-streamfunction}.}
\label{fig:num-point-support}
\end{figure} 

\begin{rem}\label{rmk:point-vortex-boundary}
For exact maximizers $\omg_p\in\calS_{1,1}^{cen}(p)$, one can prove that their free boundaries $\Gamma_p$ converge to the limiting separatrix $\Gamma_*$ in Hausdorff distance as $p\downarrow1$. Moreover, this convergence can be strengthened to $C^k$ convergence for every fixed integer $k\geq1$, including at the endpoints on the horizontal axis. The proof idea is to combine the concentration of both $\omg_p\,\dd\bfx$ and $\omg_p^p\,\dd\bfx$ established in the proof of Lemma~\ref{lem:p1_mass} with the Euler--Lagrange relation \eqref{eq: EL} and the multiplier formulas \eqref{eq:mult} to obtain uniform decay of the vorticity away from the concentration point. The free boundaries $\Gmm_p$ are the zero sets of the quotients $\Phi_p=(\psi[\omg_p]-W_px_2)/x_2$, extended continuously to the axis. The explicit limiting quotient $\Phi_*=(\psi_*-W_*x_2)/x_2$ is positive inside $\Gamma_*$ and negative outside. Thus, strengthening $\Phi_p\to\Phi_*$ to uniform convergence away from the concentration region shows that the free boundaries $\Gamma_p$ converge to $\Gamma_*$. Near this curve, the Euler--Lagrange relation and local elliptic bootstrapping further strengthen the quotient convergence to $C^k$ for each fixed $k$, since $1/(p-1)\to\ift$. The implicit function theorem transfers this convergence to the boundary graphs. Providing full details would considerably lengthen the paper, so we restrict ourselves to the above outline.
\end{rem}

 \bibliography{Sadovskii}
 \bibliographystyle{abbrv}

\clearpage
\appendix

\section{Green function estimates}
\label{app:convexity-estimates}

Fix $\omg=\bfone_\Omg\in\calS_{1,1}^{cen}(\ift)$, and let $l$ and $R$ be as in Lemma~\ref{lem: connected core all p}. Write $\psi:=\psi[\omg]$ and recall $\phi=\psi/x_2$ from \eqref{eq: stream function quotient}. For the kernel $G_l$ defined in the proof of Lemma~\ref{lem:patch-convexity}, we prove
\begin{equation}\label{conv:kernel-order}
 \begin{aligned}
 \rd_{x_2}G_l(x_2,t)&<0\qqd(0<t<x_2<R),\\
 \rd_{x_2}G_l(x_2,t)&>0\qqd(0<x_2<t<R).
 \end{aligned}
\end{equation}
Write $y=x_2$. The Euler--Lagrange relation \eqref{eq: EL} gives
\begin{equation}\label{conv:appendix-boundary-value}
 \phi(l(y),y)=W_\ift\qquad(0<y<R).
\end{equation}
\textbf{Step I} proves the first sign using \eqref{conv:slope-first}. For the second sign, \textbf{Step II} gives a lower bound for $l'\phi_{x_1}$ on the boundary. We then estimate the contributions from $0<\tau<t$ and $t<\tau<R$ in \textbf{Steps III} and~\textbf{IV}, and combine them with \eqref{conv:appendix-boundary-value} to obtain a contradiction in \textbf{Step V}.

Define
\begin{equation}\label{conv:quotient-kernel}
\begin{aligned}
 \wht G(c,y;\tau)&:=\f{G((c,y),(0,\tau))}{y},\\
 \phi(x_1,y)&=\int_0^R\int_{-l(\tau)}^{l(\tau)}
       \wht G(x_1-\xi,y;\tau)\,\dd\xi\,\dd\tau,\\
 G_l(y,t)&=\wht G(l(y)-l(t),y;t)+\wht G(l(y)+l(t),y;t).
\end{aligned}
\end{equation}
Subscripts $c$, $y$, and $\tau$ on $\wht G$ denote derivatives in its first, second, and third arguments, respectively. The function $\wht G$ is even in $c$. The Green function formula \eqref{eq: half-plane Green function} gives
\begin{equation}\label{conv:Green-signs}
\begin{aligned}
 \wht G&=\f\tau{2\pi}\int_{-1}^1\f{\dd u}{c^2+y^2+\tau^2-2y\tau u},\\
 \wht G_y&=-\f\tau\pi\int_{-1}^1\f{y-\tau u}{(c^2+y^2+\tau^2-2y\tau u)^2}\,\dd u<0\qqd(y>\tau),\\
 \wht G_c&=-\f{2c\tau}{\pi[c^2+(y-\tau)^2][c^2+(y+\tau)^2]}\le0\qqd(c\ge0),\\
 \wht G_\tau&=\f{c^2+y^2-\tau^2}{\pi[c^2+(y-\tau)^2][c^2+(y+\tau)^2]}>0\qqd(y>\tau).
\end{aligned}
\end{equation}

\medskip\noindent\textbf{Step I: The sign for $0<t<y<R$.}
We combine the two terms in \eqref{conv:quotient-kernel} into a single kernel, to which \eqref{conv:Green-signs} applies. By \eqref{conv:slope-first},
$$
 \f{\dd}{\dd y}\{l(y)^2+y^2\}=2\{l(y)l'(y)+y\}<0.
$$
To combine the two terms in $G_l$, note the identity
$$\begin{aligned}
 &\{(l(y)-l(t))^2+(y\pm t)^2\}\{(l(y)+l(t))^2+(y\pm t)^2\}\\
 &\qqd=[l(t)^2+t^2-l(y)^2-y^2]^2
       +4\{l(t)^2+t^2\}y^2+4\{l(y)^2+y^2\}t^2\\
 &\qqd\quad\pm4\{l(t)^2+t^2+l(y)^2+y^2\}yt
\end{aligned}$$
which allows us to write
\begin{equation}\label{conv:combined-kernel}
\begin{aligned}
 G_l(y,t)=\wht G\Biggl(
 &\f{l(t)}2\left\{1-\f{l(y)^2+y^2}{l(t)^2+t^2}\right\},y;\\
 &\f t2\left\{1+\f{l(y)^2+y^2}{l(t)^2+t^2}\right\}\Biggr).
\end{aligned}
\end{equation}
Since $l(y)^2+y^2\le l(t)^2+t^2$, the source height in this expression is at most $t<y$.
Differentiating and using \eqref{conv:Green-signs}, we have
$$
 \rd_yG_l(y,t)=\wht G_y
 +\f{l(y)l'(y)+y}{l(t)^2+t^2}
       \{-l(t)\wht G_c+t\wht G_\tau\}<0,
$$
where the derivatives on the right are evaluated at the arguments in \eqref{conv:combined-kernel}. This
proves the first sign in \eqref{conv:kernel-order}.

\medskip\noindent\textbf{Step II: A lower bound on the boundary.}
We prove the following estimate, which will contradict the upper bound obtained in \textbf{Step V}:
\begin{equation}\label{conv:boundary}
 -\phi_y(l(y),y)=l'(y)\phi_{x_1}(l(y),y)>\f14\qquad(0<y<R).
\end{equation}
For $u>0$ and $y\ne\tau$, direct integration of \eqref{conv:Green-signs} gives the identities below, where $\arctan$ denotes
the principal arctangent:
\begin{equation}\label{conv:horizontal-primitives}
\begin{aligned}
 \int_0^u\rd_y\{y\wht G(\xi,y;\tau)\}\,\dd\xi
 &=\f1{2\pi}\left\{\arctan\f{u}{y+\tau}-\arctan\f{u}{y-\tau}\right\},\\
 \int_0^u[-\wht G_y(\xi,y;\tau)]\,\dd\xi
 &=\f uy\wht G(u,y;\tau)+\f\tau{2\pi y^2}
       \left\{\arctan\f{u}{y+\tau}+\arctan\f{u}{y-\tau}\right\}.
\end{aligned}
\end{equation}
The first integral is bounded in absolute value by $1/2$. This bound and the local integrability
of the logarithm justify differentiation under the source integrals. The value at the single
height $\tau=y$ does not affect these integrals.

If $u,v>0$ and $uv=(y-\tau)(y+\tau)>0$, then
$$
 \arctan\f{u}{y+\tau}+\arctan\f{v}{y-\tau}
 =\arctan\f{v}{y+\tau}+\arctan\f{u}{y-\tau}=\f\pi2.
$$
Applying \eqref{conv:horizontal-primitives} on the two intervals $[-u,0]$ and $[0,v]$ therefore gives
$$
 \int_{-u}^v[-\wht G_y(\xi,y;\tau)]\,\dd\xi
 =\f\tau{2y^2}+\f{u\wht G(u,y;\tau)+v\wht G(v,y;\tau)}y>\f\tau{2y^2}.
$$
Since $-\wht G_y>0$ for $\tau<y$ by \eqref{conv:Green-signs}, enlarging the interval gives
\begin{equation}\label{conv:horizontal-lower}
 \int_{-u}^v[-\wht G_y(\xi,y;\tau)]\,\dd\xi>\f\tau{2y^2}
 \qquad(u,v>0,\ uv\ge y^2-\tau^2>0).
\end{equation}
For $0<u<v$
and $0<y<\tau$ with $uv\ge\tau^2-y^2$, we next show that $\int_u^v[-\wht G_y]\,\dd\xi\ge0$.
Integrating in the horizontal variable, we have
\begin{equation}\label{conv:horizontal-arctangent}
 \int_u^v\wht G(\xi,y;\tau)\,\dd\xi
 =\f1{2\pi y}\int_{\tau-y}^{\tau+y}
       \arctan\f{(v-u)r}{r^2+uv}\,\dd r.
\end{equation}
For $\tau-y\le r\le\tau+y$, the identity
$$\begin{aligned}
 &\f r{r^2+uv}
 -\f{\tau+y-r}{2y}\f{\tau-y}{(\tau-y)^2+uv}
 -\f{r-\tau+y}{2y}\f{\tau+y}{(\tau+y)^2+uv}\\
 &=\f{(r-\tau+y)(\tau+y-r)
          \{(uv-\tau^2+y^2)r+2\tau uv\}}
 {(r^2+uv)\{(\tau-y)^2+uv\}\{(\tau+y)^2+uv\}}\ge0
\end{aligned}$$
shows that $r/(r^2+uv)$ lies above its endpoint chord. Since $v-u>0$ and $\arctan$ is increasing
and concave, the integrand in \eqref{conv:horizontal-arctangent} also lies above its endpoint chord. Integrating this inequality and differentiating \eqref{conv:horizontal-arctangent}, we obtain
\begin{equation}\label{conv:horizontal-nonnegative}
\begin{aligned}
 &\int_u^v[-\wht G_y(\xi,y;\tau)]\,\dd\xi\\
 &=\f1{2\pi y^2}\left[\int_{\tau-y}^{\tau+y}
       \arctan\f{(v-u)r}{r^2+uv}\,\dd r\right.\\
 &\qquad\left.-y\left\{
       \arctan\f{(v-u)(\tau-y)}{(\tau-y)^2+uv}
       +\arctan\f{(v-u)(\tau+y)}{(\tau+y)^2+uv}\right\}\right]\ge0.
\end{aligned}
\end{equation}
The case $u=v$ is immediate.

By \eqref{conv:slope-first},
$$\begin{aligned}
 (l(\tau)-l(y))(l(\tau)+l(y))&\ge y^2-\tau^2\qqd(\tau<y),\\
 (l(y)-l(\tau))(l(y)+l(\tau))&\ge\tau^2-y^2\qqd(\tau>y).
\end{aligned}$$
For $\tau<y$, apply \eqref{conv:horizontal-lower} with $u=l(\tau)-l(y)$ and $v=l(\tau)+l(y)$. For $\tau>y$, apply \eqref{conv:horizontal-nonnegative} with $u=l(y)-l(\tau)$ and $v=l(y)+l(\tau)$. Thus
$$
 -\phi_y(l(y),y)
 =\int_0^R\int_{l(y)-l(\tau)}^{l(y)+l(\tau)}
       [-\wht G_y(\xi,y;\tau)]\,\dd\xi\,\dd\tau
 >\int_0^y\f\tau{2y^2}\,\dd\tau=\f14.
$$
Differentiating \eqref{conv:appendix-boundary-value} now proves \eqref{conv:boundary}.

\medskip\noindent\textbf{Step III: Contributions from $0<\tau<t$.}
Fix $0<y<t<R$. We need two estimates for the sources below $t$: their contribution to $-\phi_{x_1}$, and their contribution to the change from $\phi(l(y),y)$ to $\phi(l(t),t)$.

\medskip\noindent\textit{(Claim 1) For $x_1>0$ and $0<y<t<R$, we have
\begin{equation}\label{conv:near-bound}
 \int_0^t\{\wht G(x_1-l(\tau),y;\tau)
               -\wht G(x_1+l(\tau),y;\tau)\}\,\dd\tau<\f{t}{3y}.
\end{equation}}

\medskip\noindent\textit{Proof of (Claim 1).} By \eqref{eq: half-plane Green function} and the monotonicity in $c$ from \eqref{conv:Green-signs},
$$\begin{aligned}
 &\int_0^t\{\wht G(x_1-l(\tau),y;\tau)
               -\wht G(x_1+l(\tau),y;\tau)\}\,\dd\tau\\
 &\qquad\le\f1{2\pi y}\int_0^t\log\f{y+\tau}{|y-\tau|}\,\dd\tau
       \qqd(x_1>0).
\end{aligned}$$
The logarithmic integral satisfies
$$\begin{aligned}
 \int_0^t\log\f{y+\tau}{|y-\tau|}\,\dd\tau
 &=(t+y)\log(t+y)-(t-y)\log(t-y)-2y\log y\\
 &=\int_0^y\log\f{t^2-s^2}{s^2}\,\dd s
 \le-2\int_0^y\log(s/t)\,\dd s\\
 &=2y\{1-\log(y/t)\}\le2t.
\end{aligned}$$
Using $\pi>3$ gives \eqref{conv:near-bound}. This proves \textit{(Claim 1)}.

\medskip\noindent\textit{(Claim 2) For $0<y<t<R$, we have
\begin{equation}\label{conv:lower-source-change}
\begin{aligned}
 &\int_0^t\int_{-l(\tau)}^{l(\tau)}
       \{\wht G(l(t)-\xi,t;\tau)-\wht G(l(y)-\xi,y;\tau)\}
                      \,\dd\xi\,\dd\tau\\
 &\qquad>-\f{t-y}2.
\end{aligned}
\end{equation}}

\medskip\noindent\textit{Proof of (Claim 2).} We separate the horizontal change at height $y$ from the vertical change at $x_1=l(t)$. To estimate the latter, take $y<z<t$. By \eqref{conv:slope-first}, $l(\tau)\ge l(t)$ for $0<\tau<t$. When $\tau<z$, \eqref{conv:Green-signs} and \eqref{conv:horizontal-primitives} imply
$$
 0\le\int_0^v[-\wht G_y(\xi,z;\tau)]\,\dd\xi
 \le\int_0^\ift[-\wht G_y(\xi,z;\tau)]\,\dd\xi=\f\tau{2z^2}
 \qqd(v\ge0).
$$
When $\tau>z$, integrating \eqref{conv:Green-signs} in $\xi$ gives
$$\begin{aligned}
 \int_0^v\wht G(\xi,z;\tau)\,\dd\xi
 &=\f1{2\pi}\int_{-1}^1\arctan\f v{\tau+zu}\,\dd u,\\
 \int_0^v\wht G_y(\xi,z;\tau)\,\dd\xi
 &=\f v{2\pi}\int_0^1u\left\{\f1{(\tau-zu)^2+v^2}
                              -\f1{(\tau+zu)^2+v^2}\right\}\,\dd u\ge0.
\end{aligned}$$
Consequently,
\begin{equation}\label{conv:lower-source-vertical}
 -\int_0^t\int_{l(t)-l(\tau)}^{l(t)+l(\tau)}
       \wht G_y(\xi,z;\tau)\,\dd\xi\,\dd\tau
 \le\int_0^z\f\tau{z^2}\,\dd\tau=\f12.
\end{equation}
The change in \eqref{conv:lower-source-change} splits into
$$\begin{aligned}
 &\int_{l(t)}^{l(y)}\int_0^t
   \{\wht G(r-l(\tau),y;\tau)-\wht G(r+l(\tau),y;\tau)\}\,\dd\tau\,\dd r\\
 &\quad+\int_y^t\int_0^t\int_{l(t)-l(\tau)}^{l(t)+l(\tau)}
    \wht G_y(\xi,z;\tau)\,\dd\xi\,\dd\tau\,\dd z.
\end{aligned}$$
The first term follows by the horizontal integration in \eqref{conv:P-integral}; it is strictly positive because $l(y)>l(t)$ and the kernel difference is positive for every $r>0$ and $0<\tau<t$, by \eqref{conv:Green-signs}. The second term is at least $-(t-y)/2$ by \eqref{conv:lower-source-vertical}. This proves \textit{(Claim 2)}.

\medskip\noindent\textbf{Step IV: Kernel estimates for $t<\tau<R$.}
In \textbf{Step V}, we will suppose that $\f{\dd}{\dd y}\wht G(l(y)-l(t),y;t)\le0$. Since $l'<0$ and $\wht G_c<0$, this forces $\wht G_y(l(y)-l(t),y;t)<0$. The next claim will then give a lower bound for $l(y)-l(t)$ and a bound on the derivative ratio that controls $-l'(y)$. We will use the lower bound to apply \textit{(Claim 4)} to the contribution from $t<\tau<R$.

\medskip\noindent\textit{(Claim 3) For $0<y<t$ and $c>0$, with derivatives evaluated at $(c,y;t)$,
\begin{equation}\label{conv:eq:coupled-threshold}
 \wht G_y<0\quad\Longrightarrow\quad
 \begin{cases}
 c>(t^2-y^2)/(\sqrt3t),\\
 \f{\wht G_y}{\wht G_c}\left\{\f{4(t-y)}c+\f{4t}{3y}\right\}<1.
 \end{cases}
\end{equation}}
\medskip\noindent\textit{Proof of (Claim 3).} Assume $\wht G_y(c,y;t)<0$. By homogeneity, it suffices to prove the two conclusions for $t=1$:
$$
 \wht G(tc,ty;t)=t^{-1}\wht G(c,y;1).
$$
To estimate the derivative ratio, set
$$
 q=\tanh\{\pi G((c,y),(0,1))\}\in(0,1).
$$
Then \eqref{eq: half-plane Green function} gives
$$
 q+q^{-1}=\f{c^2+y^2+1}y,\qqd
 c^2=\f{(y-q)(1-qy)}q,\qqd 0<q<y<1.
$$
Differentiating the first identity with respect to $c$ and $y$, we have
$$
 q_c=-\f{2cq^2}{y(1-q^2)},\qqd
 q_y=\f{q(1+q^2-2qy)}{y(1-q^2)}.
$$
Since $\wht G(c,y;1)=\tanh^{-1}q/(\pi y)$, it follows that
$$\begin{aligned}
 c\f{\wht G_y}{\wht G_c}
 &=\f{cq_y}{q_c}-\f{c(1-q^2)}{yq_c}\tanh^{-1}q\\
 &=y-\f{1+q^2}{2q}
   +\f{(1-q^2)^2}{2q^2}\tanh^{-1}q.
\end{aligned}$$
We estimate $\tanh^{-1}q$ by
$$
 \tanh^{-1}q
 =q+\int_0^q\f{u^2}{1-u^2}\,\dd u
 <q+\f{q^3}{3(1-q^2)},
$$
and therefore
$$
 0<c\f{\wht G_y}{\wht G_c}
 <y-\f{q(4-q^2)}3=\f{3y-4q+q^3}3.
$$
In particular, $3(y-q)>q(1-q^2)$, and hence
$$
 3c^2=\f{3(y-q)(1-qy)}q
 >(1-q^2)(1-qy)>(1-y^2)^2.
$$
For the second conclusion, the arithmetic--geometric mean inequality yields
$$
 2qc=2\sqrt{(y-q)q(1-qy)}
 \le(y-q)+q(1-qy)=y(1-q^2).
$$
Therefore
$$
 \f{\wht G_y}{\wht G_c}
 \left\{\f{4(1-y)}c+\f4{3y}\right\}
 <\f{(3y-4q+q^3)\{12q(1-y)+2(1-q^2)\}}{9qc^2}<1.
$$
To check the last inequality, substitute $qc^2=(y-q)(1-qy)$ and observe that the denominator minus
the numerator has the positive expansion
$$\begin{aligned}
 &9(y-q)(1-qy)
  -(3y-4q+q^3)\{12q(1-y)+2(1-q^2)\}\\
 &=2\{y-q-3q(1-y)\}^2
   +\{(1-2q)^2+2q^3\}(y-q)^2\\
 &\quad+\{3(1-3q)^2+q(1-4q)^2+q^2\}(y-q)(1-y)\\
 &\quad+2q(1-q+7q^2)(1-y)^2>0.
\end{aligned}$$
Rescaling proves both conclusions of \eqref{conv:eq:coupled-threshold}. This proves \textit{(Claim 3)}.

The next estimate compares the kernel at the two boundary points. In \textbf{Step V}, we will apply it with $c=l(y)-l(t)$ and $d=l(y)-\xi$, and integrate over $|\xi|<l(\tau)$ and $t<\tau<R$.

\medskip\noindent\textit{(Claim 4) For $0<y<t<\tau$ and $d\ge c\ge(t^2-y^2)/(\sqrt3t)$, we have
\begin{equation}\label{conv:Green-secant}
 \wht G(d-c,t;\tau)-\wht G(d,y;\tau)\ge-\f c2\wht G_c(d,y;\tau).
\end{equation}}
\medskip\noindent\textit{Proof of (Claim 4).} The integral representation of $\wht G$ in \eqref{conv:Green-signs} is convex in the squared
horizontal coordinate. More precisely, for $0<c\le d$ and $\tau>y$, we have
\begin{equation}\label{conv:squared-coordinate-bound}
\begin{aligned}
 &\wht G\bigl(\sqrt{d(d-c)},y;\tau\bigr)-\wht G(d,y;\tau)+\f c2\wht G_c(d,y;\tau)\\
 &\qquad=\f{\tau c^2d^2}{2\pi}\int_{-1}^1
 \f{\dd u}{\{d(d-c)+y^2+\tau^2-2y\tau u\}\{d^2+y^2+\tau^2-2y\tau u\}^2}\ge0.
\end{aligned}
\end{equation}
{
To prove \eqref{conv:Green-secant}, we apply the minimum principle to
$$
 \wht G(d-c,t;\tau)-\wht G(d,y;\tau)+\f c2\wht G_c(d,y;\tau).
$$
By \eqref{eq: half-plane Green function}, this function is harmonic in $(d,\tau)$ on $d>c$, $\tau>t$ and tends uniformly to zero at infinity. It remains to check its values on the two boundary rays. On $d=c$, combining \eqref{conv:squared-coordinate-bound} with
$$
 \wht G_y(0,z;\tau)=\f{2\tau z}\pi\int_0^1\f{u^2\,\dd u}{(\tau^2-z^2u^2)^2}>0
 \qqd(0<z<\tau)
$$
gives
$$
 \wht G(c,y;\tau)-\f c2\wht G_c(c,y;\tau)\le \wht G(0,y;\tau)\le \wht G(0,t;\tau).
$$

On the other ray, $\tau=t$, the scaling $\wht G(td,tz;t)=t^{-1}\wht G(d,z;1)$ reduces the
calculation to $t=1$. Inequality~\eqref{conv:squared-coordinate-bound} then reduces the assertion to
$$
 \wht G(e,1;1)>\wht G\bigl(\sqrt{e(e+c)},y;1\bigr)
 \qqd\left(e>0,\ c\ge\f{1-y^2}{\sqrt3}\right).
$$
The right side decreases with $c$, so it is enough to take $c=(1-y^2)/\sqrt3$.
At this value,
$$\begin{aligned}
 &\f{\dd}{\dd e}\left\{\wht G(e,1;1)-\wht G\bigl(\sqrt{e(e+c)},y;1\bigr)\right\}\\
 &=-\f{c\left\{e(\sqrt3e-2)^2+\f{2c}3(\sqrt3e-3)^2\right\}}
 {\pi e(e^2+4)\{e^2+ce+(1-y)^2\}\{e^2+ce+(1+y)^2\}}<0.
\end{aligned}$$
Since both Green functions tend to zero as $e\to\ift$, their difference is positive. The same
comparison holds for every larger $c$. Taking $e=d-c$ and using \eqref{conv:squared-coordinate-bound}, we obtain
\eqref{conv:Green-secant} on $\tau=t$. At the corner $(c,t)$, the first kernel has a positive
logarithmic singularity. Rescaling the boundary calculation and applying the minimum principle on
truncated quadrants proves \eqref{conv:Green-secant}. This proves \textit{(Claim 4)}.

\medskip\noindent\textbf{Step V: The sign for $0<y<t<R$.}
We now combine \textit{(Claims 1--4)} with \eqref{conv:appendix-boundary-value} to contradict the lower bound \eqref{conv:boundary}. By \eqref{conv:quotient-kernel} and \eqref{conv:reflected-order}, it suffices to prove $\f{\dd}{\dd y}\wht G(l(y)-l(t),y;t)>0$. Suppose this derivative is nonpositive.
Since $l'<0$ and $\wht G_c<0$,
\begin{equation}\label{conv:contradiction-ratio}
\begin{aligned}
 0&\ge\wht G_y(l(y)-l(t),y;t)
       +l'(y)\wht G_c(l(y)-l(t),y;t),\\
 \wht G_y(l(y)-l(t),y;t)&<0,\qqd
 0<-l'(y)\le\f{\wht G_y}{\wht G_c}(l(y)-l(t),y;t).
\end{aligned}
\end{equation}

The first conclusion of \eqref{conv:eq:coupled-threshold} implies $l(y)-l(t)>(t^2-y^2)/(\sqrt3t)$.
For $t<\tau<R$ and $|\xi|<l(\tau)$, we have $l(y)-\xi\ge l(y)-l(t)$; hence \eqref{conv:Green-secant}
applies with $d=l(y)-\xi$ and $c=l(y)-l(t)$:
$$
 \wht G(l(t)-\xi,t;\tau)-\wht G(l(y)-\xi,y;\tau)
 \ge\f{l(y)-l(t)}2[-\wht G_c(l(y)-\xi,y;\tau)].
$$
Integrating over $t<\tau<R$ and using \eqref{conv:lower-source-change} for $0<\tau<t$, we have
\begin{equation}\label{conv:boundary-change-comparison}
\begin{aligned}
 0&=\phi(l(t),t)-\phi(l(y),y)\\
 &>-\f{t-y}2+\f{l(y)-l(t)}2
       \int_t^R\int_{-l(\tau)}^{l(\tau)}
          [-\wht G_c(l(y)-\xi,y;\tau)]\,\dd\xi\,\dd\tau.
\end{aligned}
\end{equation}
The equality follows from \eqref{conv:appendix-boundary-value}. Combining \eqref{conv:boundary-change-comparison} with \eqref{conv:near-bound} and the horizontal integration in \eqref{conv:P-integral}, we obtain
\begin{equation}\label{conv:boundary-horizontal-upper}
\begin{aligned}
 -\phi_{x_1}(l(y),y)
 &=\int_0^t\{\wht G(l(y)-l(\tau),y;\tau)
                    -\wht G(l(y)+l(\tau),y;\tau)\}\,\dd\tau\\
 &\quad+\int_t^R\int_{-l(\tau)}^{l(\tau)}
          [-\wht G_c(l(y)-\xi,y;\tau)]\,\dd\xi\,\dd\tau\\
 &<\f{t}{3y}+\f{t-y}{l(y)-l(t)}.
\end{aligned}
\end{equation}
Finally, evaluate the kernel derivatives at $(l(y)-l(t),y;t)$. Using \eqref{conv:boundary}, \eqref{conv:boundary-horizontal-upper}, \eqref{conv:contradiction-ratio}, and \eqref{conv:eq:coupled-threshold}, in that order, we have
$$\begin{aligned}
 1<4l'(y)\phi_{x_1}(l(y),y)
 &<-l'(y)\left\{\f{4(t-y)}{l(y)-l(t)}+\f{4t}{3y}\right\}\\
 &\le\f{\wht G_y}{\wht G_c}
       \left\{\f{4(t-y)}{l(y)-l(t)}+\f{4t}{3y}\right\}<1.
\end{aligned}$$
This contradiction proves the desired sign. Together with \eqref{conv:reflected-order}, it completes
the proof of \eqref{conv:kernel-order}.

\clearpage
\section{Numerical methods}
\label{app:num-scheme}

This appendix describes the numerical procedures used in
Section~\ref{sec:numer}: the representation by horizontal
widths, projected energy ascent, and EL correction and
reconstruction. We also give the initial profiles and explain the
modifications used for the patch and for concentration as $p\downarrow1$.
These choices illustrate one way to implement the variational approach
using the geometric results of this paper.
}

\subsection{Representation and discretization}
\label{app:num-scheme-energy}

\subsubsection{Reduction to horizontal widths}
The Steiner symmetry in Theorem~\ref{thm: ACJSW}(ii), together with
the strict decrease for finite $p$ in Theorem~\ref{thm:vor_dist},
allows us to describe the horizontal superlevel sets by
\[
\set{x_1\in\bbR:\omg(x_1,s)>c}=(-l_c(s),l_c(s)),
\qquad c\geq0,\quad s>0.
\]
We set $l_c(s)=0$ when the slice is empty. The widths must satisfy
$l_{c_2}(s)\leq l_{c_1}(s)$ whenever $c_1<c_2$, so that the intervals
are nested.
{
The layer-cake representation and the two
constraints then take the form
\begin{equation}\label{eq:num-continuous-layers}
\begin{aligned}
\omg(x_1,s)&=\int_0^\ift\bfone_{\{|x_1|<l_c(s)\}}\,\dd c,\\
\int_\domain x_2\omg&=2\int_0^\ift\int_0^\ift s l_c(s)\,\dd c\,\dd s=1,\\
\int_\domain\omg^p&=2p\int_0^\ift\int_0^\ift c^{p-1}l_c(s)\,\dd c\,\dd s=1\qquad(p<\ift).
\end{aligned}
\end{equation}
Thus both constraints are linear in the widths $l_c(s)$. For the patch case $p=\ift$, all nonempty levels have the same width $l=l_0$;
only the impulse constraint remains to be imposed.

The layer-cake representation of the vorticity expresses the kinetic energy as
\[
E(\omg)=\frac12\iiiint_{(0,\ift)^4}
K(l_c(s),l_{c'}(t);s,t)\,\dd c\,\dd c'\,\dd s\,\dd t,
\] where
\[
K(a,b;s,t)=\int_{-a}^{a}\int_{-b}^{b}
G((x,s),(z,t))\,\dd z\,\dd x,\qquad
G((x,s),(z,t))=\frac1{4\pi}
\log\frac{(x-z)^2+(s+t)^2}{(x-z)^2+(s-t)^2}.
\]
Indeed, we can evaluate $K$ explicitly. Define
\[
F(\eta,r)=\frac{r^2-\eta^2}{2}\log(r^2+\eta^2)
 +2\eta r\arctan(r/\eta)-\frac32r^2,
\qquad \eta>0,\quad r\geq0.
\]
It satisfies $\partial_r^2F(\eta,r)=\log(r^2+\eta^2)$ and
$\partial_rF(\eta,0)=0$.
At $\eta=0$, use $F(0,r)=r^2\log r-\frac32r^2$, with $F(0,0)=0$.
Writing $B_{s,t}(r):=F(s+t,r)-F(|s-t|,r)$, the two horizontal
integrations give
\begin{equation}\label{eq:num-scheme-kernel}
K(a,b;s,t)=\frac{B_{s,t}(a+b)-B_{s,t}(|a-b|)}{2\pi}.
\end{equation}
This expression remains finite and continuous at $s=t$, including
$a=b$.

The layer-cake representation also expresses the stream function as
\[
\psi[\omg](x_1,s)=\iint_{(0,\ift)^2}
K_\psi(l_c(t),x_1;s,t)\,\dd c\,\dd t,
\qd\text{where}\qd
K_\psi(a,x_1;s,t):=\int_{-a}^{a}G((x_1,s),(z,t))\,\dd z.
\]
To evaluate $K_\psi$ explicitly, define
\[
H(\eta,r)=r\log(r^2+\eta^2)-2r+2\eta\arctan(r/\eta),
\qquad \eta>0,\quad r\in\bbR.
\]
Then $\partial_rH(\eta,r)=\log(r^2+\eta^2)$, and
$H(\eta,r)=\partial_rF(\eta,r)$ for $r\geq0$.
At $\eta=0$, set $H(0,r)=2r\log|r|-2r$ for $r\neq0$ and
$H(0,0)=0$. Writing $C_{s,t}(r):=H(s+t,r)-H(|s-t|,r)$ for
$r\in\bbR$, the integrated kernel is
\begin{equation}\label{eq:num-scheme-stream-kernel}
K_\psi(a,x_1;s,t)
=\frac{C_{s,t}(x_1+a)-C_{s,t}(x_1-a)}{4\pi}.
\end{equation}
This kernel remains finite and continuous even when $s=t$ and
$x_1=\pm a$. The horizontal integrations thus remove the logarithmic
singularity and simplify the numerical evaluation of both the energy
and the stream function.

\subsubsection{Discretization}
We divide the chosen ranges of the vertical coordinate $s=x_2$ and
the vorticity level $c$ into intervals. Denote their endpoints by
$s_{i-1/2},s_{i+1/2}$ and $c_{k-1/2},c_{k+1/2}$, respectively,
with $s_{1/2}=c_{1/2}=0$. We use the midpoints and interval lengths
\[
\begin{aligned}
s_i&=\frac{s_{i-1/2}+s_{i+1/2}}2,
&\Delta s_i&=s_{i+1/2}-s_{i-1/2},\\
c_k&=\frac{c_{k-1/2}+c_{k+1/2}}2,
&\Delta c_k&=c_{k+1/2}-c_{k-1/2}.
\end{aligned}
\]
Thus $s_i$ is a vertical position and $c_k$ is a vorticity value.
The horizontal half-width sampled at this pair is $l_{c_k}(s_i)$,
and we approximate the vorticity by
\[
\omg_h(x_1,s_i)=\sum_k\Delta c_k
\bfone_{\{|x_1|<l_{c_k}(s_i)\}}.
\]
Thus each value $l_{c_k}(s_i)$ represents the widths throughout the
corresponding level interval in the layer-cake integral. The normalization constraints \eqref{eq:num-continuous-layers} become
\begin{equation}\label{eq:num-scheme-normalizations}
\begin{aligned}
2\sum_{i,k}(\Delta s_i\Delta c_k)\,s_i\,l_{c_k}(s_i)&=1,\\
2\sum_{i,k}\Delta s_i\bigl(c_{k+1/2}^p-c_{k-1/2}^p\bigr)
\,l_{c_k}(s_i)&=1.
\end{aligned}
\end{equation}

Let $L=(l_{c_k}(s_i))_{i,k}$ denote the array of sampled widths.
The discrete energy and source potential are
\begin{align}
E_h(L)&=\frac12\sum_{i,k,j,\ell}
 \Delta s_i\Delta c_k\,\Delta s_j\Delta c_\ell\,
 K(l_{c_k}(s_i),l_{c_\ell}(s_j);s_i,s_j),\label{eq:num-scheme-energy}\\
\psi_h[L](x_1,s)&=\sum_{j,\ell}\Delta s_j\Delta c_\ell
 K_\psi(l_{c_\ell}(s_j),x_1;s,s_j).
 \label{eq:num-scheme-potential}
\end{align}
Here $K$ and $K_\psi$ are evaluated using the explicit formulas
\eqref{eq:num-scheme-kernel} and \eqref{eq:num-scheme-stream-kernel}.
}
Only the vertical coordinate and the vorticity level have been
discretized; the horizontal integrations remain explicit.

For the weighted levels $d$ in \eqref{eq:num-weighted-widths}, we
apply the same construction to $\omg(x_1,s)/s^q$, where $q=1/(p-1)$.
The weighted-level intervals are $[d_{k-1/2},d_{k+1/2}]$, with
$d_{1/2}=0$ and lengths $\Delta d_k=d_{k+1/2}-d_{k-1/2}$.
We use their midpoints $d_k=(d_{k-1/2}+d_{k+1/2})/2$, except for
the large-$p$ choice in \eqref{eq:num-large-p-levels}.
At the vertical position $s_i$, $m_{d_k}(s_i)$ is the horizontal
half-width of the superlevel set
$\{x_1:\omg(x_1,s_i)/s_i^q>d_k\}$.
The vorticity approximation is
\[
\omg_h(x_1,s_i)=s_i^q\sum_k\Delta d_k
\bfone_{\{|x_1|<m_{d_k}(s_i)\}}.
\]
The normalization constraints become
\begin{equation}\label{eq:num-scheme-weighted-normalizations}
\begin{aligned}
2\sum_{i,k}(\Delta s_i\Delta d_k)\,s_i^{q+1}\,m_{d_k}(s_i)&=1,\\
2\sum_{i,k}\Delta s_i\bigl(d_{k+1/2}^p-d_{k-1/2}^p\bigr)
\,s_i^{pq}\,m_{d_k}(s_i)&=1.
\end{aligned}
\end{equation}

Let $M=(m_{d_k}(s_i))_{i,k}$ denote the array of weighted-level widths.
Its energy $E_h(M)$ and potential
$\psi_h[M]$ are given by \eqref{eq:num-scheme-energy}--\eqref{eq:num-scheme-potential}
with $l_{c_k}(s_i)$ replaced by $m_{d_k}(s_i)$ and
each weight $\Delta s_i\Delta c_k$ replaced by
$s_i^q\Delta s_i\Delta d_k$.

\subsection{Projection, energy ascent, and EL reconstruction}
\label{app:num-scheme-el}

\subsubsection{Projected energy ascent}
\label{app:num-scheme-projection}
For finite $p$, let $L=(L_{i,k})_{i,k}$ be the matrix of sampled widths,
where $L_{i,k}=l_{c_k}(s_i)$. The first index $i$ specifies the vertical
position $s_i$, and the second index $k$ specifies the vorticity level
$c_k$. With $N_s$ vertical positions and $N_c$ levels, we have
$L\in\bbR^{N_s\times N_c}$. We use the Euclidean inner product
$\langle A,B\rangle=\sum_{i,k}A_{i,k}B_{i,k}$.
The discrete energy \eqref{eq:num-scheme-energy} is a scalar function
of the $N_sN_c$ entries $L_{i,k}$, with the grids $\set{s_i},\set{c_k}$
held fixed. We first describe the admissible set for ordinary levels, using the
horizontal half-widths $l_c(s)$ of $\set{\omg(\cdot,s)>c}$.
{
For weighted levels, we use the half-widths $m_d(s)$ of
$\set{\omg(\cdot,s)/s^q>d}$ in \eqref{eq:num-weighted-widths};
the corresponding modifications are given below.

The bounds and nesting of the superlevel intervals define the set
$\mathcal C_0$ of widths satisfying
\[
0\leq L_{i,k+1}\leq L_{i,k}\leq L_{\max}.
\]
Let $C_1$ and $C_2$ denote the coefficient matrices of the impulse and
$L^p$ normalization constraints in \eqref{eq:num-scheme-normalizations},
respectively, so that the admissible set is written as
\[
\mathcal C=\{L\in\mathcal C_0:\langle C_1,L\rangle
=\langle C_2,L\rangle=1\}.
\]The bounds and ordering are linear inequalities, so $\mathcal C$ is
a closed, bounded convex polytope. 
The numerical energy optimization is therefore a constrained
maximization in $N_sN_c$ variables:
\[
\max_{L\in\mathcal C}E_h(L).
\]

For weighted levels, we replace $L$ by $M$, use the normalization
coefficients in \eqref{eq:num-scheme-weighted-normalizations}, and add
$M_{i+1,k}\leq M_{i,k}$ to $\mathcal C_0$ as in
\eqref{eq:num-weighted-order}. The updates and reconstruction below
also apply to $M$, using $E_h(M)$ and $\psi_h[M]$ from
Appendix~\ref{app:num-scheme-energy}.

Given admissible widths $L^n\in\mathcal C$, we take a gradient ascent
step and project the result back onto $\mathcal C$ to obtain the updated widths $L^{n+1}$:
\begin{equation}\label{eq:num-projected-energy-step}
V=L^n+\tau_n\nabla E_h(L^n),\qquad
L^{n+1}=\operatorname{proj}_{\mathcal C}(V).
\end{equation}
Here $\nabla E_h$ is the gradient
with respect to all scalar width variables.
Differentiating \eqref{eq:num-scheme-energy} using the kernels
\eqref{eq:num-scheme-kernel}--\eqref{eq:num-scheme-stream-kernel}
gives its components:
\begin{equation}\label{eq:num-width-gradient}
\begin{aligned}
\frac{\partial E_h(L)}{\partial L_{i,k}}
&=2\Delta s_i\Delta c_k\,
\psi_h[L](L_{i,k},s_i),\\
\frac{\partial E_h(M)}{\partial M_{i,k}}
&=2s_i^q\Delta s_i\Delta d_k\,
\psi_h[M](M_{i,k},s_i).
\end{aligned}
\end{equation}
The step size $\tau_n>0$ is chosen to keep
$E_h(L^{n+1})\geq E_h(L^n)$ up to numerical tolerance.
We prescribe the initial step size and halve $\tau_n$ as needed,
repeating \eqref{eq:num-projected-energy-step}. The next iteration's
starting value is adjusted from the accepted one.

The projection $\operatorname{proj}_{\mathcal C}$ chooses
the admissible widths closest to $V$ in Euclidean distance:
\begin{equation}\label{eq:num-width-projection}
\operatorname{proj}_{\mathcal C}(V)=\mathop{\rm argmin}_{L\in\mathcal C}
\frac12\sum_{i,k}|L_{i,k}-V_{i,k}|^2.
\end{equation}
For nonempty $\mathcal C$, closedness and convexity ensure
that this projection is uniquely defined. We compute this projection using Lagrange multipliers for the two
normalization constraints together with projection onto $\mathcal C_0$
for the bounds and ordering. 

\subsubsection{EL correction}
\label{app:num-scheme-el-correction}
Denoting the accepted projected energy update by
$\widetilde L^{\,n+1}$, we apply the EL map \eqref{eq:num-el-map}
to the vorticity it represents and extract the resulting superlevel
widths to modify the update.

At each $s_i$, we sample $\psi_h[\widetilde L^{\,n+1}](x_1,s_i)$
for $0\leq x_1\leq L_{\max}$ and compute $W,\kpp$ from
$E_h(\widetilde L^{\,n+1})$ using the Pohozaev formulas after
\eqref{eq:num-el-map}.
We use the Euler--Lagrange relation \eqref{eq: EL} to locate the crossing of
$(\psi_h[\widetilde L^{\,n+1}](x_1,s_i)-Ws_i)/\kpp$ with $c_k^{p-1}$
for ordinary levels.
For weighted levels, we use
$(\psi_h[\widetilde M^{\,n+1}](x_1,s_i)/s_i-W)/\kpp$ and $d_k^{p-1}$,
since $q(p-1)=1$. We locate these crossings by linear interpolation;
their $x_1$ coordinates give the new horizontal half-widths.

We project these extracted widths onto $\mathcal C$ to obtain
$L_{\rm EL}^{\,n+1}$. Since $\mathcal C$ is convex, the whole line segment
joining $\widetilde L^{\,n+1}$ and $L_{\rm EL}^{\,n+1}$ is admissible. We therefore
choose the next iterate on this segment:
\begin{equation}\label{eq:num-el-relaxation}
L^{n+1}=(1-\rho)\widetilde L^{\,n+1}+\rho L_{\rm EL}^{\,n+1},
\qquad 0\leq\rho\leq1.
\end{equation}
We reduce $\rho$ as needed to keep
$E_h(L^{n+1})\geq E_h(L^n)$, up to tolerance. The comparison is with
the previous iterate $L^n$; the energy may decrease relative
to the intermediate $\widetilde L^{\,n+1}$.

\subsubsection{Final field and its residual}
\label{app:num-scheme-final}
From the last iterate $L^{\rm fin}$, we reconstruct the vorticity
by applying the EL map once:
\begin{equation}\label{eq:num-final-el}
\omg_{\rm fin}^{\rm EL}(\bfx)
=\kpp_{\rm fin}^{-q}
\paren{\psi_{\rm fin}(\bfx)-W_{\rm fin}x_2}_+^q,
\qquad \psi_{\rm fin}=\psi_h[L^{\rm fin}].
\end{equation}
The multipliers are computed from $E_h(L^{\rm fin})$ using the
Pohozaev formulas given after \eqref{eq:num-el-map}.
We use this final field directly, without converting it back to
widths, projecting it, or rescaling it. Its normalization defects
can therefore differ from those of $L^{\rm fin}$. To trace its free boundary, including the axis contacts, we use the continuous quotient as in the proof of Lemma~\ref{lem: free boundary convergence}:
\begin{equation}\label{eq:num-boundary-quotient}
\Phi_{\rm fin}(x_1,s)=
\begin{cases}
\psi_{\rm fin}(x_1,s)/s-W_{\rm fin},&s>0,\\
\rd_{x_2}\psi_{\rm fin}(x_1,0)-W_{\rm fin},&s=0.
\end{cases}
\end{equation}
We solve $\Phi_{\rm fin}=0$, using its trace at $s=0$ to locate the contact points.
Near the top $(0,R)$, the boundary-tracing routine switches to the inverse
graph $x_2=h(x_1)$, solving this equation for $x_2$ at fixed $x_1$.
These roots are used both to plot the free boundary and to measure its distance from the computed patch, with the final vorticity held fixed.

To test the EL relation for the reconstructed field itself, we
recompute $\psi[\omg_{\rm fin}^{\rm EL}]$ with
$\omg_{\rm fin}^{\rm EL}$ as the source, keeping the same
$W_{\rm fin}$ and $\kpp_{\rm fin}$. This gives the residual
\eqref{eq:num-relative-el-l2}. For
Tables~\ref{tab:num-below-refinement} and~\ref{tab:num-weighted-refinement},
we sample the final vorticity on a separate spatial grid and
recompute its Green potential.
We treat each sampled vorticity value as constant over its surrounding
cell and integrate the Green kernel analytically over the cell.
}

\subsection{Benchmark, initial profiles, and level grids}
\label{app:num-scheme-inputs}

The profiles below are specified before projection. We sample their
level widths and apply \eqref{eq:num-width-projection} to obtain the
initial iterate.

\subsubsection{Lamb--Chaplygin dipole}
Let $c_0$ be the first positive zero of $J_1$, and set
$W_L=(c_0\sqrt{\pi})^{-1}$, $\lambda_L=W_L^{-1}$, and
$R_L=c_0\sqrt{W_L}$. The restriction to $\domain$ of the normalized Lamb--Chaplygin dipole in Theorem~\ref{thm: ACJSW}(i) is
\begin{equation}\label{eq:num-exact-lamb}
\omg_L(x_1,x_2)=
-\frac{2W_L\sqrt{\lambda_L}}{J_0(c_0)}
 J_1(\sqrt{\lambda_L}\,r)\frac{x_2}{r}\,
 \bfone_{\{r<R_L\}},\qquad r=|\bfx|.
\end{equation}
The initial guess in Figure~\ref{fig:num-p2-pure-input} is
\begin{equation}\label{eq:num-p2-input}
\omg_{\rm ini}(x_1,s)=1.6s
\left(1-\frac{(x_1/m(s))^2+s^2}{1.55^2}\right)_+,
\qquad m(s)=1+0.18\cos\frac{2\pi s}{2.2}.
\end{equation}
The factor $m(s)$ perturbs the circular support. The three other
inputs in Figure~\ref{fig:num-p2-initial} vary its horizontal extent,
vertical extent, and profile shape:
\begin{equation}\label{eq:num-p2-additional-inputs}
\begin{aligned}
\omg_{\rm ini}^{\rm wide}(x_1,s)
&=1.6s\left(1-\frac{x_1^2}{1.9^2}-\frac{s^2}{1.1^2}\right)_+,\\
\omg_{\rm ini}^{\rm tall}(x_1,s)
&=1.6s\left(1-\frac{x_1^2}{1.05^2}-\frac{s^2}{1.9^2}\right)_+,\\
\omg_{\rm ini}^{\rm tent}(x_1,s)
&=1.6s\left(1-\frac{|x_1|}{1.9}-\frac{s}{1.9}\right)_+.
\end{aligned}
\end{equation}
For the two final reconstructions in Table~\ref{tab:num-p2-methods},
the normalization errors satisfy
\[
\bigl|\|x_2\omg_{\rm fin}^{\rm EL}\|_{L^1(\domain)}-1\bigr|
<5.2\times10^{-5},\qquad
\bigl|\|\omg_{\rm fin}^{\rm EL}\|_{L^2(\domain)}-1\bigr|
<3.7\times10^{-5}.
\]

\subsubsection{The inputs for \texorpdfstring{$1<p<2$}{1 < p < 2}}
The two profiles in Figure~\ref{fig:num-below-inputs} are
\begin{equation}\label{eq:num-below-inputs}
\begin{aligned}
\omg_{\rm ini}^{(j)}(x_1,s)
&=1.6s\left(1-\frac{x_1^2}{1.55^2 B_j(s)^2}
              -\frac{s^2}{1.55^2}\right)_+,\qquad j=0,1,\\
B_0(s)&=1,\qquad
B_1(s)=1+0.6\exp\left(-\left(\frac{s-1}{0.23}\right)^2\right).
\end{aligned}
\end{equation}
The second profile widens near $s=1$.

\subsubsection{Weighted levels and large \texorpdfstring{$p$}{p}} 
\label{app:num-scheme-large-p}
In the weighted vorticity level representation $\set{\omg/s^q>d}$ in \eqref{eq:num-weighted-widths}, Theorem~\ref{thm:str_conv}(\ref{item:parameter-strong}) gives $\omg\to1$ uniformly on compact subsets of the limiting patch along the selected subsequence. Since $s^q\to1$ uniformly on those subsets as $p\to\ift$, this motivates a denser discretization of the weighted vorticity level $d$ near $d=1$. A logarithmic grid, used here in the central range, is one possible choice.

For weighted widths $M$, the EL correction via the map \eqref{eq:num-el-map}
is obtained at each $s_i$ by finding $x_1\geq0$ satisfying
\[
d_k=\frac{\omg^{\rm EL}(x_1,s_i)}{s_i^q}
=\left(\frac{\psi_h[M](x_1,s_i)/s_i-W}{\kpp}\right)_+^q,\quad
\text{i.e.,}\quad
\frac{\psi_h[M](x_1,s_i)/s_i-W}{\kpp}=d_k^{p-1},
\] where $d_k$ represents the grid interval $[d_{k-1/2},d_{k+1/2}]$. For large $p$, the slope of $d^{p-1}$ increases rapidly around $d=1$,
so the midpoint value of $d^{p-1}$ may poorly approximate its cell average.
We therefore choose $d_k$ so that $d_k^{p-1}$ equals the average of
$d^{p-1}$ over $[d_{k-1/2},d_{k+1/2}]$:
\begin{equation}\label{eq:num-large-p-levels}
d_k^{p-1}
=\frac{d_{k+1/2}^p-d_{k-1/2}^p}{p\Delta d_k}
=\frac1{\Delta d_k}\int_{d_{k-1/2}}^{d_{k+1/2}}d^{p-1}\,\dd d.
\end{equation}

For the computations in Section~\ref{subsubsec:numerical-p-above-two},
the input is \eqref{eq:num-weighted-input}. For the patch-limit tests
in Section~\ref{subsubsec:numerical-patch-limit}, we instead start each
$p$ from
\[
\omg_{{\rm ini},p}(x_1,s)
=1.1s^q\left(1-\frac{x_1^2+s^2}{1.55^2}\right)_+,
\]
sampling the widths of its weighted superlevel sets at the levels
$d_k$ in $0\leq d\leq16^q$ before projection.

\subsection{Patch boundary and comparison}
\label{app:num-scheme-patch}

\subsubsection{Energy maximization and local boundary refinement}
\label{app:num-scheme-patch-energy}
For the case of a vortex patch, all nonempty superlevel sets have the
same width $l(s)$ from Theorem~\ref{thm: boundary geometry}(\ref{item:core-shape}).
Thus a single level interval $0\leq c<1$ suffices in the representation
of Appendix~\ref{app:num-scheme-energy}. We follow the projected-energy
approach of Appendix~\ref{app:num-scheme-el}, imposing unit impulse
and the monotonicity in Theorem~\ref{thm: boundary geometry}(\ref{item:core-monotonicity}).

On $N_s$ uniform cells in $[0,2]$, we interpolate $l$ linearly with
$0\leq l\leq3$ and $l(2)=0$, and use two-point Gauss quadrature in
each vertical variable for the kernel \eqref{eq:num-scheme-kernel}.
The gradient and projection use an inner product weighted by the
impulse coefficients; the move toward the projected candidate is
shortened as needed for energy increase.

Near the top, the quadratic tangency in
Theorem~\ref{thm: boundary geometry}(\ref{item:core-top}) makes the exact lateral
slope unbounded. We therefore approximate this part of the computed
boundary by a polynomial graph $x_2=h(x_1)$ with $h'(0)=0$ and
$h''(0)<0$, as in Figure~\ref{fig:num-patch-ht}.
We impose concavity on this portion and match its position and slope
to the lateral boundary. We then maximize the full patch energy over the polynomial coefficients,
preserving unit impulse through a local adjustment of $l$ just below
the join. The corrected width remains nonincreasing, and the rest of
the boundary stays fixed. Neither stage uses the EL relation or the
patch computed by the iteration of Huang--Tong as input.

The four initial widths in Figure~\ref{fig:num-patch-initial}, before
projection, are
\[
\begin{aligned}
l_{\rm ini}^{\rm par}(s)&=2.08\left(1-(s/1.25)^2\right)_+,&
l_{\rm ini}^{\rm tent}(s)&=2.2(1-s/1.35)_+,\\
l_{\rm ini}^{\rm wide}(s)&=2.6\left(1-(s/1.05)^2\right)_+,&
l_{\rm ini}^{\rm circ}(s)&=\sqrt{(1.5^2-s^2)_+}.
\end{aligned}
\]
\subsubsection{Computation using the iteration of Huang--Tong}
\label{app:num-scheme-ht}
For an independent comparison, we implement the explicit iteration
of~\cite[Section~6]{HT2025} with an even profile $f_n$ satisfying
$f_n(\pm1)=0$. For the upper patch
$\Omg_n=\{(x_1,x_2):|x_1|<1,\ 0<x_2<f_n(x_1)\}$, the update is
\begin{equation}\label{eq:num-scheme-ht-update}
f_{n+1}(x_1)=
\frac{\psi[\bfone_{\Omg_n}](x_1,f_n(x_1))}{W_n},
\qquad W_n=\partial_{x_2}\psi[\bfone_{\Omg_n}](1,0).
\end{equation}
Its fixed points satisfy the EL free-boundary relation $\psi-Wx_2=0$.
For all comparisons, we use the same patch computed on the nodes
$x_{1,i}=\sin(\pi i/1024)$, $i=0,\ldots,512$, in $[0,1]$,
with even reflection to $[-1,1]$.

To compare the patch computed by the iteration of Huang--Tong with our variational patch
under the same normalization, we rescale it to unit impulse.
Let $I=\int_{\Omg_{\rm fin}}x_2\,\dd\bfx$ be the impulse of the computed
upper patch $\Omg_{\rm fin}$ before rescaling. We multiply both
coordinates and the speed by $I^{-1/3}$, then compare the normalized
patches using \eqref{eq:num-patch-distances}, without further fitting
or rescaling.

\subsubsection{Boundary distances}\label{app:num-boundary-distances}
{
For the Hausdorff distances in \eqref{eq:num-patch-distances} and \eqref{eq:num-patch-limit-distances}, we include the axis endpoints and approximate the free boundaries by line segments. For finite $p$, the vertices are roots of \eqref{eq:num-boundary-quotient}; for the variational patch, they are sampled from its piecewise-linear and polynomial boundary without EL correction. We compute the symmetric Hausdorff distance between the resulting polylines by measuring distances to their segments and adaptively subdividing source segments where necessary. Refining the finite-$p$ traces from about $3400$ to $6800$ vertices on the right-hand arc changes the values of $H_p$ in Table~\ref{tab:num-patch-limit-l2} by less than $1.3\times10^{-7}$. This checks the boundary sampling, while the solver and reference-patch discretizations remain separate sources of numerical error.

\subsection{Point-vortex comparison}
\label{app:num-scheme-concentration}

In the local coordinates of Section~\ref{subsec:numerical-point-vortex},
we apply projected energy ascent to the horizontal level widths of $f$,
without imposing monotonicity in $Y$. During EL correction, we adjust
the scale as well as the profile, determining $A,h$ from the two
normalization constraints and maximizing the energy over $\varepsilon/h$.
We accept the correction only when the energy does not decrease from
the previous iterate, up to tolerance. The final EL field is used
without further projection or normalization.

For $p=1.01$ and $1.005$, shown as open circles in
Figure~\ref{fig:num-point-concentration}, the relative $L^2$ EL
residual \eqref{eq:num-relative-el-l2} is about $2.8\%$ and $8.9\%$,
respectively. We interpret these two computations qualitatively only.
}

For the point-vortex limit in Theorem~\ref{thm:str_conv}(\ref{item:pvlim}), the stream function and traveling speed of the dipole obtained by
odd extension of $e^{-1/2}\delta_{(0,e^{1/2})}$ are
\begin{equation}\label{eq:num-point-streamfunction}
\psi_*(x_1,x_2)
=\frac{1}{4\pi e^{1/2}}
\log\paren{\frac{x_1^2+(x_2+e^{1/2})^2}{x_1^2+(x_2-e^{1/2})^2}},\qquad
W_*=\frac1{4\pi e}.
\end{equation}
These parameters are used only for comparison and are not imposed
in the computation.

For $H_p^*$ in \eqref{eq:num-point-boundary-distance}, we trace the final EL free boundary from the zero relative stream function, using its quotient by $x_2$ at the axis, and apply the polyline distance calculation in Appendix~\ref{app:num-boundary-distances}. Refining the finite-$p$ arcs from $321$ to $641$ vertices and the analytic separatrix from $2561$ to $5121$ vertices changes $H_p^*$ by less than $2.2\times10^{-6}$ for the exponents plotted. This checks boundary sampling, independently of the solver discretization and EL residuals.

\end{document}